\documentclass[11pt,reqno]{amsart}
\usepackage[a4paper,margin=27mm]{geometry}
\usepackage{amsmath,amssymb,mathtools,mathrsfs}
\usepackage{enumitem,booktabs,array,longtable}
\usepackage{needspace,tikz-cd}
\IfFileExists{lmodern.sty}{\usepackage{lmodern}\usepackage{microtype}}{}
\usepackage[starttoc]{rerunfilecheck} 
\usepackage[colorlinks=true,linkcolor=blue,citecolor=blue,urlcolor=blue]{hyperref}
\usepackage{bookmark}
\numberwithin{equation}{section}

\theoremstyle{plain}
\newtheorem{theorem}{Theorem}[section]
\newtheorem{lemma}[theorem]{Lemma}
\newtheorem{proposition}[theorem]{Proposition}
\newtheorem{corollary}[theorem]{Corollary}

\newtheorem{mainthm}{Theorem}

\theoremstyle{definition}
\newtheorem{definition}[theorem]{Definition}
\newtheorem{example}[theorem]{Example}
\newtheorem{assumption}[theorem]{Assumption}
\theoremstyle{remark}
\newtheorem{remark}[theorem]{Remark}
\newtheorem*{strategy}{Idea of the proof}
\newtheorem*{roadmap}{Overview}

\newcommand{\C}{\mathbb C}\newcommand{\Z}{\mathbb Z}
\newcommand{\R}{\mathbb R}\newcommand{\Q}{\mathbb Q}
\newcommand{\A}{\mathbb A}\newcommand{\PP}{\mathbb P}
\newcommand{\Gm}{\mathbb G_m}

\newcommand{\GL}{\mathrm{GL}}\newcommand{\SL}{\mathrm{SL}}
\newcommand{\PGL}{\mathrm{PGL}}

\newcommand{\der}{\mathrm{der}}

\newcommand{\Dol}{\mathrm{Dol}}
\newcommand{\B}{\mathrm B}
\newcommand{\MD}{M_{\Dol}}
\newcommand{\MB}{M_{\B}}
\newcommand{\UD}{U_{\mathrm D}}
\newcommand{\UB}{U_{\B}}
\newcommand{\sslash}{\mathbin{/\mkern-6mu/}}

\newcommand{\Cc}{C^{\circ}}
\newcommand{\fg}{\mathfrak g}\newcommand{\ft}{\mathfrak t}
\newcommand{\Nil}{\mathcal N}
\newcommand{\Bfl}{\mathcal B}
\DeclareMathOperator{\Spec}{Spec}
\DeclareMathOperator{\Hom}{Hom}\DeclareMathOperator{\End}{End}
\DeclareMathOperator{\tr}{tr}\DeclareMathOperator{\Gr}{Gr}
\DeclareMathOperator{\id}{id}\DeclareMathOperator{\Ad}{Ad}
\DeclareMathOperator{\ad}{ad}
\DeclareMathOperator{\Lie}{Lie}\DeclareMathOperator{\rank}{rank}
\DeclareMathOperator{\Pic}{Pic}\DeclareMathOperator{\Supp}{Supp}
\DeclareMathOperator{\im}{im}

\DeclareMathOperator{\pr}{pr}\DeclareMathOperator{\Ext}{Ext}

\newcommand{\Sp}{\mathrm{Sp}}
\makeatletter
\renewcommand{\l@part}{\@tocline{-1}{6pt plus1pt}{0pt}{}{\bfseries}}
\renewcommand{\part}{\@startsection{part}{0}{\z@}
  {1.4\linespacing plus .3\linespacing}{.5\linespacing}
  {\normalfont\large\bfseries\centering}}
\makeatother
\hypersetup{bookmarksdepth=2}
\hypersetup{pdftitle={The geometric P=W conjecture for reductive groups},pdfauthor={Pengfei Huang and Tao Su}}

\providecommand{\SO}{\mathrm{SO}}
\begin{document}

\title[Geometric $P=W$ for reductive groups]{The geometric $P=W$ conjecture for reductive groups}
\author{Pengfei Huang}
\address{School of Mathematics, Nanjing University, Nanjing 210093, China}
\email{pfhwangmath@gmail.com}
\author{Tao Su}
\address{Beijing Institute of Mathematical Sciences and Applications, Beijing, China}
\email{sutao@bimsa.cn}
\date{}

\begin{abstract}
The nonabelian Hodge correspondence identifies a moduli space of Higgs
bundles with a character variety. The geometric $P=W$ conjecture asks how
the character variety remembers the Hitchin map
at infinity.

We prove a corrected form of the conjecture for connected complex reductive
groups on compact connected Riemann surfaces, with or without punctures.
At the punctures we prescribe conjugacy-class closures with compatible,
intrinsically generic semisimple parts and arbitrary Jordan types.
For corresponding connected components $\UD$ and $\UB$ of the normalized
Dolbeault and Betti moduli spaces, we construct a homotopy commutative
square at infinity. The bottom map is a homotopy equivalence from the dual
boundary complex of $\UB$ to the link at infinity of the affinization $Z$ of $\UD$.
If $d=\dim_\C\UB>0$, then $d=2\dim_\C Z$ and both targets
are homotopy equivalent to $S^{d-1}/\Gamma$ for a finite subgroup
$\Gamma\subset\mathrm U(d/2)$.
For closed curves we may take $\Gamma=1$. On the three-punctured sphere
the adjoint group of $\Sp_{4a+2}$ gives a dual boundary complex of
homotopy type $\mathbb{RP}^{4a-1}$ for each $a\ge1$.

Parallel transport on successively finer graphs recovers the limiting
Hitchin coefficients from the growth of regular functions on the affine
variety $\UB$. A torus around a boundary crossing computes the degree of
the comparison. For punctured curves, periods and convexity give a
homeomorphism from the dual complex of a log Calabi--Yau compactification
to the link of a graded cone. Local residue conditions determine the
finite quotient structure of the cone.
\end{abstract}
\maketitle
\enlargethispage{2pt}
{\small\tableofcontents}
\section{Introduction}\label{sec:intro}

\subsection{Two moduli spaces and their ends}\label{sec:intro-two}
Throughout, $C$ is a compact connected Riemann surface of genus $g$,
$D=\{p_1,\ldots,p_k\}\subset C$ is a set of $k\ge0$ distinct points, called
\emph{marks} or \emph{punctures}, $C^\circ=C\setminus D$, and $G$ is a
connected complex reductive group. The nonabelian Hodge correspondence
relates two moduli spaces attached to $(C,D,G)$.

\smallskip\noindent\emph{The Betti side.}
Choose standard generators $a_1,b_1,\ldots,a_g,b_g,c_1,\ldots,c_k$ of
$\pi_1(C^\circ)$, where $c_i$ is a loop around $p_i$, subject to the single
relation $\prod_{j}[a_j,b_j]\prod_i c_i=1$. A homomorphism
$\rho:\pi_1(C^\circ)\to G$ is then the same as a tuple
\[
 (A_1,B_1,\ldots,A_g,B_g,M_1,\ldots,M_k)\in G^{2g+k},\qquad
 \prod_{j=1}^g[A_j,B_j]\prod_{i=1}^kM_i=1,
\]
where $[A,B]=ABA^{-1}B^{-1}$. The $M_i=\rho(c_i)$ are the \emph{peripheral
monodromies}. Require each $M_i$ to lie in a specified conjugacy-class
closure. Taking invariant functions under simultaneous conjugation gives
the affine \emph{character variety} $\MB$. Its points correspond to
completely reducible representations with these conditions, up to
conjugation (Definition~\ref{def:character-variety}).

\smallskip\noindent\emph{The Dolbeault side.}
For $G=\GL_n$, a (logarithmic) Higgs bundle is a holomorphic vector bundle
$E$ on $C$ with a \emph{Higgs field} $\Phi:E\to E\otimes K_C(D)$, that is,
an endomorphism-valued differential with at most simple poles at the marks;
for general $G$ one uses principal bundles with parahoric structure at the
marks (Section~\ref{sec:stein}). Fix homogeneous, algebraically independent generators
$P_1,\ldots,P_r$ of the algebra of invariant polynomials on
$\fg=\Lie G$, of degrees $m_1,\ldots,m_r$. The \emph{Hitchin map}
\cite{Hit87b} (for the rank-two determinant see
\cite[Theorem~8.1]{Hit87a})
\[
 H(E,\Phi)=\bigl(P_1(\Phi),\ldots,P_r(\Phi)\bigr)
       \in\bigoplus_{j}H^0\bigl(C,K_C(D)^{m_j}\bigr)
\]
recovers the characteristic coefficients for $\GL_n$ with the usual
generators. We use the moduli space $\MD$ of polystable Higgs bundles with
the weights, graded residues and degree conditions of Section~\ref{sec:stein}.
The Hitchin map is proper. On a normalized component we separate the
connected components of its fibres by Stein factorization. The resulting map
$h$ has abelian varieties as general fibres after choosing origins. In
positive dimension these compact fibres already distinguish the Dolbeault
space from the affine Betti space.

\smallskip\noindent\emph{The correspondence.}
The link between the two constructions is a harmonic metric. In rank
two the work of Hitchin and Donaldson relates self-duality to flat
connections \cite[\S4]{Hit87a}, \cite[pp.~127--131]{Don87}.
For the general harmonic-metric theory on compact manifolds see
\cite[pp.~361--364]{Cor88}, \cite[Theorem~1]{Sim88} and \cite[Corollary~1.3]{Sim92}.
At a puncture one controls the metric by a growth filtration
\cite[Synopsis, pp.~716--719]{Sim90}.
For principal bundles compare \cite[Theorems~5.1 and~6.6]{BGM20}.
For stable objects of degree zero, see the categorical correspondence of the first
author with Kydonakis, Sun and Zhao \cite[Theorem~6.15]{HKSZ25}. We treat the full
local automorphism groups, varying nilpotent orbits, the coarse topology and normalization
in Section~\ref{sec:stein}. The resulting
homeomorphism $\Psi$ allows us to compare two ways of going to infinity.

\smallskip\noindent\emph{The two ends.}
A neighbourhood of infinity contains the complement of a compact set.
First suppose that the Hitchin base is a vector space and that scaling
$\Phi$ preserves the data. The coefficient of degree $m_j$ scales by
$t^{m_j}$. Each positive dilation orbit away from zero meets a unit sphere
once. Properness therefore gives a map from the Dolbeault end to this
sphere. In general we use the link at infinity of the Stein base. In
particular, scaling a nonzero residue need not preserve its prescribed
class.

On the Betti side, suppose first that $\MB$ is smooth. Choose a smooth
projective compactification $\overline{\MB}$ with simple normal crossings
boundary $\partial\MB=\bigcup D_i$. The \emph{dual complex}
$\Delta(\partial\MB)$ of the pair $(\overline{\MB},\partial\MB)$ has one
vertex per $D_i$ and one simplex for each connected component of each
nonempty intersection of distinct $D_i$. This complex represents the
\emph{dual boundary complex} of $\MB$. Near the boundary, a partition of
unity on small tubes about the $D_i$ gives the barycentric coordinates of
a point of $\Delta(\partial\MB)$. We call this map the \emph{boundary evaluation}.
For singular spaces one must distinguish the resolution used to compute
the complex from the model used to evaluate points. Sections~\ref{sec:dual-complex}--\ref{sec:target}
make this distinction precise.
\begin{example}\label{ex:rank-one}
Let $C$ be an elliptic curve, $k=0$ and $G=\C^*$. The choice of the
generators $a,b$ identifies $\MB$ with $(\C^*)^2$. In the compactification
$(\PP^1)^2$ the boundary consists of the four curves $z_1=0,\infty$ and
$z_2=0,\infty$, and two of them meet exactly when they involve different
coordinates. Thus $\Delta(\partial\MB)$ is a square, which we draw as the
boundary of the cross-polytope $\{|x_1|+|x_2|=1\}\subset\R^2$ with vertices
$(\pm1,0)$, $(0,\pm1)$. Outside the compact real torus $|z_1|=|z_2|=1$ the map
\[
 (z_1,z_2)\longmapsto
 \frac{(\log|z_1|,\log|z_2|)}{|\log|z_1||+|\log|z_2||}
\]
represents the end evaluation up to homotopy (Section~\ref{jself:torus-detail}).
On the Dolbeault side $\MD=\Pic^0(C)\times H^0(C,K_C)$, and the Hitchin map is
the projection to the line $H^0(C,K_C)$, whose link at infinity is a circle.
The flat connection corresponding to a Higgs field $\phi\in H^0(C,K_C)$ differs
from a unitary one by $\phi+\bar\phi$, so
$\log|z_j|=\pm2\operatorname{Re}\int_{\gamma_j}\phi$ for the two handle
cycles $\gamma_j$ (with one sign for both). The real period map
$\phi\mapsto(\operatorname{Re}\int_{\gamma_1}\phi,\operatorname{Re}\int_{\gamma_2}\phi)$ is an
$\R$-linear isomorphism $H^0(C,K_C)\to\R^2$, so it induces a homeomorphism
from the circle of Hitchin directions onto the square, and the resulting square of maps commutes.
This is the simplest instance of the geometric $P=W$ conjecture.
\end{example}

\subsection{The geometric \texorpdfstring{$P=W$}{P=W} conjecture}\label{sec:intro-conjecture}
In the smooth setting with a spherical Hitchin link, the question of
Katzarkov, Noll, Pandit and Simpson
\cite[Conjecture~1.1, preprint version~1]{KNPS15} and Simpson
\cite[Conjecture~11.1]{Sim16} takes the following form. For
$d=\dim_\C\MB>0$ one seeks a homotopy commutative square
\[
\begin{tikzcd}[column sep=large]
 \text{(nbhd of $\infty$ in $\MD$)}\arrow[r,"\Psi"]\arrow[d,"\text{radial}\circ H"'] &
 \text{(nbhd of $\infty$ in $\MB$)}\arrow[d,"\text{evaluation}"]\\
 S^{d-1} \arrow[r,"\simeq"] & \Delta(\partial\MB) ,
\end{tikzcd}
\]
whose bottom arrow is a homotopy equivalence. In particular
$\Delta(\partial\MB)\simeq S^{d-1}$; this consequence is often called the
\emph{weak geometric $P=W$ conjecture} or the \emph{homotopy type
conjecture}. The name refers to the cohomological $P=W$ conjecture of
de~Cataldo, Hausel and Migliorini \cite[\S1.1, Theorem~1.1.1 and the
discussion following it]{dCHM12}. In the usual normalization the
perverse filtration of the Hitchin morphism corresponds to the weight
filtration on Betti cohomology by $P_i=W_{2i}=W_{2i+1}$. For twisted
$\GL_n$ on a curve of genus at least two, with coprime rank and degree,
the cohomological conjecture was proved by Maulik and Shen
\cite[Theorem~0.2]{MS24} and independently by Hausel, Mellit, Minets
and Schiffmann \cite[\S1.1, Corollary]{HMMS26}; see also the proof via Fourier
transforms in \cite[Theorem~0.4 and \S5.4]{MSY25}.
For a smooth $d$-fold $X$, the top weight detects the rational homology
of the dual boundary complex of $X$ \cite[Theorem~4.4]{Pay13}. As vector spaces,
\[
 \Gr^W_{2d}H^{2d-i}(X,\Q)\cong
 \widetilde H_{i-1}(\Delta_\infty(X),\Q).
\]
Under their Assumption~6.2.5, Mauri, Mazzon and Stevenson deduce the
highest-weight comparison from the geometric conjecture
\cite[Theorem~A]{MMS22}. Rational homology alone cannot distinguish an
odd sphere from real projective space of the same dimension.
Theorem~\ref{thm:psp-intro} exhibits both.

\smallskip\noindent\emph{Previous results.}
For $\SL_2$ on the punctured sphere, Komyo treated five punctures
\cite[Theorem~6.2]{Kom15} and Simpson proved the sphere result
under his very genericity condition
\cite[Theorem~1.1 and Condition~7.1]{Sim16}.
For punctured surfaces of arbitrary genus, Farajzadeh-Tehrani and Frohman
construct relative compactifications and identify the associated moment
polytope complex as a sphere \cite[Theorems~1.6--1.7, v3]{FTF23}.
The second author proved the sphere result by a cell decomposition for nonempty
tame $\GL_n$ character varieties with generic semisimple classes and at least one
regular semisimple class \cite[Definition~1.1, Assumption~1.4
and Theorem~3.10]{Su26a}. A related calculation by the same author gives a sphere for nonempty
microlocal rank-one Betti spaces on the projective line with one irregular
point, generic twisted semisimple monodromy and braid closure of the form
$\Delta\beta\Delta$, with $\beta$ positive and $\Delta$ the positive half
twist \cite[Definition~2.19 and Theorem~4.7]{Su25}. The full square
is known in fewer cases. Mauri, Mazzon and Stevenson proved it in rank one on
a compact curve and for $\GL_n,\SL_n$ on an elliptic curve
\cite[Theorem~B]{MMS22}. Szab\'o treated Painlev\'e~VI with nilpotent
Higgs residues \cite[Theorem~1]{Sza19} and studied the other Painlev\'e
spaces \cite[Theorem~2 and \S4 of the preprint]{Sza21}.
N\'emethi and Szab\'o gave a plumbing proof for the smooth Painlev\'e
surfaces with the comparison diffeomorphism in their hypotheses
\cite[Theorem~1]{NS22}. For the three-punctured sphere, Eper and
Szab\'o proved the rank-three comparison for their $\widetilde E_6$ data
\cite[Theorem~1.1 and \S2.2]{ES26}.

In our earlier joint work we proved the square for $\SL_2$ and $\GL_2$
on closed curves of genus at least two \cite[Theorem~1.1]{HS26a}.
For smooth projective varieties with nilpotent fundamental group,
Bolognese, Felisetti, Gross, K\"uronya, Nam and Ulirsch treat the
component of the trivial representation for connected reductive $G$,
using its normalization in the geometric comparison
\cite[Theorems~A and~C]{BFGKNU26}.
For marked curves under the genericity hypotheses below, the second
author proved that the normalized Betti components admit log Calabi--Yau
compactifications \cite[Theorem~A]{Su26b} and that the perverse and weight
filtrations agree on rational intersection cohomology \cite[Theorem~A]{Su26c}.
Here we compare the homotopy classes of the maps themselves.

\smallskip\noindent\emph{Three corrections.}
The moduli spaces can be singular and the Hitchin coefficients need not
provide the right target for the comparison. Following the approach to
singular spaces in \cite[\S4.2]{MMS22}, we specify three conventions.
\begin{enumerate}
\item \emph{Normalize.} Write $\UD$ and $\UB$ for corresponding connected
components of the normalizations of $\MD$ and $\MB$, respectively
(Section~\ref{sec:prescription}).
\item \emph{Replace the Hitchin base by the affinization.} Let
$Z=\Spec\Gamma(\UD,\mathcal O_{\UD})$ be the affinization of $\UD$
and $h:\UD\to Z$ the canonical map. By Stein
factorization $H=\pi\circ h$ with $\pi$ finite and $h$ with connected
fibres. The point $h(m)$ records both $H(m)$ and the connected component
of its fibre containing $m$ (Example~\ref{ex:why-affinization}).
\item \emph{Prescribe closures of conjugacy classes, and allow a finite
quotient.} Prescribing exact classes instead of their closures can make the
dual boundary complex disconnected (Section~\ref{sec:fricke}). Even with
closures, the link of $Z$ is in general only a finite quotient of a sphere
(Theorem~\ref{thm:psp-intro}).
\end{enumerate}

\subsection{Hypotheses and main results}\label{sec:intro-results}
At each mark $p_i$ fix a conjugacy class $\mathcal O_i\subset G$, let
$Y_i=\overline{\mathcal O_i}$ be its closure, and let $s_i$ be the
semisimple part of an element of $\mathcal O_i$ (Jordan decomposition,
Section~\ref{sec:groups}). We assume:
\begin{enumerate}[label=\textup{(H\arabic*)}]
\item\label{H:compatible} \emph{Compatibility:} $\prod_i s_i=1$ in the torus
$G/[G,G]$.
\item\label{H:generic} \emph{Intrinsic genericity} (for $k>0$): no choice of
conjugates of the $s_i$ inside a proper parabolic subgroup $Q$ has product
$1$ in $Q/[Q,Q]$ (Definition~\ref{def:generic}).
\end{enumerate}
These hypotheses impose no further restriction on the Jordan types.
When $k=0$ we include every topological type represented by a flat
$G$-bundle, called a \emph{flat sector}. Its class in $\pi_1(G)$ is
torsion, since every character line bundle is flat and the kernel of
$\pi_1(G)\to\pi_1(G/[G,G])$ is finite.

Fix corresponding connected components $\UD\subset\MD^\nu$ and
$\UB\subset\MB^\nu$, where $\nu$ denotes normalization. The induced map
$\Psi:\UD\to\UB$ is a homeomorphism
(Proposition~\ref{prop:NAH-homeo} and Lemma~\ref{lem:normalization-lift}).
Since $\MB$ is affine and normalization is finite, $\MB^\nu$ is affine.
Hence its closed component $\UB$ is affine as well. Write
\begin{itemize}
\item $d=\dim_\C\UB=\dim_\C\UD$;
\item $Z=\Spec\Gamma(\UD,\mathcal O_{\UD})$ for the affinization, $h:\UD\to Z$
for the canonical map, and $b=\dim_\C Z$;
\item $L_\infty Z$ for the link at infinity of $Z$, represented by a large
level set of a continuous proper semialgebraic exhaustion, and $r_Z$ for the projection
of a neighbourhood of infinity onto it (Section~\ref{sec:target});
\item $\Delta_\infty(\UB)$ for the dual boundary complex of $\UB$ (Section~\ref{sec:dual-complex}), $K_{\B}$ for a model
and $e_{\B}$ for its boundary evaluation (Section~\ref{sec:target}).
\end{itemize}

\begin{mainthm}[The corrected geometric $P=W$ conjecture]\label{thm:both}
Let $G,C,D,\UD,\UB$ be as above, with \ref{H:compatible} and \ref{H:generic}.
\begin{enumerate}[label=\textup{(\alph*)}]
\item \emph{The square.} Let $E_{\mathrm D}$ be a sufficiently small
neighbourhood of infinity in $\UD$ and put $E_{\B}=\Psi(E_{\mathrm D})$.
There is a homotopy equivalence $\beta:K_{\B}\to L_\infty Z$ for which the square
\begin{equation}\label{eq:square}
\begin{tikzcd}[column sep=large]
 E_{\mathrm D} \arrow[r,"\Psi"]\arrow[d,"r_Z h"'] & E_{\B}\arrow[d,"e_{\B}"]\\
 L_\infty Z & K_{\B}\arrow[l,"\beta"']
\end{tikzcd}
\qquad \beta e_{\B}\Psi\simeq r_Z h
\end{equation}
is homotopy commutative.
\item \emph{The finite quotient.} If $d>0$, then $d=2b$ and
\[
      \Delta_\infty(\UB)\simeq K_{\B}\simeq L_\infty Z\simeq S^{d-1}/\Gamma
\]
for some finite subgroup $\Gamma\subset\mathrm U(b)$.
For a closed curve one may take $\Gamma=1$.
\end{enumerate}
If $d=0$ then $\UD$ and $\UB$ are points and both ends are empty.
\end{mainthm}

Here $S^{d-1}/\Gamma$ is the ordinary orbit space of the unit sphere in
$\C^b$; nontrivial stabilizers are allowed. Theorem~\ref{thm:both} is proved
at the end of Section~\ref{sec:rank-test}, from Theorems~\ref{thm:comparison}
and~\ref{thm:marked-quotient} below and the closed-curve results of
Section~\ref{sec:calculations}. For semisimple parts that are not
intrinsically generic one can ask the same questions whenever the
normalized moduli spaces and the end maps are defined; we do not treat
this case.

An arbitrary homotopy equivalence $K_{\B}\to L_\infty Z$ need not
make \eqref{eq:square} commute up to homotopy. To construct one that does,
we recover the limiting Hitchin coefficients from the growth of regular
functions on $\UB$. Each such function grows at most polynomially in a
fixed system of affine generators, so we measure growth on a logarithmic scale.

\begin{mainthm}[Comparison of the maps]\label{thm:comparison}
Suppose $d>0$ and either $k>0$ or $g\ge2$. Fix affine generators $g_1,\ldots,g_N$
of $\C[\UB]$ and put $R=1+\max_i\log^+|g_i|$, the \emph{logarithmic height}.
Let $\overline{\UB}^{\log}$ be the compactification of $\UB$ recording the limits
of $|f|^{1/R}$ for all $f\in\C[\UB]$ (Lemma~\ref{lem:actual-log-path}).
\begin{enumerate}
\item For each basic invariant $P_j$ of degree $m_j$, the normalized Hitchin
coefficient $R^{-m_j}P_j(\Phi)$, transported to $\UB$ by $\Psi$, extends
continuously to $\overline{\UB}^{\log}$. The extended tuple of coefficients is
nowhere zero on the boundary.
\item The affinization $Z$ is isomorphic to a positively graded normal affine
cone $Z_0$ of dimension $b=d/2$. There is a map $\beta$ satisfying the
homotopy in \eqref{eq:square}, and $\beta$ has degree $\pm1$.
\item If $k>0$, the radial map $u_1$ from the crepant dual complex $K$
(Section~\ref{sec:target}) to the link of $Z_0$ is a homeomorphism. In all
cases $\beta$ is a homotopy equivalence.
\end{enumerate}
\end{mainthm}

To pass from degree $\pm1$ to a homotopy equivalence we use
different arguments for closed and punctured curves. For punctured
curves we prove injectivity even over the singular values.
In genus one without punctures, Proposition~\ref{je:proposition}
computes the square directly.

\begin{mainthm}[Finite sphere quotients]\label{thm:marked-quotient}
Let $k>0$ and $d=2b>0$. Under \ref{H:compatible} and \ref{H:generic}, for
every connected reductive group $G$ there is a finite subgroup
$\Gamma\subset\mathrm U(b)$ such that
\[
        \Delta_\infty(\UB)\simeq L_\infty Z\simeq S^{d-1}/\Gamma .
\]
There is no restriction on the central isogeny type of $G$ or on the
allowed Jordan types.
\end{mainthm}

We call $Z_0$ a \emph{graded finite linear quotient} if it is
isomorphic as a graded variety to $V/J$ for a positively graded vector
space $V$ and a finite group $J$ of graded linear automorphisms.
By Lemma~\ref{lem:weighted-linear-link} this description implies the
required statement about the link. We need the description for only
one complex structure on the marked surface. Theorem~\ref{thm:comparison}
then identifies the link for every other complex structure, up to homotopy,
with the same dual boundary complex $\Delta_\infty(\UB)$
(Section~\ref{sec:uniform-vertex}).

The group $\Gamma$ can be nontrivial, even when all prescribed classes are
semisimple.

\begin{mainthm}[Real projective spaces; Theorem~\ref{thm:psp}]\label{thm:psp-intro}
Let $a\ge1$, $H=\Sp_{4a+2}(\C)$ and $G=H/\{\pm I\}$. There are three closed
conjugacy classes of $G$ on the three-punctured sphere satisfying
\ref{H:compatible} and \ref{H:generic} for which a normal component $\UB$ of
dimension $d=4a$ has
\[
 \Delta_\infty(\UB)\simeq\mathbb{RP}^{d-1},
\]
and the dual complex of a projective dlt log Calabi--Yau compactification is
PL homeomorphic to $\mathbb{RP}^{d-1}$. For the corresponding component with
product-one lifts to $H$ the two conclusions hold with $S^{d-1}$.
\end{mainthm}

When is the quotient a sphere? Besides closed curves and tori, this happens
for \emph{full spectral prescriptions}, where each local condition is a whole
fibre of the adjoint quotient $G\to G\sslash G$
(Corollary~\ref{cor:spectral-sphere}, for $2g+k\ge3$), and for groups whose
simple factors are all of type $A$ or $G_2$, with arbitrary closures
(Corollary~\ref{cor:sphere-cases}). For full spectral data and $d>0$ we also find $d$
explicit trace functions which identify a neighbourhood of a regular
connected component of a Hitchin fibre with a finite covering of a region in $(\C^*)^d$ and compute
the winding lattice (Proposition~\ref{prop:finite-trace-sector}).

\smallskip\noindent\emph{A companion paper.}
In \cite[Theorems~1.1--1.3]{HS26b}, which we plan to post on arXiv shortly,
we give a new proof of the geometric $P=W$ conjecture by a different
method for $\SL_n$ and $\GL_n$ on unpunctured curves of genus $g\ge2$,
for every $n\ge2$ and every degree $\ell\in\Z$. The Betti relation is
$\prod_{j=1}^g[A_j,B_j]=e^{2\pi i\ell/n}I_n$. For $\SL_n$ we fix
$\det E\simeq\mathcal O_C(\ell p)$ for a chosen $p\in C$ and require
$\tr\Phi=0$.
The case $\ell=0$ is common to both papers. Other degrees need
not satisfy \ref{H:generic} when the twist is viewed as a local
condition. For example, if $n=4$ and $\ell=2$, both diagonal blocks
of $-I_4$ have determinant one for the parabolic of type $(2,2)$.

Both proofs compare a regular Hitchin fibre with a small torus around a boundary crossing
and use an ordered cover to compute the dual boundary complex. Here we
recover the normalized Hitchin coefficients on the entire logarithmic
boundary (Theorem~\ref{thm:comparison}(1)). In the companion paper
we deduce the comparison from estimates for finitely many traces
over an arbitrarily small ball about one suitably chosen Hitchin direction.

\subsection{Strategy of the proof}\label{sec:intro-strategy}
How much of the Higgs field can we recover from the growth of
regular functions on $\UB$? Place Hermitian norms at the vertices of
a fine equivariant graph on a finite cover of $C$. On each edge
record the ordered logarithms of the singular values of transport.
Unlike the norm alone, these lists distinguish opposite cubic
differentials (Section~\ref{sec:coefficient-measurement}).
Exterior powers lead to finitely many linear inequalities with
right-hand sides $R^{-1}\log|h_l|$ for regular functions $h_l$.
Minimize a quadratic form subject to these inequalities.
Taking logarithmic limits for each fixed mesh and then refining
the mesh recovers the directional eigenvalues in mean square
(Lemma~\ref{lem:valued-measurement} and \eqref{eq:mesh-projection}).
Polynomial interpolation in the direction gives the normalized
Hitchin coefficients.

A point $w$ of the cone over the crepant dual complex $K$ prescribes
a monomial valuation. The preceding limits along $w$ give a continuous
homogeneous map $u:C(K)\to Z_0$. Its map of links $u_1$ makes the
square commute up to homotopy (Lemma~\ref{lem:end-factor}).
To compute the degree, compare a regular fibre $F$ of the Stein map
with the torus $T$ of arguments around a crossing of $d$ boundary
divisors. Capping the classes from the two ends with the fundamental
class and using a local fibration chart gives in $H_d(\UD;\Z)$
\[
   [F]=\pm(\deg u_1)[T],\qquad [T]=m[F]\quad(m\in\Z).
\]
Since $[F]$ has infinite order, $\deg u_1=\pm1$. For closed curves of
genus $g\ge2$ this suffices. The Hitchin base is a vector space,
and sewing pairs of pants identifies $K$ with a PL sphere
(Appendix~\ref{sec:trinion-order}).

For punctured curves, scaling the Higgs field can change the prescribed
semisimple residues. Vary them to zero while keeping the graded nilpotent
conditions. The joint Stein base is $\A^1\times Z_0$
(Propositions~\ref{prop:rotation-family} and~\ref{prop:stein-product}).
Over regular values a Lagrangian intersection argument compares
the real action coordinates $I$ with the meridian periods,
\[
                     P^{\mathsf T}I(u(w))=Aw .
\]
The residue matrix $A$ is invertible (Appendix~\ref{sec:real-residue}).
The chamber maps have the same orientation sign. The degree gives
injectivity away from the images of faces and, by perturbation,
over all regular values. Convexity
of the limiting energy, expressed in periods, prevents different
sheets from meeting over singular values
(Proposition~\ref{prop:singular-separation}).

Finally, on a convenient marked curve we reduce the graded quotient
question to simply connected simple groups. In dimension at most two
a finite dominant map from a smooth germ suffices
(Proposition~\ref{prop:two-residual}). In higher dimensions we compare
the global characteristic differentials with their Taylor expansions
at the marks. Central translations preserve the base, and under
the normality hypothesis of Proposition~\ref{prop:move-flags}
refining flags recovers the original base by a finite quotient.
The table in Section~\ref{sec:case-proof} lists the remaining
calculations by type.

\subsection{Organization}\label{sec:intro-organization}
Part~\ref{part:common} sets up the comparison and computes the degree
under Assumption~\ref{ass:inputs}. Parts~\ref{part:closed}
and~\ref{part:marked} complete the proof for closed and punctured
curves, respectively. Part~\ref{part:applications} gives sphere criteria
and examples with the homotopy type of real projective space.
\begin{center}\small
\begin{tabular}{p{0.3\linewidth}p{0.24\linewidth}p{0.36\linewidth}}
\toprule
Statement & Proved in & Results used\\\midrule
Theorem~\ref{thm:comparison}(1) & \S\ref{sec:geom-inputs} & App.~\ref{sec:sampled-edge}, Lemma~\ref{lem:actual-log-path}\\
Theorem~\ref{thm:comparison}(2) & \S\ref{sec:marked-degree} & Assumption~\ref{ass:inputs}, Lemma~\ref{lem:end-factor}\\
Assumption~\ref{ass:inputs}, $k=0$ & \S\ref{sec:closed-degree} & App.~\ref{sec:degree-test-round}\\
Assumption~\ref{ass:inputs}, $k>0$ & \S\S\ref{sec:geom-analytic}--\ref{sec:regular-tori} & Props.~\ref{prop:rotation-family}, \ref{prop:stein-product}\\
Theorem~\ref{thm:comparison}(3), $k=0$ & \S\ref{sec:closed-degree} & App.~\ref{sec:trinion-order}\\
Theorem~\ref{thm:comparison}(3), $k>0$ & \S\ref{sec:regular-box} & App.~\ref{sec:real-residue}, App.~\ref{sec:period-appendix}\\
Theorem~\ref{thm:both}, $k=0$ & \S\ref{sec:calculations} & Prop.~\ref{je:proposition}, \S\ref{sec:closed-degree}\\
Theorem~\ref{thm:marked-quotient} & end of \S\ref{sec:rank-test} & \S\S\ref{sec:recognize-link}--\ref{sec:rank-test}, App.~\ref{sec:degree-test-round}\\
Theorem~\ref{thm:psp-intro} & \S\ref{sec:psp} & \S\ref{sec:volumes}\\
\bottomrule
\end{tabular}
\end{center}

\subsection{Conventions and notation}\label{sec:intro-conventions}
All varieties are over $\C$ and points are closed points unless stated
otherwise. The \emph{normalization} of a reduced variety is taken componentwise;
on a normal variety, connected components are irreducible. For a finite group
$J$ acting on $V$, $V/J$ denotes the quotient variety
$\Spec\C[V]^J$ when $V$ is affine, and the orbit space when $V$ is a
topological space. We use \emph{homotopy equivalent} ($\simeq$) and
\emph{PL homeomorphic} ($\cong_{\rm PL}$). A \emph{cone} is a normal affine
variety $\Spec A$ with a positive grading $A=\bigoplus_{j\ge0}A_j$, $A_0=\C$;
its unique fixed point is the \emph{vertex}.

Unless a local convention is specified, $k$ counts the marks,
$d=\dim_\C \UB$ and $b=\dim_\C Z$. The equality $d=2b$ is a conclusion
of Theorem~\ref{thm:both}.

\begin{center}\small
\begin{longtable}{p{0.22\linewidth}p{0.7\linewidth}}
\toprule
Symbol or term & Meaning and place of definition\\\midrule
$C,D,C^\circ,g,k$ & curve, set of marks, punctured curve, genus, number of marks\\
$G$, $T$, $W$, $r$ & connected reductive group, maximal torus, Weyl group, rank (\S\ref{sec:groups})\\
$\mathcal O_i$, $Y_i$, $s_i$ & prescribed class, its closure, its semisimple part (\S\ref{sec:prescription})\\
$\UD$, $\UB$, $\Psi$ & corresponding components of $\MD^\nu$ and $\MB^\nu$ and the homeomorphism $\Psi:\UD\to\UB$ (\S\S\ref{sec:prescription}--\ref{sec:stein})\\
$E_{\mathrm D}$, $E_{\B}$ & neighbourhoods of infinity in $\UD$ and $\UB$ with $E_{\B}=\Psi(E_{\mathrm D})$ (Theorem~\ref{thm:both})\\
$H$, $B$ & Hitchin morphism and its reduced affine image (\S\ref{sec:stein})\\
$Z$, $h$, $\pi$ & affinization $\Spec\Gamma(\UD,\mathcal O_{\UD})$, Stein map $h:\UD\to Z$, finite map $\pi:Z\to B$ (\S\ref{sec:stein}); also called the \emph{Stein base}\\
\emph{exact locus} & peripheral monodromies in the prescribed classes on $\UB$, or graded residues in the corresponding exact orbits on $\UD$ (\S\S\ref{sec:prescription}--\ref{sec:stein})\\
$\Delta(E)$, $\Delta_\infty(U)$ & dual complex of an SNC pair $(\bar V,E)$ and dual boundary complex of a quasi-projective variety $U$ (\S\ref{sec:dual-complex})\\
$K$, $K(D)$, $K_{\B}$, $e_{\B}$ & dual complex of the chosen crepant model, dual complex of a dlt pair $(Y,D)$, model of $\Delta_\infty(\UB)$, evaluation map (\S\ref{sec:target})\\
$L_\infty Z$, $r_Z$ & link at infinity of $Z$ and the projection to it (\S\ref{sec:target})\\
$R$ & logarithmic height $1+\max_i\log^+|g_i|$ (Theorem~\ref{thm:comparison})\\
\emph{homogeneous endpoint} & the fibre at $s=0$ of the residue deformation (Proposition~\ref{prop:rotation-family})\\
$Z_0$, $L(Z_0)$ & \emph{homogeneous Stein base}, a positively graded cone, and its unit link (Proposition~\ref{prop:stein-product}, \S\ref{sec:geom-inputs})\\
$u$, $u_1$ & homogeneous map $C(K)\to Z_0$ and the induced map of links (\S\ref{sec:geom-inputs})\\
\emph{graded finite\newline linear quotient} & cone isomorphic to $V/J$ with $J$ finite acting by graded linear maps (\S\ref{sec:uniform-vertex})\\
\emph{lift sector}, \emph{labelled component} & choice of central element and lifted local data through a central isogeny (\S\ref{sec:groups}); a component carrying such labels\\
\emph{effective mark} & a mark whose facet is not hyperspecial or whose graded residue is nonzero (\S\ref{sec:uniform-local-global-link})\\
\emph{full spectral fibre} & a whole fibre of $G\to G\sslash G$ (\S\ref{sec:directed-periods})\\
\bottomrule
\end{longtable}
\end{center}

\Needspace{8\baselineskip}
\part{The comparison at infinity}\label{part:common}
\section{Background and setup}\label{sec:setup}

\begin{roadmap}
Sections~\ref{sec:groups}--\ref{sec:cameral} recall standard facts on
reductive groups, nilpotent orbits, parahoric subgroups and cameral covers;
a reader familiar with them can skip ahead and return when needed.
Sections~\ref{sec:prescription}--\ref{sec:stein} define the moduli spaces in
Theorem~\ref{thm:both} and prove their basic properties: normality and a
codimension estimate (Proposition~\ref{prop:normal-codim}), the
nonabelian Hodge homeomorphism on normalizations
(Proposition~\ref{prop:NAH-homeo} and Lemma~\ref{lem:normalization-lift}),
and the Stein factorization of the Hitchin morphism
(Proposition~\ref{prop:identify-actual-base}).
Sections~\ref{sec:dual-complex}--\ref{sec:target} define the dual boundary
complex, the link at infinity and the two evaluation maps in
\eqref{eq:square}, and show that they do not depend on choices.
Section~\ref{sec:fricke} explains why we prescribe closures of conjugacy
classes.
\end{roadmap}

\subsection{Reductive groups}\label{sec:groups}
We recall the notation for a connected complex reductive group $G$.
For background see \cite[Chs.~6--8]{Spr98} and
\cite[Chs.~3 and~5]{CM93}.

\smallskip\noindent\emph{Tori, roots and Weyl groups.}
A \emph{maximal torus} $T\subset G$ is a maximal subgroup isomorphic to
$\Gm^r$; $r$ is the \emph{rank}. Write $X_*(T)$ and $X^*(T)$ for the lattices
of cocharacters and characters, and $\ft=\Lie T$. The \emph{Weyl group}
$W=N_G(T)/T$ is finite and acts on $T$, $\ft$ and $X_*(T)$. A \emph{Borel
subgroup} is a maximal connected solvable subgroup. A \emph{parabolic
subgroup} $Q$ is one containing a Borel subgroup. The quotient of $Q$ by its
unipotent radical (its maximal connected normal unipotent subgroup) is
reductive and is realized inside $Q$ as a \emph{Levi subgroup}. The
\emph{abelianization} $G/[G,G]$ is a torus; here $[G,G]$ is the subgroup
generated by commutators $[A,B]=ABA^{-1}B^{-1}$.

\smallskip\noindent\emph{Jordan decomposition and complete reducibility.}
Every $M\in G$ has a unique \emph{Jordan decomposition} $M=su$ with $s$
semisimple, $u$ unipotent and $su=us$. In a faithful matrix
representation $s$ is diagonalizable and $u-I$ is nilpotent. Hence a
conjugacy-class closure can contain several unipotent classes over the same
semisimple class. A homomorphism $\rho$ into $G$ is \emph{completely
reducible} if, whenever a parabolic subgroup $Q$ contains $\rho$, some Levi
subgroup of $Q$ contains $\rho$ \cite[\S3.2.1]{Ser05}. For matrices this says that
each invariant subspace has an invariant complement.

\smallskip\noindent\emph{Central isogenies and lift sectors.}
A surjective homomorphism with finite central kernel is a \emph{central
isogeny}. Every connected reductive group receives a central isogeny
\[
 \widetilde G=Z(G)^\circ\times G_{\der}^{\rm sc}\longrightarrow G
\]
from the product of the identity component of its centre and the simply
connected cover of its derived group, which is a product of simply connected
simple groups. The classical simply connected groups of types
$A_r,B_r,C_r,D_r$ are $\SL_{r+1}$, $\operatorname{Spin}_{2r+1}$, $\Sp_{2r}$
and $\operatorname{Spin}_{2r}$; a spin group is the simply connected double
cover of the special orthogonal group. Lifting a tuple satisfying the surface
relation across a central isogeny can change the central element on the
right of the relation. A choice of this central element and of lifted
peripheral data is a \emph{lift sector}; a component of a moduli space
together with such a choice is a \emph{labelled component}.

\smallskip\noindent\emph{Reflection groups.}
A \emph{pseudoreflection} is a nonidentity element of finite order
in $\GL(V)$ fixing a hyperplane pointwise. For a finite subgroup
$J\subset\GL(V)$ the invariant ring $\C[V]^J$ is polynomial if and only
if $J$ is generated by pseudoreflections. This is the
\emph{reflection invariant theorem} of Shephard--Todd
\cite[Theorem~5.1 and \S\S6--8]{ST54}.
See also Chevalley \cite[Theorem~(A)]{Che55} for polynomiality
in the case of generating reflections of order two.

\subsection{Nilpotent orbits and \texorpdfstring{$\mathfrak{sl}_2$}{sl2}-triples}\label{sec:nilpotent}
An \emph{$\mathfrak{sl}_2$-triple} is $(e,h,f)$ with
$[h,e]=2e$, $[h,f]=-2f$ and $[e,f]=h$. By the Jacobson--Morozov theorem
\cite[Theorem~3.3.1]{CM93} every nonzero nilpotent $e\in\fg$ lies in such a
triple. Here is a short proof. Let $S$ be a maximal torus of $Z_G(e)$.
The nilpotent element $e$ belongs to the derived algebra $\mathfrak l$
of $\Lie Z_G(S)$, since its projection to the toral quotient vanishes.
Every element of $\mathfrak l^e$ is nilpotent. Otherwise its semisimple
part would generate an algebraic torus commuting with $S$ and $e$,
enlarging $S$ since $S$ meets the derived group in a finite group.

For the Killing form of $\mathfrak l$, invariance gives
$(\mathfrak l^e)^\perp=[e,\mathfrak l]$. Commuting nilpotents have
trace-zero product in the adjoint representation, so $e$ belongs to
this orthogonal complement. Solve $[h,e]=2e$ and replace $h$ by its
semisimple part. The centralizer $\mathfrak l^e$ is stable under
$\operatorname{ad} h$. Its nonzero weight spaces are orthogonal to $h$ by invariance,
and its zero weight space by the same trace calculation. Thus we may
solve $[e,f]=h$. Taking the weight $-2$ part of $f$ gives the three
relations.

A nilpotent $e$ is \emph{regular} (or \emph{principal}) if
$\dim\fg^e=r$, where $\fg^e$ is its centralizer; regular nilpotents form a
single dense orbit in the nilpotent cone $\Nil\subset\fg$.
Indeed the cone is the image of $G$ times the nilradical of a Borel,
by the triple and a choice of positive roots. The simple root vectors
with all coefficients nonzero have regular sum
\cite[Lemma~3.1.1]{Ric17}. The orbit of such a sum has dimension
$\dim G-r$, the upper bound obtained by allowing the Borel to vary.
Irreducibility gives uniqueness. See also \cite{Kos63}.
The \emph{flag variety} $\Bfl$ parametrizes Borel subalgebras. For a
nilpotent $e$ the \emph{Springer fibre} is the variety of Borel subalgebras
containing $e$. For a parabolic $P\subset G$ the moment map
$T^*(G/P)\to\fg$ (using an invariant pairing) sends a flag and an
element of the corresponding nilradical to that element. Its image is
irreducible and consists of nilpotents, so finiteness of nilpotent orbits
gives a unique dense orbit, the \emph{Richardson orbit}. In the classical
groups the Jordan partition, with the relevant parity conditions,
determines a nilpotent orbit except that a very even partition (all
parts even, each with even multiplicity) gives two $\SO_{2n}$-orbits
\cite[\S5.1]{CM93}. See Example~\ref{ex:SO10} and
Section~\ref{sec:BCDraw}.

\subsection{Loop groups, parahoric subgroups and affine Springer fibres}\label{sec:parahoric}
In a coordinate $t$ at a mark put $F=\C((t))$ and $\mathcal O=\C[[t]]$.
We use the connected parahorics of Bruhat--Tits
\cite[\S5.2]{BT84}. The roots determine affine hyperplanes
$\alpha(x)=j$, $j\in\Z$, in $X_*(T)\otimes\R$. The connected components
of the complement are \emph{alcoves}. Their open faces, including
the alcoves, are the \emph{facets}. For $x$ in a facet the connected
parahoric is generated by $T(\mathcal O)$ and the root subgroups with
parameter of order at least $\lceil-\alpha(x)\rceil$. The full fixer
can be larger. Section~\ref{sec:stein} treats the additional
changes of frame separately. The corresponding
\emph{parahoric Lie lattice} has torus part $\ft[[t]]$ and root lines
\[
 t^{\lceil-\alpha(x)\rceil}\fg_\alpha[[t]].
\]
Its radical uses the strict inequality $j+\alpha(x)>0$ on exponents and
$t\ft[[t]]$ on the torus; equality gives the root lines of the reductive
quotient. These descriptions follow by giving $t^jE_\alpha$ weight
$j+\alpha(x)$ in the filtered bundle. A point at which every root is
integral is \emph{hyperspecial}; the standard hyperspecial parahoric is
$P=G(\mathcal O)$. Interiors of alcoves give \emph{Iwahori} subgroups; the
inverse image of a Borel subgroup under evaluation at $t=0$ is an Iwahori
subgroup. For $\GL_n$ this amounts to remembering a complete flag in the
reduction of a lattice modulo $t$.

For a parahoric $P\subset G(F)$ with Lie algebra $\mathfrak p$, the
\emph{affine Springer fibre} of $\gamma\in\fg(F)$ is the space of cosets
$gP$ with $\Ad(g^{-1})\gamma\in\mathfrak p$. The centralizer of $\gamma$ in
$G(F)$ acts on it, and its orbits distinguish the integral choices of local
lattice or flag. If $\gamma$ is regular semisimple and topologically
nilpotent (its positive-degree invariant coefficients vanish modulo $t$),
the Weyl type of $\gamma$ records the monodromy of its Cartan eigenvalues
around $t=0$; $\gamma$ is \emph{shallow} when its discriminant has the least
possible order for that type \cite[Definition~1.6 and (1.1)]{Yun21}.

\subsection{Cameral covers and abelian fibrations}\label{sec:cameral}
For $\GL_n$ the characteristic equation of $\Phi$ cuts out the
\emph{spectral curve} in the total space of $K_C(D)$. A point of the
curve records one eigenvalue. For general $G$ one can instead record
a lift of the characteristic to the Cartan. In a local trivialization of
$K_C(D)$ pull back $\ft\to\ft/W$ along the invariant coefficients of
$\Phi$. The local covers glue to the \emph{cameral cover}
\cite[Definition~2.6]{DG02}, \cite[\S5]{Ngo06}.
For $\GL_n$ a generic point of this cover orders all the eigenvalues.
The \emph{discriminant} records collisions of sheets. Its equation
pulls back to the product of all roots on the Cartan. We use
\emph{inertia} for the permutation of the sheets under a positive circuit
about a branch point. A \emph{Coxeter element} of a Weyl group is a product
of the simple reflections in some order, each taken once.

On the integrable part of the Hitchin system, the smooth connected fibres are
torsors under abelian varieties: after choosing one point, such a fibre is a
projective complex torus. Its \emph{periods} are the integrals of one-forms
over cycles. Over a contractible regular set one can identify the first
integral homology of every fibre with a fixed lattice; such an
identification is a \emph{marking}, and transporting homology classes in a
smooth family is \emph{Gauss--Manin transport}. A polarization supplies the
nondegenerate alternating form on the lattice used in
Section~\ref{sec:regular-box}.

One can also keep local labels at a puncture, for example a square
root of a nonzero rank-one symmetric form. Flags compatible with a
residue need not form a finite set. Proposition~\ref{prop:move-flags}
specifies the open orbit where the flags used for finite descent
are discrete. Finally, the \emph{homogeneous endpoint}
is the fibre at parameter zero of the residue deformation of
Section~\ref{sec:geom-analytic}. Its finite base carries a positive
grading, so real dilation identifies the complement of its vertex with the
product of a link and a ray. The original prescription can have nonzero
residues and need not carry this dilation.

\subsection{Character varieties with prescribed local monodromy}
\label{sec:prescription}
Let $C$ be a smooth projective connected complex curve of genus $g$,
$D=\{p_1,\ldots,p_k\}$, and $G$ a connected complex reductive group. Fix
conjugacy classes $\mathcal O_i\subset G$ and put $Y_i=\overline{\mathcal O_i}$
with the reduced structure.

\begin{definition}\label{def:character-variety}
The \emph{affine relative character variety} is
\[
 \MB=X_{\mathbf Y}=\left\{(A_j,B_j,M_i)\in G^{2g}\times\prod_i Y_i
       \ \middle|\ \prod_{j=1}^g[A_j,B_j]\prod_{i=1}^k M_i=1
           \right\}_{\mathrm{red}}\Big/\!\!\Big/G .
\]
Here $/\!/G$ takes the spectrum of the ring of invariants under
simultaneous conjugation; its points parametrize closed orbits, that is,
completely reducible representations. The \emph{exact locus} is the subset
where every $M_i$ lies in $\mathcal O_i$ itself. The \emph{normalized
character variety} is the normalization of $X_{\mathbf Y}$; it is the
disjoint union of the normalizations of the irreducible components, and each
connected component of it is irreducible.
\end{definition}

\begin{definition}\label{def:generic}
Let $s_i$ be the semisimple part of a representative of $\mathcal O_i$.
The tuple is \emph{compatible} if $\prod_i s_i=1$ in the torus $G/[G,G]$.
For $k>0$ it is \emph{intrinsically generic} if, for each proper parabolic
subgroup $Q$ and all choices $t_i\in Q$ conjugate to $s_i$, the product of
the images of the $t_i$ in $Q/[Q,Q]$ differs from~$1$
\cite[\S1.3]{Su26b}.
\end{definition}

For example, for $G=\GL_n$ a parabolic subgroup is the stabilizer $Q$ of a
flag. A tuple preserving a proper flag would satisfy the surface relation in
$Q$ and hence in the torus $Q/[Q,Q]$, which kills the unipotent factors and
the commutators. Intrinsic genericity excludes such tuples, even when some
eigenvalues are repeated. For compatible $\GL_n$ data it suffices to
test stabilizers of proper nonzero subspaces. The two determinants on
such a subspace and its quotient have product one after multiplying
over all marks. A failure for a longer flag also gives one for its
first subspace. Thus our test on semisimple parts agrees with
\cite[Definition~2.1.1]{HLRV11}.

\begin{proposition}\label{prop:normal-codim}
Let $k>0$ and let the tuple $(\mathcal O_i)$ be compatible and intrinsically
generic. Let $\nu_i:Y_i^\nu\to Y_i$ be the normalizations.
\begin{enumerate}
\item Imposing the surface relation on $\prod_iY_i^\nu\times G^{2g}$ and taking
the quotient gives a normal variety, finite over $X_{\mathbf Y}$ and
isomorphic to $X_{\mathbf Y}$ over the exact locus. This variety is the
normalization of $X_{\mathbf Y}$.
\item The exact locus is dense and open in every component, with complement
of complex codimension at least two.
\item Every simultaneous orbit has dimension $\dim[G,G]$ and is closed.
\item Each connected component $\UB$ of the normalization has dimension
\begin{equation}\label{eq:dim-formula}
 \dim \UB=(2g-2)\dim[G,G]+2g\dim Z(G)+\sum_i\dim\mathcal O_i .
\end{equation}
\end{enumerate}
Compare \cite[Proposition~4.2(iii)--(iv) and Theorem~5.2]{Su26b}.
\end{proposition}

\begin{proof}
The product map to $[G,G]$ is submersive in the handles together with
independent conjugations of the entries at the punctures. To see this,
put $U=ABA^{-1}$. The right logarithmic derivative of $V=UB^{-1}$ in the
directions $(X,Y)$ of $(A,B)$ is $(1-\Ad U)X+(\Ad A-\Ad V)Y$. Under a
nondegenerate invariant pairing, an element $Z\in\Lie[G,G]$ annihilating all
these derivatives is fixed by $U$ and satisfies $\Ad(A^{-1})Z=\Ad(B)Z$. Thus
$U$ and $AB$ fix $Z$, hence so do $A$ and $B$. At a puncture the derivative of
the conjugation is $1-\Ad M_i$. Applying this calculation successively removes
the preceding factors in the product rule. A common nonzero fixed vector would
put the tuple in a proper parabolic subgroup: in the Levi subgroup
centralizing the nonzero semisimple part of the vector, or in the parabolic
defined by the weight filtration of its nonzero nilpotent part. Intrinsic
genericity excludes both.

Thus the relation with the extra conjugators is smooth over
$\prod_iY_i^\nu$, and by a change of variables it is the relation on
normalized entries times $G^k$. This proves normality. Smaller classes have
codimension at least two in $Y_i$, since orbit dimensions are even; finite
normalization and smooth pullback preserve this bound. By the submersivity
above, all simultaneous orbits have dimension $\dim[G,G]$ and are therefore
closed, so the quotient also preserves codimension. The quotient is normal and
finite over $X_{\mathbf Y}$ by reductivity, and is isomorphic to it over the
exact classes. This proves (1)--(3), and (4) follows by counting dimensions.
\end{proof}

The codimension statement concerns the interior. Deleting these strata can
still change the dual boundary complex, as Section~\ref{sec:fricke} shows.

\paragraph{The star-shaped quiver.}\label{sec:star}
The rank changes in Section~\ref{sec:bc-reflections} use the following
notation for $\GL_n$ on a punctured sphere. Choose
$M_i\in\mathcal O_i$ and write its minimal polynomial as
$\prod_{j=1}^{w_i}(T-\xi_{ij})$, counting each factor with multiplicity. Form the star
graph with a central vertex of dimension $n$ and one leg of length $w_i-1$ at
each mark. The dimension at the $j$th vertex along the $i$th leg is
$\operatorname{rank}\prod_{\ell=1}^{j}(M_i-\xi_{i\ell}I)$. Write $\alpha$ for
this dimension vector and use the root system of the graph as in
\cite[\S1]{CB04}. The successive drops along an arm, including
the final drop to zero, are the column lengths of the Jordan diagrams, taken
in the chosen eigenvalue order.

\subsection{Tame Higgs bundles, the correspondence and the Hitchin morphism}
\label{sec:stein}

\paragraph{Local data on the Dolbeault side.}
Write $K_C$ for the canonical line bundle; sections of $K_C(D)$ are
differentials with at most simple poles at the marks. For $G=\GL_n$ a tame
Higgs bundle is a vector bundle $E$ with a bundle map
$\Phi:E\to E\otimes K_C(D)$ preserving a weighted flag at each marked fibre.
If $\Phi=A(z)\,dz/z$ in a local frame, the \emph{residue} is $A(0)$. For
general $G$ the connected parahoric of Section~\ref{sec:parahoric}
determines the Lie lattice. Its reductive quotient receives the
\emph{graded residue} of a logarithmic Higgs field. For the torsor
construction see \cite[\S2 and Definition~6.1.2]{BS15}.
For the root orders see \cite[Definition~2.1 and Lemma~2.5]{HKSZ25}.
The identification of groups in Lemma~2.2 there requires care.
In $\PGL_2$ take $\alpha=\operatorname{diag}(1/4,-1/4)$,
$x=-\alpha$ and let $w$ exchange the coordinates. Then
$g=z^\alpha w z^{-\alpha}$ is represented by
$\left(\begin{smallmatrix}0&z\\1&0\end{smallmatrix}\right)$.
Thus $z^x g z^{-x}=w$ is regular. Yet the determinant of any
lift of $g$ to $\GL_2$ has odd valuation, since rescaling changes
the valuation by an even integer. The torus units and root groups
generating the connected parahoric have even valuation.
We allow changes of frame such as $g$.
For this example and the local correspondence see
\cite[Example~9.8, \S2.9, Theorems~2.8, 4.9 and Appendix~A]{Su26c}. Compare
\cite[Synopsis, pp.~716--719]{Sim90} for $\GL_n$, where the real weights
of the filtration record growth rates of sections in the harmonic metric.

Choose $s_iu_i\in\mathcal O_i$ with unipotent part $u_i$,
put $N_i=\log u_i$ and $H_i=Z_G(s_i)$. In a maximal torus write
\[
 s_i=k_i\exp(v_i),\qquad k_i=\exp(2\pi i\alpha_i),\qquad
 \alpha_i,v_i\in X_*(T)\otimes\R .
\]
For zero Betti filtration weight take the growth weight $\alpha_i$,
the parahoric weight $x_i=-\alpha_i$, and the semisimple graded
residue $B_i=\sqrt{-1}\,v_i/(4\pi)$.
We impose zero parabolic degree for every character $\chi$ of $G$,
that is, $\deg L_\chi-\sum_i d\chi(\alpha_i)=0$ for the associated
character line in these lattice representatives
\cite[(2.3)--(2.5)]{Su26c}. For $k=0$ this is the ordinary
degree-zero condition for all characters. We include all topological
types satisfying these equations.

For \emph{semistability} each Higgs-invariant reduction to a
maximal proper parabolic must have highest line of nonpositive
parabolic degree. Take a positive multiple of the fundamental weight
trivial on the connected centre and extend by saturation.
\emph{Stability} requires strict inequality. \emph{Polystability}
means reduction to a stable object for a Levi (possibly $G$)
of zero character degrees. For $\GL_n$ one tests invariant
subbundles, and polystability means a direct sum of stable
filtered Higgs bundles of parabolic degree zero.

At a mark the graded residue is taken up to $Z_G(k_i)$, including
its components. After fixing its semisimple part to be $B_i$ the
remaining group is $Z_G(k_i,B_i)=H_i$
\cite[\S2.8 and Lemma~9.7]{Su26c}. For intrinsically generic
data, Proposition~\ref{prop:NAH-homeo} below treats all nilpotent
orbits together. For adapted metrics compare
\cite[Theorems~5.1, 6.6 and Table~1]{BGM20}. The nilpotent part
stays in the same $H_i$-orbit \cite[Theorem~4.9]{Su26c},
as we check from \eqref{eq:angular-transport} onwards. Hence
the correspondence respects the closed condition
\begin{equation}\label{eq:closed-condition}
  \overline{H_i\cdot N_i}
   =\bigcup_{\delta\in H_i/H_i^\circ}
         \delta\,\overline{H_i^\circ\cdot N_i}.
\end{equation}
Thus, in graded frames, the full residue condition is
$Z_G(k_i)\cdot(B_i+\overline{H_i\cdot N_i})$.
Write $\MD$ for the reduced moduli space of polystable tame
$G$-Higgs bundles with these weights, degrees and residue conditions.
The exact locus uses $H_i\cdot N_i$ itself. For an example in which
the component group exchanges nilpotent orbits, see Example~\ref{ex:SO10}.

\paragraph{Harmonic metrics and comparison.}
In an associated Hermitian vector bundle write $\nabla$ for
the Chern connection and $\psi=\Phi+\Phi^*$.
The harmonic metric equation is
$\mathcal R:=F_\nabla+[\Phi,\Phi^*]=0$.
Together with holomorphicity of $\Phi$ on the punctured curve
this says that $\nabla+\psi$ is flat and $d_\nabla^*\psi=0$.
For a principal bundle a metric means a reduction to a maximal
compact subgroup. An \emph{adapted} metric recovers the prescribed
filtration by growth. A section has growth index at most $a$
if its norm is $O(|z|^{-a-\epsilon})$ for every $\epsilon>0$.

We use one comparison estimate for two metrics, either of
which may be approximate. For a holomorphic Higgs morphism
$f$ put $H=|f|^2$ in the Hilbert--Schmidt norm,
$B=\Phi_2^*f-f\Phi_1^*$ and $R=|\mathcal R_1|+|\mathcal R_2|$.
In a flat coordinate, with $\Delta$ nonnegative on convex
functions, the Bochner formula gives
\[
 \begin{aligned}
 \Delta H&\ge c(|\nabla f|^2+|B|^2)-CRH,\\
 \Delta\log(1+H)&\ge c\,\frac{|\nabla f|^2}{(1+H)^2}
                  +c\,\frac{|B|^2}{1+H}-CR .
 \end{aligned}
\]
Indeed the defect on $\operatorname{Hom}$ acts by
$\mathcal R_2 f-f\mathcal R_1$. The commutator contributes the
second square since $\Phi_2 f=f\Phi_1$. By Cauchy--Schwarz,
differentiating the logarithm costs at most the fraction
$H/(1+H)$ of the first square after division by $1+H$.

\begin{lemma}\label{lem:end-estimate}
In a faithful representation write $\Phi=T\,dz/z$ on the cylinder
$r=-\log|z|\ge r_0$, for a tame harmonic bundle with bounded
logarithmic characteristic coefficients on that cylinder. The following
bounds hold sufficiently far out, uniformly for a common coefficient
bound and fixed limiting eigenvalues.
\begin{enumerate}
\item For a holomorphic endomorphism
$P$ commuting with $T$, the Chern connection $\nabla$ satisfies
$\Delta |P|^2\ge c\bigl(|\nabla P|^2+|[T^*,P]|^2\bigr)$ in flat
logarithmic coordinates. In particular $T$ is bounded on the tail.
\item Group the eigenvalues by their limits $a$
and let $P_a$ be the holomorphic cluster projectors. Then
$P_a-P_a^*=O(e^{-c'r})$.
\item $U=T-\sum_a aP_a$ satisfies $U=O(1/r)$, and
$[T,T^*]=O(1/r^2)$, independently of the Jordan types.
\end{enumerate}
\end{lemma}

\begin{proof}
(1) Apply the first inequality to $P$ on a coordinate disc
with $\Phi=T\,dw$, taking $w=\log z$ on the cylinder.
For $t\ge1$ put
\[
 U_t=|T/t|^2,\qquad s_t=\sum_j|\lambda_j(T/t)|^2 ,
\]
counting eigenvalues with multiplicities. In unitary Schur form
$U_t-s_t$ is the squared norm of the strictly upper part of $T/t$.
Pairing $[T,T^*]$ with $\operatorname{diag}(N-1,\ldots,0)$ in rank
$N$ bounds this difference by $C|[T,T^*]|/t^2$. Taking $P=T$ gives
$\Delta U_t\ge c't^2(U_t-s_t)^2$. On a disc of radius $\rho$
centred at $p$ compare $U_t-\sup s_t$ with
$C(t\rho)^{-2}(1-|w-p|^2/\rho^2)^{-2}$.
For $C$ sufficiently large the Laplacian of the barrier is at most
$c't^2$ times its square, excluding a positive interior maximum
of the difference. Thus
\begin{equation}\label{eq:disc-excess}
  0\le U_t(p)-s_t(p)\le
  \operatorname{osc}_{B_\rho(p)}s_t+C(t\rho)^{-2}.
\end{equation}
Taking $t=\rho=1$ proves boundedness. The same estimate also gives
convergence. If the characteristic coefficients of $T/t$ are locally uniformly
bounded, $U_t-s_t\to0$ uniformly on compact subsets as $t\to\infty$.
Indeed Cauchy estimates and continuity of unordered roots give
equicontinuity of $s_t$, even at collisions. First choose $\rho$
small, then $t$ large. In particular, all matrix limits of $T/t$
in unitary frames are normal. This disc argument works in any
representation unitary on the maximal compact.

(2) The errors of the eigenvalues from their limits are exponentially small
by the bound on the roots of a monic polynomial. The projectors $P_a$ are
uniformly bounded by the resolvent formula. In the orthogonal splitting
given by the image of $P_a$ write
\[
 P_a=\begin{pmatrix}1&D\\0&0\end{pmatrix},\qquad
 T=\begin{pmatrix}A&AD-DC\\0&C\end{pmatrix}.
\]
The lower left block of $[T^*,P_a]$ is $(AD-DC)^*$. Spectral separation and
boundedness give a uniformly bounded inverse to $D\mapsto AD-DC$. Thus
$\Delta(|P_a|^2-\rank P_a)\ge c |D|^2=c(|P_a|^2-\rank P_a)$. Comparison with
exponentials from both ends of a finite cylinder, followed by sending the far
end to infinity, gives $P_a-P_a^*=O(e^{-c' r})$.

(3) Consequently $[T^*,U]=[U^*,U]+O(e^{-c' r})$, and the eigenvalues of $U$
decay exponentially. The estimates of (1) give
$\Delta |U|^2\ge c|U|^4-Ce^{-c''r}$. On $r_0<r<R$ compare with
$C'((r-r_0)^{-2}+(R-r)^{-2})$ and let $R\to\infty$. This gives $U=O(1/r)$
and $[T,T^*]=O(1/r^2)$.
\end{proof}

\begin{proposition}\label{prop:NAH-homeo}
Under \ref{H:compatible} and \ref{H:generic}, the tame correspondence
$\Psi:\MD\to\MB$ between the moduli space of polystable tame Higgs bundles
with the local conditions \eqref{eq:closed-condition} and the character
variety $X_{\mathbf Y}$ is a homeomorphism. For a closed curve the same holds
for every connected reductive $G$ \cite[Theorem~9.11 and
Lemma~9.14]{Sim94b}, and the correspondence preserves each
topological type (flat sector).
\end{proposition}

\begin{proof}
Suppose $k>0$. Fix the growth weights and semisimple labels,
allowing all nilpotent orbits.

\smallskip\noindent\emph{Pointwise correspondence.}
The character test in Proposition~\ref{prop:rotation-family}
makes every semistable Higgs object stable. We show that each
irreducible summand $W$ of a faithful representation $V$ gives
a polystable filtered Higgs bundle $E_W$.
Its degree is zero by the determinant condition. Let $U$ be a
saturated invariant subbundle of nonnegative filtered degree.
Put $n=\dim W$, $0<q=\rank U<n$ and $L=\det U$.
The centre acts trivially on the ambient space of
\[
 L^n\otimes(\det E_W)^{-q}\subset
 (\textstyle\bigwedge^q E_W)^{\otimes n}\otimes(\det E_W)^{-q}.
\]
If a cocharacter contracted this line to zero at the generic
point (the nullcone condition), the optimal cocharacter of
Proposition~\ref{prop:projective-hitchin} would give a
\emph{proper} invariant parabolic of nonnegative dominant
character degree, contradicting stability. On the cover in
Proposition~\ref{prop:rotation-family} one also preserves the
order of exterior weights and the sign of the filtered degree
of $L$ under rational approximation.

Thus a homogeneous invariant of degree $m>0$ gives a nonzero
filtered Higgs map $L^{nm}\to(\det E_W)^{qm}$. This is an
isomorphism, since the sum of the nonnegative local orders
is nonpositive. Polarize in the $nm$ exterior factors and
restrict all but one to $L$. The isomorphism then gives a
retraction $\bigwedge^q E_W\to L$. Wedging with
$\bigwedge^{q-1}U$ yields a retraction $E_W\to U$. Hence $U$
has degree zero and splits, proving polystability by induction.

Use \cite[Proposition~3.1, Theorems~2, 3, 5 and Corollary~6.4]{Sim90}
on the filtered Higgs side, with decay index the negative of our
growth index. On the Betti side the associated local system is
semisimple. Indeed if the monodromy closure had a nontrivial
unipotent radical $U$, the invariant line $\det\Lie U$ in an
exterior power of $\Lie G$ would lie in the nullcone. A strictly
dominant cocharacter contracts the line since $U$ lies in the
unipotent radical of a Borel. The optimal parabolic would be
proper and contain the monodromy, contrary to intrinsic
genericity. Use \cite[Theorem~1.1]{Moc04} on $\Cc$ to obtain a tame harmonic
metric with purely imaginary residue eigenvalues. By
Lemma~\ref{lem:end-estimate} the self-adjoint radial coefficient
is $O(1/r)$, so flat sections and their duals grow at most as powers
of $r$. The flat growth weights are therefore zero.

\smallskip\noindent\emph{Recovering the reduction.}
Write $G$ as the stabilizer of tensors in $V$ and $V^\vee$.
Indeed the representation used in Proposition~\ref{prop:projective-hitchin}
is a summand of mixed tensor powers, by matrix coefficients
and complete reducibility. The metric connection $A$ and
$\psi$ preserve the defining tensors separately. Indeed for a flat tensor $v$ we have
$\nabla_A v=-\psi v$, hence $\Delta|v|^2=4|\psi v|^2$ by
$d_A^*\psi=0$. Cauchy--Schwarz gives
$\Delta\log(1+|v|^2)\ge4|\psi v|^2/(1+|v|^2)^2$.
For a filtered Higgs tensor $v$ the preceding Hom inequality with
trivial source and harmonic target gives subharmonicity of the
same logarithm, with equality only if $\nabla_Av=\psi v=0$.
On this side the growth filtrations of the bundle and its dual
give sublinear growth of the logarithm. On the flat side this
follows from the radial bound. Comparing with lines of arbitrarily small positive slope on
each end forces a global maximum on the compact core, hence
constancy in both cases.
At one point choose a maximal compact of $G$
containing its intersection with the unitary group of the metric.
Transport the reduction by $A$. This is well defined since that
intersection contains the holonomy, and its Lie algebra contains
$i\psi$ transported back along any path. Thus $A,\psi$ are still
the compact and self-adjoint parts for this principal reduction.
The two vector metrics are uniformly equivalent since both are
$A$-parallel.

Section~\ref{sec:geom-analytic} constructs the local holomorphic
principal frames from the flat solution and checks the orbit in
both directions. Conversely the filtered vector bundle is
polystable of degree zero, so each direct summand $E_W$ has
degree zero. Their determinants span the rational character
space by faithfulness. Hence all character degrees vanish and
the vector test of Proposition~\ref{prop:projective-hitchin}
gives semistability (preserve any violating sign in rational
approximation).

A tensor-preserving filtered isomorphism $g$ is $G$-valued.
Both $z^{-\alpha_i}g z^{\alpha_i}$ and its inverse have
nonnegative shifted orders. This is exactly the full frame
condition on the rational charts, since reindexing preserves
these signs. Algebraize by GAGA on the cover as in
Section~\ref{sec:geom-analytic}. Thus the vector correspondence
recovers the principal objects in both compositions, including
the disconnected action on the grade.

For uniqueness use a fixed maximal compact $K$ and a fixed
$K$-invariant norm on $V$. The tensor argument for the identity
gives the same $A,\psi$ for two adapted reductions. In a frame
of the first, the second is $e^X K$ with $X\in i\Lie K$, so
the metric ratio is $e^{-2X}$. Its real powers lie in $G$,
are parallel and commute with $\psi$. Thus $e^X$ identifies
the reductions by a filtered automorphism.

We prove continuity directly, including where the orbit drops.
Compare \cite[Proposition~A.6]{Su26c}.
The point is that an unbounded change of metric on the derived
adjoint bundle would produce a nonzero vector fixed by monodromy.

\smallskip\noindent\emph{Comparison on the ends.}
After passage to a subsequence, lift a converging sequence to
converging framed Higgs data. We use only the algebraic construction
in the proof of Proposition~\ref{prop:rotation-family}, before
normalization. The stabilizers modulo the centre are finite, so
locally we lift through a finite slice quotient. On a covering
disc use holomorphic frames with constant inertia (average a
connection and transport radially). The strict affine orders persist
on restoring the real weights. A local section of the semisimple
orbit map fixes $B_i$. By compact conjugation in $H_i^\circ$ put
the nilpotents in one negative nilradical, passing to a convergent
subsequence of the conjugations. This uses transitivity of the compact
form on the flag variety.

Let $E_j$ be the adjoint bundle with fibre $\mathfrak s=\Lie[G,G]$
and harmonic metric $h_j$. Assume first $\mathfrak s\ne0$.
Use the Killing form paired with negative compact conjugation
for the Hermitian metric in each unitary Lie frame.
Choose reference metrics $b_j$ from compact reductions converging
smoothly on compact sets and making the angular frames
\[
               e_{\rm hol}z^{\alpha_i}(2r)^{-H/2}
\]
unitary on the ends. Here $e_{\rm hol}$ is the punctured holomorphic
frame and $H$ is a fixed Hermitian Cartan element with values at
least two on the positive simple roots of $H_i^\circ$ (zero for
a torus). The multiplier is $k_i$. The nilpotent terms are $O(1/r)$,
the positive affine orders decay exponentially and $B_i$ commutes
with the nilpotent terms and their adjoints. The Chern curvature and
the defect $F_{b_j}+[\Phi_j,\Phi_j^{*b_j}]$ are therefore $O(r^{-2})$
uniformly in cylindrical coordinates.

Consider $f_j=\lambda_j\id:(E_j,h_j)\to(E_j,b_j)$, with
$\lambda_j>0$ chosen so that the maximum Hilbert--Schmidt norm on
the compact core is one. The logarithmic inequality above
gives $\Delta\log(1+|f_j|^2)\ge -C/r^2$ on the ends.
Thus $\log(1+|f_j|^2)\le C_0+C_1\log r$ uniformly. Add $\eta r$
to the upper barrier, apply the maximum principle on finite cylinders
and let $\eta\downarrow0$. Adaptedness gives $o(r)$ growth of the
logarithm for each fixed $j$, which suffices at the far circle.

\smallskip\noindent\emph{The limiting morphism.}
On ordinary discs the source harmonic fields are bounded on smaller
discs by the proof of Lemma~\ref{lem:end-estimate}(1) for the adjoint group, since
the characteristic coefficients converge. The harmonic equation
bounds curvature. In radial unitary Lie frames the formula
$A_i(x)=\int_0^1 t x^l F_{li}(tx)\,dt$ bounds the connection.
The holomorphic field equation gives interior $W^{1,p}$ bounds
for $p>2$, hence the same bounds for curvature and, by the radial
formula, for $A$. Iteration gives smooth compactness on smaller
discs. The compact gauge transitions satisfy a first-order equation
with these coefficients. The equation $\bar\partial f_j=0$ gives
the same compactness for $f_j$. A diagonal subsequence thus gives
a harmonic source on $\Cc$ and a nonzero Higgs morphism $f$ into
the prescribed limit.

Equip the target with its own adapted harmonic metric. The logarithm
above is now subharmonic and still $o(r)$ on every end, since the
two target metrics have the same growth weights. Comparison with
affine functions of $r$ bounds it by its core maximum. It is
constant by the maximum principle. Both squares vanish, so $f$
and $f^*$ intertwine the flat connections.

If $\lambda_j\to0$, the image of $f$ consists of commuting
nilpotents. Indeed $[f_j u,f_j v]=\lambda_j f_j[u,v]$ and the
positive-degree coefficients of the characteristic polynomial of
$\ad(f_j u)$ scale by the corresponding powers of $\lambda_j$ in
Lie frames. Identify the parallel endomorphism $ff^*$ with a tensor
by the Killing form and apply the Lie bracket. In unitary Lie
frames the resulting parallel vector is
\[
                   \sum_\ell [w_\ell,w_\ell^*],
          \qquad w_\ell=f(e_\ell),
\]
where $(e_\ell)$ is orthonormal and $*$ on $\mathfrak s$ is negative
compact conjugation. This vector is nonzero. Indeed the commuting
nilpotents $\ad w_\ell$ are simultaneously strictly upper triangular
in an orthonormal basis. Pair the adjoint matrix of the sum with
the decreasing diagonal of Lemma~\ref{lem:end-estimate}. The result
is strictly positive since $\mathfrak s$ has zero centre and $f\ne0$.
But the simultaneous stabilizer has Lie algebra $\Lie Z(G)$
by Proposition~\ref{prop:normal-codim}(3), a contradiction.

The two Lie frames preserve the Killing form, so the identity
between them has determinant of modulus one.
Thus $\lambda_j$ is bounded and we may assume $\lambda_j\to\lambda>0$.
Now $f$ is invertible. Transport by $f_j/\lambda_j$ gives convergence
of the adjoint flat connections in the original frames. For a basis
of the character lattice the line metrics converge up to constants.
Remove the prescribed powers on the ends and solve the scalar Poisson
equation on $C$ with mean zero. The remaining logarithm is harmonic
across the mark by sublinear growth. This also treats a torus.
The character differentials and the adjoint representation separate
$\fg$, so the connection forms converge in the original principal
frames. Thus the holonomies along fixed generating loops converge
in $G$ itself, so the argument also distinguishes finite central lifts.
Every subsequence admits such a subsequence, proving continuity.

\smallskip\noindent\emph{The inverse.}
For points in a compact subset of the Betti moduli space, choose
representatives whose generator matrices and inverses are uniformly
bounded in a fixed faithful representation. The minimum norm argument
of Lemma~\ref{lem:valued-measurement} gives this bound
from the invariant functions. The cusp extension and
Lemma~\ref{lem:fixed-tame-exhaustion} then bound the energy of the
corresponding harmonic norms on a fixed ordinary disc. The energy density is
subharmonic in a flat coordinate by the Bochner formula, so the Higgs fields
are bounded on a smaller disc in the harmonic metric. This bounds all Hitchin
coefficients, since restriction to the disc is injective on their
finite-dimensional spaces. Thus the inverse image of a compact set
is closed in the inverse image of a compact coefficient ball, which
is compact by projectivity. The continuous bijection on the full
spectral space is a homeomorphism. By \eqref{eq:closed-condition}
it restricts to the prescribed closed loci. On a closed curve both
structures have the same underlying smooth principal bundle, so
the correspondence preserves each flat sector.
\end{proof}

\Needspace{5\baselineskip}
\begin{lemma}\label{lem:normalization-lift}
Let $\Psi:\MD\to\MB$ be a homeomorphism of reduced complex analytic spaces,
and let $\nu_D,\nu_B$ be their normalizations. There is a unique homeomorphism
$\Psi^\nu$ with $\nu_B\Psi^\nu=\Psi\nu_D$. In particular $\Psi^\nu$ maps
connected components to connected components.
\end{lemma}

\begin{proof}
For a reduced pure-dimensional space the points of the normalization are the
local branches, with their intrinsic topology
\cite[\S\S2.1--2.3]{Sai18}. Indeed the top local homology has one
generator per branch, the local fundamental class. This follows by
triangulating the germ and orienting its smooth part, since the singular set
has real codimension at least two. Thus the topological manifold locus lifts
homeomorphically. Its connected germs over a point recover the branches
there, since upstairs the smooth part of each branch is connected and dense
in sufficiently small neighbourhoods. These lifted neighbourhoods give the
topology of the normalization.

Apply this separately to the reduced union of the components of each
dimension $n$. That union is intrinsic: it is the closure of the set of
points having a neighbourhood homeomorphic to an open subset of $\R^{2n}$.
Indeed each component has dense smooth points off the other components, and
invariance of dimension precludes such a neighbourhood at a point lying on a
component of another dimension. The disjoint union of these normalizations
is the normalization of the whole space. Transport of the branches gives the
unique proper homeomorphism $\Psi^\nu$.
\end{proof}

We denote the lift $\Psi^\nu$ again by $\Psi$, as in Theorem~\ref{thm:both}.
On the chosen components this gives $\Psi:\UD\to\UB$.

\begin{example}[Component groups exchange nilpotent orbits]\label{ex:SO10}
This is why the full centralizer enters in \eqref{eq:closed-condition}
before we pass to local branches. Let $G=\SO_{10}$ and let $s$ act as $-I_8$
and $I_2$ on two perpendicular nondegenerate subspaces. In the first subspace
take a skew-adjoint $N$ with $N^2=0$ and rank four, and extend it by zero on
the second. The image of $N$ is a maximal isotropic four-plane in the first
subspace. The two components of the maximal isotropic Grassmannian give two
$\SO_8$-orbits of such $N$: over each image the remaining datum is a
nondegenerate alternating form on its dual, and all such forms are
equivalent. An isometry of determinant $-1$ on both summands belongs to
$Z_G(s)$ and exchanges the two orbits. Both orbit closures contain zero.
\end{example}

\paragraph{The Hitchin morphism and its Stein factorization.}
If $P_j$ is a homogeneous invariant polynomial of degree $m_j$ on $\fg$, then
$P_j(\Phi)$ is a section of $K_C(D)^{m_j}$
\cite{Hit87b}, \cite[\S2.1]{Hit07}. For $\GL_n$ the coefficients of the
characteristic polynomial suffice, since restriction to diagonal matrices
gives the symmetric polynomials and diagonalizable matrices are dense. The
tuple associated to algebra generators gives the \emph{Hitchin morphism} $H$;
let $B$ be its reduced affine image. $H$ is proper; properness passes to the
closed condition \eqref{eq:closed-condition} and to the finite normalization.
For marked curves see Proposition~\ref{prop:rotation-family} and compare
\cite[Proposition~13.3 and Lemma~B.4]{Su26b}; for closed curves see
Section~\ref{sec:calculations}. The \emph{Stein factorization}
\cite[Tag~03H0]{Stacks} is
\[
            \UD\xrightarrow{h} Z\xrightarrow{\pi} B,\qquad
              Z=\Spec\Gamma(\UD,\mathcal O_{\UD}),
\]
where $h$ is proper with geometrically connected fibres and $\pi$ is finite.
Indeed $H_*\mathcal O_{\UD}$ is a finite algebra over the affine base, and its
relative spectrum is $Z$. We call $Z$ the \emph{affinization} or the
\emph{Stein base}.

\begin{proposition}\label{prop:identify-actual-base}
Let $M\to B$ be proper and dominant, with $M$ normal and irreducible and $B$
integral and affine. Then the affinization of $M$ is the normalization of $B$
in the relative algebraic closure of $\C(B)$ in $\C(M)$. Consequently, a
factorization $M\to Y\to B$ through a finite normal integral cover $Y$ gives
the affinization if $M\to Y$ is dominant with geometrically connected generic
fibre.
\end{proposition}
\begin{proof}
By the Stein factorization above, $\Gamma(M,\mathcal O_M)$
is integral over $\C[B]$. Conversely any element of $\C(M)$
integral over $\C[B]$ lies in every local ring of $M$ by normality.
This proves the first assertion. For the second, the generic
fibre over $Y$ is normal by localization, hence geometrically
normal in characteristic zero. Geometric connectedness thus
gives geometric integrality, so $\C(Y)$ is algebraically closed
in $\C(M)$.
\end{proof}

\begin{example}[Why the affinization]\label{ex:why-affinization}
Consider the finite maps $x\mapsto x^2$ and $x\mapsto(x^2,x^3)$.
In the first case adjoining $x$ enlarges the function field. In the
second it only normalizes a cusp, since $x=x^3/x^2$ in the function
field of the image. The first phenomenon really occurs for Hitchin
maps. In Corollary~\ref{cor:coefficient-fibre} two groups have the
same coefficient image but different links of their Stein bases.
The general coefficient fibre for the simply connected group is
disconnected.
\end{example}

\subsection{Dual boundary complexes}\label{sec:dual-complex}
For an irreducible quasi-projective variety $U$, choose a proper resolution
$V\to U$ and a smooth projective compactification $\bar V$ with
\emph{simple normal crossings} (SNC) boundary $E=\bar V\setminus V$.
Thus $E$ has smooth components and local equation $z_1\cdots z_j=0$
in suitable coordinates. The \emph{dual complex} $\Delta(E)$ of the pair
$(\bar V,E)$ is the $\Delta$-complex with one simplex per connected component
of each nonempty intersection of distinct components of $E$, with faces
given by inclusion. Its homotopy type is the \emph{dual boundary complex}
$\Delta_\infty(U)$ of $U$. By Payne's theorem \cite[Theorem~1.1]{Pay13},
even the simple homotopy type is independent of the choices. For the earlier result on
permissible blowups see \cite{Dan75}. Exceptional divisors of $V\to U$ lie in the interior.

\begin{example}\label{ex:cross-polytope}
(1) A projective nodal rational curve has empty dual boundary complex.
After deleting the node, the two points over it give the dual boundary complex $S^0$.
(2) For $(\C^*)^m$, the compactification $(\PP^1)^m$ gives the join of
$m$ pairs of points, the boundary of the cross-polytope in $\R^m$.
For $m=0$ this complex is empty.
\end{example}

\subsection{Log pairs and crepant models}\label{sec:volumes}
To compare the dual complexes of compactifications of a variety and of
a dense open chart, we use volume forms and the following notions from
the minimal model program \cite[\S2.3]{KM98}.

\begin{definition}\label{def:log-pairs}
A \emph{log pair} $(Y,D)$ consists of a normal variety $Y$ and an effective
$\Q$-divisor $D$ such that $K_Y+D$ is $\Q$-Cartier. For a prime divisor $F$
on a smooth model $f:Y'\to Y$, the \emph{log discrepancy} is
$a(F;Y,D)=1+\operatorname{ord}_F(K_{Y'}-f^*(K_Y+D))$, using compatible
canonical divisors.
\begin{enumerate}
\item $(Y,D)$ is \emph{log canonical} (lc) if all log discrepancies are
$\ge0$, and \emph{Kawamata log terminal} (klt) if all are $>0$
\cite[Definition~2.34]{KM98}. A normal $\Q$-Gorenstein
variety has \emph{canonical} singularities if all exceptional divisors
have nonnegative ordinary discrepancy for the zero boundary. Such a
variety is klt.
\item A centre of a divisor of log discrepancy zero is an \emph{lc centre}.
$(Y,D)$ is \emph{divisorial log terminal} (dlt) if it is lc and has an SNC
open set meeting every lc centre (compare the resolution criterion
in \cite[Definition~2.37]{KM98}). The dual complex of a dlt pair $(Y,D)$
is formed from the components of $D$ of coefficient one and their
intersections. For both descriptions see \cite[no.~6 and Definition~8]{dFKX17}.
\item Two pairs are \emph{crepant} (birational) if their log canonical
divisors have equal pullbacks on a common resolution.
\end{enumerate}
\end{definition}

Suppose $(Y,D)$ is projective and lc, the reduced boundary $D$ supports an
effective Cartier divisor, and $X=Y\setminus D$ is klt. On a projective log
resolution $f:W\to Y$ principalizing the boundary ideal
\cite[Theorems~1.0.1--1.0.3]{Wlo05}, put $P=(f^{-1}D)_{\rm red}$.
The dual complex $\Delta(P)$ of $(W,P)$ represents $\Delta_\infty(X)$.
Section~\ref{sec:target} identifies $\Delta(P)$ up to simple homotopy with
the dual complex of a crepant dlt model (compare \cite[Theorem~28(2)]{dFKX17}).
The same calculation proves PL invariance for crepant birational proper
dlt pairs, as in
\cite[Proposition~11]{dFKX17}.

\begin{remark}\label{rem:volume-forms}
If a single rational top form has, on each of two models, divisor exactly
minus the reduced boundary, then it provides compatible canonical divisors
and both log canonical divisors are zero. This allows us to recover the
dual boundary complex of an entire component from a form on a dense chart. On each marked
component $\UB$ the Goldman form extends regularly on resolutions of the
interior and logarithmically at infinity, and there is a projective lc
compactification with ample boundary support whose log generator is the
Goldman volume \cite[Theorems~5.3, 11.1 and~14.1, including the proof of
Theorem~11.1]{Su26b}. We give a direct proof in
Section~\ref{sec:logarithmic-form} (Proposition~\ref{prop:common-compactification}),
which also applies to closed surfaces. In particular $\UB$ has symplectic
singularities \cite[Definition~1.1]{Bea00}.
\end{remark}

\begin{proposition}\label{prop:dlt-retain}
Let $V$ be a normal projective compactification of a klt variety $X$ whose
complement supports an effective Cartier divisor $H$. There is a
projective birational morphism $f:U\to V$, an isomorphism over $X$,
such that $(U,\Gamma_U)$ is dlt for $\Gamma_U=\Supp f^*H$.
If $(V,\Supp H)$ is lc, then $(U,\Gamma_U)$ is crepant to
$(V,\Supp H)$. For the lc case compare
\cite[Theorem~4.1, scheme case]{VP21}.
\end{proposition}

\begin{proof}
Take a projective log resolution $r:W\to V$ by blowups over a set of
codimension at least two. Let $P=\Supp r^*H$, and add all other exceptional
divisors with coefficients sufficiently close to one from below to form
$\Gamma$. Choose $E$ effective and exceptional with $-E$ relatively very ample,
by adding successive exceptional divisors with rapidly decreasing positive
coefficients on their total transforms and clearing denominators.

We use one ample model. Put $B=\Gamma-\epsilon r^*H$ for $0<\epsilon\ll1$, take
a very general $C\in|r^*A-E|$ for $A$ sufficiently ample on $V$, and put
$D_t=K_W+B+tC$. Along a rational sequence $t_i\downarrow0$ we may pass to a
subsequence with a single relative ample model $W\dashrightarrow U$, given by
sufficiently divisible multiples of $D_{t_i}$
\cite[Corollary~1.1.5(2) and Lemma~3.6.5(4)]{BCHM10}. Indeed for
$0<t<\delta=1/m\ll1$ we have $B+tC\sim_{\Q,V}\delta C+B+(\delta-t)E$, with
common general ample part $\delta C$ and klt boundary; relative bigness is
automatic since $r$ is birational.

Over $X$, $D_{t_i}$ is rationally equivalent modulo pullbacks to an effective
exceptional divisor, since the exceptional coefficients in
$K_W+\Gamma-r^*(K_V|_X)$ are strictly positive by the klt condition and the
choice of $\Gamma$. Thus the relative sections recover $X$ itself there.
Write $\Gamma_U$ for the reduced inverse image of the boundary. The ample
model extracts no divisors. On a common resolution $p:R\to W$, $q:R\to U$
write
\[
 p^*D_{t_i}=q^*D_{t_i,U}+F_{t_i},
\]
with $D_{t_i,U}$ the ample transform over $V$ and $F_{t_i}\ge0$ the fixed
part, exceptional over $U$. Both terms depend affinely on $t_i$, so two
parameters give a $\Q$-Cartier intercept. Passing to $t=0$ and restoring the
pullback of $\epsilon H$ gives
\[
 p^*(K_W+\Gamma)=q^*(K_U+\Gamma_U)+F_0,\qquad F_0\ge0 .
\]
Thus $(U,\Gamma_U)$ is lc. For any valuation $v$ of log discrepancy zero on
$U$ we have $v(F_0)=0$. The orders $v(F_t)$ are nonincreasing as $t$
increases: locally over $V$ the least order in $|mD_t|$ is $m v(F_t)$ for
divisible $m$, and multiplication by a section of the free difference avoiding
the centre proves the claim. Thus all these orders vanish. A section avoiding
the centre at a smaller parameter, times a basis of the very ample difference,
recovers the embedding of $W$ near the generic point of the centre and gives
the inverse there. Thus each lc centre meets the SNC locus, which proves that
$(U,\Gamma_U)$ is dlt. If the reduced pair on $V$ was lc, the difference from
its log pullback on $U$ is effective, exceptional and relatively nef by the
limit above, hence zero by the negativity lemma.
\end{proof}

\subsection{Links at infinity and boundary evaluations}\label{sec:target}
\paragraph{The Dolbeault target.}
The cones below have an explicit collar. In positive homogeneous coordinates,
dilation from the unit sphere gives a product with $\R_{>0}$ off the vertex,
since the squared norm increases strictly from zero to infinity along every
nonzero ray. For any other continuous proper semialgebraic radius with values in $\R_{\ge0}$, for
instance the squared norm pulled back from $B$, Hardt's theorem \cite[p.~295]{Har80}
gives a product structure over a final ray, by the finite partition of
\cite[Theorem~6.4]{DK82}. The \emph{link at infinity} $L_\infty Z$ is a
large level of such a radius, and projection along the product structure to
this level defines $r_Z$. Interleaving two systems of collars, any two
successive inclusions compose to an equivalence; so each inclusion is an
equivalence and identifies the projections up to homotopy. Thus $L_\infty Z$
and $r_Z$ are well defined up to homotopy.

\paragraph{The Betti target: SNC compactifications.}
Let $X$ be a klt variety with a projective compactification whose
boundary supports an effective Cartier divisor. Write $K_X$ for a model
of $\Delta_\infty(X)$ and $e_X:E_X\to K_X$ for the evaluation on a
neighbourhood of infinity $E_X\subset X$.
For a smooth compactification with SNC boundary
one may take small tubes around the boundary divisors and a subordinate
partition of unity; the nonzero weights locate the point in the simplex
indexed by the nearby intersection component. Shrinking the tubes and
interpolating two subordinate partitions gives the same end homotopy class
\cite[\S4.2 and Lemma~4.3.4]{MMS22}.

\paragraph{The Betti target: dlt compactifications.}
For singular $X$ choose a projective dlt compactification
$(Y,D)$ with $Y\setminus D=X$ (Proposition~\ref{prop:dlt-retain}). We require only that the
reduced boundary $D$ support an effective Cartier divisor $H$. Write $K(D)$
for the dual complex of $(Y,D)$. As in the SNC case, there is one simplex
for each connected component of each nonempty intersection of distinct
components of $D$. These intersection components are
irreducible, and they are precisely the closed strata of the dlt pair
\cite[no.~6 and Definition~8]{dFKX17}. For $X=\UB$, fix a crepant
dlt refinement $(Y,D)$ of the log Calabi--Yau compactification of
Proposition~\ref{prop:common-compactification}. Then $K_Y+D\sim0$
and $D$ supports the pullback of an ample divisor. We call
$K=K(D)$ the \emph{crepant dual complex}.

The same tube construction defines an evaluation on $X$. Indeed each nonempty
intersection has finitely many disjoint compact components; choose disjoint
neighbourhoods of these components. By compactness the intersections of
sufficiently small tubes lie in their union, with labels compatible under
omitting indices. This proves continuity and independence up to homotopy
after shrinking the end. Under a morphism of such compactifications over
$X$, send each source divisor to any target divisor containing its image; a
connected source stratum specifies the target intersection component.
Different choices give homotopic maps by linear interpolation in common
simplices. Using sufficiently small source tubes gives the same comparison
for the two evaluations, since positive weights at a point then have
compatible labels. In particular these \emph{stratum maps} compose up to
homotopy.

\begin{proposition}[Independence of the model]\label{prop:model-independence}\leavevmode
\begin{enumerate}
\item For every projective log resolution $g:W\to Y$ of a dlt pair $(Y,D)$
as above, with $P=(g^{-1}D)_{\rm red}$, the stratum map
$\Delta(P)\to K(D)$ is a homotopy equivalence. In particular
$K(D)\simeq\Delta_\infty(X)$.
\item Crepant birational projective dlt pairs have PL homeomorphic
dual complexes. This assertion does not require their interiors to agree. For comparable models
with common interior $X$ the stratum maps are homotopy equivalences.
\item Any finite collection of projective compactifications of $X$ is
dominated by a dlt compactification of $X$ via maps restricting to the identity on $X$.
\end{enumerate}
\end{proposition}

\begin{proof}
(1) We need no lift of points of $X$ to $W$. We follow the stratum map
through the collapse of \cite[Corollary~22 and \S27]{dFKX17}. Use $P,\Gamma,H$ as in the
proof of Proposition~\ref{prop:dlt-retain} for $g$, so $P$ is the
coefficient-one part of $\Gamma$. Run the relative minimal model program for
$\Gamma-\epsilon g^*H$ with scaling of a sufficiently ample general
fractional divisor \cite[Corollary~1.4.2 and Lemma~3.10.10]{BCHM10}.
The perturbed boundary is effective and klt for small $\epsilon>0$,
and big over $Y$ by birationality. Choose the scaling divisor
so that the sum remains klt and its adjoint is relatively ample.
The pullback does not change the relative degrees or scaling thresholds.
The divisor
\[
 A=K_W+\Gamma-g^*(K_Y+D)\ge0
\]
is exceptional, supported exactly on the exceptional primes of positive log
discrepancy by the choice of coefficients. In particular the adjoint
is relatively pseudo-effective, so the program ends with a nef
model. The transform of $A$ vanishes by
negativity, so the final pair is crepant. The cited collapse applies because
$g^*H$ is numerically trivial over $Y$ and has support exactly the
coefficient-one boundary. The surviving subcomplex $K'\subset\Delta(P)$
consists of the faces supported on the components of log discrepancy zero.
Indeed the components of positive log discrepancy are contracted, and a
stratum of the zero components cannot be lost: the valuation obtained by
blowing up its generic point has log discrepancy zero over $Y$, whereas
losing the stratum would strictly raise this discrepancy.

On $K'$ the map can be read directly from orders of vanishing. For every
divisorial valuation $v$ of log discrepancy zero over $Y$,
\[
  0\le a(v;W,\Gamma)=a(v;Y,D)-v(A)=-v(A).
\]
Thus the centre of $v$ avoids $A$ generically. Conversely every stratum of
the surviving components has generic point outside $A$, by normal crossings.
The rational rays in the cones over $K'$ and over $K(D)$ therefore describe
exactly the same valuations. Here we use the local calculation of
Lemma~\ref{lem:closed-polar-descent}: at a generic SNC centre, zero
discrepancy forces a monomial order on the unit components.

The generic point of a surviving stratum maps to the generic point of an lc
centre, by applying this observation to the equal-weight order. Boundary
equations there pull back to monomials times units. The exponent matrices
act linearly on weights and agree on faces. Slice the two cones by
\[
                   v(g^*H)=1,\qquad v(H)=1,
\]
respectively. Each slice realizes the corresponding complex by affine
simplices, since all multiplicities are positive, and the matrices preserve
these equations. The resulting map is bijective on rational points, hence a
PL homeomorphism. Indeed its image is closed, and a collision would give a
rational solution of the same linear equations and strict inequalities in the
relevant open faces. This map and the chosen stratum map land in common
simplices, so interpolation proves (1) for the prescribed map.

(2) For two crepant dlt pairs take a common log resolution. The log pullback on the resolution has the same unit components
for both, and the monomial argument of (1) identifies their cones with the
two target cones, linearly on each source cone. Without a common $H$,
subdivide the cones compatibly, match the vertices of the ray sections and
extend affinely; this gives the PL identification of the links. Subdivision
preserves simple homotopy type. Applying the stratum comparison on a common
resolution shows that the map between any two comparable models is an
equivalence.

(3) Include the fixed model above, and let $V$ be the normalized closure of
the diagonal. The pullback of $H$ is supported on the full boundary by
separatedness, so Proposition~\ref{prop:dlt-retain} applies.
\end{proof}

Thus one may start with any projective compactification, refine it as in
Proposition~\ref{prop:dlt-retain}, and compute the boundary evaluation there.
By Proposition~\ref{prop:model-independence}(1) the dual complex of this
dlt pair represents $\Delta_\infty(X)$. For $X=\UB$ write $K_{\B}=K_X$ and
$e_{\B}=e_X$ on $E_{\B}=E_X$. Common refinement gives a homotopy equivalence
$j:K\to K_{\B}$ with homotopy inverse $j^{-1}$.

\subsection{Why the closure matters}\label{sec:fricke}
On the four-punctured sphere prescribe traceless monodromies
$A,B,C\in\SL_2$ and the closure of the nontrivial unipotent
class at the fourth puncture. Every such representation is irreducible.
On an invariant line the first three eigenvalues would be
$\pm i$ and the fourth $1$, so their product could not be one.

In the trace coordinates $x=\tr(AB)$, $y=\tr(BC)$, $z=\tr(CA)$, the Fricke
equation \cite[\S5.2, (5.2.1)]{Gol09} becomes
\[
                   x^2+y^2+z^2+xyz=0.
\]
For $-\tr(UV)/2$ on $\mathfrak{sl}_2$, the matrices are unit
vectors with oriented volume $\tr(ABC)/2=1$, normalized by
the example below. Their Gram determinant is therefore
$1-(x^2+y^2+z^2+xyz)/4=1$. Conversely the Gram map on frames
of volume one is a smooth $\SO_3=\Ad(\SL_2)$-torsor over the
symmetric matrices of determinant one. Restricting to unit
diagonals gives the stated quotient.

The condition $ABC=1$ forces $x=y=z=0$, since $AB=C^{-1}$
and cyclically. The origin is realized by
$A=\operatorname{diag}(i,-i)$,
$B=\left(\begin{smallmatrix}0&1\\-1&0\end{smallmatrix}\right)$,
$C=(AB)^{-1}$. At any affine singularity Euler's identity gives
$xyz=0$, and the gradient equations force the origin.
Blowing up this ordinary double point gives an exceptional conic.

The projective equation $w(x^2+y^2+z^2)+xyz=0$ gives a triangle
at infinity in the smooth locus, by the gradient test.
For the closure prescription the conic lies over the interior,
so the triangle represents the dual boundary complex $S^1$.
Prescribing the exact class removes the origin. The conic now
contributes an isolated vertex to the dual boundary complex,
giving $S^1\sqcup\{*\}$, whereas every finite quotient of
$S^1$ is connected. Thus Theorem~\ref{thm:both}(b) requires
the closures.

\section{Recovering the prescribed homotopy}
\label{sec:square-reduction}

\begin{roadmap}
Assume $d>0$ and either $k>0$ or $g\ge2$. We prepare the
Dolbeault and Betti models in Sections~\ref{sec:common-models}
and~\ref{sec:logarithmic-form}, then construct the comparison
map $\beta$ and compute its degree in
Sections~\ref{sec:geom-inputs}--\ref{sec:marked-degree}.
We verify (G1) and (G2) separately for closed
curves (Section~\ref{sec:closed-degree}) and for punctured
curves (Sections~\ref{sec:stein-split}--\ref{sec:regular-tori}).
\end{roadmap}

\begin{assumption}\label{ass:inputs}\leavevmode
\begin{enumerate}[label=\textup{(G\arabic*)}]
\item \emph{A graded model of the affinization.} There are a normal
positively graded affine cone $Z_0$ and a family of proper maps
$h_s:M_s\to Z_0$, $s\in\A^1$, compatible with the positive dilations
$\delta_t$ of $Z_0$ and of the Higgs fields. We have $M_1=\UD$, and
$h_1$ is the Stein map $h:\UD\to Z$ under an isomorphism $Z\cong Z_0$.
The basic invariants of degree $j$ descend to functions $w_j(s,z)$
on $\A^1\times Z_0$ of weight $j$ for joint dilation, and the map
\[
           (s,z)\longmapsto\bigl(s,(w_j(s,z))_j\bigr)
\]
is finite onto its image. For punctured curves this is the finite
part of the joint Stein factorization in
Proposition~\ref{prop:stein-product}. For closed curves we take the
constant family with $Z=Z_0=B$.
\item \emph{Regular fibres.} There is a dense open subset of $Z$ over which
$\UD$ is smooth and $h$ is a smooth proper fibration with connected fibres,
which are compact real $d$-tori.
\end{enumerate}
\end{assumption}

\subsection{Projectivity of the Hitchin map}\label{sec:common-models}
We use the same vector bundle construction on a closed curve
and on a finite cover in the marked case.

\begin{proposition}\label{prop:projective-hitchin}
Let $Y$ be a smooth connected projective curve with an action of a finite group
(possibly trivial), let the twist be an equivariant line bundle, and let
$G\subset\GL(V)$ be faithful. Consider equivariant twisted $G$-Higgs pairs on
$Y$ all of whose character degrees vanish.
\begin{enumerate}
\item Such a pair is semistable if and only if the associated vector Higgs
pair is semistable of degree zero; it suffices to test equivariant
reductions.
\item The moduli space of such semistable pairs is projective over the
affine space of $G$-invariant (Hitchin) coefficients.
\end{enumerate}
\end{proposition}

\begin{proof}
Put $H=\GL(V)$ and $n=\dim V$.
For $K_Y(D_Y)$ with $D_Y$ effective, the Higgs fibre of
\cite[Theorem~2.26]{FHZ26} gives the quasi-projective vector moduli
space. We prove projectivity over the coefficients for any line
bundle twist $L$ by a relative spectral construction. Compare
\cite[proof of Theorem~6.11]{Sim94b}. Over
$\bigoplus_{j=1}^n H^0(Y,L^j)$ the universal monic spectral curve
in the total space of $L$ is finite flat of degree $n$ over the
product of $Y$ with that affine space. Use a sufficiently high
power of a pulled-back polarizing line bundle. A pure sheaf of
dimension one pushes forward to a torsion-free sheaf on $Y$,
hence a vector bundle. Its module structure gives exactly an
$L$-twisted field satisfying the monic equation. Conversely such
a pair gives a sheaf, pure since the vector bundle is torsion-free.
The Hilbert polynomial fixes rank $n$ and degree zero, and its
reduced-polynomial inequalities are the slope inequalities for
invariant subsheaves. The same correspondence works in flat
families. Equality of the characteristic coefficients with the
base parameters is a closed condition, invariant under passage
to the associated graded by block triangularity. Cayley--Hamilton
recovers every pair on this closed locus. Use relative sheaf GIT
\cite[Theorems~1.19 and~1.21]{Sim94a}, with frames of
sections after a sufficiently positive deck-linearized twist.
If $U$ is the space of sections, scalars act trivially on the
vector Quot chart, so the $\SL(U)$ and $\GL(U)$ quotients agree
there. For reductions and deck data use the full $\GL(U)$,
since scalars can move the reduction tensor.

We give the instability argument with all character degrees
zero, allowing several central weights. Compare
\cite[Proposition~2.32 and Construction~2.34]{FHZ26}.
Suppose a line $A$ maps generically nontrivially to an associated
bundle with Higgs-invariant image in the \emph{nullcone}, the
vectors whose orbit closures contain zero. A cocharacter contracts
any such vector $v$. Indeed over $\C$ write $k_j a_j u_j v\to0$
by polar decomposition with $k_j,u_j$ compact and $a_j$ in
a fixed positive torus. Pass to $u_j\to u$. Every weight of
$uv$ tends to zero on $a_j$, so a rational separating direction
exists. Clear denominators and conjugate back. At the geometric
generic point embed a field of definition in $\C$ and descend
existence by the Nullstellensatz.

For a cocharacter $\lambda$ let $V_m$ be its weight-$m$ space
on $V$. Maximize the least weight at the geometric generic point
divided by $\|\lambda\|=(\sum_m m^2\dim V_m)^{1/2}$.
For each torus the optimal ray is given
by the nearest point of the weight hull to zero when the hull
misses zero. There are finitely many supports after conjugating
to one torus. The optimal parabolic is unique since two parabolics
share a maximal torus, and conjugating the cocharacter inside
its parabolic preserves least weight. Thus the reduction descends,
respects any deck symmetry of the line, and is Higgs invariant
by containment of the line stabilizer. It extends by properness
of the flag variety. The line maps into the subbundle of weights
at least the generic minimum, since this holds generically.
Projection to the least-weight quotient is therefore regular.
For the optimal $\lambda$, the trace-dual dominant character $\chi=\prod_m(\det V_m)^m$
of the Levi extends to the parabolic. Its degree is nonnegative
if $\deg A\ge0$, strictly positive if
$\deg A>0$. Indeed the least-weight projection is semistable
for $\ker\chi$ in the Levi. A contracting cocharacter there
would commute with the optimum and be orthogonal to it. A small
perturbation in this direction would increase the least weight to
first order and the norm only to second order. Thus some homogeneous
$\ker\chi$-invariant of positive degree is nonzero on the projection.
Taking a weight component for the quotient torus gives a nonzero
map $A^a\to\mathcal L_\chi^b$ with $a,b>0$, by positivity of the
least weight.

Thus principal semistability with all character degrees zero
is equivalent to vector semistability in degree zero, also when
only equivariant reductions are tested. Indeed the determinant
of the maximal destabilizing Higgs subbundle is deck invariant
and generically null for $G$, since the restriction of any
positive-degree homogeneous invariant is a section of a
negative power of this determinant. The resulting positive
character degree contradicts semistability if the optimal
parabolic is proper, and the degree hypothesis if it is $G$.
Conversely the
determinants of the central weight summands have degree zero and
span the rational character space. The degree of any dominant
parabolic character is, up to positive scaling, the weighted
degree of the filtration of $V$ by the trace-dual cocharacter,
hence nonpositive by summation by parts.

Passage to vector pairs is finite on good quotients.
A finite-dimensional $H$-stable generating space of $\C[H]^G$
embeds $H/G$ as a closed orbit in its dual $W$. On the affine section-frame charts of the vector
quotient, reductions are sections $t$ of $W(E)$ annihilated by
the induced field and valued in this orbit. Dropping the orbit
condition gives an affine cone over each chart. Indeed sections
are kernels between vector bundles by twisting by a large divisor
and restricting to it, also after base change. The field and
orbit equations are closed by the same construction.

On the quotient of the cone by changes of frame, the values
at $t$ of positive-degree homogeneous $H$-invariants on $W$
cut out the zero section set-theoretically. Indeed these evaluations are
constant on $Y$. If all vanish and $t\ne0$, apply the preceding
argument for $H$ with $A=\mathcal O_Y$. The weighted degree is
zero by semistability, so every proper filtration step has degree
zero. Hence the graded factors are semistable of degree zero.
The Rees family stays over the same vector quotient point and
takes $t$ to zero since $t$ lies in strictly positive weights.
Near the limit choose a frame of the twisted sections by
cohomology and base change. Thus all positive-degree frame
invariants vanish on this null locus. Modulo these
evaluations the positive ideal is nilpotent, hence the quotient
ring is finite over degree zero. Lifting homogeneous generators
by induction gives finiteness over the algebra of evaluations
and degree zero. On the closed orbit the evaluations are fixed
constants, so exactness of invariants gives finiteness.

For a nontrivial finite group, forgetting its action is finite by
the following argument. Over invariant affine neighbourhoods of
fixed quotient points use the affine scheme of framed objects
$R$ over the neighbourhood, with its commuting deck and $\GL(U)$
actions. Such neighbourhoods exist by intersecting the finitely
many translates of an affine open. The deck action on $U$ has
finitely many representation types $\sigma$, locally constant
in families. For a fixed type take the twisted fixed locus in
$R$ modulo $Z_{\GL(U)}(\sigma)$. Indeed, isomorphisms inducing
the specified maps on sections are unique by generation, so
the fixed condition supplies the cocycle. Locally one frames
the multiplicity spaces, leaving precisely this centralizer.
Embed $R$ equivariantly as a closed subscheme of a module for
the frame group and the deck group, as in
\cite[Lemma~B.4]{Su26c}. The frame nullcone on this module
intersects the twisted fixed subspace in exactly the centralizer
nullcone. To see this, choose unitary structures making $\sigma$
unitary and the module norm invariant under unitary frames and
the deck group. A nonzero minimum in a centralizer orbit closure
is still twisted fixed. The derivative of the squared norm there
in any Hermitian direction equals that in its average under
$\Ad\sigma$, hence vanishes. Convexity along Hermitian exponentials
and polar decomposition make this a minimum for the full frame
group as well. The graded ring argument above gives finiteness
on linear quotients and exactness of invariants then gives
finiteness on the closed loci.
Finally the vector coefficients are polynomials in the
$G$-coefficients, so the graph gives projectivity over the latter.
\end{proof}

\subsection{The Goldman form on a smooth model}\label{sec:logarithmic-form}

Goldman \cite[\S1.7]{Gol84} constructed a symplectic form on the smooth locus of
character varieties of closed surfaces; for punctured surfaces with fixed
conjugacy classes see \cite[Theorems~8.3 and~10.5]{GHJW97}. We show that after a finite field
extension twice this form is an integral sum of wedges of logarithmic
differentials (Lemma~\ref{lem:log-goldman}). This controls its poles on every
compactification and its double residues at boundary crossings, which are
used in Appendix~\ref{sec:real-residue}.

We use the trace pairing in a faithful representation. The
Goldman form $\Omega_{\rm B}$ pairs infinitesimal variations
by taking their cup product with this pairing and evaluating
on the oriented surface. At a boundary circle the variation
is a coboundary since the conjugacy class is fixed. One may
therefore use relative cohomology in the first argument.

For a marked component its generic nondegeneracy follows directly.
Let $\Sigma$ be the compact surface obtained by deleting open discs
and $\mathcal L$ the adjoint local system at an exact tuple.
By Proposition~\ref{prop:normal-codim} the relation is smooth on
the dense exact locus and stabilizers modulo the centre are finite.
Linearizing the relation gives cocycles, peripheral variations
restrict to coboundaries and infinitesimal conjugations give global
coboundaries. The tangent space on a slice is therefore
\[
   \im\bigl(H^1(\Sigma,\partial\Sigma;\mathcal L)
                    \longrightarrow H^1(\Sigma;\mathcal L)\bigr).
\]
The relative-to-absolute arrow is skew-adjoint under the perfect
Poincar\'e--Lefschetz pairing, so its kernel annihilates its image
and the induced alternating pairing on the image is perfect.
The finite slice stabilizer preserves it. Off the fixed sets of
the nontrivial effective elements the quotient is locally \'etale,
giving generic nondegeneracy on $\UB$.
Compare \cite[proof of Theorem~5.3]{Su26b}.

\begin{lemma}\label{lem:log-goldman}
Let $F/L$ be a function field in characteristic zero. Consider an
$F$-point of the character variety with fixed peripheral conjugacy
classes over $\overline L$. Take differentials relative to $L$.
After a finite extension, $2\Omega_{\rm B}$ is an integral sum
of wedges $d\log f\wedge d\log g$. The form is logarithmic on
every smooth model, with rational double residues, and is
regular at every divisor where all word traces are regular.
\end{lemma}
\begin{proof}
Choose a point of the generic closed orbit over an algebraic
closure of $F$. Its finitely many coordinates lie in a finite
extension. Work in $\GL_n$ via the faithful representation.
Changing the common frame adds a coboundary to the infinitesimal
cocycle after transport, so the trace pairing is unchanged.
Write each peripheral matrix as $gDg^{-1}$ with $D$ constant upper
triangular. For matrices over this field put
\[
 c(A,B)=\tr(A^{-1}dA\wedge dB\,B^{-1}).
\]
Cut the surface to a polygon, using paths to the boundary
circles. In boundary frames its sides have matrices
$A_1,\ldots,A_l$ with product one. Each handle gives a commutator
and each puncture gives the three successive factors $g,D,g^{-1}$.
Up to orientation the cup formula is
\[
       2\Omega_{\rm B}=\sum_{j=1}^l c(A_1\cdots A_{j-1},A_j).
\]
Indeed the right logarithmic derivatives $U(A)=dA\,A^{-1}$
satisfy $U(AB)=U(A)+\Ad(A)U(B)$ and vanish on the boundary
edges $D$. On a triangle of the fan from the first vertex,
the alternating cup product is
$\tr(U(A)\wedge\Ad(A)U(B))=c(A,B)$. Alternation doubles
the skew pairing. Equivalently the three factors at a puncture
contribute, besides the term for their product,
$\tr(dg\,g^{-1}\wedge U(gDg^{-1}))$.
Compare \cite[(5.4) and Key Lemma~8.4]{GHJW97}.

\smallskip\noindent\emph{Logarithmic poles.}
Work modulo the additive subgroup generated by the wedges
$d\log f\wedge d\log g$. The product
\[
 (A,u)(B,v)=(AB,u+v+c(A,B))
\]
is associative by the product rule. The zero lifts $(A,0)$
of upper triangular matrices form a subgroup, since only the
diagonal contributes to $c$. Permutation matrices also lift
with zero correction. We claim that together these lifts
generate a group projecting isomorphically onto $\GL_n$.

By elimination it suffices to reduce every lifted word to
$bwb'$ with $b,b'$ upper triangular and $w$ a permutation.
For right multiplication by the adjacent transposition $s_i$
write $b'=x_i(a)b_0$, where $x_i(a)=1+aE_{i,i+1}$ and
$s_i b_0s_i$ is upper triangular. Move $b_0$ past $s_i$.
If $w(i)<w(i+1)$ absorb $wx_i(a)w^{-1}$ on the left.
Otherwise write $w=w's_i$. For $a\ne0$ use the identity
on the two coordinates
\[
 s_i x_i(a)s_i
 = x_i(a^{-1})s_i
      \begin{pmatrix}a&1\\0&-a^{-1}\end{pmatrix}.
\]
It lifts exactly since all differentials are multiples of $da$.
Now $w'(i)<w'(i+1)$, so the first factor can be absorbed.
For $a=0$ cancel the transpositions. This proves the reduction.
A word over the identity has $w=1$, so the triangular lifts
cancel. This proves the claim.

Write $(A,\tau(A))$ for the unique lift in this group.
Then $c(A,B)=\tau(AB)-\tau(A)-\tau(B)$ modulo logarithmic
wedges. The polygon sum telescopes to $-\sum_j\tau(A_j)$.
Paired sides cancel since $c(A,A^{-1})=0$, and $\tau(D)=0$.
At a divisor with parameter $t$ each
$d\log f$ is an integral multiple of $d\log t$ plus a regular
form. This proves the logarithmic bound, also for exterior powers.

\smallskip\noindent\emph{Regularity over the affine variety.}
Let $R$ be the discrete valuation ring. The matrices of the
surface group preserve a lattice if all word traces lie in $R$.
Indeed for a semisimple representation the trace pairing on the
span of the words is nondegenerate, since over an algebraic
closure this algebra is a product of matrix algebras with
positive multiplicities. Pairing with a basis of words puts all
words in one dual lattice. Hence the translates of $R^n$ span
a bounded stable lattice. In general apply this to the associated
graded of a composition series and rescale its successive blocks
to clear the finitely many off-diagonal denominators of the
generators and their inverses.

In a lattice basis the only possibly nonintegral sides are
the paths $g$ and $g^{-1}$. Factor $g=h b$ with
$h\in\GL_n(R)$ and $b$ upper triangular, by extending the
flag of columns over $R$. Then $B=bDb^{-1}$ is integral with
constant diagonal. Replace the three sides by $h,B,h^{-1}$.
The correction is
$c(b,D)+c(bD,b^{-1})=0$ even before passing to the quotient,
by triangularity and constancy of the diagonal of $D$.
Indeed, in regrouping $h,b,D,b^{-1},h^{-1}$ the two other
corrections cancel since $c(h,b)=-c(b^{-1},h^{-1})$.
All remaining terms are regular.

Finally both conclusions descend. Under a finite extension
$t=u^e v$ with $v$ a unit, $d\log t=e\,d\log u+d\log v$.
Together with differentials of a separating residue
transcendence basis this gives a logarithmic basis upstairs.
Residues pull back with factor $e$, so their vanishing descends
as well. At a crossing, extend the two divisorial valuations
successively, with indices $e_1,e_2$. The first residue of a
logarithmic wedge is an integral sum of logarithmic differentials
of residue units. The next residue is integral. Hence every
double residue $r$ of $\Omega_{\rm B}$ satisfies
$2e_1e_2r\in\Z$.
\end{proof}

\Needspace{8\baselineskip}
\begin{proposition}\label{prop:common-compactification}
Let $\UB$ be a normalized marked component, or a normalized closed sector as in
Appendix~\ref{sec:trinion-order}, on which the Goldman form is generically
nondegenerate. There is a normal projective compactification
$\UB\subset\overline{\UB}$ whose reduced boundary $D$ supports an ample Cartier
divisor, such that the Goldman volume form has divisor exactly $-D$. The pair
$(\overline{\UB},D)$ is log canonical, and $\UB$ has canonical singularities.
\end{proposition}

\begin{proof}
We recall the filtration of
\cite[Propositions~11.4--11.5 and Lemma~11.6]{Su26b}
in a form which also applies to the closed sectors of
Appendix~\ref{sec:trinion-order}. Use a free tuple of $2g+k-1$
generators for $k>0$ marks and $2g$ generators for $k=0$.
Filter functions of the tuple by degree in entries and inverse entries of a faithful
representation. Take conjugation invariants and restrict to the
chosen reduced component. The quotient filtration is exhaustive
and the Rees algebra finitely generated by reductivity, since
the free Rees algebra is generated in degree one.

The Goldman bracket of degrees $p,q$ has degree at most $p+q$.
It suffices to check the bound on the dense smooth locus where the
cup product gives the form. Thicken a bouquet of generators
to the surface with boundary, removing an auxiliary disc in the
closed case. The differential of an invariant lift is a cycle
with adjoint coefficients. Indeed for
$dF=\sum_i\langle U_i,dg_i\,g_i^{-1}\rangle$ the endpoints
of band $i$ carry $U_i$ and $-\Ad(g_i^{-1})U_i$, the signed
invariant derivatives. Their total sum is zero by conjugation
invariance. Restricting to the prescribed leaf takes these
cycles modulo peripheral classes, or fills the auxiliary disc.
By surface duality the bracket is their intersection pairing.
Move one cycle to parallel tracks and join the ends in the
vertex disc. All intersections now pair endpoint values with
constant signs. Invariant derivatives preserve degree, proving
the bound independently of the lifts. Compare
\cite[(16) and Propositions~2, 3 and~5]{FR99} and, for
fusion and reduction on a compact form,
\cite[Definition~2.2, Proposition~5.1 and Examples~5.3--5.4]{AKM02},
\cite[Theorem~6.1 and Examples~6.2 and~10.8]{AKM02}.

The Rees bracket has degree zero with central parameter $t$.
Normalize the projective spectrum. The chart $t\ne0$ is $\UB$
and a divisible power of $t$ cuts out an ample Cartier divisor
supported on the full boundary. Hamiltonians on the original
projective spectrum preserve its ideal, locally generated by
$t^N/f$ for $f$ homogeneous of degree $N$, since
$\{t^N/f,h\}=-(t^N/f)\{f,h\}/f$. They lift to the
normalization. Indeed the formal exponential of a derivation
acts on fractions by the quotient rule. Thus integral
elements map into the power series ring over the normalization
by integral closedness. Take linear terms and
compare \cite[Theorem~1.5(i)--(ii)]{Kal09}.
At each prime of the normalization take a uniformizer upstairs
and lift a separating transcendence basis of the residue field
downstairs. Their differentials give a basis by finite separability.
Their brackets are regular, and at the boundary
those with the uniformizer vanish modulo it by differentiating
a unit times a positive power of the uniformizer.
Thus the top Poisson wedge is regular in codimension one and
vanishes on every boundary prime.

Where the Goldman form is generically symplectic its volume
is reciprocal to this top wedge up to a constant. Hence
Lemma~\ref{lem:log-goldman} gives a simple pole at every boundary
prime and no zeros or poles along interior primes. The same
lemma on a resolution proves log canonicity of the pair and
canonicity of the interior. In the marked case this gives the
compactification of \cite[Theorem~11.1]{Su26b}.
\end{proof}

\subsection{The comparison map}\label{sec:geom-inputs}

On the Dolbeault end $E_{\mathrm D}$ put
\[
 p=r_Zh:E_{\mathrm D}\longrightarrow L_\infty Z,\qquad
 q=j^{-1}e_{\B}\Psi:E_{\mathrm D}\longrightarrow K ,
\]
with $j:K\to K_{\B}$ as in Section~\ref{sec:target}. We shall read
both maps from logarithmic limits of regular functions on $\UB$.
First we recover the normalized Hitchin coefficients. In the
marked case several points of the base can have the same
coefficients. The following observation selects the correct
point by connectedness.

\begin{lemma}\label{lem:cluster-lift}
Let $U$ be dense and open in a compact Hausdorff space $T$, let
$A$ and $B$ be compact Hausdorff spaces, and let $f:A\to B$ be
continuous with finite fibres. Suppose $a:U\to A$ is continuous
and $fa$ extends continuously to $b:T\to B$. Suppose also that
for each $t\in T\setminus U$ and each neighbourhood $V$ of $t$
there is a smaller neighbourhood $V'$ of $t$ such that
$V'\cap U$ lies in a connected subset of $V\cap U$.
Then $a$ has a unique continuous extension to $T$.
\end{lemma}
\begin{proof}
The fibre of the closed graph $\overline{\Gamma_a}$ over $t$
is a nonempty compact subset of $f^{-1}(b(t))$. Separate the
finitely many points of the latter by disjoint open sets with
disjoint closures. By compactness some $V$ has $a(V\cap U)$
in their union. The connected set in the hypothesis then places
$a(V'\cap U)$ in just one of them. Thus the graph fibre is a
singleton, so the compact graph projects homeomorphically to $T$.
\end{proof}

Use (G1) of Assumption~\ref{ass:inputs}. Group the basic degree-$j$ invariants
as $P_j$ with tuple of values $w_j$. Joint homogeneity gives
\[
   t^{-j}w_j(1,z)=w_j(1/t,\delta_{1/t}z).
\]
Thus $w_j(0,z)$ is the weight-$j$ part of $w_j(1,z)$. Together
these leading parts give a finite map $H_0$ onto its image.
The weighted radius $\max_j\|w_j(0,z)\|^{1/j}$ is proper
and positive off the vertex since $H_0^{-1}(0)$ is finite
and dilation invariant. The unit shell $L(Z_0)$ meets each
nonzero ray once, giving a homotopy equivalence
$\sigma:L_\infty Z\to L(Z_0)$ by Section~\ref{sec:target}.

\begin{proof}[Proof of Theorem~\ref{thm:comparison}(1)]
Use the logarithmic height $R$ of Theorem~\ref{thm:comparison}.
In the compactification of Lemma~\ref{lem:actual-log-path} one
records the limiting values of $|f|^{1/R}$ for regular functions $f$.
Limits here may be taken along nets, since the set of tests need
not be countable. The normalized coefficient of degree $j$ is
$R^{-j}P_j(\Phi)$.
To measure this coefficient one uses a mesh on a finite cover of the curve.
Assign Hermitian norms to the vertices equivariantly for the given holonomies.
The vector on an oriented edge consists of the ordered logarithms of the singular values for its transport.
The sum of the first $\ell$ entries is the log norm of the $\ell$-th exterior power. By rescaling these exterior powers, Lemma~\ref{lem:valued-measurement} replaces the choice of norms by linear inequalities on the normalized vectors. The closest feasible vector to zero approximates the directional spectra of the harmonic map in mean square, by \eqref{eq:mesh-projection}. Power sums in finitely many directions recover the holomorphic invariant by polynomial interpolation.
For a fixed mesh of side $h$, first let $R\to\infty$. The limsup of the error is $O(h^{1/k_0}+h)$ on a closed curve, where $k_0$ is the largest ramification index of the auxiliary cover. With marks there is an additional $O(e^{-cL})$ for truncation at height $L$ by Section~\ref{sec:tame-estimate}. Thus one can first choose $L$ large and then $h$ small.
For each fixed mesh the limiting measurement is a continuous function of finitely many logarithmic tests. Thus at a boundary point any two cluster values of a normalized coefficient differ by at most twice the approximation error. Letting the error tend to zero gives a unique limit. The coefficients are continuous at finite points, so the compact closure of their bounded graph gives the asserted extension.
Finally the last estimate of Section~\ref{sec:coefficient-measurement} bounds $R$ by a constant times $1+\max_j\|P_j(\Phi)\|^{1/j}$, proving nonvanishing.
\end{proof}

\paragraph{Recovering the point over the coefficients.}
For $z=h(\Psi^{-1}x)$ the finite map in (G1) sends
$(1/R,\delta_{1/R}z)$ to $(1/R,(R^{-j}w_j(1,z))_j)$.
The latter extends continuously by part~(1). Its compact range
has compact inverse image, so Lemmas~\ref{lem:cluster-lift}
and~\ref{lem:actual-log-path} extend the lift as well.
Its $Z_0$-coordinate is nonzero on the boundary.

Let $C(K)=(K\times[0,\infty))/(K\times\{0\})$, with the simplices
of $K$ placed at height one. Each nonzero vector $w$ in the cone $C(K)$ assigns positive weights to the local equations of the divisors at the generic point of the corresponding stratum.
The least weight in the expansion of a regular function $f$ defines a monomial valuation $v_w(f)$, allowing poles along the boundary.
On each face this is continuous and piecewise linear, by finiteness of the coordinatewise minimal exponents after clearing poles.
Put $a(w)=\max_i(-v_w(g_i))$ for the affine generators. This is positive, since otherwise the valuation would have a centre in $\UB$ as well as on the boundary of the proper model.
The logarithmic point defined by $v_w/a(w)$ is realized by letting the normal radii decay as $e^{-tw_i}$, choosing generic nonzero leading constants for any finite list of tests.
Dilate the lifted value by $a(w)$. This gives a continuous homogeneous map $u:C(K)\to Z_0$, proper with only the vertex over zero by compactness of the link.
For $w\in K$ let $u_1(w)$ be the unique intersection of
the ray of $u(w)$ with $L(Z_0)$.

\begin{lemma}\label{lem:end-factor}
On a sufficiently distant end, $u_1q\simeq\sigma p$.
\end{lemma}
\begin{strategy}
We separate distinct angular limits by finitely many inequalities
on regular functions. On a model recording these inequalities,
each boundary divisor then determines the angular value to
within a small error. Interpolating on the simplices gives
the homotopy.
\end{strategy}

\begin{proof}
Take the angular projection $\alpha$ of the lifted base value.
On the end this represents $\sigma p$ and extends to the
logarithmic boundary. By finite triangulation we may realize
the link in Euclidean space with a neighbourhood retraction. Write
$a(f)=\lim R^{-1}\log|f|$, allowing $-\infty$. For any
$\epsilon>0$ finitely many tests $a(f)<l/n$, with $l\in\Z$
and $n>0$, strictly separate every pair of boundary points
whose angular values differ by at least $\epsilon$. Indeed
the strict inequalities on opposite sides of a rational number
give an open cover of this compact set of pairs.

We realize each cut by a morphism defined on all of $\UB$.
For $l_\pm=\max(\pm l,0)$ and $G_j=(1,g_1^j,\ldots,g_N^j)$
use the two blocks of projective coordinates
\[
                         [G_{l_+}: f^n G_{l_-}].
\]
The logarithm of the ratio of the second maximum norm to the
first, divided by $R$, tends to $na(f)-l$. As in Section~\ref{sec:target},
choose a dlt refinement of the joint graph closure over the fixed
crepant model, with the refinement map an isomorphism over $\UB$. Label each boundary prime
$D$ by $\alpha$ at its normalized divisorial order. If that
order is strictly below a cut, the second block vanishes at the
generic point of $D$, hence on all of $D$. Above the cut the
first block vanishes instead. Thus no logarithmic limit obtained
on approaching $D$ is strictly separated from its order by a
chosen cut. By compactness $\alpha$ is within $2\epsilon$ of
the label on a sufficiently small punctured tube.

Interpolate the labels on each simplex and retract. For small
$\epsilon$ this is defined and, after tube evaluation, homotopic
to $\alpha$ by the same interpolation. To identify the map, take
a common log resolution. On its surviving subcomplex $K'$ the
map to $K$ represents the identification of monomial rays
by Section~\ref{sec:target}. At such a ray each incident label
on the refinement is within $2\epsilon$ of $u_1$ on that ray,
by approaching a general point of the stratum with generic
leading constants for each finite test list. Interpolating again gives the desired homotopy on
$K'$. Its inclusion in the dual complex of the resolution pair
and both stratum maps are equivalences, proving the assertion on the original end.
\end{proof}
\subsection{The degree of the comparison}\label{sec:marked-degree}
\begin{strategy}
The same orientation class on the end yields two cycles in
$H_d(\UD;\Z)$. On the Dolbeault side it gives a regular fibre
$F$ of infinite order. On the Betti side it gives $\deg(u_1)$
times a meridian torus $T$ at a full crossing, up to sign.
Choosing $T$ inside a regular fibration chart makes $[T]$
an integral multiple of $[F]$, forcing $|\deg(u_1)|=1$.
\end{strategy}

\begin{proof}[Proof of Theorem~\ref{thm:comparison}(2)]
Use Assumption~\ref{ass:inputs}. The smooth fibration of (G2)
gives $2d=2b+d$ by real dimensions, hence $d=2b$. Put $m=d-1$.
Lemma~\ref{lem:end-factor} gives the asserted homotopy for
$\beta=\sigma^{-1}u_1j^{-1}$, where inverses denote homotopy
inverses. Transport the link orientation class along $\sigma$,
set $v=\sigma^{-1}u_1$ and use $p\simeq vq$.

The link of the normal cone $Z_0$ is a connected oriented pseudomanifold of dimension $m$.
Indeed away from the vertex the cone is the product of the link and a positive ray. The regular locus is connected and complex oriented and the singular locus has real codimension at least two.
The connecting map from the end to $H^d_c(Z;\Z)$ carries the top orientation of the link to the class of a small oriented ball around a regular value, up to sign.
This follows by excision on a product collar, using a ball on its smooth part.
Pull back by $h$ and cap with the locally finite fundamental class of $\UD$. The result is the class $[F]\in H_d(\UD;\Z)$ of the regular fibre, since the fibration is smooth over the ball.
This class has infinite order by evaluation of the top power of a relatively ample class.
Thus the orientation class pulls back by $p$ to a nonzero class
on the end even over $\Q$. Since $p\simeq vq$, it already pulls
back nontrivially by $v$ to $H^m(K;\Q)$. This forces $\dim K=m$,
the largest possible dimension, and $H_m(K;\Q)\ne0$.
We use the pseudomanifold property of the dual complex of a
projective dlt log Calabi--Yau pair \cite[Lemma~5.4, p.~397]{FMM25}.
Write $(Y,D)$ for the crepant model defining $K$. We have
$K_Y+D\sim0$ and a zero-dimensional stratum. To see why all top cells communicate, apply
\cite[Definition~9 and Theorem~10, v3]{Kol16} over a point.
All minimal lc centres are points and any two are joined by a
chain of one-dimensional lc centres. Thus $K$ is pure and its
facets are connected through ridges. Each ridge belongs to at most
two facets. Indeed, adjunction on the corresponding curve of
genus $g'$ gives an effective boundary of degree $2-2g'\le2$
with coefficient one at each incident point.

In a top cycle every interior ridge equates two coefficients up
to sign, while a boundary ridge forces a zero. Hence the nonzero
cycle rules out boundary and, after rescaling, has coefficients
$\pm1$. This primitive orientation defines local degrees on the
open cone.
On a common resolution with reduced boundary $P$, the oriented cycle
is supported on the log-discrepancy-zero subcomplex $K'\subset\Delta(P)$
of Section~\ref{sec:target}. Since $\dim\Delta(P)\le m$, a small open ball
inside a full facet of $K'$ is open in $\Delta(P)$ as well. By excision
the compactly supported orientation class of the ball gives compatible
top generators on both complexes, since restriction is an equivalence.
Choose metrics on the boundary line bundles for which the canonical sections have norms $|z_i|$ near the chosen crossing. Use the tube weights $x_i=(-\log\|s_i\|-c)_+$, their sum $\rho$ and the normalized weights $x_i/\rho$.
At large radius all $d$ weights over the ball must be positive, localizing to the unique crossing it labels.
The connecting class is the product with a compactly supported generator on a distant $\rho$-interval. The inverse coordinate change to the $-\log|z_i|$ has absolute Jacobian $\rho^{d-1}$ and local degree one. Capping thus leaves just one torus of arguments $T$.
Push the class down to $\UB$ and transport it to $\UD$ by $\Psi^{-1}$. Proper pushforward of the fundamental class has degree one and the cap product is natural, so
\[
                       [F]=\pm(\deg v)[T].
\]
In particular $u_1$ has nonzero degree and is surjective.

Choose a nonzero homogeneous polynomial on $Z_0$ obtained as the highest part of a function vanishing on the complement of the smooth fibration locus in $Z$.
In a small ball of directions where this polynomial is nonzero, all sufficiently remote dilates lie in the smooth locus of the fibration.
Pick an inverse point in a full facet with rationally independent positive weights, possible by openness and density, and use that facet for the preceding calculation.
For every regular test the leading monomial is then unique. Convergence on the corresponding tori to the logarithmic boundary point is uniform in all phases, since every neighbourhood uses finitely many tests.
Thus the whole torus maps into the product of a regular ball of directions and a ray.
The inverse image of that product retracts onto one connected oriented fibre, with top homology $\Z$.
All regular fibres have the same class by transport on the connected smooth base open.
Consequently $[T]=k[F]$ for some integer $k$, proving $|\deg v|=1$.
Orient each full
orthant by the radial direction followed by the orientation of
$K$, and order the argument circles accordingly. Then \emph{all}
full-crossing meridians represent the same class $\epsilon[F]$,
with one sign $\epsilon=\pm1$. Indeed each oriented facet class
represents the same generator, and passing from the complex
orientation to all negative log radii followed by all arguments
costs a sign depending only on $d$. The radii may vary by homotopy
in the complement of the boundary.
\end{proof}

In dimension two this already proves Theorem~\ref{thm:both}(a).
The normal graded base is a line. Indeed restriction to the dense
$\C^*$-orbit gives a monomial subring of $\C[t]$. If $e$ is
the gcd of the positive weights, $t^e$ lies in its fraction
field and is integral, so the ring is $\C[t^e]$.
The dual complex $K$ is a connected graph with every vertex
of valence two, hence a PL circle. A map of circles of
degree $\pm1$ is a homotopy equivalence.

\Needspace{9\baselineskip}
\part{Closed curves}\label{part:closed}
\section{Periods and dual boundary complexes for closed curves}\label{sec:calculations}

We prove both assertions of Theorem~\ref{thm:both} for $k=0$.
In genus zero the fundamental group is trivial. More
generally, for a point component both $\Delta_\infty(\UB)$ and $L_\infty Z$ are empty.
For positive-dimensional components, real periods give the
comparison in genus one. In higher genus we identify both
targets as spheres and use the degree.

\subsection{The torus calculation}\label{jself:torus-detail}
Let $G=(\C^*)^a$. Compatible puncture values have product
one. Choose a reference system with these values and trivial
holonomy on a system of handles. Dividing by this system on
the Betti side and by its Higgs bundle on the Dolbeault side
reduces the comparison to the closed curve. Indeed tensor
product adds Higgs differentials, and the difference of two
differentials with the prescribed residues is holomorphic.
Thus the two spaces are
\[
 (\C^*)^{2ga},\qquad
 \operatorname{Pic}^0(C)^a\times H^0(C,K_C)^a .
\]
Projection to the differentials is the Stein map by properness
and connectedness of the Picard factor. If $ga=0$ both
spaces are points.

Let $\Lambda=X_*(G)$, $\Lambda_{\R}=\Lambda\otimes\R$.
For $z\in G$ define $\log|z|\in\Lambda_{\R}$ by
$\langle\chi,\log|z|\rangle=\log|\chi(z)|$ for every character.
Since the flat connection differs from a unitary one by
$\phi+\bar\phi$, the handle logarithms are
\[
 P_C:H^0(C,K_C)\otimes_{\Z}\Lambda\longrightarrow
       \Lambda_{\R}^{2g},\qquad
 \phi\longmapsto \left(\pm 2\operatorname{Re}\int_{\gamma_j}\phi\right)_j ,
\]
with one sign fixed by parallel transport \cite[\S4.4]{MMS22}.
This is an isomorphism, since exact harmonic forms vanish and the
dimensions agree. It commutes with every lattice automorphism.

For $ga>0$ the boundary evaluation for any smooth projective
toric compactification of $G^{2g}$ is represented by the ray of
$-\log|z|$. Indeed write that vector in its fan cone as
$\sum_\rho a_\rho v_\rho$ in the primitive ray generators, setting
$a_\rho=0$ elsewhere. In a maximal cone containing it the torus
coordinates have moduli $e^{-a_\rho}\le1$. Thus the continuous
weights $(a_\rho-R)_+$, normalized by their sum, are supported
in prescribed divisor tubes for $R$ large, by compactness of the
finitely many closed coordinate polydiscs. Decreasing $R$ to zero
on a distant end gives the ray map equivariantly for fan symmetries.
Consequently $-P_C^{-1}$ on rays gives the comparison. For the
coordinate compactification $(\PP^1)^{2ga}$ this is the
cross-polytope calculation of Example~\ref{ex:rank-one}, with
positive logarithms when the infinity vertices are labelled positive.

\subsection{Ordinary flat sectors on an elliptic curve}
\label{je:elliptic}
Let $E$ be an elliptic curve and use a positively oriented basis
of $H_1(E;\Z)$ in the period map $P_E$ above.

\begin{proposition}\label{je:proposition}
Fix an ordinary flat topological class of a connected complex reductive
$G$ on $E$. The degree of this class in the abelian quotient $G/[G,G]$ is zero. Write
$c$ for the commutator of lifts through
$Z(G)^\circ\times G_{\rm der}^{\rm sc}\to G$, viewed in
$G_{\rm der}^{\rm sc}$.
For a maximal torus $T$ let $w_c$ be the Weyl element carrying the
chosen fundamental alcove (the bounded chamber for the affine root
hyperplanes) to its translate by minus the vertex representing $c$
(on each simple factor). Set
\[
 S_c=(T^{w_c})^\circ,\quad L_c=Z_G(S_c),\quad
 T_c=S_c/(S_c\cap[L_c,L_c]),\quad W_c=N_G(S_c)/Z_G(S_c).
\]
Put $\Lambda_c=X_*(T_c)$, $b=\operatorname{rank}\Lambda_c$, and
$V_c=H^0(E,K_E)\otimes_{\mathbb Z}\Lambda_c$.
The normalized Betti and Dolbeault components satisfy the prescribed
square \eqref{eq:square}, with actual Stein base $V_c/W_c$. For $b>0$ we have
$\Delta_\infty(\UB)\simeq S^{2b-1}/W_c$, where $W_c$ acts on
two copies of $\Lambda_{c,\mathbb R}$. The map of the Stein base to
the reduced coefficient image is finite and bijective. If $b=0$, the component is a point.
\end{proposition}

\begin{proof}
We first identify the normalizations with the two quotients
\[
  T_c^2/W_c,\qquad
  ((\operatorname{Pic}^0(E)\otimes\Lambda_c)\times V_c)/W_c .
\]
For the compact form of the simply connected derived cover use
\cite[Propositions~3.4.4, 4.2.1 and Corollary~4.2.2]{BFM02}.
Their $L_c$ is the derived group of the compact Levi upstairs. Choose a compact reference pair $(a_1,a_2)$
of defect $c$ there and use the same letters for its image.
Uniqueness up to conjugacy holds in the derived group.
In the full Levi the two entries may also vary by elements of $S_c$.

Indeed every compact pair is conjugate to $(a_1s_1,a_2s_2)$
with $s_i$ in the compact part of $S_c$. This torus is maximal
in the pair centralizer. Two such presentations can therefore
be compared by a normalizer of $S_c$, by conjugacy of maximal
tori. Projecting to $L_c/[L_c,L_c]=T_c$ gives precisely the
$W_c$-action. Conversely the normalizer preserves the derived
reference class and multiplication by elements of
$S_c\cap[L_c,L_c]$ is absorbed by the same uniqueness upstairs.
For a general $G$ this calculation descends through the central
isogeny above. Its kernel acts by the two central translations,
and passing to $L_c/[L_c,L_c]$ downstairs divides out exactly
their images.

The parametrization extends to semisimple pairs
\cite[Proposition~6.2.1(2)--(3)]{LNY24}. Indeed the Zariski closure of the
subgroup generated by a commuting semisimple pair is diagonalizable. Conjugate its entire maximal compact
subgroup into a maximal compact $K$ of $G$. The positive parts
then have logarithms in $i\Lie K$ centralizing the compact pair.
Contracting the positive parts to one keeps the defect, since
it varies continuously in a finite group. After putting the compact
pair in the displayed form, its compact centralizer can move the
two commuting logarithms simultaneously into $i\Lie(S_c\cap K)$.
Conversely a conjugacy preserves the compact and positive parts.
Its compact polar factor induces the same conjugacy on the compact
subgroups, hence on their complexifications. The compact part of
$S_c$ is still maximal in the full pair centralizer, so adjust
the conjugator there and project to $T_c$ as before.
These are precisely the closed orbits, since a commutative
algebraic group is reductive exactly when all its elements
are semisimple.

Twist the unitary reference bundle, with zero Higgs field,
by the universal degree-zero $S_c$-Higgs bundle. The reference
holonomies commute with $S_c$, so the transition functions
multiply and the torus field gives an adjoint-valued field.
Normalized Poincar\'e bundles in the torus coordinates give
an algebraic family. The product metric solves the harmonic
equations, hence the correspondence on these parameters is
the torus correspondence. In particular the two logarithms
are $P_E(\phi)$ for $\phi\in V_c$. The isogeny $S_c\to T_c$
is a finite quotient on the Picard factor and an isomorphism
on the field factor. By naturality, the family map to the
coarse space is constant on the fibres of this quotient and
then on $W_c$-orbits. It descends since the parameters are
reduced and the target separated. This proves bijectivity on
closed points for both displayed maps. See also
\cite[Theorem~3.14, Proposition~4.1 and Remark~6.7]{FGN19}.

The ring of global functions on the second parameter space
is $\C[V_c]^{W_c}$ by properness and connectedness of the
Picard factor. The coefficient map on $V_c$ restricts the
finite Chevalley map to $\Lie S_c\subset\Lie T$, after
trivializing $K_E$. Thus $V_c/W_c$ is finite over the image.
We give a direct check of injectivity and of the reflection
description of $W_c$ (cf.\ \cite[Theorem~1.6.2(3) and \S7.3]{BFM02}).
By conjugacy of maximal tori in $L_c$, the action of $W_c$
is induced by ambient Weyl elements preserving $\Lie S_c$.
It suffices to work on each simple factor upstairs, since
the connected inverse image of $S_c$ is the product of the
fixed tori and the central torus.

Write $\lambda$ for the vertex above. The affine symmetry
$H\mapsto\lambda+w_c H$ fixes the alcove barycentre $H_0$,
hence has fixed plane $H_0+U$, where $U=\ker(1-w_c)$ in
the real Cartan. For $\alpha|_U\ne0$ take a general point
$p$ of the intersection with $\alpha(H)=0$. All affine root
walls through $p$ cut the plane in this same hyperplane.
Their reflections generate a finite group with an invariant
choice of chamber pointing towards $H_0$. The longest element
therefore commutes with the symmetry. Its linear part fixes
$\ker(\alpha|_U)$ pointwise and takes $H_0-p$ to the opposite
side, inducing the desired reflection on $U$.
These reflections act transitively on the restricted chambers
by crossing successive walls. A chamber stabilizer in $W_c$
is trivial since the chamber lies in a closed ambient chamber,
where each ambient Weyl orbit has just one representative.

Now suppose $x,wx\in\Lie S_c$ for an ambient Weyl element $w$.
Take $y=\Re x+t\Im x$ with $t$ general real in compact
Cartan coordinates, so every Weyl element fixing $y$ fixes $x$.
Move $wy$ by $W_c$ into a closed restricted chamber containing
$y$. This chamber lies in a closed ambient chamber, so the
two representatives coincide. The same element carries $wx$
to $x$, proving injectivity.

The Dolbeault parameter space is proper over the coefficient
image. Its map to the separated moduli space is thus proper
by the graph criterion and finite by quasi-finiteness. For the Betti one, each
$a_j$ belongs to a maximal torus containing $S_c$ since it
is semisimple in $L_c$. Thus $s\mapsto[a_js]$ is finite to
$G/\!/G$ by the finite Weyl quotient. Taking the product shows
that even before dividing by the finite groups the parameter
ring is integral over the two individual conjugacy invariants.
Both parametrizations are finite and birational in characteristic
zero, with normal sources, as asserted.

For $b>0$, choose a $W_c$-invariant smooth projective fan for $T_c^2$
and take two barycentric subdivisions. On $\Lambda_c^2$ the action is
diagonal on two copies, so no nonidentity element is a pseudoreflection.
The toric quotient pair is dlt, its dual complex is the quotient of
the fan link, and its evaluation is the descent of the toric evaluation.
For these assertions and the equivariant comparison see
\cite[Theorem~4.3, Lemma~4.4, Proposition~4.5(a),(b), Lemma~4.6
and \S4.4]{BFGKNU26}. In applying Lemma~4.6, choose lifts
of intersecting divisors through one lift of a common point.
In the first subdivision rays have distinct colours in each
cone, given by the original cone dimensions. A cone of the second
subdivision is a flag of these cones. Two flags with the same
ray orbits agree up to the group action. Indeed align the largest
members, then the colours determine every subface. Thus each
downstairs intersection is the image of one orbit closure.
Its generic point is free upstairs, since a pointwise stabilizer of
the orbit fixes the rays and acts trivially modulo their span,
hence is unipotent of finite order. This gives simple normal
crossings at the generic strata. A multiple of the boundary is
Cartier by taking norms. The orbit sums of the toric weights
of Section~\ref{jself:torus-detail} give the downstairs tube
evaluation. Thus $-P_E^{-1}$ on rays gives the comparison
after quotienting by $W_c$.
For $c=1$ one recovers the elliptic specialization of \cite[Theorem~C]{BFGKNU26}.
\end{proof}

\Needspace{7\baselineskip}
\begin{corollary}\label{je:all-elliptic-spheres}
Let $\UB$ be a positive-dimensional normalized Betti component in any ordinary flat sector of a connected complex reductive group on an unpunctured elliptic curve.
With $b$ as in Proposition~\ref{je:proposition}, the corresponding Dolbeault affinization is $\mathbb A^b$ and $\Delta_\infty(\UB)\simeq S^{2b-1}$.
There is a projective dlt log Calabi--Yau compactification of $\UB$ whose dual complex is PL homeomorphic to $S^{2b-1}$.
The PL conclusion holds throughout its crepant birational class.
\end{corollary}

\begin{proof}
The reflection action on $N=\Lambda_{c,\mathbb R}$ above
gives $V_c/W_c\simeq\A^b$ by the reflection invariant theorem.
The quotient of $N\oplus N$ is PL Euclidean
\cite[\S6.2, Lemma~6.2]{Lan16}. Here is the argument for
the doubled action, also used in Appendix~\ref{sec:trinion-order}.

Split off the fixed space, which contributes a join with
a sphere on links. If the action is trivial we already have
the ordinary sphere. On the moving space let $\Sigma$ be
the chamber decomposition of the unit sphere. The quotient
$(\Sigma*\Sigma)/W_c$ is the two-sided Coxeter complex of
\cite[Remark~8 and Proposition~10]{Pet18}.
Indeed its top simplices are $(C,wC)$ for one chamber $C$.
Faces obtained by deleting types $I,J$ in the two copies
are indexed by the double cosets $W_I w W_J$, since the
parabolic subgroups fix the corresponding faces pointwise.
No simplex identifies two of its own faces, as types and
copies are preserved. In order of increasing length, a
simplex meets its predecessors in the facets for the left
and right descents, by the minimal double coset representative
criterion. Each facet has exactly two incident simplices.
Except at the first and last steps the attaching set is a
nonempty proper union of facets of a simplex, hence a PL ball.
The shelling therefore builds a ball and closes it by the
last simplex along its entire boundary, giving a PL sphere.
This is the quotient fan link after common subdivision.

Write $(Y,D)$ for the quotient of the toric pair
$(\widetilde Y,B)$ compactifying $T_c^2$ by $W_c$. The logarithmic volume descends to
$\omega$ since $\det(w\mid N\oplus N)=1$. On the torus the fixed
locus of $w\ne1$ has codimension $2\operatorname{rank}(w-1)\ge2$.
At a boundary prime $D_i$ of ramification index $e$ we have
$-1=e\operatorname{ord}_{D_i}(\omega)+e-1$.
Thus $\operatorname{div}(\omega)=-D$, giving $K_Y+D\sim0$
integrally and a crepant finite map.
Every lc centre is the image of a toric stratum, since log
discrepancies multiply by the ramification index. Thus the
quotient is dlt by the generic calculation in
Proposition~\ref{je:proposition}, which also gives a PL homeomorphism
from the dual complex of the quotient pair to the quotient fan link. Compare
\cite[Proposition~3.13, p.~394]{FMM25}.
Crepant birational invariance gives the last assertion.
\end{proof}

For example, an elliptic $\PGL_N$ sector with primitive defect
$\zeta$ is a point. Indeed $AB=\zeta BA$, so for an
$A$-eigenvector $v$ the vectors $v,Bv,\ldots,B^{N-1}v$ form
an eigenbasis.
Rescaling the lifts gives $A=\operatorname{diag}(1,\zeta,\ldots,
\zeta^{N-1})$ and $B$ the cyclic shift.

\subsection{Curves of genus at least two}\label{sec:closed-degree}
\begin{proof}[Proof of Theorem~\ref{thm:comparison} for $k=0$ and $g\ge2$]
Let $g\ge2$ and fix an ordinary flat sector of positive dimension.
Its Hitchin map to $B=\bigoplus_j H^0(C,K_C^{m_j})$, for basic
invariant degrees $m_j$, is proper. The vector reduction in
Section~\ref{sec:common-models} applies with twist $K_C$,
since an ordinary flat sector has
zero character degrees. See also \cite[Theorem~6.11 and
Corollary~9.15]{Sim94b}. Riemann--Roch
and $\sum_j(2m_j-1)=\dim G$ give
$b=\dim B=(g-1)\dim G+\dim Z(G)=d/2$ by Appendix~\ref{sec:trinion-order}.

The general cameral curve is smooth and connected. Evaluation of the
coefficients is submersive since $K_C$ is generated. Thus a general
section misses the strata of codimension at least two and meets the
smooth discriminant transversally, by generic smoothness. Each orbit
of reflecting hyperplanes occurs since its discriminant has positive
degree on $C$. By Chevalley freeness the direct image of the structure
sheaf of the cover has one degree-zero summand $\mathcal O_C$ and the
remaining summands $K_C^{-j}$, $j>0$, from a homogeneous coinvariant
basis. Hence the cover is connected. Full Weyl monodromy excludes any
invariant proper parabolic. We use the reductive twisting calculation and the transverse
branch calculation in Appendix~\ref{sec:degree-test-round},
with no marked discs. Patching the rational Kostant section as there gives
one object. The acting group is now a product of ordinary
Jacobians. Its orbits are closed by properness and are abelian
torsors, being quotients by closed subgroups. The component
calculation gives exactly one orbit for each class in
\[
       X_*(T)/\langle\alpha^\vee\rangle=\pi_1(G),
\]
since Weyl differences are already coroot combinations and
all coroots occur. Indeed the modification at an unramified
point by $\lambda\in X_*(T)$ changes type by the class of its
clutching loop $z^\lambda$, so no two such classes coincide.
The stabilizer of a Higgs bundle is just the centre. On the
complete smooth cameral curve an automorphism is a constant
torus element, and at each branch its root value must be one
by the rank-one calculation in that appendix. For the derived
summand of the deformation complex, degree zero therefore
vanishes and degree two vanishes by Serre duality. The central
summand is abelian and bracket-free, hence unobstructed. Since
the stabilizer acts trivially, the stable coarse points are
smooth. In particular normalization does not split an orbit.
Shrinking the dense base open by generic smoothness and
properness gives the smooth proper fibration of
Assumption~\ref{ass:inputs}. Compare
\cite[Claim~3.5(i),(iii) and \S5]{DP12}.
Properness and normality of the
vector space now give $Z=B$ by Proposition~\ref{prop:identify-actual-base}.

Appendix~\ref{sec:trinion-order} gives a crepant dlt compactification
of $\UB$ whose dual complex $K$ is a PL $(d-1)$-sphere.
We can now apply Section~\ref{sec:square-reduction} with the constant
family $Z=Z_0=B$. The link of $B$ is also a
$(d-1)$-sphere. By Section~\ref{sec:marked-degree} the comparison
has degree $\pm1$, hence is a homotopy equivalence.
\end{proof}

This proves Theorem~\ref{thm:both} for every closed curve,
with $\Gamma=1$ in positive dimension. The proof in genus
at least two uses the graph estimates of
Sections~\ref{sec:graph-valued} and~\ref{sec:coefficient-measurement}
but requires no analysis of periods at singular values.

\Needspace{9\baselineskip}
\part{Punctured curves}\label{part:marked}
\section{Deforming the residues and comparing periods}
\label{sec:marked-comparison}

Suppose $k>0$. There are two difficulties. First, dilation
of the Higgs field moves a nonzero residue. We let the residues
move and show that the family of affine bases is a product.
This supplies the graded model used in
Section~\ref{sec:geom-inputs}. Second, degree one no longer
suffices. We use periods on regular fibres to show that the
map of cones has just one point in every fibre.

\subsection{Rotation of the residues}\label{sec:geom-analytic}

Use one faithful trace pairing throughout, also on the centre.
Write the semisimple parts in a maximal torus $T$ as
$s_i=k_i\exp(v_i)$, with $k_i=\exp(2\pi i\alpha_i)$ compact
and $v_i$ in the real cocharacter space. Thus $\alpha_i$ is the
growth weight. In the lattice convention $t^{\lceil-\rho(x)\rceil}$
for a root $\rho$ in Section~\ref{sec:parahoric} we take $x=-\alpha_i$.
Indeed the parabolic weight $\vartheta$ of
\cite[(2.3)--(2.5)]{Su26c} has compact monodromy
$\exp(-2\pi i\vartheta)$.

\begin{lemma}\label{lem:compact-rotation}
For all sufficiently small $\epsilon>0$ the tuples
$k_i\exp(\lambda v_i)$ along the segment from $1$ to $i\epsilon$
are compatible and intrinsically generic, with constant full
centralizers. The last tuple is compact.
\end{lemma}
\begin{proof}
Up to conjugacy there are finitely many proper parabolics $Q$
containing $T$ to test. Semisimple elements in $Q$ are conjugate
there into $T$, so the products to exclude in $Q/[Q,Q]$ come
from finitely many Weyl translates. Each product is
$k\exp(\lambda v)$. If $v\ne0$ the modulus detects it for
$\Re\lambda>0$. At $i\epsilon$ use continuity for $k\ne1$ and
local injectivity of the exponential for $k=1$, $v\ne0$.
The product in the global abelianization has $k=1$, $v=0$.
Apply the same tests to the roots and the ratios $w(s_i)/s_i$
for Weyl elements $w$. Roots with value one determine the
connected centralizer. Each component meets the torus normalizer,
by conjugacy of maximal tori in the identity component, so the
Weyl tests determine the whole group.
\end{proof}

The graded semisimple Higgs residues are $B_i=c v_i$ with
$c=i/(4\pi)$ by the zero Betti weight convention
\cite[\S2.9, (2.5)]{Su26c}. Set
\[
 \alpha_i'=\alpha_i+\epsilon v_i/(2\pi),\quad
 K_i=Z_G(k_i)^\circ,\qquad L_i=Z_{K_i}(B_i)=Z_G(s_i)^\circ.
\]
The new connected parahoric is the inverse image of a parabolic
$Q_i\subset K_i$ with Levi $L_i$. Indeed, among affine roots
vanishing at $-\alpha_i$ the new sign is determined by evaluation
of the linear part on $-v_i$, and the other affine root signs persist. For $w$ fixing
$k_i$ and $v_i$ the exponent $wx-x=\alpha_i-w\alpha_i$ of
the loop $t^{wx-x}\dot w$ is unchanged at $\alpha_i'$. Thus the same
loop representatives act on the two descriptions, preserving
the refinement. Work on the union of the labels, including any
degrees permuted by these changes of frame. For clarity distinguish
the Lie algebra condition from the group closure $Y_i$.
Let $\mathcal N_i^{\rm nor}$ be the normalization of
$\overline{H_i\cdot N_i}\subset\Lie L_i$ in
\eqref{eq:closed-condition}, with normalization map $\mu_i^{\rm nil}$.
This includes all the translates under the full centralizer before
passing to the quotient.

\begin{proposition}\label{prop:rotation-family}
At the fixed refined weights, impose graded residues
$sB_i+\mu_i^{\rm nil}(y_i)$ for $y_i\in\mathcal N_i^{\rm nor}$
and $s\in\A^1$. The resulting normalized family is flat with
normal total space and normal geometric fibres, and it is projective
over the parameter and the Hitchin coefficients together. Near every
point of the total space the parameter morphism is analytically a
product, preserving orbit and stabilizer strata. The slice at $s=1$
identifies with the original normalization, and the slice at $s=0$
(the \emph{homogeneous endpoint}) is the homogeneous compact prescription.
Joint dilation multiplies the relative
holomorphic symplectic form on the smooth exact locus by its factor.
\end{proposition}

\begin{strategy}
For $s\ne0$ the semisimple part $sB_i$ of the residue forces a unique flag,
so forgetting the refined flag is an isomorphism, and the stability
conditions at the refined weights agree with the original ones because the
character degrees change by residues that sum to zero. Projectivity is proved
on a cyclic cover with the vector bundle construction of
Proposition~\ref{prop:projective-hitchin}. The ambient framed
Higgs chart is smooth symplectic with graded residue as moment
map. Lifting the residue velocity $B=(B_i)$ through this map gives
the local products before and after reduction.
\end{strategy}
\begin{proof}
First take $s\ne0$. Suppress the subscript $i$, write
$\overline{\mathcal O}=\overline{H\cdot N}\subset\Lie L$ for the
nilpotent closure and let
$\mathfrak u$ be the radical of $\Lie Q$. Forgetting the flag
is given on graded residues by
\[
 K\times^Q(sB+\overline{\mathcal O}+\mathfrak u)
          \longrightarrow K\cdot(sB+\overline{\mathcal O}).
\]
This is an isomorphism. In the filtration of $\mathfrak u$ by
positive parabolic degrees, $\ad(sB+N)$ is invertible on every
successive quotient for $N\in\overline{\mathcal O}$, being the
sum of an invertible semisimple map and a commuting nilpotent.
Successively conjugating away the radical gives, uniquely and
algebraically, $K\times^L(sB+\overline{\mathcal O})$ on the
left. On the right the semisimple part gives the inverse flag in
$K/L$ since the orbit of $sB$ is $K/L$. Taking the semisimple part
is polynomial by interpolation to the maximal Jordan orders at
the fixed eigenvalues in a faithful representation. These maps lift
to the normalization and are equivariant under the stabilizer of
$K_i\cdot B_i$ in $D_i=Z_G(k_i)$. For $g\in D_i$ we have
$\Ad(g)B_i\in K_i\cdot B_i$ exactly when $g\in K_i Z_{D_i}(B_i)$.
Taking the quotient of one orbit by this stabilizer thus gives the
quotient of the union of its translates by $D_i$.

Invariant reductions correspond over the function field, with
extensions given by saturation in the periodic lattices. To compare
degrees, take highest lines for integral multiples of the fundamental
characters of maximal parabolics. The initial line in a tied graded
piece is residue invariant, hence an eigenline of the semisimple part.
The new filtration splits this piece by the $v_i$-weights. Take
$\epsilon$ small enough to preserve all strict inequalities among
the finitely many representation weights modulo integral shifts.
For a character $\chi$ in relative positions $w_i$, refinement
therefore changes the parabolic degree by
$-\epsilon\sum_i d\chi(w_i v_i)/(2\pi)$ in the growth
convention \cite[\S2.8, p.~13, before (2.4)]{Su26c}.
Indeed a lattice change shifts the ordinary degree and growth
weight by the same integer.
The character Higgs differential has residues $sc\,d\chi(w_i v_i)$.
Their sum is zero, so all stability inequalities agree.
Division of the field by $s$ now recovers the original problem.

In fact semistability implies stability at every parameter.
An equality would give equality for a maximal parabolic,
since each test is a positive combination of fundamental
tests after projection. Modulo global characters the character
space of a maximal parabolic has rank one. Global character
degrees vanish in our sector, so all parabolic character
degrees would vanish for this reduction. Integrality of the
ordinary degrees gives
$\sum_i\langle\chi,w_i\alpha_i'\rangle\in\Z$ for every integral
character $\chi$ of the parabolic, contradicting
Lemma~\ref{lem:compact-rotation}. This includes all smaller
nilpotent orbits.

We prove projectivity algebraically, including for the full
spectral condition, as needed in \cite[Lemma~B.4]{Su26b}.
First take rational weights. Use a cyclic cover $p:Y\to C$ with
the required inertia orders and auxiliary branching with trivial
bundle inertia if necessary
\cite[proof of Proposition~4.2, pp.~19--20]{Su26c}.
In $z=u^e$ we have $p^*(dz/z)=e\,du/u$. For the local parabolic
weight $x$, multiply the frame on the right by $u^{-ex}$.
Thus logarithmic coefficients are conjugated by $u^{ex}$,
giving the prescribed root lattices and the full inertia centralizer.
Character degrees upstairs are $\deg p$ times parabolic degrees.
Use the logarithmic twist $K_Y((p^{-1}D)_{\rm red})$, imposing
membership in $p^*K_C(D)$ afterwards. This is closed, requiring
divisibility by $u^{e-1}$ at auxiliary points, and does not
change invariant reductions.

Apply Proposition~\ref{prop:projective-hitchin} on $Y$ with the
deck action. The inertia and degree types are open and closed.
Imposing the subsheaf condition and taking the graph over the
pullback of coefficients gives projectivity downstairs.

At the original weights the full spectral condition is closed
even before normalization. For the graded residue (the upstairs
residue divided by $e$) take the $D_i/K_i$-translates of the
fibre through $B_i$ of the adjoint quotient of $\Lie K_i$.
At the refined weights the translated residue condition on the
product with the line is closed and invariant. Finite equivariant normalization of the
residue data induces a finite map on quotients by finite generation
of invariants of finite equivariant modules. Real weights use
rational representatives preserving the facet, full stabilizers,
central degree equations and stability signs, including equalities
\cite[Lemma~4.1]{Su26c}. In a bounded chart there are only finitely many such
rational walls, including the comparisons modulo integral
shifts among the weights of the highest-line tests and zero.

On a common cover $z=u^e$,
a matrix entry from weight $\eta$ to $\lambda$ in a gauge
or logarithmic coefficient has exponents
$e(j+(\lambda-\eta)(x))$, $j\in\Z$. If $x,x'$ preserve
these signs, including zeros, conjugation by $u^{e(x'-x)}$ identifies the
rational charts for $x,x'$ and preserves the graded evaluation.
Under refinement only old order-zero entries can be lost,
precisely the flag condition above. These operations work in
families. Lift inertia frames successively by averaging at
each order. The new lattice is the inverse image of a subbundle
in $u^{-N}E/u^NE$. The quotient is locally free over the parameter
space, so the construction commutes with base change. In the adapted
frame the reduction tensor has no pole and its equations extend
since $u$ is a nonzerodivisor. For a highest line with generator
$(v_\lambda(z))_\lambda$ the local degree contribution is
$\min_\lambda(\operatorname{ord}_z v_\lambda+\lambda(x))$,
by saturation. This also describes the real walls.

Frame the reductive quotient fibres at the marks. The framed
weak Higgs stack is cotangent to the framed torsor stack. Its
moment map $\mu$ for changing frames is graded residue, by the
residue pairing with infinitesimal frame changes
\cite[(13.3)]{Su26b}.
For clarity, this works also with unstable underlying torsor.
If $\mathcal A$ is the infinitesimal framed automorphism sheaf,
the deformation complex is
$[\mathcal A\to\mathcal A^\vee\otimes K_C]$ with differential
given by the Higgs field. Its obstruction space is dual to its
infinitesimal automorphisms by Serre duality. Only the Lie centre survives before framing. Indeed a
noncentral semisimple infinitesimal symmetry has constant orbit
by the adjoint invariants and yields a proper compatible Levi,
contrary to stability by opposite parabolics. A nonzero nilpotent
symmetry gives a nonnegative parabolic degree by the same nullcone
argument with $A=\mathcal O_Y$ in the adjoint representation.
The graded frames kill the Lie centre since the curve is
marked. Thus the graded-framed stack is smooth symplectic.
Here the auxiliary section frames have been removed.
The transpose of $d\mu$ has kernel the diagonal Lie centre, the
infinitesimal stabilizer of the frame action. Hence $\mu$ is smooth
onto the annihilator of that centre locally. Restoring section
frames preserves smoothness by composition. Compatibility puts
$(sB_i+\mu_i^{\rm nil}(y_i))_i$ in this annihilator.

The smooth pullback over $\A^1\times\prod_i\mathcal N_i^{\rm nor}$ is flat over
the line and normal, also on each fibre. We explain the local
quotient. Use section frames on the irreducible summands of $V$.
Each associated summand has degree zero by the character condition.
After the common twist its sections form a deck-equivariant
subbundle, so adapted frames replace the section frame group
by the product of the corresponding centralizers. Divide out the trivial diagonal action of the connected
centre on section and graded frames. The remaining frame group
$J$ has finite stabilizers, so the orbits are closed by dimension.
In an affine equivariant embedding take a slice $S$ through $x$
by a complement to the orbit tangent invariant under $F=J_x$.
Then $J\times^F S$ maps \'etale to the chart along the orbit
by the ambient inverse function theorem and restriction.
The quotient germ is $S/F$. Indeed the map identifies completions
along the orbit, which is the set-theoretic quotient fibre.
The two ideals have cofinal powers, and taking invariants
commutes with completion in the extended quotient ideal by
averaging. Thus the map from $S/F$ to the affine quotient
induces an isomorphism of completed local rings at the marked points.
It is therefore \'etale there and identifies the analytic germs.
Smooth descent to $S$ and finite
averaging preserve normality and flatness and commute with
specialization. Stabilizers nearby are conjugate to subgroups
of $F$. Indeed if $x_n$ and $g_nx_n$ converge in the chart
but $g_n$ escapes compact sets, Cartan decomposition and a
limiting unit direction give nonpositive weights on the support
of a compact translate of the first limit. A nonzero rational
direction satisfies the same inequalities. Its one-parameter
subgroup then has a limit in the chart with infinite stabilizer,
a contradiction. Now use local injectivity along the orbit.
The exact orbits are dense on each component by openness of smooth
maps. Thus the finite morphism to the reduced residue locus,
an isomorphism there over the exact orbits, gives precisely the
normalization, also fibre by fibre.

Choose the transverse slice first on the smooth ambient chart,
invariant under the stabilizer there. Its pullback to the space
with finite labels is transverse since projection is equivariant
and injective on orbit tangents. Lift $B=(B_i)$ through $d\mu$
on the ambient chart, project along frame orbits onto the slice
and average over the finite stabilizer.
The projected vector field satisfies $\dot\mu=B+[v,\mu]$ for
a holomorphic infinitesimal frame change $v$. Since $B$ is central
in the refined Lie algebras, $\mu-sB$ evolves by conjugation.
This flow lifts by the group action to the normalizations $\mathcal N_i^{\rm nor}$.
The flow and its inverse give the asserted local products on the
slice and its quotient. They need not preserve the Hitchin map.

Finally the symplectic form is given by cotangent reduction with
the orbit forms. In the flag comparison the local reduction of
$T^*K$ with the Levi orbit $sB+\mathcal O$ by $Q$ gives the above
incidence space on the exact open, since $(\Lie Q)^\perp=\mathfrak u$.
Its $K$-moment map is the displayed isomorphism onto an orbit, so
the reduced form is the orbit form by the moment identity on
fundamental vectors. Reduction in stages therefore preserves the
form on forgetting flags. Dilation scales both the cotangent and
the orbit pairings. Lower orbits have codimension at least two
by evenness of orbit dimensions and the smooth pullback. The
same holds for nontrivial effective stabilizers on the exact open
since finite symplectic linear actions have no reflections.
\end{proof}

\paragraph{Central lifts on a marked curve.}
We explain the reduction to simple groups, including the
finite action on the base. Let $F$ be the kernel of
$\widetilde G=Z(G)^\circ\times G_{\rm der}^{\rm sc}\to G$.
In the rational chart above take each inertia order divisible
by the order of the prescribed inertia element times the
exponent of $F$. Every lift then satisfies the cyclic relation.
The same finite choice of walls works for all lifted labels.

A holomorphic lift off the marks exists since
$H^2(C\setminus D,F)=0$ for $D\ne\varnothing$.
On each covering disc lift the constant inertia action.
The two lifts on the punctured quotient disc differ by an
$F$-torsor. Multiplying the lifted inertia by the inverse
monodromy cancels this difference. Thus the lifts glue,
with trivial inertia at auxiliary points. They are algebraic
by \cite[Th\'eor\`emes~2--3]{Ser56}, applied on $Y$ to
a faithful vector bundle, the deck maps and the reduction
section in the closed orbit used above. All changes of lift
come from $H^1(C\setminus D,F)$, since every such torsor
extends over the covering discs with its prescribed inertia.

The Lie algebras and flag varieties agree and the character
lattices agree rationally. Hence Higgs fields lift uniquely and
stability is unchanged. Take all lifted inertia types and
connected orbit closures above the prescription, without repetitions.
Extension of group on the reduced quotients is proper by
projectivity over the same coefficients, and finite since
the twists act transitively on lifts and there are finitely
many labels. To see how components enter, put $D_i=Z_G(k_i)$
or $Z_G(k_i,B_i)$. The commutator $[\widetilde g,\widetilde k_i]$
of lifts embeds $\pi_0D_i$ into $F$. Indeed its kernel in $D_i$
is the image of the connected centralizer upstairs. For one
compact element this follows from generation of the affine Weyl
stabilizer by the incident wall reflections on the simply connected
factor. Imposing $B_i$ takes a Levi. Thus the exact lifted labels are
unique up to conjugacy for a fixed lift.
By density and characteristic zero,
the quotient of the disjoint normalized lifts by the twists
is therefore finite birational and normal, hence the required
normalization. This argument applies also on each slice.

A lifted component is a product. Each simple prescription
is intrinsically generic, since the central labels have
product one by the character degree equations and a forbidden
parabolic relation would descend to $G$. The central factor
is a Picard torsor times the space of differentials with
the given residues. At $s=0$ the latter is
$H^0(C,K_C)\otimes\Lie Z(G)$. The twists preserve dilation
and the adjoint pairings. On one component we divide by
its stabilizer.

\paragraph{The two pairings on the smooth exact locus.}
We specify the real form used below, including the boundary
calculation in the situation of \cite[Lemma~13.2]{Su26b}.
Work first on a semisimple lift and before the residual finite
quotient. On a small smooth chart of the exact problem fix
holomorphic local frames at the marks in which the graded
residues are constant. Such frames are available since the
orbit maps are submersions. Smooth identifications on the
complement can be patched to these identifications on annuli.
Hence the infinitesimal Dolbeault representatives
$(\dot{\bar\partial},\dot\Phi)$ have $\dot{\bar\partial}=0$
near a puncture and $\dot\Phi$ in the radical lattice there.
In an adapted unitary frame the latter decays exponentially in
$r=-\log |z|$, up to powers of $r$, by the strict affine-root
inequalities and \cite[(5.7)--(5.12)]{BGM20}.

To differentiate on this chart start with the adapted harmonic
metric constructed in Proposition~\ref{prop:NAH-homeo}. For comparison
with \cite[Theorem~5.1]{BGM20}, their degree formula (5.27)
with total curvature requires the full derivative
$D''u=\bar\partial u+[\Phi,u]$ as in their \S5.3.
If one uses only $\bar\partial u$, the Chern curvature must replace
the total curvature, since the
commutator term cancels the Higgs square
\cite[Remark~A.2]{Su26c}.
We prove the degree-zero estimate directly on the adjoint
bundle. Compare \cite[\S4, Theorem~5.1 and Remark~5.2]{Biq97}.
Write $D=d_A+\psi$ with $\psi=\Phi+\Phi^*$. The metric derivative
up to normalization and the compact gauge Laplacian both equal
\[
 Q=\nabla_A^*\nabla_A+\sum_j(\ad\psi_j)^2 .
\]
Indeed $D^*D=Q$ on sections by $d_A^*\psi=0$, and the linearization
of the Higgs metric equation is a multiple of the same operator
by the harmonic bundle identities \cite[\S12.C]{Biq97}.

At one mark write the graded residue as $B+Y$, with $Y$ nilpotent,
and put $k=\exp(2\pi i\alpha)$. In $\Lie Z_G(k,B)$ choose a
triple $(H_{\rm gr},X,Y)$ with $Y$ lowering, allowing the zero
triple. A change of graded frame puts the compact form of the
triple in the maximal compact, so $X=Y^*$. Define $h_0$ by making
the angular frame $e_{\rm hol}z^\alpha(2r)^{-H_{\rm gr}/2}$ unitary,
where $z=e^{-r+i\theta}$. Its deck multiplier is $k$.
All Fourier decompositions use this twist, also on an affine
wall. The model is
\[
 A_0=-iH_{\rm gr}\,d\theta/(2r),\qquad
 \Phi_0=(B+Y/(2r))\,dz/z .
\]
Write $\psi_0=\Phi_0+\Phi_0^*$ and let $Q_0$ denote $Q$ for this model.
Split off the angular constants fixed by $k$ and commuting
with $B$. On these modes $r^2 Q_0=-\partial_t^2+\partial_t+C$
for $t=\log r$, where $4C$ is the sum of the squares of the
adjoint actions of $H_{\rm gr},X+Y,i(X-Y)$. On the complement
$Q_0$ differs by $O(1/r)$ in its lower order coefficients from
$-\partial_r^2-\partial_\theta^2+(\ad(2iB))^2$ with a positive
angular and algebraic gap. The splitting is preserved by the
model.

\smallskip\noindent\emph{Decay in the model frame.}
We need bounded comparison of the harmonic metric $h$ with $h_0$
on each end. Compare \cite[(5.25) and (6.10)]{BGM20}.
For Higgs data, $\log(1+|\id|^2)$ in each direction is $o(r)$
by the growth filtrations and their duals. The model curvature defect is exponentially small by strict
affine order. The Hom Bochner inequality therefore bounds these
logarithms from above by comparison with
$C-C'e^{-cr}+\eta r$ and passage to $\eta\downarrow0$.
For flat data use the model of the actual monodromy displayed
below. Both harmonic maps have radial speed $O(1/r)$, for the
given one by Lemma~\ref{lem:end-estimate}. Their distance
is therefore $O(\log r)$ and is subharmonic by nonpositive
curvature. The same linear barrier gives boundedness. Neither comparison uses prior identification of the
nilpotent orbits.
Write $P=h_0^{-1}h$ in a faithful representation unitary on the maximal compact,
$\nabla=\nabla_{A_0}$ and
$\ell^2=|\nabla P|^2+\sum_j|[\psi_{0j},P]|^2$.
For fixed flat data the change of adjoint connection is $P^{-1}V$
with $V_j=\nabla_j P-[\psi_{0j},P]$. Subtracting the two harmonic
equations gives
\[
 0=\sum_j(\nabla_j+\ad\psi_{0j})(P^{-1}V_j),\qquad
 -Q_0P=\sum_j V_j^*P^{-1}V_j .
\]
For fixed Higgs data put $\Phi_0=\phi\,dw$ in $w=\log z$,
$U=\nabla_wP$ and $W=[\phi^*,P]$. Strict affine order gives
\[
 -\nabla_{\bar w}(P^{-1}U)+[\phi,P^{-1}W]=O(e^{-cr}).
\]
Multiplying by $P$ and using the model curvature equation gives
$-Q_0P=4(U^*P^{-1}U+W^*P^{-1}W)+O(e^{-cr})$.
In the flat case $\sum_j|V_j|^2=\ell^2$ by real orthogonality
of Hermitian and skew-Hermitian matrices. In the Higgs case
$4(|U|^2+|W|^2)=\ell^2$. Hence in both cases
$\Delta\tr P\ge c'\ell^2-C'e^{-cr}$.
The bounded convex circular mean of $\tr P+C''e^{-cr}$ therefore
gives $\int r\ell^2\,dr\,d\theta<\infty$ by integration twice.

Consequently $\ell\to0$ and all cylindrical derivatives are bounded.
Indeed the ordinary Dirichlet integrals on late unit discs tend to
zero since $A_0=O(1/r)$. If gradients were unbounded, maximize
distance to the disc boundary times $|dP|$ and rescale by the
gradient at a maximizing point. Gradients are then bounded by two
on every fixed smaller disc and equal one at the centre. The displayed
equations and interior elliptic estimates give $C^1$ compactness,
contradicting the vanishing Dirichlet integrals. Bootstrapping on
unit discs now gives the bounds and uniform continuity gives the limit.

Write $P=P_0+P_1$ for the two summands above, taken in matrices.
First average over the compact closure of $\langle k,\exp(\R B)\rangle$,
then over the circle on periodic terms, so $P_0^{\pm1}$ are bounded.
Subtract the quadratic right side evaluated at $P_0$ alone, which
projects to zero on the complement. The difference is bounded by
$o(1)(|P_1|+|dP_1|)$ since $\ell\to0$. Pair with $P_1$ and absorb
by the angular gap and the radial derivative square. Thus
$F=\|P_1\|_{L^2(S^1)}^2$ satisfies $F''\ge c'F-C'e^{-cr}$.
Comparison from both ends of a finite cylinder gives exponential
decay, also for every fixed derivative by interpolation.

Finally $Z=(\operatorname{pr}_{(\ker C)^\perp}P_0,\partial_tP_0)$
lies in $L^2(dt)$ by the weighted integral above. The projected
equation is $Z'=MZ+O(|Z|^2)+O(e^{-cr/2})$, decreasing $c$ if necessary.
Integration over unit intervals from a point where $|Z|$ is least
gives $Z\to0$. On a triple summand of highest weight $m$,
$C=m(m+2)/4$, by applying $4C=H_{\rm gr}^2+2(XY+YX)$
in that representation to a highest vector.
The exponents of $M$ are $-m/2,1+m/2$ for $m>0$ and $1$ for
$m=0$. Write the quadratic error as $B(t)Z$ with $B(t)=o(1)$.
Integrate negative exponents from a late initial point and positive
ones from infinity. The kernels are integrable even with weight
$e^{\epsilon t}$ for $0<\epsilon<1/2$. Thus the integral equation
contracts both with and without this weight on a late tail.
Its bounded solution is the weighted one. Integrating the derivative
in $\ker C$ gives a limit commuting with the triple, with error
$O(r^{-\epsilon})$ in every fixed $t$ derivative by the equation.

\smallskip\noindent\emph{The inverse and variations.}
Take $H^4$ for the unknown and $H^2$ for the equation.
On the first summand require $e^{\delta t}(u-u_\infty)\in H^4(dt)$
and $e^{\delta t}r^2f\in H^2(dt)$ for $Qu=f$, allowing a free
$u_\infty\in\ker C$. On the complement require $r^4u\in H^4$
and $r^4f\in H^2$ in $dr\,d\theta$. Fix $0<\delta<\epsilon<1/2$.
For the tail Dirichlet inverse, the roots $-m/2,1+m/2$ straddle
$-\delta$ when $m>0$. Integrate the growing factor from infinity
and the decaying one from the initial circle. For $m=0$ solve
first for the decaying derivative and integrate from the boundary,
leaving the limit free. On the complement
the constant coefficient Dirichlet inverse follows from the
gap and ordinary elliptic estimates. Conjugating by $r^4$
adds only small lower order terms. All estimates are uniform
as the initial circle moves out. On the first summand
$\ad B=0$, so the errors in the first and zeroth order
coefficients of $Q$ are $O(r^{-1-\epsilon})$ and
$O(r^{-2-\epsilon})$. Terms mixing the summands decay faster
than any inverse power. Thus the perturbation is small even on
the limiting constants. Products are continuous by Sobolev
embedding, as in \cite[Lemma~4.6]{Biq97}. Indeed a first-summand
factor preserves both summands. A product involving the complement
that contributes to the first summand has at least two factors
of weight $r^4$, while two $t$ derivatives and the equation factor
cost at most four powers of $r$.

We record the scalar estimate also used in
Section~\ref{sec:bc-reflections}. For $a\ne1$ a primitive of
$f$ taken from the initial circle if $a<1$, or from infinity
if $a>1$, satisfies
\[
       \|u\|_{L^2(r^{a-2}dr)}\le
       \frac{2}{|1-a|}\|f\|_{L^2(r^a dr)} .
\]
Indeed $r^{(a-1)/2}u$ in $t=\log r$ solves the equation with
operator $\partial_t-(a-1)/2$ and right side $r^{(a+1)/2}f$.
The one-sided exponential kernel has the indicated integral.
At $a=0$ apply this to a cutoff of $|u|$. The quadratic form
of $Q$ controls $\|u/(1+r)\|_2^2$ up to a compact core norm.
Local compactness absorbs the core norm, since a zero-energy
limit is a flat infinitesimal stabilizer and hence zero. For
each right hand side $f$ we have $(1+r)f\in L^2$, so Riesz
representation gives a weak solution in the energy completion.
Cutting off to a tail identifies this solution with the weighted
inverse by interior regularity and uniqueness. Indeed testing a
difference with cutoffs on $[R,2R]$ costs at most
$C\int_{R\le r\le 2R}|u|^2/r^2$, which tends to zero.
The Banach implicit function theorem now applies in fixed frames
because the varying coefficients have strict affine order.
The resulting variations in the first summand are $r^{-1}$
times decaying $H^3(dt)$ terms, since the limits commute with
the triple and $B$. Thus the compact gauge equation has source
in the same weighted target and the same inverse puts these
variations orthogonal to compact gauge.

We check below that quaternionic rotations preserve the tangent
space of the exact problem. Compare the logarithmic endomorphism
complex in \cite[\S12.A, Theorem~12.1 and \S12.C]{Biq97}.
The three pairings descend from the constant $L^2$ pairings
on variations of the unitary connection and self-adjoint
one-form. They are closed, since contraction with a gauge
direction on solutions is the derivative of the corresponding
gauge moment and vanishes. In this integration by parts the
parameters are bounded and the one-form variations are
$O(r^{-1-\delta})$ in cylindrical coordinates for some
$\delta>0$, by the preceding Sobolev estimates. The same bounds permit
changing the above Dolbeault representatives by the infinitesimal
complex gauges without changing the integrated trace pairing.
On the fixed graded representatives the orbit correction in
cotangent reduction is zero. The integrated pairing is therefore
the algebraic cotangent pairing in the normalization specified
below.

\smallskip\noindent\emph{Peripheral monodromy.}
We need the actual nilpotent orbit, since the limiting holonomy
alone loses its unipotent part. In the angular frame the model
flat coefficients in the radial and angular directions are
\[
 -\frac{X+Y}{2r},\qquad 2iB+\frac{i(Y-H_{\rm gr}-X)}{2r}.
\]
Since $Y-H_{\rm gr}-X=\Ad(e^{-X})Y$ and $k,B$ centralize the
triple, transport around one circle gives
\begin{equation}\label{eq:angular-transport}
 H_r=H_0\exp(N/r)+O(r^{-1-\delta}),\qquad
 H_0=k\exp(-4\pi iB),\quad N=-i\pi\Ad(e^{-X})Y.
\end{equation}
Indeed the error in the bounded angular coefficient has this order
by the metric estimate, uniformly on compact subcharts of the
exact problem. Compare
\cite[(5.11), (5.12), (6.1) and proof of Proposition~6.3]{BGM20}.

To identify the orbit, start instead with the actual monodromy
$S\exp(-2\pi Y')$, where $S=k'\exp(-2\pi V)$ is semisimple,
$k'$ unitary and $V$ Hermitian. Conjugate into this form and
choose $Y'$ lowering in a triple $(H',X',Y')$ in the centralizer
with $X'=(Y')^*$, allowing the zero triple. This is possible by
conjugating the compact form of the triple into a maximal compact
of the connected centralizer. On the angular cover with frame
multiplier $k'$ use the connection
$d+(V+Y')\,d\theta$ and the metric of squared weights $r^j$
in $H'$-degree $j$. In its unitary frame the connection is
\[
             d-H'\,dr/(2r)+(V+Y'/r)\,d\theta .
\]
This model is harmonic. In the divergence of the self-adjoint
part, the radial derivative $H'/(2r^2)$ cancels the bracket
$[Y'-X',Y'+X']/(4r^2)$.

By the flat comparison above the two harmonic maps have bounded
distance. Hence $H_r$ is conjugate to $S\exp(-2\pi Y'/r)$
by elements in a compact subset of $G$. Take a convergent
subsequence of the conjugators. In a faithful representation
the semisimple part and logarithm of the unipotent part are
polynomials on the fixed spectrum by interpolation. Applying
the latter polynomial and multiplying by $r$ shows that the
limiting conjugator takes $(S,-2\pi Y')$ to $(H_0,N)$.

Conversely the flat model is exactly the Higgs model above.
Set $k=k'$, $2iB=V$ and change triples by
\[
 H_{\rm gr}=i(Y'-X'),\qquad Y=\tfrac12\bigl(H'-i(Y'+X')\bigr),
 \qquad X=Y^* .
\]
Then $[X,Y]=H_{\rm gr}$, $[H_{\rm gr},Y]=-2Y$,
$X+Y=H'$ and $i(Y-H_{\rm gr}-X)/2=Y'$.
Thus the common decay estimate applies to the adapted flat
metric as well. For the holomorphic frame in
\cite[Lemma~6.8 and the following paragraph]{BGM20},
work on the angular cover and solve
$\bar\partial_0 g+a g=0$ for $g=\exp w$, where $a$ is the
connection error. In logarithmic coordinates the operator on
$w$ is $-\partial_r+i\partial_\theta+\ad(H_{\rm gr})/(2r)$,
with right side the error times an analytic function of $\ad w$.
On angular constants commuting with $B$ use weight $r^\delta$
after multiplying by $r$, with $0<\delta<\min(\epsilon,1/2)$.
The exponents are half-integral, so integration in $\log r$
from the appropriate end gives a bounded inverse. On the
complement use weights $r^M,r^{M+1}$ for $w$ and the source,
with $M$ larger than two and all absolute half-weights. Integrate
the constant Euler modes from infinity. On nonzero twisted frequencies
use one-sided exponential kernels and absorb the $1/r$ term. These estimates hold in the supremum of circle $H^2$ norms.
The first summand is a Lie subalgebra and the complementary error
decays faster than any power, so on a sufficiently late tail
the integral equation is a contraction on a small ball.
The corrected frame, multiplied by $(2r)^{H_{\rm gr}/2}z^{-\alpha}$,
is holomorphic. The slow correction commutes with $B$, so the
error in the model Higgs coefficient is still $O(r^{-1-\delta})$.

The holomorphic logarithmic coefficient conjugated by
$z^{-\alpha}$ has twisted Laurent exponents. The
$O(r^{-1-\delta})$ error in the model unitary frame allows
no negative exponent, since powers of $r$ cannot compensate
exponential growth. At exponent zero, in $\Lie Z_G(k)$, a term of
$H_{\rm gr}$-degree $d$ contributes order $r^{d/2}$.
Thus only extra degrees $d<-2$ are possible. Kill these
successively in decreasing degree, using $\ad B$ off its
kernel and on its kernel the surjection $\ad Y$ from degree
$d+2$ to $d$. Both conjugations have negative degree and
affect no higher component. This proves conjugacy to $B+Y$
without simultaneously diagonalizing $\alpha$ and $H_{\rm gr}$.

\smallskip\noindent\emph{Flat forms on the ends.}
Use the complete cusp metric $(dr^2+d\theta^2)/r^2$.
For the adjoint bundle, or any linear test admitting the
bounded comparison just proved, a smooth closed $L^2$ one-form
is exact on each end, and any primitive is $L^2$.
Use the equivalent model norms above. On a joint eigenspace
write $k'=e^{-2\pi i\beta}$, $0\le\beta<1$, and $V=v\in\R$.
Since the frame has multiplier $k'$, coefficients have multiplier
$(k')^{-1}$. The angular operators are $i(n+\beta)+v+Y'$,
$n\in\Z$. Outside $n+\beta=v=0$ the inverses are uniformly bounded
since $Y'$ has norm $O(1/r)$. On the remaining mode the angular
coefficient modulo $\im Y'$ is constant in $r$ by closedness.
It vanishes, since the top degrees $j\ge0$ of the strings
have nonintegrable weights $r^j\,dr$. This kills the circle
class. For a primitive the angular derivative controls all
but the bottom degrees in this mode with the required factor
$1/r$. In a bottom degree $j\le0$ the scalar
estimate above with $a=j$ controls the primitive up to a
constant, itself square integrable against $r^{j-2}\,dr$.

In orthogonal gauge the linearized equations for
$\xi=\dot A+\dot\psi$ are $D\xi=D^*\xi=0$.
They are preserved by $\xi\mapsto i\xi$ and
$\xi\mapsto *\bar\xi$, since $D^*=-*\bar D*$ on one-forms,
with conjugation in the compact real form. Solutions with the
stated decay inject into parabolic cohomology by the end calculation
and integration against an $L^2$ primitive with complete cutoffs.
Chart tangents inject into these solutions by the nondegenerate
cotangent pairing above.

For surjectivity compare complex dimensions on the semisimple
lift. Put $n=\dim G$, $m_i=\dim Z_G(k_i)$ and
$h_i=\dim Z_G(H_{r,i})$, the centralizer dimension of the
graded residue in $Z_G(k_i)$ by the angular model.
For the unframed automorphism sheaf $\mathcal P$ and the
divisor of marks $D_C$, opposite root orders give
$\mathcal A^\vee=\mathcal P(D_C)$ and
$\operatorname{length}(\mathcal P/\mathcal A)=\sum_i m_i$.
Thus $-2\deg\mathcal A=\sum_i(n+m_i)$. Riemann--Roch and
reduction at the graded orbits give the chart dimension
\[
 -2\chi(\mathcal A)-\sum_i(m_i+h_i)
       =(2g-2)n+\sum_i(n-h_i).
\]
On the flat side $H^0$ vanishes by finite stabilizer. Hence
restriction in degree one to the boundary circles is onto
by surface duality. Subtracting their dimensions $h_i$
from the first Betti number with adjoint coefficients gives
the same answer by the Euler characteristic. The injection
is therefore onto over $\mathbb R$, proving the assertion
about rotations.

To compute the flat pairing of two such variations $\xi,\xi'$,
subtract from $\xi$ the covariant derivative of an end primitive
cut off to equal that primitive near infinity. This gives a
compactly supported representative without changing the pairing
with $\xi'$. Indeed the cutoff primitive and its derivative are
$L^2$, so Stokes applies by approximation with complete cutoffs
and Cauchy--Schwarz. Do the same for $\xi'$. Hence
\cite[Theorems~8.3 and~10.5]{GHJW97}, extended complex bilinearly,
give the Goldman form on the original variations. We take the
complex orientation for the integral, corresponding to
$-\Sigma^\bullet$ in their formula~(10.5.1).

These identities pass through the finite central quotient,
since changes of lift act through the same adjoint complexes.
Finite stabilizers on the solution charts preserve the tensors,
which descend to the effective free locus. On a torus these are
the linear Hodge identities on harmonic one-forms.
Write flat variations as $a+i p,b+i q$ with compact
real coefficients. In the orientation with
$I(a,p)=(*a,-*p)$, $J(a,p)=(-p,a)$ the metric is
$-\int\tr(a\wedge *b+p\wedge *q)$. Expanding
$\int\tr((a+i p)\wedge(b+i q))$ gives
\[
 \Omega_{\mathrm B}=-\omega_I+i\omega_K,\qquad
 \Omega_{\mathrm{Dol}}=\omega_J+i\omega_K .
\]
In the second equality we normalize the cotangent form by
$2\int\tr((ip)^{1,0}\wedge b^{0,1}-(iq)^{1,0}\wedge a^{0,1})$.
Thus the shared form is $\omega_K$, with the same trace normalization
on every factor. The holonomy differential is precisely the
parabolic cohomology isomorphism above, so the Betti complex
structure pulls back to $J$. On either exact chart the smooth
locus is the effective free locus. Indeed a finite symplectic
action has no reflections, so over a smooth quotient the
Jacobian of the quotient map is invertible in codimension one,
hence everywhere.

\subsection{Splitting the Stein base}\label{sec:stein-split}

\begin{lemma}\label{lem:trace}
Let $A$ be a finitely generated normal positively graded
$\C$-domain with $A_0=\C$. Let $s_1,\ldots,s_l$ be homogeneous
of positive weights $w_i$ and put $I=(s_1,\ldots,s_l)$.
Suppose there are finite local embeddings of the vertex completion
$R$ into formal power series rings $T_\nu$ over $\C$ such that
the images of the tangent maps of the $s_i$ together span $\C^l$.
Then there is a graded isomorphism
\[
               A\simeq (A/I)[s_1,\ldots,s_l]
\]
over $\C[s_1,\ldots,s_l]$, identical modulo $I$ and equivariant
for any given finite graded action preserving the span of the $s_i$.
\end{lemma}
\begin{strategy}
Tangent vectors at the vertex coming from the finite plane germs are
integrated, by taking normalized traces, into derivations $D_i$ of $A$ with
$D_i(s_j)=\delta_{ij}$. The exponential of $\sum_iu_iD_i$, evaluated at
$u=-s$, then splits off the polynomial variables $s_i$.
\end{strategy}

\begin{proof}
The vertex powers and the degree filtration are cofinal by finite
generation, so $R=\prod_{j\ge0}A_j$. It is the invariant subring
of $A[[t]]$ for the grading on $A$ and inverse scaling of $t$,
via $(a_j)\mapsto\sum a_jt^j$. The series ring is normal, as is seen by checking
coefficients over $\operatorname{Frac}(A)$ and all height-one
localizations of $A$. Thus $R$ is normal.
For a constant vector field $\partial$ on
a formal source the normalized field trace of $\partial|_R$
belongs to $R$ by integrality and defines a derivation.
Its value at the vertex is the image of the given tangent vector.
Indeed the normalized trace of any $g\in T_\nu$ has residue $g(0)$.
Reduce all conjugates at a prime over the vertex in a normal
closure. Every reduction on $T_\nu$ has the unique maximal
ideal above the vertex as kernel and fixes $\C$.

Take linear combinations realizing the coordinate vectors in
$\C^l$. The degree $-w_i$ part of the $i$th derivation on $A$
gives $D_i$ with $D_i(s_j)=\delta_{ij}$ for $w_j\le w_i$.
In descending order of weights subtract
$\sum_{w_j>w_i}D_i(s_j)D_j$ from $D_i$. The identities now
hold for all $i,j$.

Introduce variables $u_i$ transforming like $s_i$.
Average $D=\sum u_iD_i$ over the group, keeping $D u_i=0$.
Still $D s_i=u_i$. Since $D$ lowers the degree in $A$,
$\exp D$ is a finite sum on each element. The homomorphism
\[
              f\longmapsto(\exp D)(f)\big|_{u=-s}
\]
kills $I$ and is the identity modulo $I$. Thus it splits
$A\to A/I$ equivariantly, without any commutativity
assumption on the $D_i$. The lifts and the $s_i$ generate by
degree induction. For a nonzero relation of least parameter
order $a$, apply $\exp D$ modulo $I$. The terms of $u$-degree
$a$ are exactly the initial terms with $s_i$ replaced by $u_i$,
a contradiction.
\end{proof}

\begin{lemma}\label{lem:fibre-stein}
Let $h:\mathcal M\to\mathcal Z$ be a proper surjection with
geometrically connected fibres over a parameter space $V$.
Let $T\to V$ be a base change for which $\mathcal M_T$ is
normal and $\mathcal Z_T$ normal, integral and affine.
Then $\mathcal M_T$ is integral with affinization $\mathcal Z_T$.
\end{lemma}
\begin{proof}
The components of the normal space $\mathcal M_T$ are disjoint.
By properness and connected fibres their images form a finite
disjoint closed cover of $\mathcal Z_T$, so there is only one.
Apply Proposition~\ref{prop:identify-actual-base} to $h_T$
\textup{(}Stein factorization \cite[Tag 03H0]{Stacks}\textup{)}.
\end{proof}

We treat all central translations together. Keep the refined
weights of Proposition~\ref{prop:rotation-family} fixed. Replace
$sB_i$ by $B_i(s)$, linear in $s\in V$ for a vector space $V$,
central in the graded Lie algebra and satisfying
$\sum_i\langle B_i(s),c\rangle=0$ for every global central $c$.
Use labelled frames so that the allowed changes of frame fix the
translations. We also allow finite equivariant covers of the
exact nilpotent orbits extended by finite normalization.
Give $V$ weight one, or two for squared dilation on an orbit
cover. Write $s_1,\ldots,s_l$ for linear coordinates on $V$.

\begin{proposition}\label{prop:stein-product}
On each integral total component $\mathcal M$ the joint Stein base
is graded isomorphic over $V$ to $V\times Z_0$, identically over $0$,
where $Z_0$ (the \emph{homogeneous Stein base}) is a normal
positively graded affine cone. One can respect finite graded
symmetries acting linearly on the parameters. The factorization
remains a Stein factorization after pullback along every map
$T\to V$ from a smooth integral affine variety.
Each moduli slice $M_s$ is
integral, with affinization $Z_0$. Writing $\dim M_s=2b$,
we have $\dim Z_0=b$. Every component of every Hitchin fibre
has dimension $b$ and meets the smooth exact locus.
\end{proposition}

\begin{strategy}
An upper bound $b$ for the dimension of every compact subvariety of the
central fibre $M_0$ follows from isotropy: a primitive of the symplectic form
extends regularly to resolutions, so on any projective subvariety its pullback
is closed and the subvariety is isotropic in its stratum. Poisson
commutation bounds the dimension of the coefficient image on each
slice by $b$, hence gives the opposite bound on fibre dimensions.
A transverse $b$-plane in the central slice, enlarged by all
parameter directions, then gives the finite map of completed germs
used in Lemma~\ref{lem:trace}.
\end{strategy}
\begin{proof}
The fixed-weight construction in Proposition~\ref{prop:rotation-family}
applies. The weights exclude equality in the stability tests independently
of the translations. The central condition puts the translations
in the image of the moment differential. The residue equations
over $V$ are closed and the added markings finite, so the joint
map to parameters and coefficients is projective. On framed
charts the constrained family is smooth over $V$ times the product
of the normal residue labels, by base change of the moment map.
This gives flatness over $V$ and normality of the total space and
slices, descending as before through the finite slice quotients.
The local product proof lifts velocities along straight segments
in $V$. On a cover use
squared dilation. For a connected reductive quotient $L$ at a mark,
a connected cover of the orbit
of $e$ has the form $L/H'$ with $Z_L(e)^\circ\subset H'\subset Z_L(e)$.
The triple cocharacter normalizes $H'$ by connectedness, so its right
action lifts squared dilation and extends by normalization.

Let $h:\mathcal M\to\mathcal Z$ be the joint Stein map.
The component is open and closed by normality and is
preserved by dilation. Its joint coefficient image is closed by
projectivity, hence contains the origin. The parameter image is open
by flatness and invariant, so it is all of $V$. The slices have
pure dimension $2b$ by flatness and the dense symplectic locus.

We prove the fibre bound on $M_0$ directly, including for the
finite markings and orthogonal systems below. Compare
\cite[Proposition~13.3]{Su26b}. Take the pieces of fixed graded orbits and stabilizer
type, also for finite residue markings. These are smooth
symplectic locally on the quotient charts. Indeed over an orbit
the reduced preimage under a finite equivariant normalization is
a union of finite homogeneous covers, since the connected
stabilizer acts trivially on each finite fibre. Smooth moment
reduction gives the symplectic charts. For a finite group the
fixed tangent space is symplectic by averaging, and a piece of
exact stabilizer is open in the fixed locus before the free
residual quotient. The \'etale slices give finitely many such charts by
quasi-compactness. Dilation preserves the orbit and stabilizer
types since the graded orbits are nilpotent and the actions
commute with the changes of frame.
The dimension $2r$ of a piece is at most $2b-2$ for a smaller
orbit or a nontrivial effective stabilizer on the exact locus.

Write $\Omega$ for the stratum form. With Euler field $\mathcal E$
and dilation weight $w$ of the form, put
$\lambda=\iota_{\mathcal E}\Omega/w$, so $d\lambda=\Omega$.
Here $w=1$, or $2$ for squared dilation on a finite marking.
On the framed stratum this primitive is the ambient cotangent
primitive minus the orbit primitives, by contraction. The
difference is horizontal by the moment identities.

We claim that for any map from a smooth variety to $M_0$
generically in the given stratum the pulled-back one-form extends
regularly. Let $L$ be the reductive quotient at a mark. For a residue $e\in\Lie L$ in the orbit of the stratum
use the nonnegative triple parabolic $P\subset L^\circ$. The map
\[
 L^\circ\times^P(\Lie L)_{\ge2}\subset T^*(L^\circ/P)
       \longrightarrow\overline{L^\circ e}
\]
is proper and surjective. Indeed $[\Lie P,e]=(\Lie L)_{\ge2}$
by the triple strings, so $Pe$ is dense in the vector fibre.
On the dense orbit the moment identity identifies the form with
the restriction of the cotangent form, hence likewise the
primitive by dilation. At any prime divisor lift to a framed
slice after an \'etale localization and a finite extension,
using finiteness of the slice quotient. Lift the generic
residues to the open homogeneous pieces of these incidences after a further
finite extension, and extend by properness. The difference of
the cotangent primitives is regular there. As in
\cite[proof of Proposition~2.4]{Bea00}, a pole downstairs
would persist. In separating residue coordinates and normal
parameter $z=u^m$, absorbing a unit \'etale locally, pole order
$k\ge1$ becomes $mk$ in tangential terms and $m(k-1)+1$ in the
normal term. This proves the claim, including on every resolution
of $M_0$, where it also gives extension of $d\lambda$.

For an irreducible projective $Y\subset M_0$ apply the claim to
a smooth projective resolution of $Y$ and its generic stratum.
The pulled-back one-form is closed by projectivity. Thus the
general tangent of $Y$ is isotropic in this stratum and
$\dim Y\le r\le b$, strictly below $b$ on every lower piece.

Apply upper semicontinuity both to the joint coefficient map and
to its restriction to the closed complement of the smooth exact
locus. The projective fibres at the origin satisfy bounds
$b$ and $b-1$ respectively. These bounds hold everywhere since any
nonempty closed invariant exceptional set contains the origin.
Conversely the Hitchin functions commute on each stratum
(compare \cite[Proposition~13.3]{Su26b}).
Invariant Hamiltonians are tangent to each finite fixed locus.
Indeed evaluations at ordinary points span the dual coefficient
spaces. Write $\Phi=A\,dz$ near such a point $z=0$. For an
invariant $p$, evaluation of $p(A)$ has Hamiltonian variation
given up to sign by the transition cocycle $\nabla p(A)/z$
and zero change of field, by the residue pairing. This is a
deformation since $[\nabla p(A),A]=0$. Every other evaluation
is unchanged. Commutation persists on products and under finite
symplectic descent. Thus on each slice the image has dimension at
most $b$ by isotropy, and at least $b$ by the fibre bound. Hence
$\dim\mathcal Z=b+l$.

The graded normal domain $A=\C[\mathcal Z]$ is finite over
the joint parameter and coefficient algebra, so has no negative
degrees and $A_0=\C$. The fibre over zero is finite, hence fixed
by dilation and supported at the vertex $o$. Under a finite Noether
normalization of $\mathcal Z$, each composite fibre is a disjoint
union of Stein fibres, set-theoretically. It is cut out by
$b+l$ equations. Thus each component of a Stein fibre has
dimension at least $b$, hence exactly $b$, and meets the smooth
exact locus by the strict bound above.

Take a general point of one reduced component over $o$, smooth
and exact in $M_0$. The parameter morphism is smooth there by
flatness and fibrewise smoothness. Extend a transverse $b$-plane
germ in $M_0$ by all $l$ parameter directions. The vertex has
isolated inverse image on this smooth germ, so the
induced map of completions is finite. Indeed the extended vertex
ideal is primary for the maximal ideal and lifting a basis modulo
it generates the target by successive approximation. The map is
injective by equal dimension since the completed vertex ring
is a domain. The parameters form part of a coordinate system on
the germ, so Lemma~\ref{lem:trace} applies simultaneously.

Write $A'=A/(s_1,\ldots,s_l)$. Since $A=A'[s_1,\ldots,s_l]$,
we have $A'=A\cap\operatorname{Frac}(A')$, so $Z_0=\Spec A'$ is
normal. For any map $T\to V$ from a smooth integral affine variety,
the framed charts remain smooth over $T$ times the normal
residue labels. Hence $\mathcal M_T$ is normal. Indeed the averaging projection
for each finite slice group is linear over the parameter ring,
so commutes even with nonflat base change. The target
$T\times Z_0$ is normal and integral, so
Lemma~\ref{lem:fibre-stein} identifies the actual affinization,
in particular on every slice.

Split equivariantly for the stabilizer of one labelled component
and transport the splitting to its translates. For symmetries
moving the parameters, first restrict to a specified parameter
and then take invariants by the stabilizer of the component
and parameter. In the original family all changes of lift fix $s$,
so the product descends over the parameter line.
\end{proof}

\subsection{The regular fibres}\label{sec:regular-tori}
On a lower stratum of dimension $2r$, Poisson commutation as
in Proposition~\ref{prop:stein-product} bounds the dimension
of the coefficient image, hence of the Stein image, by $r<b$.
Compare \cite[Proposition~13.3, Theorem~13.11 and its application
in the proof of Theorem~14.1]{Su26b}.
Remove these finitely many image closures. By properness and
generic smoothness we may shrink further so that the fibration
and the coefficient image are smooth and the finite map is
\'etale. Now each fibre lies entirely in
the smooth exact locus. The Hamiltonian fields of $b$ independent
coefficients span its tangent space by isotropy and dimension.
They commute and are complete by compactness. Their $\C^b$-action
is transitive by connectedness, with discrete stabilizer.
Thus each fibre is a projective complex torus after choice of origin.

A proper submersion is locally a smooth fibration, by lifting
radial segments in a coordinate ball. On the original slice the
real dimension of a fibre is $2b=\dim_\C \UD=d$, the last equality
by the homeomorphism with $\UB$. This proves (G2).
On the central slice the regular open may be taken dilation
invariant. The joint map is smooth along the fibres there by
flatness over the parameter and fibrewise smoothness. Properness
then gives smoothness for nearby parameters over any box with
compact closure in this open.

\subsection{Comparing periods on a regular fibre}\label{sec:regular-box}
\begin{strategy}
The map $u_1$ has degree $\pm1$. To prove injectivity, we work
on the cones. Over a regular box the periods $I$ of the fibration
give local coordinates. A meridian around a full crossing determines
a marking $P$ of a nearby torus fibre. Comparing primitives on
the two sides gives, on each chamber,
\[
                   P^{\mathsf T} I(u(w))=Aw ,
\]
with $A$ the invertible real residue matrix of
Appendix~\ref{sec:real-residue}. All these local maps have the
same orientation sign in a box, so degree gives uniqueness
over regular values. At singular values density gives connected
fibres. A convex period potential then separates points of each
fibre within a chamber closure (Appendix~\ref{sec:period-appendix}).
\end{strategy}

\begin{proof}[Proof of Theorem~\ref{thm:comparison}(3) for marked curves]
Assume $k>0$. Use the one-parameter family of
Section~\ref{sec:geom-analytic} with the shared real symplectic form.

\smallskip\noindent\emph{Action coordinates.}
Identify a regular central fibre and nearby reference fibres
at parameter $s$ smoothly with $F=\R^d/\Z^d$. Choose cotangent
charts near these tori. Indeed Lagrangian complements identify
the normal bundles with $T^*F$ so that in tubular coordinates
the shared form agrees with $d\lambda$ along the zero section,
where $\lambda$ is the tautological form. Radial contraction
gives a primitive of the difference vanishing there. The Moser
flow identifies the forms on a smaller neighbourhood, uniform
in $s$ by compactness.

Over a small regular box all nearby fibres lie in these charts
by properness. Each projects diffeomorphically to $F$, being
$C^1$-close to the zero section in a smooth trivialization.
Hence the fibre at $y$ is the graph of a closed form
$\alpha_{s,y}$. The classes $[\alpha_{s,y}]$ give local coordinates.
Indeed a nonzero base tangent differentiates the graphs to a
nowhere vanishing closed form by submersivity. Such a form
cannot be exact on compact $F$, and the dimensions agree.
On the central box these coordinates divided by $2\pi$ agree
up to translation with
\[
 I(y)=(2\pi)^{-1}
 [\Im(\iota_{\mathcal E}\Omega_{\mathrm{Dol}})|_{F_y}]
\]
since the two primitives differ by a closed form and the
fibres are homotopic in the chart. Here $\mathcal E$ is the
Euler field.

\smallskip\noindent\emph{Chambers.}
Near a weight mapping to the box take a small closed polyhedral
neighbourhood mapping inside it. In each incident full cone put
$z_i=\exp(-tw_i+i\theta_i)$ in the logarithmic Darboux coordinates
of Appendix~\ref{sec:real-residue}. We claim there is a finite
subdivision such that on compact subsets of each open chamber,
for $t$ large, the whole meridian $T_t(w)$ lies over the box
after transport to the system at $s=1/t$.

Indeed by compactness and continuity of the logarithmic lift,
finitely many basic neighbourhoods of the normalized monomial
orders suffice. Include the height generators to control
$R/t$ near $a(w)$, since undoing normalization dilates by $R/t$.
Also include a test cutting out a dense principal open in the
smooth exact locus where the resolution is an isomorphism.
After clearing poles each test has finitely many minimal monomials.
Subdivide by the equalities of their weights. Away from the walls
the unique leading terms dominate uniformly in the phases on
compact subsets, proving the claim. The same argument works
over any open neighbourhood of a singular value. For rationally
independent weights \emph{all} tests have unique leading terms,
so the base values then tend uniformly to $u(w)$.

\smallskip\noindent\emph{The period identity.}
The meridian $T=T_t(w)$ is a compact embedded Lagrangian by
Appendix~\ref{sec:real-residue}. Its projection $f:T\to F$ has
degree $\pm1$. Indeed the box retracts onto a fibre, and after
undoing dilation and flag changes its class satisfies
$[T]=(\deg f)[F]=\pm[F]$ in $H_d(\UD;\Z)$, with $[F]$ of infinite
order by Section~\ref{sec:marked-degree}. Thus $P=f_*$ on $H_1$ is an integral
marking since $\det P=\deg f$ on tori. It is constant in each chamber by
uniformity on compact segments and large $t$.

Let $\xi_t(w)$ be the constant covector on $F$ with
$f^*[\xi_t(w)]=[\lambda|_T]$. For any closed form $\alpha$ on
$F$ let $\alpha_{\rm c}$ denote its constant representative.
Translate $T$ in the full cotangent bundle by
$-\alpha-(\xi_t(w)-\alpha_{\rm c})$. The resulting Lagrangian
is exact, hence meets the zero section by
Gromov's theorem \cite[pp.~331--332]{Gro85}.
Compare \cite[Théorème~2, p.~19]{LS91}.
Thus $\xi_t(w)-\alpha_{\rm c}=p-\alpha(q)$ at some $(q,p)\in T$.
For independent weights take $\alpha=\alpha_{s,u(w)}$.
By uniform convergence of the base values and smooth variation
of the graphs, the right side tends to zero.

In the crossing chart $d\lambda$ pulls back to
$t^{-1}\Im\Omega$. Subtracting the rescaled logarithmic primitive
of Appendix~\ref{sec:real-residue} therefore gives a closed form.
Its periods agree on the two meridians at the ends of any compact
segment in a chamber, for all sufficiently large $t$. Thus
\[
 (2\pi)^{-1}P^{\mathsf T}\bigl(\xi_t(w')-\xi_t(w)\bigr)=A(w'-w).
\]
Pass to the limit with independent weights at both ends.
The translation in the action coordinates cancels. By density
and continuity $P^{\mathsf T}I(u(w))-Aw$ is constant throughout
the chamber. Both terms scale linearly on a short radial interval,
so this constant is zero.

\smallskip\noindent\emph{Uniqueness over regular values.}
Orient the orthants as in Section~\ref{sec:marked-degree}.
The markings in one box all have the same determinant sign,
since the meridians represent the same class and $[F]$ has
infinite order. As $A$ is real alternating and nonsingular,
$\det A>0$. Thus all branches $I\circ u=P^{-\mathsf T}Aw$
have the same orientation sign. Properness gives finitely many
charts over a smaller closed box. Each formula is invertible up
to its faces, so each fibre is finite. The degree of $u$ away
from the vertices is the degree of $u_1$, since the remaining
radial coordinate is multiplied by a positive continuous function.

Over a regular value isolate the inverse points in disjoint
neighbourhoods with boundaries missing the fibre. The local
degree in each neighbourhood is the coefficient of the target
orientation in the image of the relative fundamental class.
Compute it at a nearby point off all face images, chosen in the
image of one incident chamber. At least one sheet occurs and
all signs agree. These local degrees are therefore nonzero of
the same sign. Their sum is $\pm1$, proving uniqueness also
on the faces.

\smallskip\noindent\emph{Connectedness at singular values.}
By Proposition~\ref{prop:polar-measure} regular weights have full
measure in each full cone, hence are dense by purity. At a
discriminant value $z$ take nested relatively compact connected
open neighbourhoods $U_n$ shrinking to $z$. Normality keeps
$U_n\setminus\Delta$ connected, where $\Delta$ is the complement
of the regular open. Its inverse image is homeomorphic to it by
properness and uniqueness. The closure of this inverse image
contains $u^{-1}(U_n)$ by density. These nested compact connected
closures intersect in $u^{-1}(z)$, which is therefore connected.

\smallskip\noindent\emph{Specialization of the markings.}
Near a singular value $z$ we need a single retraction transporting
both one- and two-cycles to the central system. Cover $h_0^{-1}(z)$
by finitely many product charts of Proposition~\ref{prop:rotation-family}
with parameter discs, choosing continuous cutoffs $\chi_i$ supported
inside them with open sets of value one covering the fibre. Concatenate
the homotopies
\[
    (q,s)\longmapsto(q,(1-\tau\chi_i(q,s))s),\qquad 0\le\tau\le1,
\]
extended by the identity. Each preserves orbit strata and fixes the
central slice. For a fibre point choose $i$ with $\chi_i=1$
nearby. All earlier homotopies fix that point, so their composite
sends a neighbourhood into $\{\chi_i=1\}$. At step $i$ the
parameter becomes zero and stays zero. Thus we obtain a retraction $r$
near the fibre. Given a neighbourhood $U$ of $z$, properness
allows us to shrink the relative tube so all tracks stay over $U$.

Write $S_U$ for the central smooth exact locus over $U$ and
$L=H_1((S^1)^d;\Z)$ for the meridian lattice. In a strict chamber
for this smaller tube the labelled meridians over any compact segment
give one homotopy in the smooth exact part for all sufficiently
large $t$, by the finite test argument above. Composing with $r$
fixes the homology classes of the coordinate circles and two-tori
in $S_U$. For $w$ in the chamber with $y=u(w)$ regular refine the tests
using a smaller regular box. Over the box and a short parameter
interval the fibration trivializes. Contracting to $F_y$ there
and applying $r$ gives the same classes since $r$ fixes $F_y$.
Thus for the same marking $P_y:L\to H_1(F_y;\Z)$ both
\[
      j_yP_y,\qquad P_y^*([\omega_{I,0}]|_{F_y})
\]
are fixed throughout the chamber, where $j_y$ is induced by
$F_y\hookrightarrow S_U$. Indeed the map on torus two-cycles is
the exterior square of the map on circles. At a regular weight
on a new wall use a marking from an adjacent refined chamber.
The period identity extends by continuity in that box. This
avoids any estimate at a tie of leading monomials.
Appendix~\ref{sec:period-appendix} lifts these circle classes to
a resolution and obtains the affine support of
Lemma~\ref{lem:period-support} from the limiting Euler periods.

\paragraph{Conclusion at singular values.}
The finite neighbourhood construction above covers each compact nonzero inverse fibre by finitely many closed full-dimensional cells, taking closures of the chambers in each incident full cone.
On each cell the common specialization gives an affine support for
the convex period potential, touching at every inverse point.
Proposition~\ref{prop:singular-separation} excludes a segment of
contact, hence gives at most one inverse point per cell.
The fibre is therefore finite and connected, hence a singleton. Properness makes $u$ a homeomorphism. Passage to rays and Lemma~\ref{lem:end-factor} give the asserted equivalence and homotopy.
\end{proof}

\section{Recognizing the link of the affinization}
\label{sec:recognize-link}

Passing from the coefficient image to the link requires two
steps. We must identify the function field of the Stein base
(Proposition~\ref{prop:identify-actual-base}) and determine the
singularity at the vertex. We begin with the second question.

\subsection{From a quotient germ to a sphere quotient}\label{sec:uniform-vertex}
Let $Y=\Spec A$ be a normal irreducible cone of dimension $b>0$,
with vertex $o$, $A_0=\C$ and all other weights positive.
In the definition of a graded finite linear quotient $V/J$
(Section~\ref{sec:intro-results}) we allow multiplication of all
weights by a common positive integer.

\begin{lemma}\label{lem:weighted-linear-link}
The link of $V/J$ is $S^{2b-1}/J$ for a $J$-invariant Hermitian
metric on $V$.
\end{lemma}
\begin{proof}
Average a metric on each weight space $V_j$ and take their
orthogonal sum. For $v\ne0$ the function
$\sum_j t^{2j}\|v_j\|^2$ increases strictly from zero to infinity
on $t>0$. Thus every orbit of the dilation meets the unit sphere
once, and the intersection depends continuously on $v$.
This gives an equivariant collar, which descends to the quotient.
\end{proof}

Fix a finite group $H$ of graded automorphisms of $Y$. Let $U$
be the regular part of $Y$ in a small $H\times S^1$-invariant
ball about $o$ in homogeneous coordinates.

\begin{lemma}\label{lem:graded-cover}
Suppose the universal cover $\widetilde U\to U$ is finite and
a bounded holomorphic function on $\widetilde U$ separates
one fibre. Then the cover extends to a finite map of normal
affine cones $\widehat Y\to Y$, allowing a common multiple of
the weights. The deck group $D$ and all lifts of $H$ act by
graded automorphisms, and $\widehat Y/D=Y$. If $\widehat Y$ is
smooth at the vertex, $Y$ and $Y/H$ are graded finite linear quotients.
\end{lemma}
\begin{proof}
Lift the grading circle at speed $|D|$, since one turn lifts
to a deck transformation. All lifts of $H$ form an extension
$\widetilde H$ by $D$ commuting with this circle by discreteness
of $D$. Finitely many Fourier coefficients of the separating
function still separate the fibre by Fourier uniqueness.
These are bounded holomorphic functions of definite weights.

Adjoin them and their $\widetilde H$-translates to $A$. Each
homogeneous $D$-invariant descends to $U$ and extends by
normality. Its weight is divisible by $|D|$, so taking this
weight in an ambient Taylor series gives a polynomial.
Thus the invariants are $A$, and orbit polynomials give
finiteness. Evaluation over $U$ is finite by properness,
onto since every fibre is one $D$-orbit, and generically
one-to-one by separation and the identity theorem.

Normalization therefore recovers the cover over $U$.
All actions extend by normality. Clearing denominators by
orbit products shows the invariants remain $A$. Integrality
excludes negative weights and makes the degree-zero part
finite over $\C$, hence equal to $\C$.

At a smooth vertex choose a $\widetilde H$-invariant graded
complement of $\mathfrak m^2$ in the maximal ideal $\mathfrak m$
by averaging. Its $b$ basis elements generate by induction on degree
and are algebraically independent by dimension. The actions of
$D$ and $\widetilde H$ are linear in these coordinates.
\end{proof}

\begin{proposition}\label{prop:finite-graded-descent}
Suppose $(Y,o)\times(\C^m,0)$ is a finite quotient of a smooth
analytic germ for some $m\ge0$. Then $Y$ and $Y/H$ are graded
finite linear quotients.
\end{proposition}

\begin{proof}
Average coordinates with prescribed linear parts to write the
given germ as $(V/J,0)$ for a linear group $J$. Let $R$ be
generated by its pseudoreflections, the nonidentity elements fixing a
hyperplane pointwise. By the reflection invariant theorem
\cite[Theorem~5.1 and \S\S6--8]{ST54}, $W=V/R$ is
smooth. The nonfree locus of $J/R$ on $W$ has codimension at
least two, since upstairs it lies under the fixed spaces of
elements outside $R$. Thus $W\to V/J$ is \'etale over the smooth
locus by purity \cite[Tag 0BMB]{Stacks}. Indeed the Jacobian
there cannot vanish only in codimension two or more.

To remove the smooth factor, lift its coordinate vector fields
over the regular locus and extend on $W$ by Hartogs. For the
pulled-back parameters $s_j$ the lifts satisfy
$D_i s_j=\delta_{ij}$ even over the origin. Hence $W_0=\{s=0\}$
is smooth and $W_0/(J/R)=(Y,o)$, since averaging commutes
with imposing invariant equations. The map remains \'etale
above $Y_{\rm reg}$.

Over $U$ this cover is universal. Choose linearizing coordinates
on the smooth germ $W_0$ by averaging. In small invariant balls
there, the inverse singular set has complex codimension at least
two by finiteness and normality, so its complement is simply
connected by general position. On the regular locus the quotient
balls and the homogeneous balls are cofinal. Inclusions within
either system induce isomorphisms on fundamental groups by
radial contraction. Interleaving the two systems shows the
same for restriction from a quotient ball to a sufficiently
small homogeneous ball.

A linear form in local coordinates separates a fibre. Apply
Lemma~\ref{lem:graded-cover}. The vertex of $\widehat Y$ is
smooth by uniqueness of finite normal extension across
codimension two, comparing with $W_0$. The last assertion of
the lemma applies.
\end{proof}

\Needspace{5\baselineskip}
\begin{proposition}\label{prop:two-residual}
For $0\le b\le2$, a finite dominant germ $(\C^b,0)\to(Y,o)$ makes
$Y$ a graded finite linear quotient. This applies in particular
to the homogeneous Stein base.
\end{proposition}
\begin{proof}
A point is immediate. For the Stein base use the transverse plane of
Proposition~\ref{prop:stein-product}. Its fibre at $o$ is isolated,
so over a sufficiently small neighbourhood the map is proper
with finite fibres (compact analytic subsets of a ball are finite)
and dominant by dimension. Smooth vertices are covered by
Proposition~\ref{prop:finite-graded-descent}. By normality only
an isolated surface singularity remains.

Take a source ball on whose closure only the origin maps to $o$.
Lift its punctured interior to the universal cover of the punctured
cone by simple connectedness. Choose $U$ small enough to miss
the image of the boundary sphere. The cover restricted to $U$
is universal by dilation. On the inverse image of $U$ the original
map is proper by the boundary choice, so the lift is proper too.
It is open by finiteness of its fibres and equality of dimensions,
hence onto. Thus the number of sheets is finite.

Trace a polynomial in the two source coordinates along the
lifted map. The trace is bounded and holomorphic by removability
across the branch curve. On one unbranched fibre over $U$ choose
the polynomial by interpolation so that the sums on the different
sheets are distinct. Lemma~\ref{lem:graded-cover} gives a normal
algebraic surface with simply connected link, by dilation on the
punctured cover. Thus its vertex is smooth by Mumford's theorem
\cite[pp.~5, 18--20]{Mum61}. The last assertion of
Lemma~\ref{lem:graded-cover} concludes the proof.
\end{proof}

\paragraph{Reduction to simple groups on one curve.}
Fix the oriented surface, the ordered prescriptions and the normalized Betti component. Theorem~\ref{thm:comparison} identifies the link for every marked complex structure with the same $K_{\B}$ up to homotopy. Thus it suffices to obtain the sphere quotient up to homotopy for one convenient curve. The homotopy in \eqref{eq:square} still uses the comparison for the original curve.

On that curve apply the central lifting argument of Section~\ref{sec:geom-analytic} and the splitting of Proposition~\ref{prop:stein-product}. Global functions on a product over $\C$ form the tensor product. Thus before taking the stabilizer quotient, the graded base is the product of the simple bases and a vector space. If each simple base is a graded linear quotient, so is the product. Proposition~\ref{prop:finite-graded-descent} handles the whole stabilizer, even when the central kernel couples several factors. The homotopy types of the separate links alone would lose this action.

\subsection{The dimension of the local coefficient image}\label{sec:uniform-local-global-link}

At a marked point the residue restricts the Taylor coefficients of
the characteristic differentials. To prove a proposed list of
conditions complete we shall compare dimensions. The same
calculation controls the fibres over singular coefficients.

Let $G$ be simple of dimension $n$ and rank $r$, with
homogeneous basic invariants $p_i$ of degrees $d_i$. On a formal
disc let $L$ be a parahoric Lie lattice with radical $L^+$, reductive
quotient $\mathfrak h$ of dimension $h$, and fixed nilpotent residue
$e\in\mathfrak h$. Write $q=\dim\mathfrak h^e$. Use precision
$N>\max(n,d_i)$ and logarithmic coefficients
$u_{i,j}=[z^j]p_i(X)$ for $j<N$. The lifts of $e$ modulo a sufficiently
deep stable congruence lattice form an affine space $S$. Let $T$ be
the normalization of the image closure in any finite intermediate
field inside $\C(S)$. Use the Higgs grading, doubled and corrected
on the source by the inverse cocharacter of a triple for $e$.
This fixes $e$ and preserves every such field, since the relative
algebraic closure is finite with finitely many intermediate fields.
Integrality gives a morphism $S\to T$ and a positive grading on $T$.

\begin{lemma}\label{lem:local-null-jets}
The cone $T$ has dimension $rN-(q+r)/2$. The fibre over its vertex
has pure codimension $\dim T$ in $S$.
\end{lemma}
\begin{strategy}
The upper bound on $\dim T$ comes from the order of vanishing of the
maximal minors of the differential of the invariant map on the lattice,
computed through an identity relating the wedge of the invariant gradients
to a power of the form $\beta_X$. The opposite bound comes from a count of
jets on the Springer resolution, which also gives the dimension formula
$\dim\mu^{-1}(a)=(q_a-r)/2$ for Springer fibres.
\end{strategy}

\begin{proof}
Use an invariant pairing, and set $l=(n-r)/2$. The wedge of the $r$
gradients at $X$, contracted into a fixed volume form, equals up to
constant the $l$th exterior power of
$\beta_X(v,w)=\langle X,[v,w]\rangle$. Indeed on the regular Cartan
both are supported on the root directions with coefficient the
product of the positive roots, by the Jacobian of the Weyl quotient.
Invariance and density give the identity.

In a lattice basis of $L$ the volume has order $(n-h)/2$ and
$L^+=zL^\vee$, by pairing opposite root lines. The reduction of
$\beta_X$ has rank $h-q$ since it factors through the reductive
quotient. Thus $\beta_X^l$ has order at least $l-(h-q)/2$.
The gradient wedge in $\bigwedge^r L$ has order at least $(q-r)/2$.
The maximal minors of the invariant differential on $zL^\vee$
therefore have order at least $(q+r)/2$. Elementary divisors
modulo $z^N$ give the asserted upper bound on generic rank and
hence on dimension.

For the opposite bound take a hyperspecial lattice and a
nilpotent residue $a$, with $q_a=\dim\fg^a$. Write
$\chi=(p_i)$, $d=n-r$, $\Nil=\chi^{-1}(0)$ and
$\mu:Y=T^*\Bfl\to\Nil$ for the Springer map. The cone $\Nil$
is a normal complete intersection of dimension $d$. Indeed the
map is proper and onto since every nilpotent belongs to a
Borel nilradical. An element with all simple root coefficients
nonzero there belongs to just one such nilradical by Bruhat
decomposition. Thus the map is birational, and the wedge
identity gives smoothness on the dense orbit. All smaller
orbits have codimension at least two, giving reducedness and
normality by complete intersection. The resolution is crepant
since both canonical bundles are trivial and a principal
exceptional divisor vanishes by normality.

Put $f_a=\dim\mu^{-1}(a)$. Then $2f_a\le q_a-r$. Indeed
$Y\times_{\Nil}Y$, after negating the second covector, is the
union of conormals of the finitely many diagonal orbits on
$\Bfl\times\Bfl$, so has dimension $d$. Its part over the
orbit of $a$ has dimension $n-q_a+2f_a$.
For jets modulo $z^N$ we claim
\[
  (N-1)d+(q_a-r)/2\ \le\ \dim J_{N-1}(\Nil)_a
       \ \le\ (N-1)d+f_a .
\]
The first inequality follows from the upper bound on the
coefficient image already proved, since the source with fixed
constant term has dimension $(N-1)n$. The second also follows
from inversion of adjunction and the contact-locus estimate
\cite[Theorem~3.1 and Corollary~3.2]{EM04}. We give the
finite-jet proof.

Let $V$ be an irreducible component of these jets. It contains
the constant jet by rotation of $z$. This jet is the truncation
of a generically regular nilpotent arc obtained by adding
$z^N$ times a sum of simple root vectors in a Borel nilradical
containing $a$.
Let $e_0$ be the minimum order of the maximal minors of
$d\chi$ along this arc. Choose $M>N+3e_0$, put $L=M-e_0$,
and take a component $V'$ through this arc modulo $z^M$
of the inverse image of $V$ in $J_{M-1}(\Nil)$. The
$r(M-N)$ new equations give
$\dim V'\ge\dim V+(M-N)d$. On a dense open of $V'$ the
order of the minors is a constant $e\le e_0$.

The image of that open modulo $z^L$ has dimension at least
$\dim V+(L-N)d-e$. Indeed two lifts differing in $z^L\fg[[z]]$
differ by a solution of the linearized equations modulo $z^M$,
since $2L\ge M$. The solution space in these last $e_0$ layers
has dimension $e_0d+e$ by elementary divisors. Moreover each
truncation is the reduction of a genuine arc in $\Nil$.
An error in $z^m$ for $m\ge M$ is corrected in $z^{m-e}$
since the differential contains $z^e\C[[z]]^r$ in its image.
The next error has order at least $2(m-e)>m$, preserving the
order of the minors and the truncation.

Each such arc lifts to $Y$ by properness since it is generically
regular. At the lift the maximal minors of $d\mu$ in ambient
coordinates have the same order $e$. Indeed each wedge of $d$
coordinate differentials is the complementary minor of $d\chi$
times a local canonical generator on the smooth locus, up to
sign, and the generator pulls back without zeros by crepancy.
Thus the fibre of the map on jets modulo $z^L$ has dimension
at least $e$ even with fixed initial lift. In smooth coordinates
vary the last $e$ layers in the kernel of $d\mu$ modulo $z^L$,
of dimension $e$ by elementary divisors, with quadratic terms
vanishing since $L>2e$. Jets of $Y$ starting over $a$ have
dimension $(L-1)d+f_a$. Consequently
$\dim V+(L-N)d-e\le (L-1)d+f_a-e$, as claimed.
This also proves $f_a=(q_a-r)/2$, the formula
\cite[(1.4.4)]{Yun17} used below. It extends to reductive
groups by products and the trivial toral case.

Choose a common Iwahori by taking an alcove incident to the facet
and a hyperspecial vertex of that alcove. Its radical is the inverse
image of a Borel nilradical in either reductive quotient. In the
hyperspecial description, vary $a$ in its orbit intersected with
this nilradical, of dimension $(n-q_a)/2$ by the Springer formula
applied to pairs of a residue and a Borel. Adding this dimension to
the jet bound and taking the finite union over orbits gives
codimension at least $rN-r$ for the zero locus in the Iwahori
radical. Extra congruence directions are free. In the other
description conjugate $e$ into the indicated nilradical. The
Iwahori source has $(h-r)/2$ more dimensions than $S$, and moving
$e$ in the corresponding orbit intersection adds $(h-q)/2$
dimensions to the zero fibre since conjugation identifies these
fibres. Hence the codimension in $S$ is at least $rN-(q+r)/2$.
The fibre dimension inequality and the upper bound above give
equality on every component.
\end{proof}

\paragraph{Two consequences.}
Write $\pi:S\to T$ for the coefficient map and $o$ for the vertex.
For $x\in\pi^{-1}(o)$ a general affine plane of dimension $\dim T$
through $x$ misses the projectivized tangent cone of that fibre
in its directions. Thus $\widehat{\mathcal O}_{T,o}$ embeds
finitely in the completed local ring of the plane at $x$.
Indeed the extended maximal ideal is primary, so lifts of a
basis modulo the extended ideal generate by completeness. Injectivity follows by
dimension since the completion is a normal domain as in
Lemma~\ref{lem:trace}.

In particular
\[
               \C(T)\cap\C[S]=\C[T].
\]
A fraction regular on $S$ restricts to the plane, so belongs to
$\widehat{\mathcal O}_{T,o}$ by integrality and normality.
Faithful flatness applied to its denominator ideal gives
regularity at $o$. This holds for every homogeneous part, since
the intersection is stable under dilation and the parts are
linear combinations of translates. A nonempty closed invariant
pole locus would contain $o$.

We call a mark \emph{effective} if the facet is nonhyperspecial
or the graded residue is nonzero.

\section{The finite quotient on marked components}\label{sec:case-proof}
By Section~\ref{sec:recognize-link} it suffices to prove that
the homogeneous Stein base $Z_0$ of each labelled simply connected
simple factor, for one choice of marked curve, is a graded finite
linear quotient. Only this assertion uses the changes of data
below. The maps of Theorem~\ref{thm:comparison} remain those of
the original component. Recall that a mark is \emph{effective}
if its facet is not hyperspecial or its graded residue is nonzero
(Section~\ref{sec:uniform-local-global-link}). The proof of
Theorem~\ref{thm:marked-quotient} splits into the following cases.
\[
\begin{array}{l|l|l}
\text{type}&\text{main calculation}&\text{result}\\\hline
 A&\text{norm of a spectral line bundle}&\ref{thm:type-a}\\
 B,C,D\ (g>0)&\text{lattices with a bilinear form}&\ref{prop:BCD-positive}\\
 D\ (g=0)&\text{one freely varying regular residue}&\ref{prop:D-sphere}\\
 B,C\ (g=0)&\text{rank reduction}&\ref{prop:sp4},\ \ref{thm:bccomplete}\\
 G_2,F_4&\text{two root lengths}&\ref{thm:gpw-g2},\ \ref{thm:F4-all}\\
 E_6,E_7,E_8&\text{regular residue and null jets}&
 \ref{prop:typeE}
\end{array}
\]
The finite map matters. Over $y=x^2$ the sign of $x$ may
distinguish two fibre components. Adding $x^3$ recovers
$x=x^3/y$ generically, leaving only the normalization of a cusp.
Section~\ref{sec:free-reserve} detects such choices on Lie algebra jets.

\subsection{Moving central residues and refining flags}\label{sec:flags}

We shall move scalars on graded blocks without changing the affine
base. Refining the flags can change the base by a finite cover.

\begin{proposition}\label{prop:move-flags}
Work at the homogeneous endpoint of a labelled simply connected simple factor, with nonempty marking. Write $H_p$ for the connected reductive quotient at $p$, $\mathcal O_p\subset\Lie H_p$ for the prescribed nilpotent orbit and $Z_0$ for the homogeneous Stein base of a component.
\begin{enumerate}
\item Add arbitrary elements of the centres of $\Lie H_p$ to the graded residues. On the space $V$ of these parameters the joint Stein base of the corresponding component is graded isomorphic to $Z_0\times V$ over $V$, identically over $0$. One can respect finite changes of labels, even if they act on $V$.
\item At a mark suppress $p$ and choose a parabolic $P=JN$ in $H$, with Levi $J$ and unipotent radical $N$. Suppose that the image of
\[
 H\times^P(\overline{\mathcal V}+\Lie N)\longrightarrow\Lie H,
 \qquad [g,x]\longmapsto\Ad(g)x
\]
is $\overline{\mathcal O}$, where $\mathcal V\subset\Lie J$ is nilpotent. The flags over $e\in\mathcal O$ form a transitive finite set under $A=\pi_0 Z_H(e)$. If the stabilizer $A'$ of a flag is normal, $Z_0$ is a graded finite quotient of the base of a refined component, with reductive quotient $J$ and residue $\overline{\mathcal V}$. For a unique flag the bases agree. Normality holds whenever the effective group on the flags is abelian.
\end{enumerate}
\end{proposition}
\begin{proof}
For (1) the global Lie centre is zero, so every collection
of central translations satisfies the condition of
Proposition~\ref{prop:stein-product}. Use the splitting there
before quotienting by any symmetries that move the parameters.

For (2) put $h=\dim H$, $r=\rank H$, $q=\dim Z_J(v)$ for
$v\in\mathcal V$ and $q'=\dim Z_H(e)$. The incidence is irreducible
of dimension $h-q$, with fibres of dimension $q'-q$ over $\mathcal O$.
On the dense part with Levi type $\mathcal V$ complete the flags to
Borels containing $e$. Lemma~\ref{lem:local-null-jets} gives
\[
         0\le q'-q,\qquad q'-q+(q-r)/2\le(q'-r)/2.
\]
Thus $q'=q$. Smaller Levi orbits cannot occur over $\mathcal O$ by
dimension. Each centralizer orbit in the finite fibre gives an open
and closed homogeneous cover, so there is just one by irreducibility.
In the classical cases the action factors through determinant signs
on the Jordan multiplicity spaces, since the kernel of reduction to
their isometries is unipotent by the string filtration. A central
cover does not affect flags.

Move the weight slightly in the derived apartment of $H$ in a
direction defining $P$. This replaces the parahoric by the inverse
image of $P$ (Section~\ref{sec:geom-analytic}). The stability signs
persist even over lower orbits by intrinsic genericity, integrality
of ordinary degrees and finiteness of relative positions.
Forgetting flags is projective by the graph over the common
coefficient space. Over the old exact locus, before dividing by
frames, it is the pullback of the homogeneous flag cover. For
$A'$ normal this is a torsor under $\Lambda=A/A'$, acting on the right
and commuting with changes of frame. Thus after dividing by
frames each geometric fibre there is a single $\Lambda$-orbit.

Let $M$ be the original normal component at the homogeneous endpoint and $M_j$ the normal
refined components dominating it. Over the geometric generic
point transitivity gives
\[
           \Big(\prod_j\C(M_j)\Big)^\Lambda=\C(M)
\]
by separability. Take the integral closure in each field of the coordinate ring
of the common reduced coefficient image. By Proposition~\ref{prop:identify-actual-base}
this gives exactly the Stein rings, and integrality in the
invariant field is unchanged. Thus the original ring is the
invariants on one factor by its stabilizer, since $\Lambda$ permutes
the factors transitively. Dilation commutes with the deck action
by connectedness. Iterate for several flags.
\end{proof}

For the calculations below write $n_G=\dim G$ and $q_p=\dim Z_{H_p}(e_p)$ for $e_p\in\mathcal O_p$. The dimension formula is
\begin{equation}\label{eq:charge-dim}
 b=(g-1)n_G+\frac12\sum_p(n_G-q_p).
\end{equation}
This follows from \eqref{eq:dim-formula}, and refinement preserves
$q_p$. Section~\ref{sec:regular-tori} applies also after translation,
so we can test the component field by Appendix~\ref{sec:degree-test-round}.
It suffices to find a linear quotient at a translated value.
Indeed the vertex corresponds to a point with quotient germ by
its stabilizer. Apply Proposition~\ref{prop:finite-graded-descent}.

\subsection{Arbitrary Jordan types in type \texorpdfstring{$A$}{A}}\label{sec:type-a}

Repeated eigenvalues can force every spectral curve to be singular.
We need smooth strict transforms only at one translated value.

\begin{theorem}\label{thm:type-a}
On every marked curve in the scope of Theorem~\ref{thm:comparison},
the homogeneous Stein base for $\SL_n$ is a graded affine space.
Consequently the finite quotient assertion holds for every central
form of a product of type $A$ factors and a torus.
\end{theorem}
\begin{strategy}
Give the columns of each Jordan diagram distinct scalar residues
and blow up once at each new eigenvalue. The spectral construction
\cite[Proposition~3.6]{BNR89} reduces connectedness to that of a
norm fibre. One dimension estimate excludes both reducible spectral
curves and intermediate \'etale covers for the general member.
\end{strategy}

\begin{proof}
It suffices to consider $n\ge2$ and a component of dimension $2b$
with $b\ge2$, by Proposition~\ref{prop:finite-graded-descent} and
the normal curve calculation in Section~\ref{sec:marked-degree}.
In the vector bundle description fix the parabolic determinant and
impose trace zero. Indeed, taking the determinant of the periodic
lattices gives the parabolic determinant, and frames preserving
its trivialization are precisely the special linear frames.
Choosing representatives for the weights in a common interval of
length one at each mark fixes an ordinary determinant line. Changing
the determinant trivialization has no effect on isomorphism classes,
since every scalar has an $n$th root.

\paragraph{Separating columns.}
For a Jordan diagram of column heights $m_1\ge\cdots\ge m_s$
in one weight space, impose
$\dim U_j=\sum_{i\le j}m_i$ and $NU_j\subset U_{j-1}$ on
a flag starting at $U_0=0$. The incidence is a vector bundle
over the flag variety. Equality in $\dim\ker N^j\ge\dim U_j$
for all $j$ defines the nonempty open of the given type, with
unique flag $U_j=\ker N^j$. Thus the proper projection has image
the prescribed closure. Separate the weights slightly in flag
order, fixing the weighted sum in each original block.
Proposition~\ref{prop:move-flags}
preserves the graded base.
Write $(m_{pl})_l$ for all the columns at $p$. Give the refined
quotients scalar residues $\beta_{pl}$, distinct at each mark,
subject to $\sum_l m_{pl}\beta_{pl}=0$. Choose them so that
\[
 \sum_{p,l}a_{pl}\beta_{pl}=0,\quad
 0\le a_{pl}\le m_{pl},\quad a_{pl}\in\Z,\quad
 \sum_l a_{pl}=r\ \text{for every }p
 \quad\Longrightarrow\quad
 a_{pl}=(r/n)m_{pl}.
\]
Indeed the finitely many linear forms vanishing identically are
proportional to the trace form at each mark. We may take the
$\beta_{pl}$ in the real line $c\R$ of Section~\ref{sec:geom-analytic}.
These scalars are central in the refined Levi. Thus the Stein
base for these residues is isomorphic to the homogeneous base
by Proposition~\ref{prop:move-flags}.

\paragraph{A dimension bound on the spectral surface.}
Put $L=K_C(D)$. Temporarily allow the trace to vary. Let $J$ be the
affine linear system of monic degree-$n$ spectral polynomials with
coefficients in $H^0(C,L^j)$ in degree $j$ and multiplicity at least
$m_{pl}$ at $(p,\beta_{pl})$ in the total space of $L$.
These conditions set to zero the Taylor terms of total degree
$<m_{pl}$ in $z,y-\beta_{pl}$, where $z$ is a local parameter and
$y$ the coefficient of $dz/z$. Compare
\cite[Proposition~3.12 and Theorem~4.20]{LL25}.
On the local eigenfactor the Higgs matrix is
$\beta_{pl}I+zB(z)$, so the system contains the characteristic image.
Adding a holomorphic scalar differential preserves $J$ and varies
the trace arbitrarily in $H^0(C,K_C)$. Hence $\dim J\ge b+g$.
Write
\[
 h=b+g=1+(g-1)n^2+
             \tfrac12\sum_p\left(n^2-\sum_l m_{pl}^2\right).
\]
Indeed a centralizer in $\GL_n$ has dimension $\sum_l m_{pl}^2$
by counting maps between Jordan blocks. Apply the dimension formula
\eqref{eq:dim-formula} to the special linear problem.

We claim $\dim J\le h$ whenever $J$ contains an integral curve.
The same bound applies in every rank, with the corresponding
multiplicities, also on finite \'etale covers of $C$.
Blow up the indicated points once. The fibre polynomial at $p$
has exactly the indicated multiplicities since their sum is $n$.
Thus the strict transform $S$ misses the strict marked fibres.
Locally the new coordinate is $(y-\beta_{pl})/z$. The two-form
$dy\wedge dz/z$ becomes regular and nonvanishing there. This
form is the derivative of the tautological differential, so
adjunction gives $N_{S}\simeq\omega_S$ for the normal line bundle
in the blown-up surface. The arithmetic genus of $S$ is $h$.
Indeed the original spectral algebra is
$\bigoplus_{j=0}^{n-1}L^{-j}$ as a module, and the blowup increases
its Euler characteristic by $\binom{m_{pl}}2$ at each point,
by replacing the powers of $y-\beta_{pl}$ through degree $m_{pl}-1$
by the corresponding powers of $(y-\beta_{pl})/z$.
The translation space of $J$ injects into $H^0(S,N_S)$, since a
difference of degree $<n$ vanishing on $S$ is zero. Duality now
gives the bound.

\paragraph{Irreducibility and smoothness.}
Put $q=\gcd_{p,l}m_{pl}$. Then $h=1+u q^2$ for a positive integer
$u$, since the difference of squares appearing at each mark is
even after division by $q^2$ and $h\ge2$. We exclude at once
factorizations and intermediate \'etale covers. Consider
\[
            \prod_{i=1}^s\operatorname{Nm}_{C_i/C}(F_i),
       \qquad d_i=e_i\deg F_i,\qquad \sum_i d_i=n ,
\]
where $C_i\to C$ is connected \'etale of degree $e_i$ and $F_i$
is monic and integral. The norm multiplies over the sheets.
Taking $e_i=1$ allows ordinary factors, including repetitions.
If an integral spectral curve factors through $C_1$, its equation
over $C_1$ gives such a presentation with $s=1$, since the
spectral coordinate generates the function field over $C$.

The coefficients upstairs are regular by integrality.
At $(p,\beta_{pl})$ the order of each local factor is at most
its multiplicity $m^i_{p'l}$ on the fibre. Both numbers add under
products and agree for the product, so agree on each sheet.
The coefficient just below the leading term of $F_i$ is a
differential with residue $-\sum_l m^i_{p'l}\beta_{pl}$ at $p'$.
The residue theorem and the choice of labels therefore give
\[
  \sum_{p'|p}m^i_{p'l}=(d_i/n)m_{pl},
  \qquad d_i/n=q_i/q,\qquad q_i\in\Z_{>0}.
\]
By Riemann--Hurwitz and the sum of squares inequality on each
fibre, the dimension bound upstairs is
$1+(h-1)(d_i/n)^2/e_i=1+u q_i^2/e_i$.
The sum is strictly less than $h$ unless $s=e_1=1$.
Indeed $\sum q_i=q$ and $2u\sum_{i<j}q_iq_j>s-1$ for $s>1$.
Only finitely many covers and arrays occur since $e_i\le n$
and $\pi_1(C)$ is finitely generated. Thus the general member
is integral, has no nontrivial intermediate \'etale cover,
and $\dim J=h$.

The normal sections on an integral $S$ are now all induced by
$J$. They generate $\omega_S$ everywhere. Indeed for a point $x$
one has $\Hom(\mathcal I_x,\mathcal O_S)=\C$ for the ideal sheaf
of $x$. At a smooth point a nonconstant such function would give a
finite birational map to $\PP^1$, impossible since $h\ge2$. At a singular point multiplication
must preserve the maximal ideal, since otherwise that ideal would
be principal. The function is then integral there by the determinant
trick, hence constant on the projective normalization. Thus by duality
$H^1(\mathcal I_x\omega_S)\to H^1(\omega_S)$ is an isomorphism,
which proves generation.
The linear system spanned by the strict transforms is consequently
base point free along $S$, hence everywhere. Bertini's theorem
gives a smooth general strict transform.

\paragraph{The determinant.}
All three general properties
persist on the trace-zero slice by scalar translation. This slice
is an affine $b$-plane and equals the chosen characteristic image
by properness and dimension.

For such a cover $\pi:S\to C$ the Higgs bundles are pushforwards
of line bundles on $S$ by the spectral module construction
\cite[Proposition~3.6 and Remark~3.8]{BNR89}.
Indeed on each completed eigenfactor the lattice is preserved by
$(y-\beta_{pl})/z$ exactly when the residue is scalar there, so the
rank-one torsion-free module is defined on the smooth strict
transform. The flags are forced by the eigenspaces and irreducibility
implies stability. Determinant fixes the norm up to the constant
$\det\pi_*\mathcal O_S$, as one sees by adding one point to a divisor.
The norm on Jacobians is surjective since its composite with pullback
is multiplication by $n$. On period lattices it is
$\pi_*:H_1(S,\Z)\to H_1(C,\Z)$ by integration. A proper image would
give a lift of $\pi$ to the nontrivial finite abelian cover defined
by the cokernel. Thus the map of lattices is surjective and the norm fibres
are connected.

The whole general trace-free fibre is therefore connected, as the
image of a norm fibre under pushforward. All these stable points are
smooth by framed reduction, with only scalar automorphisms. Hence
normalization does not split this fibre. The finite Stein map to
the affine plane has degree one and is an isomorphism. Smoothness
at the homogeneous vertex and graded linearization as in
Proposition~\ref{prop:finite-graded-descent} finish the proof.
\end{proof}

\subsection{The classical groups with a bilinear form}\label{sec:BCDraw}
We treat $B,C,D$ together, using the standard representation.
The distinction between the three types at a puncture amounts to
a parity convention and, in odd orthogonal dimension, the zero
eigenline. We shall need the local calculation on a specified open
set, since a global curve can impose relations on the coefficients
of a general formal series.

\paragraph{Local data.}
Put $O=k[[z]]$, $F=k((z))$ over algebraically closed constants of
characteristic zero. At a vertex the standard lattice of the local model has
\[
 z\Lambda\subset\Lambda^\vee\subset\Lambda,\qquad
 V_1=\Lambda/\Lambda^\vee,\quad V_2=\Lambda^\vee/z\Lambda .
\]
The two forms are induced by $z$ times the form and the form
itself, respectively. Indeed, in split planes with basis $e,f$ of
pairing one, use $z^{-1}e,f$ in the half-integral coordinates and
$e,f$ in the remaining ones. This gives the vertex models since
the classical alcove vertices have coordinates zero or half a
unit, up to integral shifts and signs. Hyperspecial vertices include
the case of a missing grade. Lattice isometries induce all grade
isometries with product of determinants one in the orthogonal
case. Constant frame changes lift them and the kernel has successive
unipotent quotients, by reduction modulo powers of $z$. Thus the
connected parahoric fixes the two grade orientations. We keep the
signed Pfaffian in type $D$.

Let $p,q$ be the decreasing Jordan lists on $V_1,V_2$.
Put $\epsilon=1$ for the symplectic form and $0$ for the symmetric
form. An entry of parity $\epsilon$ occurs an even number of
times. Indeed for a skew nilpotent operator $x$, primitive strings
of size $a$ carry the form $\langle v,x^{a-1}w\rangle$ on their
multiplicity space, alternating just for that parity. Splitting
off the longest strings by orthogonality and continuing gives
this description, with isometries on the primitive spaces lifting
and unipotent kernel. In particular the Lie centralizer dimension
for one list $p$ is
\[
 \frac12\left(\sum_i(2i-1)p_i+(2\epsilon-1)\#\{i:p_i
                       \text{ odd}\}\right).
\]
In the endomorphisms commuting with $x$ the dimension is
$\sum_{i,j}\min(p_i,p_j)$, and negative adjoint has trace zero
on opposite off-diagonal blocks. On equal lengths $a$ it is
negative adjoint on multiplicity matrices times $(-1)^j$ at
powers $x^j$, $0\le j<a$, giving the formula.

\paragraph{The list of field degrees.}
First suppose the total dimension is even. Pad the shorter list
with zeros and pair consecutive occurrences of each entry of
parity $\epsilon$ in each list, including zeros in the orthogonal
case. Here both orthogonal lists have even length. Draw each pair
as an edge between the two row indices. The output consists of
single fields stable under $\lambda\mapsto-\lambda$ and dual
pairs exchanged by this involution, where $\lambda$ is the
eigenvalue.
\begin{enumerate}
\item An isolated row gives a single field of degree $s_i=p_i+q_i$.
A double edge, or a single edge forming a two-row component with
equal unpaired entries, gives a dual pair, each of this degree.
\item On any other connected interval of $N$ rows exchange the
grades if necessary so that the first edge belongs to $p$.
Renumber locally and write
\[
\begin{aligned}
 p_i&=2M_i+\epsilon-\mathbf1_{i=N,\ N\ {\rm odd}},\\
 q_i&=2U_i+\epsilon+\mathbf1_{i=1}-\mathbf1_{i=N,\ N\ {\rm even}}.
\end{aligned}
\]
Take single fields of degrees $s_i=2n_i=2(M_i+U_i+\epsilon)$.
\end{enumerate}
The lists $M,U$ are nonnegative and decreasing weakly, with
$M_{2j-1}=M_{2j}$ and $U_{2j}=U_{2j+1}$ wherever defined.
At a change of parity the original difference is at least one,
and unequal endpoints of a single edge differ by at least two.
The degrees are positive. Only the first and last row sums in
the second rule are changed, by $-1,+1$, respectively. Thus
degrees drop strictly across the ends of those intervals.
Elsewhere equal degrees require identical entries in both columns.
In type $B$ append a part one to the longer list before padding
(the lengths have opposite parity). Apply the rules, then delete
the final single field of degree two or final dual pair of degree
one, replacing this plane by the zero axis.

For example, on two symplectic planes the lists $(1,1),(1,1)$
give a dual pair of degree two, while $(2),(1,1)$ give two
single fields of degree two. Thus for $Y^2+c_1Y+c_2$ both
require orders at least $1,2$ on $c_1,c_2$, but only the
first requires $[z^2]c_2=([z]c_1)^2/4$.

\begin{proposition}\label{prop:BCD-local}
Form the polynomial in $Y=\lambda^2$ of degree $r$ for rank $r$,
omitting the fixed zero axis. Give the coefficient of degree
$d=2j$ in $\lambda$ the lower order bound
\[
 v(d)=\left\lceil\textstyle\sum_{a=1}^d \rho_a\right\rceil,
 \qquad (\rho_a)_a=\big(1/s_1,\ldots,1/s_1,1/s_2,\ldots\big),
\]
where $1/s_i$ occurs $s_i$ times in increasing order of slopes.
In type $D$ the last coefficient is $P^2$ for the Pfaffian $P$
up to a constant, with bound $v(2r)/2$ on $P$.

On each edge of this Newton polygon read the coefficients at
successive lattice points, as coefficients of a polynomial in
one variable. For dual fields of even degree require this polynomial
to be a square. These conditions describe the closed local image,
taking the component of the prescribed orientations. Require the
vertices nonzero and all roots simple on ordinary edges and in
the square roots on square edges. On a square edge of field degree
$2l$, substitute $Y=z^{1/l}y$, divide out the lowest power of $z$
and require that at every doubled nonzero root the coefficient of
$z^{1/l}$ be nonzero.

Throughout this open the reducing lattices form one geometric
orbit under the loop centralizer before grade orientations are
specified. In $C$ this gives one unmarked local class. In all
three types the actual classes, even with finite induction flags,
are defined over the field obtained by adjoining square roots
of the nonzero Newton vertices. These assertions hold for the
simply connected group. The normalizations in the intermediate
fields are quotients of affine spaces by diagonal sign changes.
\end{proposition}
\begin{strategy}
We construct a lattice on the prescribed open by a Vandermonde
calculation. The dimension bound of Lemma~\ref{lem:local-null-jets}
then determines the whole image. Products of primitive orientations
will be read at strict drops of field degree.
\end{strategy}

\begin{proof}
A single field of degree $2l$ contributes one simple primitive
root of slope $1/l$ in $Y$. A dual pair of odd degree $s$ gives
one of slope $2/s$, and a dual pair of degree $2l$ contributes
a double root of slope $1/l$. These types do not mix on an edge,
by the ordering just proved. Conversely Hensel lifting gives the
indicated fields. At a double root the two corrections have
order $1/(2l)$ in $y$, giving a field of degree $2l$ in which $Y$
has even valuation and hence two opposite square roots. All
eigenvalues in each field are uniformizers. In $D$ the number of
single fields is even, by counting the parity of the first
grade on each interval, so the Pfaffian bound is integral.

\smallskip\noindent\emph{Constructing a lattice.}
Use the trace pairing of each field with its involution, with an
anti-invariant multiplier in the alternating case, and the dual
pairing between exchanged fields. These choices are unique up to
isometry over geometric constants. Indeed units admit square roots
and the norm from a ramified quadratic field also realizes every
valuation. On an isolated field the unique ideal with dual
$\lambda^{p_i}$ times itself exists by parity, since the different
exponent is $s_i-1$. On a dual pair choose the first ideal freely
and the other to give the same gaps. Their grade lengths are
$p_i,q_i$.

For an interval of the second kind choose the unique ideals $I_i$
with $I_i^\vee=\lambda_i^{\epsilon-1}I_i$. Specify $\Lambda$ between
the sums of $\lambda_i^{-M_i}I_i$ and $\lambda_i^{-M_i-1}I_i$
by a subspace $A$ of the outermost layer. Write
$D=\operatorname{diag}(d_i)$ with $d_i=(z/\lambda_i^{s_i})(0)$,
and $C=\operatorname{diag}(c_i)$ for the nondegenerate pairing
of levels $-M_i-1,M_i+\epsilon-1$ in chosen ideal generators.
Here and below a level $a$ means $\lambda_i^aI_i$.
Then $\Lambda^\vee$ has outer layer $A^{\perp_C}$ at
$M_i+\epsilon-1$ and $z\Lambda$ has layer $DA$ at
$s_i-M_i-1$.

To produce the two desired Jordan lists simultaneously, take
an auxiliary variable $t$, $y_i=d_it^{2n_i}$ and $f(Y)=\prod_i(Y-y_i)$.
Use the columns
\[
 a_{ik}=\frac{y_i^k}{\sqrt{c_i t^{-2M_i} f'(y_i)}},
 \qquad 0\le k<\lfloor N/2\rfloor .
\]
Use one root per row, rescale each column to minimum valuation
zero and take its reduction. Let $A$ be their span.
The initial valuations and successive differences are
\[
 w_{ik}=M_i-(i-1)n_i-\sum_{j>i}n_j+2kn_i,\qquad
 w_{i+1,k}-w_{ik}=-\Delta M_i+(i-1-2k)\Delta n_i,
\]
where $\Delta n_i=n_i-n_{i+1}$ and similarly for $M,U$.
Thus the minima lie on the equal-degree intervals meeting
$2k+1,2k+2,2k+3$ within the list. Assign column $k$ to row $2k+2$.
On the even rows the matrix is invertible. Indeed at a strict
degree cut after an even row the columns on the right vanish on
the left, and after an odd row the reverse holds. Each diagonal
block is Vandermonde in distinct $d_i$ up to invertible scalars.

Project successively to equal-$M$ groups in decreasing order,
at each step using the kernel of the previous projections.
Do likewise for equal-$U$ groups in increasing order.
Each projection has one column per even row by the pivots above.
The first projections are $C$-isotropic, and the second are
$CD$-isotropic except for rank one on the lowest-$U$ group when
$N$ is even. Indeed before reduction the pairings for
$\operatorname{diag}(c_it^{-2M_i})$ vanish by
$\sum_i y_i^j/f'(y_i)=0$ for $j<N-1$. Multiplication by
$t^{-2\epsilon}y_i$ gives the second form with entries
$c_id_it^{2U_i}$. Its sole possible nonzero moment, the last
square for even $N$, becomes $t^{2U_N}$ after rescaling since the
last column minimum is $-U_N-\epsilon$.
At a strict $M$ cut after $j$ (even), the scaled valuations
of right columns at $i\le j$ exceed $M_i-M_{j+1}$, by summing
the displayed differences. At a strict $U$ cut after $j$ (odd)
those of left columns at $i>j$ exceed $U_j-U_i$. Thus outside
terms do not affect the indicated leading pairings.

Between the bounding levels of
the first grade the strings have length $2M+1+\epsilon$.
Keep the preimage of the projected head and divide out its
annihilator in the bottom layer. One may split the projections
for this computation since a head map from a longer string to
a shorter one lifts to a module map $F$ whose adjoint has zero
head map. The isometry $\exp(F-F^*)$ gives the corresponding
shear, since the square of $F-F^*$ raises the string filtration.
On $m$ strings of length $a\ge2$ a head of dimension $u$ and form
rank $h$ leaves $h,2(u-h),m-2u+h$ strings of lengths $a,a-1,a-2$,
respectively, by taking ranks of powers. For the second grade
the ambient lengths are $2U+1+\epsilon$. Its head on a group is
$V^{\perp_C}$ for the reverse projection $V$ of $A$, by duality
of opposite filtrations. Its pairing to the bottom is $CD^{-1}$
up to sign, by moving powers of $\lambda_i$ across the form.
The radical thus has dimension $\dim\operatorname{rad}(CD|_V)$.
Substitution gives exactly $p$ and $q$, including the extra long
first string and the shorter last one. For length one the
coisotropic quotient has dimension the form rank. Indeed at
$M=0$ the pure part of $A$ there is Lagrangian and contains the
projection of $A^{\perp_C}$, while at $U=0$ the projection $V$
is $CD$-isotropic. These are precisely the inclusions needed
when the bounding levels coincide. Interchanging grades on an
interval replaces the lattice by its dual and divides the
form by $z$.

\smallskip\noindent\emph{The dimension check.}
Write $Q$ for the sum of the two centralizer dimensions,
$h$ for the number of dual pairs, $h_0$ for those of even degree,
and $m$ for the number of fields. For discriminant order $\delta$,
\[
 \delta=\tfrac12\sum_i(2i-1)s_i+h_0
                  -\begin{cases}m&\text{in }D,\\0&\text{in }B,C,\end{cases}
 \qquad \delta+h=Q .
\]
For the first identity count ordered eigenvalue differences.
Within field $i$ and against earlier fields the contribution is
$(2i-1)s_i-1$, with two extra units per even dual pair from the
first splitting. Opposite pairs contribute $m$ in total. Count the
others with weight $1/2$ and include the contribution of opposite
pairs only in $B,C$. For the second identity in even dimension insert the
centralizer formula. In the second rule the weighted correction
$\sum_i(2i-1)(p_i+q_i-s_i)/2$ is $-(N-1)$, cancelled by
the parity correction relative to $N$ isolated rows.
The coefficient codimension is $(Q+r)/2$. Indeed
$2\sum_{j=1}^r v(2j)=\sum_i i s_i+h-h_0$ by counting even
indices in each field, and the square conditions cost $h_0$,
with $m/2$ subtracted for the Pfaffian in $D$.

The following length formula also detects specialization to a
smaller orbit. For a regular semisimple lift $x$ with this
characteristic let $L$ be the vertex Lie lattice,
$W=L^+=zL^\vee$, $E$ the inverse image of the residue Lie
centralizer of dimension $Q_x$, $T=\ker\ad x$,
$K=T\cap L$ and $U=T^\perp$. Then
\[
 \ell\big((W\cap U)/[x,E]\big)=\delta-Q_x+r-\nu(\det K)
                              \le\delta-Q_x+h ,
\]
where $\det K$ is the Gram determinant. Indeed orthogonal
projection to $T$ sends $W,L$ to $zK^\vee,z(T\cap W)^\vee$
by extension of functionals on primitive sublattices. Hence
$\ell((L\cap U)/[x,L])=\delta-\ell(\pr_T L/K)$ and
$\ell(\pr_T L/K)=\nu(\det K)+\ell(K/(T\cap W))-r$.
Subtract using $[x,L]\cap W=[x,E]$. Here $\ell$ denotes length and $\nu$ denotes $z$-adic order. The lattice $K$ lies in
the integral toral lattice since its eigenvalues are integral
after splitting. The latter has Gram order $r-h$. Indeed in a
tame splitting $z=u^a$ the invariant summands of exponents
$j,a-j$ for $0<j<a$ pair with a factor $z$, and the fixed
space has dimension $h$. Thus $Q_x\le Q$. At equality $K$ is
the full integral toral lattice and $[x,E]=W\cap U$.

\smallskip\noindent\emph{The odd-dimensional case.}
Let $R$ be the longer original length. The added row consists
of a one and a zero. Its plane is a last single quadratic field
or a separate dual pair of degree one. The preceding even-dimensional
construction works also if the two augmented dimensions are odd,
using the resulting quadratic space without prescribing its
discriminant. Removing the plane decreases $\delta+h$ by $R$.
Indeed interaction with the extra coordinate accounts, after
subtracting the short roots of $B$, for one per remaining field,
and a deleted dual pair also lowers $h$ by one. The centralizer
dimension decreases by $R$ by the partition formula. This proves
the two identities above for $B$.

On the last quadratic field take $\tau^2=z$ with eigenvalue
$b\tau$ and form $\operatorname{Tr}(v\bar w)$, where
$\bar\tau=-\tau$. Take $I=O[\tau]$. Choose the involution
$v\mapsto(-1)^{M+1}\bar v$, fixing the outer layer at $-M-1$, and extend by identity elsewhere. It preserves the
lattice and dual. Its negative line has lattice $O\cdot1$
when $M=0$ and $O\tau^{-1}$ when $M=1$, giving exactly the
added line in the appropriate grade. In a dual pair use
eigenvalues $\pm bz$ and reflect in a constant orthogonal line
of its modular lattice. Let $b$ tend to zero, taking the limit
of the subspace $A$ in its Grassmannian. Inclusions, stability
and the reflection persist. The operator now commutes with the
reflection. Split off its negative line, leaving the zero axis.
The half-integral grade has even dimension as required. Ranks
of powers can only drop, also after removing the extra size-one
block. A proper orbit drop would increase $Q_x$, just excluded.

This limit still commutes with coefficient automorphisms up to
packet signs. In the last quadratic field $d_0=b^{-2}$ and
$c_0$ is a constant times $b^{-2}$. Each leading difference in
$f'(y_0)$ involving this field is a constant times $b^{-2}$
to leading order in $b$. Fix the leading square root there once.
Old rows receive from the new field only factors with even
$b$-valuation, so the old comparison signs are constant in $b$.
The limiting subspace is algebraic locally after choosing the
old roots. Indeed its Pl\"ucker coordinates on the even-row
minors are products of row factors and Vandermonde determinants.
More generally any minor on rows $i_1<\cdots<i_a$ before reduction
is the same product with Vandermonde in the $y_{i_j}$. Its
$t$-order depends only on the degrees and its leading coefficient
is a unit after extracting the indicated power of $b$.
Thus the construction and its reductions use only roots of units
on the stated open. In the orthogonal even-dimensional case the
ambient orientation is fixed by $P$. In odd dimension the central
$-1$ corrects any ambient orientation change without moving a lattice.

\smallskip\noindent\emph{Exhaustion of the integral classes.}
The families just constructed realize the stated open. Choose
frames on the graded pieces giving the prescribed Jordan
representatives and a compatible Pfaffian sign. Squaring each root polynomial is
finite since the homogeneous map has zero fibre only at zero.
Neighbouring square edges share one endpoint, with the initial
root one and the terminal root in $D$ equal to $\pm P$ when
present. Hence each component is parametrized finitely by
independent root coefficients, simple edge coefficients and
unrestricted higher coefficients. The dimension check and
Lemma~\ref{lem:local-null-jets} identify its closure with the
irreducible coefficient image for the fixed residue. Over the
stated open this parametrization is locally \'etale onto the
image, by recovering square roots recursively from either nonzero
endpoint.

Over the generic series all geometric classes are Galois
conjugate by Lemma~\ref{lem:reserve-field} below. This part
of the lemma uses only the differential calculation.
After forgetting grade orientations the constructed class
is invariant. Changing an ideal generator by a unit of residue
$a$ multiplies $c_i$ by $a^2$, cancelled in the row of
$(a_{ik})$ up to a centralizing sign. Equal degrees within
an interval have identical $M_i,U_i$, so permutations simply
reindex the formula. Elsewhere equal degrees exchange identical
summands. Changing the first ideal in a dual pair is a torus
translation. The odd-dimensional limit respects the same
choices. This proves generic uniqueness.

For any given series $x$ in this open deform to $x+s y$ in
$e+W$, with all coordinates of $y$ independent. The generic series
is generic at every finite precision, by the highest power of
$s$ in each polynomial test. Thus over algebraically closed
extended constants its unoriented chain is the constructed one up
to the loop centralizer. To specialize this assertion, over the
trait with ring $k[[s]]$ (enlarging $k$ first) the same field factors
lift, with all leading differences units after their prescribed
powers are removed. After inverting $z$ the spectral projections
split the given module into lines over
$k[[s,u_i]][1/u_i]$, $u_i^{s_i}=z$. These are free since the
rings are localizations of factorial rings. Use dual generators
in each pair. In a single field, after removal of the fixed
invariant or anti-invariant power of $u_i$, the form multiplier
is a unit in the invariant power series ring, hence has a square
root. The zero axis has fixed square class by the ambient
determinant. This places both chains in one relative spectral model.

Integral torus units in the identity component fix a reducing
lattice since their Lie algebra is $K$ by the index calculation,
and the action on bounded lattices factors through finite jets
in characteristic zero. Remaining representatives are powers
$(u_i^j,u_i^{-j})$ on a pair and signs on a single field, with
at most a sign on the zero axis. They extend over the trait.
The representative giving generic equality gives equality at
$s=0$ by separatedness of a bounded Grassmannian. This proves
uniqueness up to the loop centralizer before grade orientations,
and discreteness since bounded lattices allow only bounded powers.
The same representatives show that extending algebraically
closed constants did not change the conclusion.

\smallskip\noindent\emph{The signs.}
In both grades orient the orthogonal primitive multiplicity
spaces, those of odd size in $B,D$ and positive even size in $C$.
These orientations determine the finite induction flags once a
reference flag is chosen, since the remaining stabilizer is connected
modulo a central kernel. In $B,D$ the product of the signs is fixed by
the ambient determinant. In $C$ include zero as a label with no sign.

Join two labels when they are the unpaired ends of a complete
interval, including an isolated row. Omit the interval shortened
in $B$. The common minus sign on the summand flips both ends,
counted with multiplicity and ignoring zero. Dual pairs contribute
no relation. The components are consecutive since each label occupies
consecutive rows in its column, overlapping labels are joined and
no other label occurs between the ends of a path. The unpaired
last label in $B$, or zero in $C$ if present, comes last.
Edge flips on a connected graph generate all even changes, and
all changes if the component contains zero. Thus products on
successive prefixes distinguish the remaining choices. Omit the
fixed total product in $B,D$ and stop before zero in $C$.

Each prefix ends at a strict degree drop or the last field.
Hence the spectral summand is intrinsic and a direct summand
of the constructed lattice. The leading coefficient of its
operator determinant is the Newton vertex up to a fixed scalar.
We read the orientation product as a square root in two ways.

In $B,D$ write $B_0$ for the Gram matrix in a lattice basis lifting
the graded frames. Its determinant has order minus the first grade
dimension and fixed leading coefficient. The leading coefficient
of $\operatorname{Pf}(B_0x)$ gives the desired root, since its
sign is the product of determinants on odd strings. A very-even
label only restricts the choices. Passing to $\mathrm{Spin}$ adds
no classes. A transporter of two lifted reductions is a product of
lifted loops and a connected parahoric element. The latter lifts by
split root subgroups and integral torus units, which have square roots.

In $C$ both entries of each prefix row are positive, so no unit
field occurs. Over $w^2=z$ multiply the first grade frame by $w$
to make the symplectic form $\omega$ unimodular. In this frame
$x$ has even diagonal and odd off-diagonal powers of $w$.
The symmetric form $\omega(x\,\cdot,\cdot)$ on a prefix of $m$
fields has determinant order $2m$, exactly its residual nullity
since each grade has $m$ strings. Its first form on the kernel
is therefore a perfect off-diagonal pairing, with determinant
a fixed sign times the square of one cross determinant. On
the nonsingular quotient each size-$a$ primitive determinant
occurs to power $a-1$ by pairing opposite string levels.
Thus the leading determinant recovers precisely the prefix
character after taking a square root.

Finally take roots also at the isolated vertices. The covering
coordinates are independent as above, and the generic fibres
are precisely the simultaneous signs on each unanchored chain
of square roots and the signs on isolated roots. Thus every
intermediate field has normalization the invariants of a subgroup
of this diagonal sign group.
\end{proof}

\Needspace{5\baselineskip}
\begin{proposition}\label{prop:BCD-positive}
In positive marked genus every component in types $B,C,D$ has
a graded finite linear quotient as its homogeneous Stein base.
\end{proposition}
\begin{strategy}
Separate the general linear blocks from the residual vertex.
For $g\ge2$ all polar coefficients are independent. In genus one
intrinsic genericity supplies a mark at which to solve the residue
relations. In both cases adjoining the local roots gives polynomial
coordinates for a finite cover of the base.
\end{strategy}

\begin{proof}
For a labelled simply connected factor translate the centres
to general elements $a$ as in Proposition~\ref{prop:move-flags}.
The roots of $Z_G(a)$ are those in the span of the old graded
roots. Thus the integral walls have full rank modulo the centre
and the residual facets are vertices. At each positive affine
depth $\ad(a+e)$ is invertible outside the centralizer, being a
nonzero scalar plus a commuting nilpotent. Successive conjugation
therefore removes the complementary directions uniquely modulo
centralizer frames, with the removed coordinates free also on
the first layer.

Nonzero opposite clusters give hyperspecial general linear blocks.
Their Jordan rows give single fields of the corresponding degrees
with distinct simple heads and no extra choices. Indeed take the
sum of the maximal orders with eigenvalue as uniformizer. The
centralizer dimension is
$\sum(2i-1)s_i$, the order inequalities cost $\sum i s_i$,
and $\delta=\sum(2i-1)s_i-m$, with split rank $m$. The index,
variation and specialization arguments of
Proposition~\ref{prop:BCD-local} apply verbatim, using independent
integer shifts of ideals. The zero cluster is covered by that
proposition. A transporter on the blocks carrying two reductions
in the simply connected orbit lifts by the same connected
parahoric argument used there.

For the global interpolation, use the frame $dz/z$. At order $j$,
write $x_j$ for the vector of invariant
coefficients of the residual centralizer after subtracting $a$,
and $y_j$ for the global rows. For $j\ge1$ one has
\[
       y_j=Jx_j+F_j(x_1,\ldots,x_{j-1}).
\]
The constant matrix $J$ is invertible, since translation identifies
the formal quotient by the Weyl stabilizer with the completion
of the Weyl quotient at the orbit of $a$. Its entries from a
local degree $e$ to a global degree $d<e$ vanish by homogeneity.
Hence the block from $e\le j$ onto $d\le j$ is surjective.
The imposed conditions and the vertex roots needed for signs
use orders $j<e$. If the first field has degree at least two,
the first two slopes sum to at most one, so $v(d)\le d-1$ for
$d\ge2$. In type $D$ use also the evenness of $v(2r)$ for the
Pfaffian. Linear rows of general linear factors have only their
constant terms fixed. Lists consisting of degree-one fields
have no polar variables and require no sign roots.
The open tests use at most $j=e$, since the first splitting
needs at most one further coefficient.

In genus at least two prescribe the polar coefficients of each
global row independently at every mark, with a free holomorphic
section, by $H^1(K_C^d)=0$. More precisely, use increasing $j$.
The rows with $d\le j$ are already determined by their earlier
polar coefficients and holomorphic sections. Solve these rows
for $x_j$ of degrees $e\le j$ by a fixed right inverse with free
kernel coordinates. The remaining $x_j$ are the prescribed
local polar variables. The equations in $d>j$ assign the new
global polar coefficients. This is a polynomial product
parametrization with polynomial inverse, also with all the
local roots adjoined. At any selected mark, to prescribe even
the $e=j$ entries solve first for $d<j$ and use the free
holomorphic sections in degree $j$ for the new values.
At an ordinary point their values are independent as well,
since a change in degree $d$ first affects order $d$ and then
only compensations of higher degree.

In genus one take a nonzero holomorphic differential and its
local primitives. For each row $d$ there is one relation, the
sum of the order $d-1$ coefficients being zero, and one free
additive constant. We describe a mark where all these relations
can be solved without disturbing the local conditions.
For $r\ge3$ in $B,C$ or $r\ge4$ in $D$, the determinant on an
isotropic two-plane is the primitive parabolic character
$e_1+e_2$. Some mark has no invariant isotropic two-plane of
determinant one for its semisimple part, by intrinsic genericity.
Thus nonselfdual reciprocal pairs have multiplicity one and
both selfdual spaces have Witt index at most one. A two-dimensional
orthogonal space contributes a movable torus. Hence after
translation there is a freely movable nonzero squared eigenvalue
$T$, and the residual semisimple part is absent in $D$, of rank
at most one in $B$, and of rank at most two in $C$.
The last rank-two possibility consists of opposite symplectic
planes in $C_2$. In $C_2=B_2$ itself some mark has a
nonselfdual pair: otherwise a mixed sign mark lets one choose
the isotropic line signs to give product one, and for only
scalar marks the two-plane determinant gives the contradiction.
Even a repeated nonselfdual pair leaves rank at most one and
has a free centre with nonzero quadratic derivative.

At order $j$ use the preceding recursion at all other marks and
prescribe at the chosen mark also the rows $d=j+1$ by residues.
Through $j=2$ there is at most the degree-two equation. The free
central derivative solves it without affecting the first holomorphic
tests on rank-one clusters. In the residual $C_2$ case write its
squared polynomial $Y^2-c_1Y+c_2$. At $j=3,4$ use the free
entries for $T,c_1$ to solve degrees two and four. The two rows
are $(1,1),(S-T,S)$, where $S$ is the sum of the nonzero squared
values, and their determinant is $T$. These equations impose no further
conditions on $c_2$ through order four. All later entries are free tails and the full
Jacobian solves the required rows. This gives the same polynomial
product. At any other mark the free constants let us impose
the first holomorphic tests as above. Each open test is therefore
nonempty, hence they hold simultaneously.

By Riemann--Roch and the local costs $(q_p+r)/2$ the closed
irreducible image has dimension $b$ in \eqref{eq:charge-dim}.
Translation preserves these costs by the invertible jet change.
Thus every actual component fills this image by
Proposition~\ref{prop:stein-product}.

In both genera the triangular variation of holomorphic terms
makes ordinary evaluation a split projection.
Thus there is full arithmetic Weyl group and ordinary intersections
with the discriminant are transverse and in its smooth part as
in Appendix~\ref{sec:degree-test-round}. Each root orbit occurs.
Indeed its product of roots has degree the orbit size times
$2g-2+\#D$ as a differential with logarithmic poles in the
marking $D$. Each marked root order is at most one by the local
lists, including the opposite contacts of order $2/s$ when
$s$ is even. In genus one each orbit has a root of order zero
at the solving mark, since the translating element is nonzero
and each orbit spans. Geometric monodromy is therefore full.
By Proposition~\ref{prop:exceptional-component-field} the Stein
field lies in the simultaneous sign extension. Its normalization
is therefore a diagonal quotient. Return to the homogeneous
grading by Proposition~\ref{prop:finite-graded-descent}.
\end{proof}

\subsection{One freely varying regular residue}\label{sec:free-reserve}

To identify the finite quotient without computing the global Picard
group, we prove that the finite Stein map is unramified over a
smooth component of an incidence variety.

Use Section~\ref{sec:uniform-local-global-link} at fixed residue $e$.
Over $O=\C[[z]]$ set $W=L^+=zL^\vee$, $S=(e+W)/z^NW$,
$S_1=(e+W)/zW$, with $N$ sufficiently large. Call $S_1$ the
first layer. Let $V$ normalize the closed coefficient image modulo
$z^N$ in the relative algebraic closure of its field in $\C(S)$.
Write $J$ for the identity component of the parahoric frame group
fixing $e$, acting through finite jets. Its Lie lattice is
$E=\{a\in L:\bar a\in\mathfrak h^e\}$. A reductive factor of $J$
is the connected centralizer of a triple for $e$ in $H$.

\begin{lemma}\label{lem:reserve-local}
Every $J$-invariant polynomial on $S_1$ descends to $V$.
If $V$ is a graded finite linear quotient, then $V$ is smooth.
Off the inverse image of a proper closed $J$-stable $B\subset S_1$
the raw coefficient map has rank $\dim V$, so $S\to V$ is submersive
when $V$ is smooth.
Suppose either that the local grading has period one or two, or
that the effective connected action on $S_1$ has no nontrivial
characters. For each divisorial component $F$ of $B$ there is a
regular function on $V$ whose pullback is a polynomial on $S_1$
vanishing to order one at $F$.
\end{lemma}

\begin{proof}
For the smoothness assertion assume $V$ is a graded finite linear
quotient. Rotation in the tame frame contracts $S$ to $e$ and
preserves the coefficient field and its relative algebraic
closure. For a fibre component $F$, close the translates
$(t,t\cdot x)$, $t\ne0$, $x\in F$, in $\A^1\times S$. The closure meets $t=0$ at
$(0,e)$, so its special fibre has dimension at least $\dim F$
and lies in the null fibre by equivariance. Thus
Lemma~\ref{lem:local-null-jets} bounds every fibre by the
expected dimension.

Divide out the pseudoreflections as in
Proposition~\ref{prop:finite-graded-descent}. This gives a
finite cover $W\to V$ with $W$ smooth, \'etale over $V_{\rm reg}$.
The inverse image of $V_{\rm reg}$ in $S$ is simply connected,
since its complement has codimension at least two by the fibre
bound. Hence the map there lifts to $W$. The graph is a component
of the finite \'etale pullback, hence algebraic. Thus
$\C(W)\subset\C(S)$, so $\C(W)=\C(V)$ by relative algebraic
closure. Normality gives $W=V$.

Write $c=(q+r)/2$, $l=(n-r)/2$ and let $\chi$ denote the invariant
map. In the wedge identity of Lemma~\ref{lem:local-null-jets},
$\beta_x$ on $L$ has rank $h-q$ modulo $z$. Its $l$ skew elementary
divisors at a generically regular $x$ therefore have at least
$l-(h-q)/2$ positive orders. The minimal order $c$ of the maximal
minors of $d\chi_x$ on $W$ is attained exactly when those positive
orders are all one. It is attained generically by the dimension
formula of that lemma and generic rank in characteristic zero,
since $N>c$. This depends only on $S_1$ since changing $x$ by
$zW$ changes $\beta_x$ by a multiple of $z^2$ on $L$. Use the
locus of failure as $B$. Off $B$, reduction modulo $z^N$ has rank
$rN-c=\dim V$. Moreover
\[
              \ker(d\chi_x|_W)=[x,E].
\]
Indeed over the field the kernel is the orthogonal complement of
$\ker\ad x$, by the independent gradients. The elementary divisors
show that $[x,L]$ contains $z$ times the annihilator of this kernel
of $\ad x$ in $L^\vee$, and $[x,L]\cap W=[x,E]$.
Modulo $z^N$ the differential kernel is contained in
$[x,E]+z^{N-c}W$ by the elementary divisors of $d\chi_x$.

Every $J$-invariant polynomial on $S_1$ therefore belongs to
$\C(V)$. Its differential kills this generic kernel and $\C(V)$
is relatively algebraically closed in $\C(S)$. The conclusion of
Section~\ref{sec:uniform-local-global-link} gives regularity.
Even without the null-fibre bound, when $V$ is already known
to be smooth, smooth descent gives regularity on the image off
$B$. Indeed the two pullbacks on the fibre product agree there
by density and smoothness.

The prime equation $f$ of $F$ is a semi-invariant by connectedness
and factoriality. If invariant, use $f$. Otherwise in periods one
and two choose compact conjugation $\sigma$ commuting with the grading
and adapted to the triple $(e,h_0,f_0)$. Indeed its compact
$\mathrm{SU}_2$ and the grading automorphism generate a compact
subgroup in the semidirect product and lie in a maximal compact
subgroup. Compose $\sigma$ with conjugation by the image of
$\left(\begin{smallmatrix}0&1\\-1&0\end{smallmatrix}\right)$
in this $\mathrm{SU}_2$. The resulting $\tau$ fixes the triple
and preserves each graded piece since the grading eigenvalues
are real. Applied coefficientwise it preserves $S_1$ and $J$.
It restricts on the triple centralizer to compact conjugation,
and all characters are trivial on the unipotent radical.
Consequently $f^\dagger(x)=\overline{f(\tau x)}$ has inverse
character, by checking on the compact subgroup. These primes
are nonassociate since the connected group has no character of
order two. Use $ff^\dagger$.
\end{proof}

A convenient way to keep track of the classes is to change
coordinates on the invariant series. In a cyclic frame $z=u^m$,
write a first layer as
\[
 X(x)=e+\sum_{i=1}^m u^i x_i,\qquad x_i\in\fg_{i\bmod m},
\]
where the subscript denotes the grading. Full lifts are obtained
by replacing the $n$ coordinates $x$ by series $x(z)$.

\begin{lemma}\label{lem:reserve-field}
For $p=\chi(X)$ one can choose $r$ rational functions
$y=T(z,p)$ integral after substitution, with algebraically
independent reductions $H=y\bmod z$ on $S_1$. Use any such
choice where the initial denominators do not vanish. Put
\[
 P=\text{relative algebraic closure of }\C(H)\text{ in }\C(S_1).
\]
For general $H$ and arbitrary tails of $y$, the $J$-classes
of lifts are indexed by the points over $H$ in the normalization
in $P$. Each class determines $p$. For fixed $p$ take only the
classes giving that series.

Let $K_N$ be the field of the raw coefficient image at sufficiently
large precision. Then $\C(V)=K_N P$ inside $\C(S)$.
Over the generic $p$ with independent tails, truncation identifies
the $J$-classes with the geometric points of $V$ above the raw
image. Galois acts transitively, also after passage to full frames.

Thus for the quotient hypothesis of Lemma~\ref{lem:reserve-local}
it suffices to have a finite Galois extension of $K_N$ with graded
polynomial normalization and linear deck action over which the
$J$-classes split after adjoining the same independent tails.
\end{lemma}
\begin{proof}
Restrict the $z$-adic valuation of $\C(x)(z)$ to
$K=\C(z,\chi(X(x)))$. Over $\C(u)$ the change from $x$ to
$X(x)$ is affine invertible. Thus the extension over $K$ has
transcendence degree $n-r$. The residue extension
$\C(x)/\kappa(K)$ has transcendence degree at most $n-r$.
Indeed lift residue-independent elements and reduce a proposed
relation after scaling a coefficient of least valuation to one.
Hence $\kappa(K)$ contains $r$ independent elements. Lift these
to $T_j\in K$.

Cancel powers of $z$ in each numerator and denominator after
substitution. Replacing $x$ by $x(z)$ leaves the initial
denominators and $H$ evaluated at $x(0)$. Thus all lifts of
the same tested $p$ lie in the chosen open. Independence gives
a unit maximal minor of $d_x y$ generically, so by the chain rule
and the minor calculation of Lemma~\ref{lem:reserve-local}
(which used no quotient hypothesis),
\[
        \operatorname{ord}_z\det(\partial T/\partial p)
                   =-c,\qquad c=(q+r)/2
\]
generically. The order can only increase on this open.
Over general $H$ the map to $H$ is smooth. The chain rule
and the lower bound $c$ for the minors of $d_x p$ now force
equality in both bounds throughout that fibre. Consequently
the frame tangent $[X,E]\bmod zW$ has dimension $n-r$ by
Lemma~\ref{lem:reserve-local}, hence equals $\ker dH$.
Every $J$-orbit is open, so each component is one orbit.

Over generic $H$ these components correspond to embeddings
of $P$ by separability. The description holds over an open
set of values. Indeed the normalization in $P$ is finite
\'etale there after shrinking, and the omitted points and
pairs in the same fibre of the lifted map lying in distinct
orbits are constructible and miss the generic value.
Surjectivity of $dH$ lifts each orbit to every tail of $y$.
Two such lifts agreeing through order $j-1$ in $x(z)$ differ
at order $j>0$ by an element of $\ker dH$, removable by a
frame in $\exp(z^j E)$. Iteration converges.

Take $N>2c$ large enough to read the reductions and initial
denominators. Then $K_N P\subset\C(V)$ by algebraicity.
The integral closure of $\C[H]$ in $P$ pulls back regularly
to both $S_1$ and $V$ on the denominator open by normality.
Every geometric point of the generic fibre of $V$ over
$K_N$ comes from a Lie jet by dominance. On the smooth
geometric generic fibre of the raw map, the rank $rN-c$ gives
$z^c O^r\subset d\chi(W)$ by elementary divisors. Thus we may
prescribe every tail of $p$. An error of order $a\ge N$ is
corrected in $z^{a-c}W$, leaving an error of order at least
$2(a-c)>a$. The straight line of correction preserves the
first layer and the truncated coefficients, hence the point
of $V$ by finiteness. Conversely $J$ preserves that point by
connectedness. Two embeddings agreeing on $P$ therefore give
lifts of the same prescribed $p$, hence of the same $y$, in
one $J$-class. This proves the field equality and the bijection.
Independent tails preserve Galois transitivity. A splitting
field as in the statement thus contains $\C(V)$ already before
adjoining tails by pure transcendence. Take invariants of the
corresponding subgroup on the polynomial normalization.
\end{proof}

We give the two global ingredients separately. Use a labelled
semisimple factor in any genus, with a mark $p_0$ of Iwahori
level whose whole toral residue varies freely. We call $p_0$ the
regular reserve and use the open
where this residue is regular semisimple and fix all other central
translations. We allow finite equivariant covers of the exact
graded orbits, extended by finite normalization.
Proposition~\ref{prop:stein-product} applies with these
markings and after restriction of the parameters. In particular
every component of every Stein fibre meets the smooth exact locus.

\begin{lemma}\label{lem:translated-incidence}
At every mark let $V_p$ be a smooth finite model over the closed
local coefficient image at common determining precision, of the
dimension in Lemma~\ref{lem:local-null-jets}. Suppose the actual
fixed-residue Lie jets lift regularly to $V_p$, invariant under
the frames preserving the chosen markings. The image of the
marked Stein base in the incidence equating the model jets with
the jets of global coefficients is a whole smooth component,
both at each fixed regular residue at $p_0$ and in the varying
family.
\end{lemma}
\begin{proof}
The model functions descend on the exact marked locus and extend
by integrality over the coefficients on the normal moduli space.
For a fixed regular value at $p_0$ let $U$ be the space of global
coefficient sections, $T$ the product of their local jet spaces,
and $\Phi:\prod V_p\to T$ the finite local maps. At $p_0$ only
the invariant constant terms are prescribed. Writing $\rho:U\to T$ for evaluation, the incidence
$\rho(u)=\Phi(v)$ has expected dimension $b$, since the local costs
are $(q_p+r)/2$ and Riemann--Roch gives
$\dim U=(g-1)n+\#D\,(n+r)/2$. The relevant $H^1$ vanish by
degree, with at least three marks on a nonempty stable sphere.
The map from the Stein base is finite over its closed image.

At each image point choose an exact object with Higgs field $A$.
A functional killing the incidence differential is represented
by principal parts $\eta_i$ of meromorphic sections of
$K_C K_C(D)^{-d_i}$, by the residue description of Serre duality
applied to evaluation on jets. Annihilation of $d\Phi$ implies
annihilation of the invariant differentials on all local
fixed-residue Lie variations $W_p$, because their maps lift to
$V_p$. Thus $\sum_i\eta_i\nabla p_i(A)$ is a global gauge
section since in the logarithmic frame the residue annihilator of
$W_p$ is $L_p$. It commutes with $A$, hence vanishes by stability.
The gradients are independent over the function field since
$A$ is regular semisimple at $p_0$. All the principal parts
therefore vanish. This proves surjectivity and smoothness of
the incidence at every image point. The closed irreducible
image of dimension $b$ is a whole smooth component. The argument
also gives smoothness with the parameter varying, of dimension
$b+r$. Denote this image by $Y$.
\end{proof}

\begin{lemma}\label{lem:reserve-open}
In the family with the full toral variation at $p_0$, evaluation on
the exact locus to the framed first layer at any other mark, or to
the ordinary Higgs value at an unmarked point, is smooth outside
a set of codimension at least two. On the sphere the evaluation is smooth
everywhere. The generic object has regular Higgs value at every
ordinary point, and each other first-layer projection is dominant.
\end{lemma}
\begin{proof}
An ordinary point can be viewed as an artificial mark of zero
residue, its first layer being the ordinary Higgs value. At the
point $p$ being tested fix the residual representative.
The local deformation complex there is
$E\xrightarrow{[A,-]} W\,dz/z$ by the orbit tangent isomorphism
$\mathfrak h/\mathfrak h^e\simeq[\mathfrak h,e]$. Fixing the
first layer replaces $W$ by $zW$, with a sufficiently deep
congruence gauge lattice for the frame. At $p_0$ the Higgs term
is $L_0\,dz/z$ since the entire torus varies. The relative
obstruction lies in second hypercohomology. Lifting transition
functions and local fields across a square-zero extension gives
the triple-overlap and double-overlap errors of this complex.
By Serre duality the dual space consists of commuting meromorphic
sections $h$ with
\[
 h\in z^{-1}L_p,\qquad h\in W_0,\qquad h\in L_j\quad(j\ne p,p_0),
\]
regular elsewhere. At $p_0$ conjugate the field to the Cartan by
successively dividing root entries by their unit eigenvalues.
A commuting element of $W_0$ then belongs to $z\ft[[z]]$, so
$h\in zL_0$ in the original frame. On the sphere multiplication by
a function of divisor
$p-p_0$ gives a global infinitesimal automorphism, hence zero.

In positive genus, if $h\ne0$, order its Cartan coordinates on
a connected normalized cameral cover $\pi$. Each nonzero
coordinate has divisor at least $\pi^*(p_0-p)$ by applying
integrality of $\ad h$ in gauge lattices to the root values.
Equality follows by degree.
Thus the ordered section is $fv$ with $v$ constant. The line
$\C v$ is monodromy invariant. Its character is trivial on inertia
since the order of $f$ is everywhere divisible by the ramification
index.
On the resulting unramified cyclic cover, $h/f$ is a regular
gauge section in the fixed nonzero semisimple orbit of $v$,
also at each tame disc since that orbit is closed. Frames taking
$v$ to it give a reduction to the proper Levi $M=Z_G(v)$.
Its centralizer descends, giving a reduction to $N_G(M)$ with
unramified finite quotient. In particular the order of $p-p_0$
in the Jacobian divides the exponent of the Weyl group, by
taking that power of $f$. Only finitely many $p$ can occur.

Such reductions have codimension at least
$(2g-1)(n-\dim M)\ge2$. Indeed at the generic point of any
exceptional locus spread out the reduction after finite extension,
fixing its finite quotient and local types. Its infinitesimal
automorphisms inject into those of the original object. Its
fixed-residue dimension is given by twice \eqref{eq:charge-dim}
with $M$ in place of $G$. For clarity, its gauge sheaf has
degree $-\sum_j(\dim M-\dim H_{M,j})/2$ by the paired
nonzero weights, the finite determinant twist having degree zero.
The Higgs sheaf is the Serre dual with orbit tangents added.
The complex is self-dual by the same orbit tangent isomorphism,
so the dimension follows by Riemann--Roch. At each mark
$0\le q_{G,j}-q_{M,j}\le n-\dim M$ since the smaller residual
centralizer Lie algebra is the intersection with $\Lie M$
in a compatible tame frame. There is equality of the two
$q$'s at $p_0$. Allowing the torus adds $r$ parameters for $G$
and at most $r$ for $M$. This proves the bound, including the
finitely many possible ordinary exceptions.

Thus the relative obstructions vanish in codimension one,
giving smooth evaluation. Its nonempty open image in the affine
first layer proves dominance at the marks. A nonregular
ordinary value costs at least three dimensions in the Lie algebra
since the centralizer dimension is at least $r+2$ and the semisimple
parameter dimension at most $r-1$. Smooth evaluation and variation
of the ordinary point therefore cost at least two dimensions,
with the finitely many possible exceptions handled above.
\end{proof}

\begin{proposition}\label{prop:reserve-incidence}
On a labelled semisimple factor in any genus suppose one mark $p_0$
has Iwahori level with freely variable toral Higgs residue. At the
other marks one may first translate the centres as in
Proposition~\ref{prop:move-flags}. In each residual factor assume
that the local model $V$ of Lemma~\ref{lem:reserve-local} is smooth
(it suffices that it be a graded finite linear quotient) and that
the character or period condition of that lemma holds. Then the
homogeneous Stein base is a graded finite linear quotient. The same
conclusion holds with finite
equivariant coverings of the exact graded nilpotent orbits, extended
by finite normalization.
\end{proposition}

\begin{proof}
Use at each other mark the homogeneous orbit cover with stabilizer
$Z_H(e)^\circ$, and take a connected component. This covers all the
specified finite markings, since the connected stabilizer acts
trivially on a finite set. Likewise $J$ acts trivially on the
relative algebraic closure, so the local functions on $V$ are
invariant under the marked frame changes.

The local coordinate argument of Proposition~\ref{prop:BCD-positive}
works in any type. At each positive depth $\ad(a+e)$ is invertible
off $\Lie Z_G(a)$, leaving these omitted directions free even
on first layers. Translation identifies coefficient completions by
the Weyl stabilizer of $a$, so the lemmas apply after translation.

At $p_0$ use the raw chart prescribing only constant
invariants. At every other mark take $V$ from
Lemma~\ref{lem:reserve-local}. By Lemma~\ref{lem:translated-incidence}
the resulting incidence component $Y$ is smooth.
Consider a prime divisor of the marked Stein base over $Y$,
and above it a divisor of the Higgs space dominating it, which
exists by proper surjectivity. Work at its general point on
a smooth exact local frame chart. By Lemma~\ref{lem:reserve-open}
all ordinary values are regular there.

If a first layer lies in $B$ of Lemma~\ref{lem:reserve-local},
smooth evaluation at the generic divisor point puts it at a
general point of a divisorial component. The function given by
the lemma restricts rationally to $Y$, since at its generic point
the first layer avoids $B$ by Lemma~\ref{lem:reserve-open}. Its
pullback agrees identically with the first-layer polynomial, hence
has order one on this divisor.
Since $Y$ is smooth and the Stein map finite, its ramification
index on this branch divides that order by multiplicativity of
valuations. Otherwise the map to $Y$ is
submersive there. Indeed a tangent vector of the incidence
lifts locally at the marks by Lemma~\ref{lem:reserve-local}, since the raw
differential has full rank on $V_p$. Lifting the finite jets
suffices for the whole local series since
$d\chi(W)\supset z^c O^r$ and $N>c$ in the local notation.
At $p_0$ the regular toral differential supplies every prescribed
variation. At ordinary points regularity gives local lifts by
the wedge identity. Globally
the degree-one hypercohomology of the deformation complex
surjects onto sections of its cokernel sheaf since the kernel
has no $H^2$ on the curve. The chosen local lifts give such a
section. Away from the marks the invariant differential identifies
the cokernel with the coefficient sheaf, so they agree on all
overlaps. This proves the asserted submersion, including the
toral parameter by its regular evaluation. Again the index is one.

Hence the finite Stein map to $Y$ is \'etale by purity
\cite[Tag 0BMB]{Stacks}. The actual varying Stein base is
smooth. The product of Proposition~\ref{prop:move-flags}
implies smoothness of the marked homogeneous base. Forget the
finite markings by the component stabilizer, using invariants
of the finite normal extensions as in that proposition. Graded
linearization and Proposition~\ref{prop:finite-graded-descent}
give the assertion.
\end{proof}

\Needspace{5\baselineskip}
\begin{proposition}\label{prop:D-sphere}\label{prop:BC-regular}
For $B,C,D$ with a regular prescribed class the homogeneous
Stein base is a graded finite linear quotient, also with finite
equivariant residue markings away from that class. For $D_r$,
$r\ge4$, intrinsic genericity supplies such a mark.
\end{proposition}
\begin{proof}
In $D_r$ every root is conjugate to the primitive parabolic
character $e_1+e_2$. If every semisimple part killed a root,
intrinsic genericity would fail. In general a regular class
has centralizer dimension $r$.
Thus the graded nilpotent is regular in its reductive quotient. Refine to a Borel with
zero toral orbit. The full Springer fibre has dimension zero
and the regular orbit has a unique such flag. Indeed a regular
nilpotent generates one Jordan chain in the symplectic and
odd orthogonal factors, and the even orthogonal case has
partition $(2l-1,1)$ in dimension $2l$. Here the successive
images of the chain give the unique isotropic flag of dimensions
one through $l-1$, which already determines a Borel. The general
linear factors use the ordinary single chain. Hence the base
is unchanged by Proposition~\ref{prop:move-flags}.

At the other marks general central translations leave ordinary
general linear blocks and a vertex of period at most two on the
zero cluster, as in Proposition~\ref{prop:BCD-positive}.
General linear blocks have connected frame stabilizers
and affine coefficient charts. On the zero cluster Proposition~\ref{prop:BCD-local}
splits the classes for connected frames by the diagonal sign cover
of the vertex roots. Indeed the primitive orientations distinguish
the components of the isometry groups of the multiplicity spaces,
and a central isogeny maps the connected stabilizer onto the
connected stabilizer. Thus Lemma~\ref{lem:reserve-field} and
Proposition~\ref{prop:reserve-incidence} apply.
\end{proof}

\section{Orthogonal and symplectic groups on the sphere}\label{sec:bc-sphere-all}
By Propositions~\ref{prop:BCD-positive} and~\ref{prop:D-sphere}, among the
classical groups it remains to treat types $B,C$ on the sphere when no
prescribed class is regular.
We start with rank two, then use the mark provided by the
determinant test on isotropic two-planes. In the remaining
configurations we reduce the rank and track the finite choices
attached to signs.

\subsection{The two sign planes in rank two}\label{sec:ranktwo-c}
Two six-point prescriptions for $\Sp_4=\operatorname{Spin}_5$
need the quadratic reflection of the higher-rank argument.

\begin{proposition}\label{prop:sp4}
For $\Sp_4$ on the sphere the homogeneous base of each labelled
component is a graded finite linear quotient for any distinct
marks. If $b\ge3$, this base is a graded affine space. In the two
exceptional six-point cases below the central changes of lifts
stabilizing the component act trivially on this space.
\end{proposition}
\begin{proof}
Use Proposition~\ref{prop:two-residual} for $b\le2$ and assume $b\ge3$.
Absorb singleton central marks into another mark by multiplying its
label by their product. On the compact side this tensors with the
central character with these prescribed values, so the adjoint field
and the grading are unchanged. Let $m$ be the number of marks left.
Refine a regular nilpotent by its unique Borel and a scalar sign
block of partition $(2,2)$ by its Lagrangian kernel. For the latter
flag $N^2=0$ and $\im N=\ker N$, and the incidence over that plane
consists of the symmetric maps from its dual. Both refinements have
degree one in Proposition~\ref{prop:move-flags}.

An ordinary pair means a pair of reciprocal eigenvalues different
from $\pm1$. Listing the symplectic partitions of two and four and
the partitions of ordinary multiplicity at most two gives the
following table. We give the translated equations for
$Y^2+uY+v$, where $Y$ is the squared eigenvalue in the frame
$dz/z$. Put $\Delta=u^2-4v$. Write $w=O(z^l)$ for divisibility
by $z^l$, and $s,s'$ for distinct nonzero squared residue values.
\[
\begin{array}{c|l|l}
 &\text{refined data}&\text{equations}\\ \hline
 R&\text{two simple ordinary pairs}& u(0)=-s-s',\ v(0)=ss'\\
 A&\text{one sign plane and one simple pair}&u(0)=-s,\ v=O(z^2)\\
 Q&\text{a repeated scalar ordinary pair}&u(0)=-2s,\ \Delta=O(z^2)\\
 P&\text{opposite scalar sign planes}&u(0)=0,\ \Delta=O(z^3)\\
 T&\text{a transvection times a sign}&u(0)=0,\ v=O(z^3)
\end{array}
\]
At $Q$ the two eigenvalues in one ordinary block agree to order
zero. At $P$ the two one-letter grades give a doubled initial root,
and at $T$ the field degrees are $2,1,1$. Thus the table, including
a unique local orbit when the displayed orders are exact with
general initial coefficients, follows from
Proposition~\ref{prop:BCD-local} and separation of the nonzero
clusters. In particular at $P$ one must test the cubic term of
$\Delta$ and the linear term of $u$.

Denote the counts by $r,a,q,p,t$ in table order. By
\eqref{eq:charge-dim}, $b=2m+2r+a+q-10$, so $m\ge4$.
Since $u,v$ are sections of $\mathcal O(2m-4),\mathcal O(4m-8)$,
the free line for $u$ has degree $m-4$ and the free line for $v$
after fixing $u$ has degree
\[
 e=4m-8-r-2a-2q-3p-3t=m+2r+a+q-8=b-m+2 .
\]
For $e\ge-1$ interpolate $v$ linearly in the prescribed Taylor
values. This gives an affine $b$-space, the actual image by properness
and dimension. For $e\ge0$ the first free coefficients at any mark
are general and ordinary evaluation is a split projection.
Thus the ordinary zeros of $v,\Delta$ are simple and disjoint,
numbering respectively
\[
             e+r+p+2q,\qquad e+r+2a+t .
\]
The double cover of squared eigenvalues is connected by an
ordinary zero of $\Delta$, or if the second count vanishes by a
cubic zero at $P$ (otherwise $b<3$). One ordinary zero of $v$
therefore supplies both coordinate coroots by transport.

If the first count is zero then $e=r=p=q=0$ and $t>0$. The ordinary
interchanges of squared roots together with the single sign change
at a $T$ generate the signed permutation group. The two transported
interchange coroots generate the even-sum lattice. The remaining
parity is killed at $T$ by $-I$, which preserves the local lattice.
Indeed one eigenpair there is a ramified quadratic field, the
other a split pair. On the ramified norm-one torus
$w\mapsto w/\bar w$ identifies the modification class modulo
the neutral subgroup with $\operatorname{ord}(w)\bmod 2$ in the
quadratic field. A uniformizer negated by the involution gives
$-1$, whereas $-1$ on a split pair is a unit of the connected
model. Thus this is a coordinate class modulo the inertia
differences. Appendix~\ref{sec:degree-test-round} now gives
connectedness in both cases.

\paragraph{The last interpolation.}
If every mark is $P$ or $T$, a $P$ allows either sign in the
line test, while with only $T$ the isotropic plane determinant
is always one. Hence $e<0$ and $b\ge3$ force $m=6$, $e=-1$,
$r=0$ and $a+q=1$. With one $A$, the line test excludes every
$P$. With one $Q$, the isotropic plane test forces $p$ odd,
since at $Q$ we may select reciprocal ordinary eigenvalues from
perpendicular lines.

For $p=1,3$ put $Q$ at infinity. Let $G_P,G_T$ be the monic
products on the two finite subsets, and $F=G_PG_T$. Write
\[
 u=FU,\qquad \Delta=F^2G_P V,\qquad
 4v=F^2G_T W,\qquad G_T W=U^2-G_P V .
\]
Vary the cubic $U$ before normalizing its leading coefficient.
Its values at the $5-p$ points of type $T$ are independent.
Thus $V$, interpolating $U^2/G_P$ there, is a general polynomial
of degree $4-p$. The polynomial $W$ has degree $p+1$ and
generically avoids zero at the marks. Indeed at a $T$ take
the values of $U$ zero except at one other $T$, so $V$ has a
simple zero at the point tested. At $P$ we have $W=U^2/G_T$,
and at $Q$ the degree of $V$ gives order exactly two for
$\Delta$.

At any ordinary $x$ the quadric $G_T(x)W(x)$ in $U$ has rank
at least three. For four interpolation points $V(x)$ has rank
four by Lagrange interpolation. For two, $U(x)$ is an independent
third value. Hence $W(x)=U(x)=0$ costs two conditions, excluding
a common zero of $V,W$ for general $U$ as $x$ varies. The singular
loci of the quadrics cost at least three. Generic smoothness
on the remaining incidence gives simple zeros of $W$. Scaling
$U$ gives any prescribed nonzero leading coefficient. Thus the
marked tests hold and the ordinary sign crossing and interchange
at $P$ give both coroots. All cases treated so far give a smooth
translated base and hence a graded affine space.

\paragraph{Five equal prescriptions.}
With one $A$ and five $T$ we have $v=0$ identically, and with
one $Q$ and five $P$ we have $\Delta=0$ identically, by degree.
We use the quadratic reflection in the proof of
Theorem~\ref{thm:bccomplete}. Its calculation from the selected
columns onwards is independent of the initial rank. We verify
the hypotheses here and give the rank-one conclusion separately.
As in Lemma~\ref{lem:bc-trans}, choose finite-order compact labels
in the same facets and stability chambers. Absorb any central
product defect into the label at the distinguished mark.

For $A+5T$ select the unique sign at each mark. Their product
is $-1$ by the line test. The first columns have heights
$2,3,3,3,3,3$, so $\delta=4\cdot4-17=-1$. At $A$ the reflected
orthogonal system has a single axis and one ordinary pair.
Each $T$ gives two equal signs and one opposite sign. Twisting by
the determinant gives $\mathrm{SO}_3$ with five involutions and
a regular ordinary pair at $A$. The pair precludes a line relation.
No nonidentity central twist preserves the original classes.

For $Q+5P$ pass first to $\mathrm{SO}_5$ on the primitive
two-forms. At $Q$ the spectrum is $1,1,1,\gamma^2,\gamma^{-2}$
for the ordinary parameter $\gamma$. Here $\gamma^2\ne\pm1$,
since $\gamma^2=-1$ would give a determinant-one plane selection
using opposite signs at each $P$. Each $P$ gives a positive
axis and a negative four-space. The only isotropic sign at $P$
is negative, so the line test holds, and a maximal isotropic
plane at $Q$ must use one ordinary eigenvalue. Select $+$ at
$Q$ and $-$ elsewhere. Now $\delta=4\cdot5-(3+5\cdot4)=-3$.
The five ranks off $Q$ after dividing by their selectors sum
to five, and the product has no fixed vector. Thus the rank
inequality is saturated. The reflected $\Sp_2$ has one regular
ordinary pair and five single size-two blocks up to sign, again
without any line relation.

In both cases the full class-closure reflection and the dimension
calculation in that proof identify whole components, of dimension
$6$ on each side. In the second case every negative selector
has height four, so the locus losing any axis has codimension
at least $4-2=2$. The spin calculation there identifies the
axis choices with the five primitive generators of the reflected
nilpotents, also under the compact correspondence. Simultaneous
reversal interchanges the two spin product defects and becomes
the scalar $-1$ on the reflected system. Thus the prescribed
defect gives exactly the vector choices modulo simultaneous
reversal. The lift at $Q$ is fixed, and the remaining central
changes act by even sign changes on these vectors. These
identifications on the general locus determine the finite
normal extensions.

Both rank-one bases can now be read from the same quadratic
differential. In the first case lift to $\SL_2$, fixing the lift at
$A$. Involutions lift to the traceless class, with product-one
sign changes at these five marks. Squaring excludes any line
relation upstairs. In the second case $\Sp_2=\SL_2$ already,
and the two generators mark the components of the regular
nilpotent stabilizer $\{\pm1\}$ times a unipotent group.

At the homogeneous value the image fills
$H^0(K_{\PP^1}(D)^2(-D))\simeq\A^3$ by properness and $b=3$.
The general quadratic differential has six simple marked zeros
in logarithmic frames and two simple ordinary zeros. At a scalar
sign use a hyperspecial frame, shifting by an adjoint cocharacter
if necessary. The determinant has order one, so a cyclic vector
and its image give the unique integral model, rescaling by the
square root of a unit to fix the frame determinant. The reduction
forces the Iwahori flag, and $-I$ exchanges the generators of a
marked nilpotent. Thus the local orbit sets are singletons.
Ordinary branching excludes a rational eigenline, leaving only
scalar automorphisms, so the markings modulo simultaneous
reversal are \'etale here. Either ordinary crossing supplies the
primitive coroot. Appendix~\ref{sec:degree-test-round} gives
connectedness, hence the finite Stein map to $\A^3$ is an
isomorphism. Stabilizing signs fix its coefficients.
Now apply Lemma~\ref{lem:bc-trans} with the spin identification.
\end{proof}

\subsection{The remaining signs in types \texorpdfstring{$B,C$}{B,C}}
\label{sec:BC-regular}

We now have to consider the sphere without a regular class.
At a mark $*$ we will move all but one or two eigenvalue pairs.
At every other mark kept at the homogeneous value, induce to an
incident vertex and include the flag in the data. The fibre is finite
over the induced orbit and the centralizer dimension is unchanged
by Proposition~\ref{prop:move-flags}. The index inequality of
Proposition~\ref{prop:BCD-local} excludes a smaller vertex orbit
on the indicated open. Write $v_i(d)$ for its orders,
$t_i(d)=d-v_i(d)$, and $a_F$ for half the polynomial degree on
a square edge $F$.

\paragraph{Local signs.}
Use the prefix cuts of Proposition~\ref{prop:BCD-local}.
None is needed after a unit field. In $B$ all unit rows carry
the same odd label continuing to the last unpaired row, and
in $C$ a cut precedes the zero label.

A prefix of $j$ quadratic fields requires a root only on a
square edge. Indeed the entries of the two lists in this
prefix sum to $2j$, since the endpoint corrections cancel
on each complete interval. In $C$ both entries in every row
are positive, hence all are one. In $B$ if a quadratic field
was deleted, its interval begins before the deleted row
since the added row has sum one. A cut before this interval
would require a strict drop from degree two. If a unit pair
was deleted, the label one at the end of the longer list
cannot occur in the prefix. Hence that list starts with $j$
twos, with zeros opposite. Both $(1,1)$ in $C$ and $(2,0)$
in $B$ give dual pairs. Hence no isolated vertex after an
entirely quadratic prefix needs a root.

\paragraph{Monodromy and parity.}
Throughout the following interpolations $r\ge3$ and $*$ has
both zero and nonzero squared eigenvalues. Suppose ordinary
contacts are transverse in the smooth discriminant. We will
check that the arithmetic group contains the even sign changes
$E\subset\mathbb F_2^r$ and its permutation image $P$ acts
transitively on unordered pairs, for instance $P\supset A_r$.

Let $H$ denote geometric monodromy, with permutation image
$N\triangleleft P$. If $N=1$ the squared roots are rational
functions over algebraically closed constants. Transitivity
would then give identical orders at $*$. Thus $N\ne1$ and
$N$ is transitive by invariance of its orbit partition.
Moreover $P$ acts trivially on $N^{\rm ab}$. Indeed a single
ordinary transposition gives all of $S_r$ by normality.
Otherwise the abelianization is generated by inertia at the
fixed marks, since the base is a sphere. The $N$-class of
each such generator is $P$-stable, since coefficient
automorphisms lift fixing local fractional powers and roots
of unity.

An $N$-fixed class in $E^*=\mathbb F_2^r/\langle\mathbf1\rangle$
gives a character by $nv-v=\chi_v(n)\mathbf1$. This assignment
is injective by transitivity and $P$-equivariant. Hence $[v]$
is $P$-fixed, making all $v_i+v_j$, $i\ne j$, equal and thus
zero by the triangle identity. Dualizing gives $E_N=0$, so
$E=[E,H]\subset H$ by normality. Now $H$ acts transitively
on signed letters and fixes no nonzero Cartan vector, excluding
proper parabolics.

In $B$ the cocharacter lattice has even sum. Monodromy differences
contain $2e_i$ by flipping $i,k$ on $e_i+e_j$ for distinct
indices. Modulo $2\Z^r$ we just proved $E_N=0$. In $C$ only
parity survives in $\Z^r$, killed by any ordinary sign coroot.
Thus Appendix~\ref{sec:degree-test-round} gives connectedness
for each tuple of local classes, except possibly in $C$
without ordinary zeros of the constant coefficient.

\paragraph{The remaining sign in type $C$.}
Let $K$ be the ordered coefficient field with the required vertex
roots, adjoining also a square root of the scalar left after
stripping the forced divisor of the constant coefficient. The generic
spectral polynomial $f$ in $\lambda$ is even. Trivialize the twisting
line with divisor supported at $*$, or at $q$ in the two-plane
case of Section~\ref{sec:bcshift}. Use the symmetric form
$Q=\omega(\lambda\,\cdot,\cdot)$ on the spectral algebra with
$\sigma(\lambda)=-\lambda$ and
\[
       \omega(u,v)=\operatorname{Tr}\big(u\sigma(v)/f'(\lambda)\big).
\]
If the frame is $a$ times a local logarithmic frame, then
$\lambda=\lambda_{\rm loc}/a$ and $\omega=a^{2r-1}\omega_{\rm loc}$.
Hence $Q=a^{2r-2}Q_{\rm loc}$. In the local calculation use
$Q_{\rm loc}$, transporting lattices by the homothety $a^{r-1}$.
Take duals for the actual alternating form. Away from the marks the
monogenic order is self-dual by the inverse different. At translated marks use dual
reference ideals on the ordered opposite clusters and the
specified reference on any remaining zero cluster, as verified
in each application below. On each nilpotent cluster choose
representatives with the primitive orientations over
$\overline K$. Proposition~\ref{prop:BCD-local} matches each
coefficient conjugate over $K$ to the chosen local class,
with its orientations, by a norm-one element $u=a/\sigma(a)$.
Take $a=1+u$ away from $u=-1$, and an anti-invariant generator
on the remaining factors.

Only the parity of the total valuation of these $a$'s on the
normalized spectral curve can obstruct connectedness. Indeed a
line bundle $L$ there acts through $L\otimes(\sigma^*L)^{-1}$,
using local generators at the marks. Changes of generators give
ratios in the connected integral torus units and preserve
lattices and flags. Off the marks the curve is smooth by
transversality, so this gluing works in families. The divisor
of local orders gives the indicated modification. Pullbacks
from the involution quotient act trivially and reduce any
even degree to zero. The normalization is connected by signed
transitivity, hence so is its degree-zero Picard.
If any nilpotent cluster has an odd number $m$ of fields,
$a=\lambda$ in its logarithmic frame reverses parity while
$u=-1$ fixes the flags. Nonzero clusters contribute only units.

Suppose now all $m$ are even. The determinant $f(0)$ is a square
in $K(\PP^1)$ up to a fixed sign, by its prescribed divisor and
the chosen top root. Thus $Q$ is split over this field. Indeed
$1,\lambda,\ldots,\lambda^{r-2}$ span a totally isotropic space
by the trace identity $\operatorname{Tr}(\lambda^j/f')=0$ for
$j<2r-1$, and the remaining binary space has square determinant.

Opposite nonzero clusters contribute hyperbolic spaces locally.
On the nilpotent cluster, after removing them, $Q$ therefore
remains split and the following calculation is unchanged.
On such a cluster put the longer Jordan list first, replacing
the lattice by its dual and $\omega$ by $\omega/z$ if necessary.
Use the split symmetric form $zQ$ on $\Lambda$. Its determinant
order is $\dim V_2+m$, precisely the radical dimension modulo
$z$ since the longer list has $m$ strings. Thus its elementary
divisors have orders zero and one only. Its nonsingular grade
modulo $z$ is $V_1/\ker e_1$, where $e_1$ is the first graded
residue. Both ranks are even. The orientation of this grade
is given by the product of all first-grade even primitive
orientations, as in the prefix calculation.

We compute parity directly with lattices for $zQ$. For two
self-dual lattices over $\overline K[[z]]$ put
\[
 \delta(L,L')=\operatorname{length}(L/(L\cap L'))\pmod2 .
\]
This is additive on triples. Indeed put all three between
$z^N L_0$ and $z^{-N}L_0$ for a fixed split self-dual lattice
$L_0$ over $K$. In the quotient with the residue pairing
(coefficient of $z^{-1}$) they give maximal isotropics.
The sign of an isometry matching two of these is $(-1)^\delta$,
by exchanging complementary hyperbolic partners, since the
stabilizer has determinant one. Thus $\delta(L,gL)$ is independent
of $L$ and additive in $g$.

Enlarge $\Lambda$ to $L$ by a maximal isotropic in the residue
space $\Lambda^\vee/\Lambda$. A matching transporter $g$ from a
coefficient conjugate matches both grade orientations.
Indeed for $d=\dim(\Lambda^\vee/\Lambda)$ the fixed split
volume form divided by $z^{d/2}$ induces the product orientation
on the two grades, using $z\Lambda^\vee/z\Lambda\simeq
\Lambda^\vee/\Lambda$. The transporter has determinant one
and matches the first orientation. Thus $g$ takes
the conjugate enlargement to one in the same family, at even
distance from $L$. Conjugation itself has even distance on
self-dual lattices by comparison with $L_0$. Hence $\delta(L,gL)=0$.

This sign counts exactly the orders of $a$ for $g=a/\sigma(a)$.
On a dual pair use dual ideals, shifted by opposite orders,
whose common absolute shift is the sum of the two orders modulo
two. On a single ramified field a unit ratio is a square in
norm-one units by the binomial series. An anti-invariant uniformizer $\lambda_{\rm loc}$
gives $-1$ on this summand. The determinant of its form has odd order,
since the different exponent is odd and the invariant multiplier
has even order. So does the complementary form. Over geometric
coefficients diagonalize each with one line of scale $z$ and
all others units, pairing off odd lines in hyperbolic planes.
The two remaining lines admit two self-dual enlargements,
interchanged by this sign change. Their distance is one.
This proves that every matching transporter has even parity.

Consequently the component of the glued reference object is
fixed over $K$. For each tuple of actual local classes there
are at most two components by the Picard calculation of
Appendix~\ref{sec:degree-test-round}, since the monodromy
differences leave only parity. The other one, if present, is
therefore fixed as well.

\paragraph{Passing back to the homogeneous cone.}
For this descent let $K$ be the field of one unordered
coefficient component, $M/K$ its Galois extension by the sign
coordinates and $K'$ the field of a chosen ordering of the moving
pairs, all in one algebraic closure. On the ordered component
it suffices to prove $K'\subset F\subset MK'$ for the actual
Stein field $F$. Restriction embeds $J=\operatorname{Gal}(MK'/F)$
in $\operatorname{Gal}(M/K)$. Then $F=M^J K'$ because the subgroup
of $\operatorname{Gal}(MK'/K')$ fixing $M^J$ is exactly $J$.
No linear disjointness is required.

Over the open of distinct nonzero moving pairs the ordering
is finite \'etale. Thus the pullback of the normalization in
$M^J$ is normal. The component for the chosen compositum has
field $F$ and is the ordered Stein base by
Proposition~\ref{prop:identify-actual-base}, applied locally.
It inherits quotient germs from the sign quotient by \'etaleness.
By Proposition~\ref{prop:move-flags} this base is the product
of the homogeneous cone with a smooth parameter space. Apply
Proposition~\ref{prop:finite-graded-descent} at the vertex.

\begin{proposition}\label{prop:BC-strip}
In types $B_r,C_r$, $r\ge3$, choose a mark $*$ on the sphere
excluding the determinant-one isotropic two-plane, as in
Proposition~\ref{prop:BCD-positive}. Refine each regular
rank-one residue there to its unique Borel. Let $k$ be the
remaining rank, so $k\le1$ in $B$ and $k\le2$ in $C$.
Induce the other marks to vertices. Put
\[
 B_d=\sum_{i\ne *}t_i(d)-d,\qquad B=B_{2r}.
\]
The conclusion of Proposition~\ref{prop:BCD-positive} holds
if $k=0$, or if $k=1$ and $B\ge2$.
\end{proposition}

\begin{proof}
For $k=0$ use Proposition~\ref{prop:BC-regular}. For $k=1$
translate the $r-1$ independent nonzero squared eigenvalues
at $*$, with monic polynomial $g$. The remaining residue
is zero on a rank-one factor. Thus the top logarithmic
coefficient $a_{2r}$ vanishes to order at least two. At
order exactly two this factor has a split pair of order
one in $\lambda$ and a single local class.

\smallskip\noindent\emph{Interpolation.}
After stripping the compulsory zeros at $i\ne *$ the section
in degree $d$ has degree $B_d$, nonnegative for $d<2r$
since the values at $*$ vary independently.
For $d=2j$, $2\le j<r$, let $h'_d$ count the marks using
this value for a square coefficient or a required vertex root.
Each saves $t_i(d)\ge j$, since the first $d$ letters there
belong to completed fields of degree at least two. Thus
$B_d+1\ge h'_d$ if $h'_d\ge3$ or $h'_d\le1$.
A failure for two marks requires both savings to be $j$ and
all others zero. All fields there would have degree at most
two, contrary to $B\ge2$.

At $j=r-1$ we even have $B_{2j}\ge h'_{2j}$.
Otherwise, writing $h=h'_{2j}$, total saving is at most
$2j+h-1$. Each counted mark gains at most one in the final
step, since only two letters remain beyond the cut.
Any other mark gaining there has already saved at least $j$,
and gains at most two. If $h=1,2$ there are at most $2-h$
such others, giving total saving at most $2j+3<2r+2$.
For $h\ge3$, $hj\le2j+h-1$ forces $h=3,j=2$, with
each saving two. A final gain would then require three
degree-two fields, giving neither a square nor a vertex
at this interior point. This too contradicts $B\ge2$.

Keep the quadratic section free. On a square edge using it
the first coefficient of the monic root is half the given
value. Interpolate the other assigned values by fixed linear
right inverses. Use root coefficients with shared endpoints
along square chains and root each required isolated vertex.
Together with the free kernels these are polynomial coordinates.
Matching endpoint signs along each chain gives every compatible
tuple. The map to the unrooted rows is finite with simultaneous
signs as generic fibres. Each square costs $a_F$ equations,
since its $2a_F$ new coefficients come from $a_F$ root
coefficients, with any previously fixed entry eliminating one of each.

All assigned vertices are generically nonzero, and the root
polynomials are generically simple. Forgetting isolated roots,
let $h_d$ count just square evaluations, endpoints included.
An extra simple-edge index through fields of degree at least
two uses one extra evaluation in the same inequality. This
makes the simple heads distinct. For the next terms below the
last two rows use the following tests, writing $j'$ for the
squared index just before the right endpoint of a doubled
edge of field degree $2l>2$. If the edge starts at index $j$
and height $u$, then
$t_i(2j')-j'=j-u+2a_F(l-1)-1\ge1$.
The index is off the edge and $B_{2j'}\ge h_{2j'}$ by the
other savings. Varying this coefficient gives the first term
after the edge under $Y=z^{1/l}y$ with nonzero multiplier
at every doubled root.

For a nonterminal doubled edge of degree two use instead the
first index $j$ to its right. This contributes the first
correction under $Y=zy$. Now $j\ge3$ and $t_i(2j)\ge j-1$.
If $j<r-1$, then $B_{2j}\ge h_{2j}$ unless $h_{2j}=1$ and
$B_{2j}=0$. In this case the unique square mark in this row
has saving at most $j+1$. Its active field degree must be two,
since fields of degree at least four would save at least
$3j/2$. All other marks besides these two save at most one
and hence are already in their unit tails. Thus total savings
can increase by at most one per remaining step, contradicting
$B_{2r}\ge0$.

The stripped top has degree $D=B-2$. All required top roots
are independent if $D>0$. Each costs at least $r$ by the
prefix calculation. Thus there are at most
$2+\lfloor B/r\rfloor\le D+1$, except at $B=r=3$.
Three roots would then require three quadratic fields at
each contributing mark. Such an edge cannot be a square,
so the prefix observation excludes these roots.

For $D=0$ take just the root of the constant top section,
with compatible signs. This gives a polynomial sign chart
on every branch. The moving dimension is $b+r-1$ since
the two equations at $*$ accompany an orbit dimension
drop of two from the regular orbit. Thus the actual moving
image fills a component, with the coefficients of $g$
varying independently.

The penultimate kernel supplies the linear coefficient
at a unit tail, the first off-edge term at a terminal
square of field degree greater than two, and the next Taylor
term on every degree-two square ending in the last two rows.
It generates at unassigned points and has a simple zero
available at each assigned point. The top evaluations are
generically nonzero.

\smallskip\noindent\emph{The pencil and the field.}
Vary the penultimate coefficient by a kernel section with
all zeros at marks. For the squared polynomial $f_x(Y)$ at
a general curve point $x$, the rational function $f_x(Y)/Y$
has distinct simple finite critical values. Indeed near $*$
the polynomial part tends to $g(Y)$, with general
simple critical values different from its value at zero,
and derivative $u\ne0$ at zero. For constant term
$a=a_{2r}(x)$ the two additional critical points have leading
terms $\pm\sqrt{a/u}$ and their values differ to first order
by $4\sqrt{au}$. The connected degree-$2r$ map
$X\mapsto f_x(X^2)/X^2$ has signed transpositions at finite
branches, generating by the loop relation at infinity.
Make the signs positive on a spanning tree by relabelling.
This gives $S_r$, and transitivity on the $2r$ letters
requires a negative edge. Thus the arithmetic group contains
$W(D_r)$. Away from the finitely many exceptional points
generic smoothness gives transverse pair crossings.
At those points the free parameter avoids repeated roots.
At an ordinary zero of the top section the same pencil
avoids any other collision. These zeros are simple for
general sections by the independent top evaluations and
the kernel coordinates.

The monodromy calculation above applies since $*$ has both
zero and nonzero pairs. For $D>0$ there is an ordinary sign
coroot. Only type $C$ with $D=0$ needs the remaining parity
argument. At $*$ the ordered nonzero pairs have dual reference
ideals. The first coefficient of the split pair is determined
up to sign by the roots of the stripped constant and $g(0)$,
both available. Choose dual ideals here too.
Thus the field lies in the stated sign extension. The descent
at the start of this subsection gives the graded conclusion.
\end{proof}

\subsection{Moving a second residue in the classical groups}
\label{sec:bcshift}

Small degree of the last coefficient can force the zero
eigenvalue to persist over the entire curve. A translation at
a second mark often removes this difficulty.

Take the setup of Proposition~\ref{prop:BC-strip}, with $k=1,2$.
Say that a mark $q$ is \emph{free of signs} if its compact
semisimple part has no selfdual eigenvalues except for the
mandatory positive axis in odd dimension. For $k=2$ in $C$
such a $q$ exists, since otherwise one can choose a sign on
an isotropic line everywhere and either sign at $*$.
For the two-plane case we may exclude any choice of
smaller $k$, treating those cases first. Then every mark
admits an isotropic two-plane of determinant $1$ or $-1$,
the latter available at any two-sign mark. No mark admits
both by genericity. Hence each two-sign mark has just two
opposite scalar sign planes and simple ordinary pairs, since
a larger sign space or a repeated ordinary pair allows
determinant one, and a regular sign block can be refined.
All other marks allow determinant one. Consequently the
number of two-sign marks is odd.

At $q$ translate all ordinary pairs to $\pm1$, after choosing
one of each pair. The partition on the positive half is the
row sum $\lambda$ of their partitions. Indeed concatenate the
Jordan chains row by row. The column list is the union of
the original ones, giving equality of centralizer dimensions
as in Proposition~\ref{prop:move-flags}. The general linear
flags are unique by connectedness of the centralizer.
Write $R=\ell(\lambda)$ and $d_j$ for the row containing box $j$
read along successive rows of $\lambda$. We may take $R\ge2$ by the regular case.
At the remaining points $i\ne *,q$ use vertices as before,
in type $C$ choosing a single symplectic grade wherever possible.
Set
\[
 T_i=t_i(2r),\quad D=\sum_iT_i,\quad
 L_j=\sum_i t_i(2j)-d_j,\qquad B'=D-R .
\]
Put $T=T_J=\max T_i$, $S=D-T$, $A=r-R$, and
\[
 m=A+S+\tfrac12\sum_{s\text{ at }J}\max(s-2,0).
\]
Here $s$ ranges over the field degrees, with repetitions.

\begin{proposition}\label{prop:bcshift}
If $q$ is free of signs, the homogeneous cone is a graded
finite linear quotient in each of the following cases.
\begin{enumerate}
\item $k=1$ and $B'\le1$.
\item $k=2$, with no choice of smaller $k$, except possibly
when $B'\le1$, $D\ge3$ and $m=1$.
\end{enumerate}
\end{proposition}

\begin{proof}
Assume $b\ge3$. In the frame of a differential with just
two simple poles $*,q$, normalize the translated value at $q$
as above and put $X=Y-1$. Before imposing the conditions at
$*$ the polynomial has the form
\[
 P=X^r+\sum_{j=1}^r u_j X^{r-j},\qquad
 u_j\in L(E_j),\qquad E_j=\sum_i t_i(2j)i-d_jq .
\]
Here $L(E)$ is the space of rational functions with divisor
at least $-E$. Indeed the shift is of order two at each $i$
in a logarithmic frame. Hence all the inequalities persist
in both directions, and the initials are unchanged below
slope two in $Y$. At the last slope two translate back before
testing the unit fields. At $q$ squaring is \'etale at the
translated pair. The general linear Newton calculation gives
the displayed orders. Every $L_j\ge0$ since the polynomial
at $*$ has a root $-1$ of multiplicity $k$ and all other roots
vary freely. In particular $B'\ge0$, $D\ge2$.
At $*$ put $x=X+1$, $z=t-t(*)$ for a local coordinate $t$.
For $k=1$ we require $P(-1,t)$ divisible by $z^2$.
For $k=2$ the constant and linear terms in $(x,z)$ vanish
and the quadratic term is a square, with nonzero $x^2$
coefficient.

For $j\ge2$ let $h_j$ count the square inputs and required
vertex roots at the $i$'s as in the preceding proof.
In the one-grade symplectic case put $h_j=0$ since there
are no squares or necessary roots. Indeed an even size on
the occupied side pairs with zero on the other, and the graph
in Proposition~\ref{prop:BCD-local} has only the zero
component.

For $k=2$, let $s$ count the other two-sign marks. If $s>0$
then $s\ge2$. At each, induce all $r-2$ simple pairs towards
one sign, giving grades $(2r-4,2),(1,1)$. Indeed the first
addition changes $(1,1)$ to $(2,2)$ and each further one
lengthens the first string by two, by the local construction
in Lemma~\ref{lem:bcmax}. At $r=3$ this gives a dual pair of
degree three and a single even primitive size. At $r\ge4$
one interval gives single fields of degrees $2r-4,4$.
Its common minus sign changes both even primitive orientations.
Thus no square occurs and only the product of orientations
can matter. The prefix calculation of
Proposition~\ref{prop:BCD-local} gives this product over the
terminal vertex root, also for the single size at $r=3$.
Count only this input at each such mark, so $h_r=s$ and
$h_j=0$ for $j<r$.

For $h_j>0$ each counted mark saves at least $j$.
Hence $L_j\ge h_j$ unless there is a single effective $J$,
$d_j=j$, $t_J(2j)=j$ and this initial is counted. Then all
ordinary rows at $q$ are units, and every field at $J$ has
degree at most two. Thus $D\ge R=r$ requires all fields
there of degree two. With $t(J)=0,t(q)=\infty$ the polynomial
in $tX$ obtained by multiplying by $t^r$ is constant in $t$.
This contradicts the simple moving root at $*$ and the double
vanishing along $X=-1$. Interpolating all assigned entries
therefore gives the same polynomial sign chart as before.
In row one we choose the quadratic section freely. Its value at
each relevant mark determines the linear coefficient of the corresponding monic square.

\smallskip\noindent\emph{A jet test for one or two residual planes.}
Let $D\ge3$. After subtracting the assigned points from $E_j$
write $e_j=L_j-h_j$, with $h_1=0$. For $k=1$ do not use row one
for corrections if it occurs in a degree-two square. The
following conditions suffice.
\begin{enumerate}
\item For $k=1$, one $e_j\ge2$ or two positive $e_j$ with
consecutive $d_j$.
\item For $k=2$, two $e_j\ge2$ or three positive $e_j$ with
one at least two. When $s\ge2$ the last two rows suffice since
$e_r\ge s(2r-3)-r\ge3$ and $e_{r-1}\ge(s-1)(r-1)\ge2$.
\end{enumerate}

To fix the value at a test point $p\ne *$, subtract $p$ from the
remaining divisors. Changing $p$ multiplies all these directions
by the same rational function invertible at $*$. It therefore
suffices to take $p=\infty$ off the marks and $z=t-t(*)$.
We claim these directions span all jets below degree $k$ in
$(x,z)$ at $*$ and some direction killing those jets has a
nonzero homogeneous term $Q$ of degree $k$. For $k=1$ restrict
throughout to $x=0$.

For one plane a row of degree at least two suffices. For two degree-one
rows of consecutive heights their divisors differ by $i-q$
for some mark $i$. Indeed the coefficients away from $q$ are
nondecreasing, since a new input requires a gain of at least
one. Thus the two generators after subtraction have M\"obius
ratio and separate first jets. For two planes, two rows of
degree at least two give arbitrary values and derivatives
multiplying two powers of $X$ independent modulo $x^2$.
Opposite derivative variations after normalization give a mixed
term. Alternatively three powers span $1,x,x^2$ by Vandermonde
and the available derivative supplies $z$.

Before subtraction one can also multiply these variations by
$z$. Thus all jets through degree $k$ are free, using a third
power for $x^2$ in the two-plane case ($r\ge3$ and $e_j\ge0$).
Kill the lower jets and for $k=2$ impose $C(x-cz)^2$, $C\ne0$,
by solving for the $z^2$ entry. This is a smooth irreducible
chart on the indicated open, with $c$ free. We have used the
kernels of the assigned evaluations throughout. In the two-plane
case independent terminal roots occur only through their
squares in the eliminations, so their signs act diagonally.

With the test value fixed, the derivative of the last
condition on the lower-jet kernel is a nonzero multiple
of $Q(0,1)$ for $k=1$ or $Q(c,1)$ for $k=2$, nonzero for
general $c$. If we allow the test value to vary, multiplying
the variation by $z$ gives exact order two or the required
cubic splitting, respectively. Thus on a common
open we have smooth ordinary evaluation and
dominance for all marked tests. At $q$ these use the leading
values, at a doubled edge at most the next value after the
assigned input or an off-edge initial. Vary the independent
terminal roots for the remaining tests.

Fix the independent sign coordinates and the ordinary evaluation.
When row one enters a monic square, its remaining coefficients
are free. The square can depend nonlinearly on them, but the
jet corrections use a fixed surjective linear map in the other
rows. Each residual line supplies an independent value since
$e_j\ge0$. Thus for $k=1$ the fibre is open in an affine space.
For $k=2$ only the square condition on the quadratic jet at $*$
remains, giving an open subset of a quadric.

Over the field of the independent sign
coordinates and the ordinary point, the evaluated coefficients
are algebraically independent. The field they generate over
it has relative algebraic closure of degree at most two in the
parameter field, since the geometric generic fibre has at most
two components. In particular the Cartan splitting field meets
the parameter field in degree at most two. Thus before ordering
the moving pairs the arithmetic signed group has index at most
two. Such a subgroup contains all even signs by conjugacy of
individual flips and projects onto a group containing $A_r$. Ordinary
contacts are transverse and the terminal has $D-2>0$ ordinary
zeros. Section~\ref{sec:BC-regular} gives connectedness.

Finally $\sum_j d_j=(r+\sum_j(\lambda'_j)^2)/2$ at $q$.
Thus the moving dimension is
$\sum_j(L_j+1)-\sum_F a_F-2k=b+r-k$ by the local count.
As in Proposition~\ref{prop:BC-strip} this identifies the
actual image. The component field lies in the polynomial sign
extension, so ordering and graded descent give the conclusion.

\smallskip\noindent\emph{The small degree $D=2$.}
Here $R=2$, $\lambda=(a,r-a)$. There are two cost-one marks
or a single mark $J$ of cost two, with two nonunit fields of
degree two. The latter may form a square in the case $k=1$.
Set $U_0=\sum T_i i$. Choose $v,w\in L(U_0-q)$ with values
one at $*$ and respective orders one and two at $q$, taking
$w=v^2$ for a single $J$, with $v$ then of pole order one.
We have
\[
 P=X^r+vU+wV,\qquad X^{r-a}\mid U,\quad
 \deg U,\deg V\le r-1.
\]
For a single $J$, $\deg V\le r-2$, and on the square locus
$[X^{r-2}]V=([X^{r-1}]U)^2/4$. The function $P(-1,t)$
is determined by its double zero at $*$ and its value
$(-1)^r$ at $q$. In particular the poles are exact.
Fix $H=P(X,*)$. This fixes $V=H-X^r-U$ and $U(-1)$.
For $k=2$ the square equation fixes also $U'(-1)$ after taking
the root of $[x^2]H$, available on ordering, since $v-w$ has
a simple zero at $*$. Thus each branch is affine, with one
leading coefficient of $U$ fixed at a single $J$ and one more
on the square locus. There are at least three remaining
coefficients since $b\ge3$ and the moving parameters are
independent. The count just given identifies the actual image.

At $q$ the leading term in
row $a$ varies by $[X^{r-a}]U$, independently of the nonzero
constant $V(0)=H(0)$. At an ordinary point the coefficients
are free with $P(-1)$ prescribed. To see this, $v,w,v-w$
are nonzero there, choosing $v$ locally in the two-mark case.
With one $J$ assign the highest coefficient by $U$ first,
and on the square locus the next one by $U$ as well.
Varying $H$ with $U$ fixed supplies all lower directions
divisible by $x$ for $k=1$. For $k=2$ these variations supply
multiples of $x^3$, and varying $U$ by $X^{r-a}x^2$ supplies
the missing quadratic. Finally varying the chosen root of
$[x^2]H$ varies $U'(-1)$ linearly with nonzero slope, hence
the remaining first derivative. These are triangular rational
eliminations with affine free variables. The same proof works
on the leading pole polynomial at either cost-one mark:
the leading coefficients of $w$ and $v-w$ are nonzero there.
At a single $J$ it applies to $V$ of degree $r-2$ with
$V(-1)$ prescribed. In the square case its leading coefficient
is a square of a free parameter. In the nonsquare case the two
leading coefficients on the quadratic face can be chosen
independently. For a square the next coefficients of $U,V$
separate the double root by substitution $X=vy$.
All unit tails therefore have the required generic roots.

The arithmetic group contains $W(D_r)$ since at an ordinary
point one prescribes just the nonzero product of the squared
roots. The discriminant on this torus has the usual simple
pair locus and higher collisions of codimension at least two.
Thus ordinary crossings are transverse, and the monodromy
calculation applies. In type $C$ use the parity argument of
Section~\ref{sec:BC-regular}.
At $q$ the separated paired clusters have dual reference
ideals. At $*$ use the same choices as in
Proposition~\ref{prop:BC-strip} for $k=1$. For $k=2$ take the
maximal ideal in both exchanged quadratic fields of the
zero cluster, and dual ideals on the nonzero pairs.
This descends even if the quadratic fields are permuted.
In their uniformizers the derivative in $\lambda$ has order
four, one from $2\lambda$ and three from separation of the
squared roots. The different has order one. Thus each ideal
of order one has dual of order two in its partner under
the trace form, giving the required opposite planes.
For two cost-one marks a field count is odd. For a single cost-two mark the
fixed function $P(-1,t)$ is a square up to a constant.
This proves the assertion for $D=2$.

\smallskip\noindent\emph{Which degrees are available?}
Assume $D\ge3$. For $k=2$ we may suppose $s=0$, since
the preceding test already covers $s\ge2$. At each $i$ let $2n_i$ be the total degree of
its nonunit fields and put $n=\max n_i$. The saving $t_i(2j)$
increases by at least one per step through $n_i$, since the
slopes there are at most $1/2$, and is constant thereafter at
$T_i=n_i+\frac12\sum_{a>2}(a-2)$, where $a$ runs over the
field degrees at $i$ with multiplicity. Here $n_i$ is integral since odd degrees
occur in pairs. Each input at $i$ has $j\le n_i$.
Since $d_j$ increases by zero or one, the $L_j$
increase weakly to $L_n=D-d_n$ and thereafter decrease by
zero or one. Recall that
$\sum_j L_j=b+k+\sum_F a_F\ge3+k$.

Suppose first $L_n\ge2$. For $k=2$, failure of the jet test
requires at most two positive degrees, at most one above one,
so $L_n\ge4$. If $n<r$ then $L_{n+1}\ge3$. If $n=r$, either
two marks have $n_i=r$, giving $L_{r-1}\ge r-1$, or the last
step gains at most two, again giving $L_{r-1}\ge2$. Both
contradict failure.

For $k=1$, $L_r=B'\le1$, so $n<r$. Row $n+1$ is unassigned
and suffices unless $L_n=2$, $L_{n+1}=1$. Then
$d_{n+1}=d_n+1$, so row $n$ completes the test if $e_n\ge1$. This is automatic for $n=1$ since no square occurs.
For $n\ge2$, losing two degrees requires
$2n\le D=2+d_n\le2+n$, hence $n=d_n=2$, $D=4$.
Now $\lambda$ has only units and the degrees are $1,2,1$
followed by zeros. No square occurs by the sum formula. Both counted marks
would have two quadratic fields followed by units, so the
prefix observation excludes either input.

The sum bound leaves only $L_n=1$, hence $B'\le1$.
Here $n-d_n\le1$ and $d_n=D-1\ge2$. In fact $n\ge4$.
If $n=d_n\le3$, then $n\ge2$ forces all parts of
$\lambda$ to be units and only the first $n$ degrees can be
positive. For $n=3,d_n=2$
the first part is two, and a single mark of cost three
accounts for $D$. Thus $L_1=0$, and $d_j\ge3$ for $j\ge5$,
again leaving at most three positive degrees. Since
$j-d_j\ge\min(A,\lfloor j/2\rfloor)$ by reading the nonunit
rows of $\lambda$ first, we obtain $n-d_n=A$.
The mark with $n_i=n$ has largest cost since all others
together cost at most one. Thus it is $J$, and
$m=A+D-n=1$. In particular $r\ge5$ for $k=2$ by the sum formula.

\smallskip\noindent\emph{The remaining one-plane pencils.}
Suppose $m=k=1$, $D\ge3$. Put $t(J)=0,t(*)=1,t(q)=\infty$,
replace $X$ by $tX$ and monicize in this new variable.
Write $a=1-B'$. There are three cases. In the third put
$j_0=2,3$ for a single four-field or paired three-fields.
After multiplying by $d(t)$ the polynomial is
\[
        (1-t)K(X)+tH(X),\quad H(-1)=0,\quad K(-1)=-H'(-1).
\]
Here $H$ is the freely moving monic leading polynomial at $*$,
and $K=X^aL$. The complete restrictions from $E_j$ are
\[
\begin{array}{c|c|l}
 &d(t)&K\\\hline
 A=1 &1 &\text{monic of degree }r,\ [X^{r-1}]K=[X^{r-1}]H\\
 S=1 &(t-t(p))/(1-t(p))&[X^r]K=d(0),\quad\deg K\le r\\
 m-A-S=1 &t &\deg K\le r-j_0 .
\end{array}
\]
Here $p$ is the additional cost-one point. Indeed the allowed
poles of each rescaled row at $q,J$ are now $j-d_j$ and
$t_J(2j)-j$ respectively. In the last case the latter
becomes one from $j_0$ through $r-a$. In every case $J$
has $2a$ unit fields. The only possible square is the entire
degree-two plateau, requiring $L=Q^2$. For fixed general $H$
the displayed pins, including $K(-1)$, are linear on $L$,
or linear on $Q$ after choosing constant roots for the endpoint
and leading pins. The coefficient of $X^{r-1}$ in the first
case fixes the second coefficient of the monic root.
This gives an affine chart on each branch, of dimension $b$
by the same count. When $b\ge3$ at least three coefficients
remain after the pins, so $L$ or $Q$ has general simple
nonzero roots. In the nonsquare case two adjacent interior
degree-one rows have consecutive $q$ orders. Indeed use
rows two and three in the first profile, one and two in
the second, and $j_0+1,j_0+2$ in the third since
$b=r-a-j_0\ge3$ there. These avoid every required vertex,
so the jet test applies. It remains to treat a square. Its root degree
is at least three, and the pins give $r\ge8$.

At fixed $K$ one can vary $H$ by every
$(X+1)^2U(X)$, $\deg U\le r-4$. The squared cover is the
connected rational graph
\[
          t=-K/(H-K).
\]
Indeed $H,K$ are coprime by the free evaluation away from
$-1$, and $K(-1)\ne0$. At $J$ a double root of $K$ has
nonzero next term $H$ and gives the required simple splitting.
If $a=1$, $H(0)$ avoids $0,K'(0)$, giving a simple unit
pair. The point $X=\infty$ lies over $q,p,J$ in the three
respective cases. Its orders over these points are $2,1,j_0$
by the displayed degrees, giving the two-row at $q$, the
cost-one field at $p$, or the larger fields at $J$. The finite
roots at $q$ and $p$ are simple and avoid the prohibited
values since the variations of $H$ separate first jets there.
At $*$ the condition $t'(-1)=-1$ is exact to first order
by varying $H''(-1)$.

The signed cover takes the square root of $(X+t)/t$.
Away from the marks the squared graph has simple distinct
branch values, and the zeros of $X+t$ are simple and avoid
all those fibres. Indeed a triple contact costs three
equations on the two variables $X,t$, and two double contacts
cost four on three. A zero and a double contact cost three on
two variables or two on one if coincident. The corresponding
jets of $H$ have total length at most four, hence are independent
by the displayed variations. There are $D-2>0$ ordinary zeros
by the marked tests. Thus all sign reversals occur geometrically
by transitivity. The squared monodromy is the full symmetric
group. To see this, quotient by the normal subgroup generated
by ordinary transpositions. The induced connected cover on
its orbits can ramify only at $J$ and possibly $q$, since
$p,*$ are unramified. Any nontrivial connected cover of the
twice punctured sphere has a full cycle at both punctures.
At $q$ the inertia fixes at least one letter, a contradiction.
Thus transpositions act transitively. The Picard is connected
as above. At $J$ the only required vertex roots are those of
the leading and constant coefficients of $L$, already supplied
by $Q$. At the other marks no additional roots occur.
This finishes the field computation and the proof.
\end{proof}

\subsection{Changing the rank by middle convolution}
\label{sec:bc-reflections}
Several remaining cases reduce to smaller rank by middle convolution,
an operation on local systems on the punctured sphere developed by Katz
\cite[\S\S2.6--2.10]{Kat96}. For the algebraic realization see
\cite[Theorems~2.4 and~4.4]{DR03}. See also \cite[\S3.1]{Sim09} and, for
the quiver description used below,
\cite[Theorems~1.7--1.9]{CBS06}.

Use the star-shaped quiver of Section~\ref{sec:prescription} with $l$ arms. Write a dimension
vector of central rank $d$ by its column heights $a_{ij}$, so
the vertex $[i,j]$ has dimension $d-\sum_{k\le j}a_{ik}$.
Write $\xi_{ij}$ for the eigenvalue of the column, with columns
of the same eigenvalue in decreasing order. For vectors $a,b$
of central ranks $d,e$ the root pairing and parameter test are
\[
 (a,b)=-(l-2)de+\sum a_{ij}b_{ij},\qquad
                   \xi^b=\prod \xi_{ij}^{b_{ij}}.
\]
A simple reflection is allowed if the parameter on its root
is different from one. The arm operations swap adjacent columns
and labels. The central operation $s$ changes $d$ and each first
height by $\delta=(l-2)d-\sum_i a_{i1}$. Put
$\lambda=\prod_i\xi_{i1}$. The new first labels are
$c_i\xi_{i1}$ and the others $c_i\lambda\xi_{ij}$, where
$\prod c_i=\lambda^{-2}$. This is the dual action on the
parameters. Two choices $(c_i)$ and $(c'_i)$ differ by a rank-one
twist, since the ratios $c'_i/c_i$ have product one.

These rules induce isomorphisms of the reduced affine general
linear quotients with full class closures. Compare
\cite[Theorems~2.13, 3.6 and Remark~3.7]{ST22}. We give the
maps on all representations, including summands supported on
an arm. Suppress the arm index. For $w$ columns take $V_0$ the central
space, $V_w=0$ and arrows $P_j:V_j\to V_{j-1}$, $Q_j$ in
reverse, the rescaling in \cite[Lemmas~8.1--8.2]{CBS06}
writes the relations as
\[
 A_{j-1}=\xi_j I+P_jQ_j,\qquad
 A_j=\xi_j I+Q_jP_j,
\]
with the product of the central matrices $A_0$ equal to one.
The arrows intertwine consecutive matrices and the determinant
identity for the two products gives
$\det(T-A_j)=\prod_{k>j}(T-\xi_k)^{a_k}$.
Moreover $\prod_{k\le j}(A_0-\xi_k I)=
P_1\cdots P_jQ_j\cdots Q_1$. On each primary this gives
the rank bounds of the class closure by factoring through the
corresponding primary of $V_j$. Conversely the flags of
successive images on the exact class extend as incidence flags
over its closure by properness, with
$(A_0-\xi_j I)V_{j-1}\subset V_j$. Inclusions and restrictions
realize the arrows.

On reduced quotients the resulting surjection on points is an
isomorphism. Indeed by polarization and the general linear
invariant theorem, contractions at the vertices give products
of cycle traces. Taking invariants commutes with imposing the
relations. In a cycle visiting a deepest vertex the turn
$P_jQ_j$ can be replaced by $Q_{j-1}P_{j-1}$ plus a scalar,
or at the first vertex by $A_0-\xi_1I$. Induction leaves just
traces in the central matrices, proving surjectivity on rings.
Only the identification with class closures requires ordered
endpoints. The trace reduction works for every dimension vector.

We use the kernel description of the reflections in
\cite[Theorem~1.7, \S4, (16)--(18)]{CBS06}.
For an arm swap put $p=\binom{P_j}{Q_{j+1}}$,
$q=(Q_j,-P_{j+1})$. Then $qp=(\xi_{j+1}-\xi_j)I=\delta I$.
Replace $V_j$ by $\ker q$, $p$ by inclusion and $q$ by
$pq-\delta I$ with target $\ker q$. The neighbouring matrices
are unchanged and repeating the swap recovers $V_j$ via $p$.

At the centre write $U_i=V_{i1}$, $U=\bigoplus_i U_i$ and put
$p=(\xi_{i1}^{-1}P_{i1})_i:U\to V_0$, $q=(Q_{i1})_i:V_0\to U$.
Let $T$ be the strictly upper block part of $qp$. Expanding in
increasing index order gives
\[
 X=p(1-T)^{-1},\qquad 1+Xq=\prod_i(1+p_iq_i)=\lambda^{-1}I .
\]
Take $V'_0=\ker X$, $q'$ the inclusion and
\[
 E=1-qX/(\lambda^{-1}-1),\qquad p'=(\lambda-1)E(1-T).
\]
Here $E$ projects onto $V'_0$ along $\im q$. Since
$q'p'=\lambda qp+(\lambda-1)(1-T)$, the upper part remains $T$,
and $1+p'(1-T)^{-1}q'=\lambda I$. Take $Q'_{i1}=q'_i$, $P'_{i1}=c_i\xi_{i1}p'_i$
and multiply all later $P_{ij}$ by $c_i\lambda$, leaving the later
$Q_{ij}$ unchanged. This scales $A_{i1}$ by $c_i\lambda$ as required.
Repeating with inverse scalars recovers $V_0$ via $q$ and restores $qp$.
All these kernels split functorially. Hence these are inverse equivalences,
regular in local frames over any base. Passage to the affine quotient
removes the frame choices.

In a simple of positive rank, $\im(Q_j\cdots Q_1)$ with full centre
and $\ker(P_1\cdots P_j)$ with zero centre are subrepresentations,
hence full and zero respectively. Any invariant central subspace
extends by successive images, so the local system is irreducible.
At rank zero the simples are intervals on one arm, unique for their vector
\cite[Theorems~1.8--1.9 and proof of Lemma~8.3]{CBS06}.
Indeed at rank zero propagate one nonzero vector outwards
from the first occupied vertex. By the arm relations every
return arrow takes the propagated vector to a prescribed
multiple of the preceding one. This gives the whole simple
and no internal return arrow can vanish, proving uniqueness.
A line is also determined by its vector and labels.

For clarity we identify the central operation on the underlying
local system. Choose a point at infinity and twist the finite
first labels to one. Take the same gauge after reflection.
The first infinity label changes from $\lambda$ to $\lambda^{-1}$.
On irreducibles of rank at least two, and on lines with at least
two nontrivial finite monodromies, the finite operation is
$\mathrm{MC}_\lambda$ of \cite[\S2.1, Theorems~2.4, 4.4]{DR03}.
Indeed let $D_i=A_i-I$ for the finite monodromies. As in
\cite[\S4, (17)--(18) and Lemma~4.3]{CBS06} identify the corresponding
$U_i$ with $\im D_i$. The map
$(v_i)\mapsto\sum_{i\ {\rm finite}}p'_i D_i v_i$ into
$\ker X$ intertwines the convolutions. By the formula for $q'p'$
its $j$th projection
is $D_j$ applied to
\[
 \lambda\sum_{i<j} D_i v_i+(\lambda A_j-I)v_j+
                                     \sum_{i>j}D_i v_i ,
\]
the changed row minus the old one. Write $R$ for the operator
of these row differences and $K=\bigoplus_i\ker D_i$.
The finite projections are jointly injective on $\ker X$,
since the infinity column of $X$ is $p_\infty$ multiplied on
the left by the product of the finite matrices. Thus the intertwiner has
kernel $R^{-1}K=K\oplus\ker R$, since $R|_K=(\lambda-1)I$.
This is precisely the subspace removed in middle convolution.
The dimensions agree as in \cite[Theorem~2.4(i)]{DR03}.
Indeed $Rv=0$ gives $v_i=A_{i+1}\cdots A_r v_r$ and
$(\lambda A_1\cdots A_r-I)v_r=0$. Thus the dimension removed
after $K$ is the nullity of $A_\infty-\lambda I$, giving
$\dim\ker X$ by the split surjection above.
In the projective description the
kernel has diagonal character $\lambda$, source characters
$\xi_{i1}^{-1}$ and target characters $c_i\xi_{i1}$ of product $\lambda^{-1}$
\cite[\S3.1]{Sim09}. These meridians specify the kernel, so
a different infinity only changes the two trivializations
and the surface twists.

The symplectic and full orthogonal character varieties embed
as closed reduced subvarieties of the general linear quotient.
Indeed \cite[Theorems~7.1 and~10.1(a)]{Pro76} gives generators by
traces of words in matrices and their adjoints, the latter
being inverses on isometry tuples. Reductivity preserves the
surjection on imposing equations. To test denseness in an
image of the expected dimension one can work with just the
exact Jordan types. Indeed let $p$ strictly dominate $u$ at
one sign and write $d_i=\sum_{j\le i}(p_j-u_j)$. The increase
in the sum of squared column lengths is
$\sum_i(2i-1)(u_i-p_i)=2\sum_i d_i$ by summation by parts, whereas
the odd-row count changes by at most
$\sum_i|d_i-d_{i-1}|\le2\sum_i d_i$, with $d_0=0$. Equality
of centralizer dimensions requires equality at both steps. Thus
the nonzero $d_i$ are isolated and equal to one,
with every changed row of $p$ subject to even multiplicity.
Thus each change replaces adjacent parts $a,b$ by $a-1,b+1$
with $a\ge b+2$. The largest changed size loses exactly one
copy, impossible for admissible partitions.

\begin{lemma}\label{lem:bc-trans}
Use compact finite-order labels. Suppose an admissible word
of star reflections and finite-order character twists identifies
whole reduced Betti components, including their endpoint forms,
or the corresponding closed loci with a prescribed unitary
line summand. The operation may adjoin or remove such a fixed
summand. Assume the full tame correspondences at both ends,
and at most finitely many choices of form or label over the
general underlying tuple. Then the normalized Dolbeault spaces,
and hence their Stein bases, are graded isomorphic.
\end{lemma}
\begin{proof}
Apply the coarse homeomorphisms at the ends. It suffices to
construct the resulting continuous map algebraically on dense
opens and check equivariance there. In fact take the graph
closure over the normalization of the source after compactifying
the target. Analytic and algebraic closures of a constructible
set agree. Continuity makes every fibre a singleton. The
projection is proper quasi-finite and birational, hence an
isomorphism. Lift to normalization by dominance and argue
likewise for the inverse.

Blow up $\mathbb P^1_x\times\mathbb P^1_y$ at all $(p_i,p_i)$
and project to $y$ by $f:X\to Y$. Denote by $Q$ the target punctures,
by $D$ the reduced inverse image together with the strict
transforms of the source sections and the diagonal. The latter
are disjoint sections through the smooth locus, and the special
fibres are reduced nodal curves. Pull the input back from $x$
and tensor with the unitary kernel line, whose Higgs field is
zero. We follow the degree-one approach of
\cite[(2), (22) and \S7.2]{DPS16}. We include the variation and
growth arguments, using only the torsion-free quotient.

Use growth cut $a$ on both components over a target mark
and zero on the horizontal sections $H$. Cut $a$ allows norm
$O(|y|^{-a-\epsilon})$ for every $\epsilon>0$. In a frame
splitting the source filtration, pull back the powers and add
the line exponents, adjusting by integral powers of the local
equations to meet these cuts. On the horizontal weight-zero
quotients take the weight filtration of the residue $N$,
centred at zero. Write $W_j$ for its inverse images in the
lattice along the horizontal sections.
The ranks are constant even over a collision. On the diagonal
the quotient vanishes since $\lambda\ne1$. Near a fixed section the source coordinate is $z$ or $yz$
up to a unit, so a given
horizontal graded block undergoes just one vertical shift.
Set
\[
 C_a=[W_0\xrightarrow{\theta_{\rm rel}}
        W_{-2}\otimes\omega_{X/Y}(H)],\qquad
 F_a=(R^1 f_* C_a)/\mathrm{torsion}.
\]
Here $\theta$ is the pulled-back Higgs field and
$\omega_{X/Y}(H)=\Omega^1_X(\log D)/f^*\Omega^1_Y(\log Q)$.
In the absolute complex impose $W_{-2}$ on terms containing
the horizontal logarithmic differential and $W_0$ otherwise.
The base coefficient preserves $W_j$ since on the graded
piece it commutes with $N$ by integrability. Filtering by base forms gives a logarithmic Higgs field on
$F_a$ by the connecting map. We show that these are the
growth lattices and Higgs field of middle convolution.
Scaling in form degree $j$ by
the $j$th power gives one extra factor on the base form.

\smallskip\noindent\emph{Harmonic representatives.}
On each smooth punctured fibre take a complete cusp metric
and write $B=\bar\partial+\theta$ and
$D_h=B+\partial_h+\theta^*$ for the Higgs and flat
differentials. We check that $C_a$ computes the maximal
$L^2$ complex of $B$. At a puncture write $s=-\log|z|$.
Lift standard $\mathfrak{sl}_2$ strings on the graded pieces
to a holomorphic frame, with $[N,N_{\rm std}^*]$ acting
by $-k$ in weight $k$. The squared norms are uniformly
equivalent to the diagonal model
$|z|^{2\beta}(2s)^k$, with decay $0\le\beta<1$ and string
weight $k$. Indeed the model solves Hitchin's equation up to
$O(e^{-cs})$ in cylindrical coordinates. The lowering operator
cancels the curvature $k/(4s^2)$, and other entries either
increase decay or vanish at $z=0$. The logarithms of the two
traces comparing the metrics are $o(s)$ by the growth
filtrations for the bundle and its dual. Their Laplacians
are bounded below by $-Ce^{-cs}$ by the Bochner formula on
the identity in each Hom bundle. Adding $C'e^{-cs}$ and
comparing with linear barriers on finite cylinders gives
the equivalence.

For logarithmic forms of degree $q$, after multiplying
coefficients by $|z|^\beta$, the square norm uses
$s^{k+2q-2}ds\,d\arg z$. Thus the holomorphic $L^2$ terms
are exactly those of $C_a$. The Higgs operator is bounded.
To solve $\bar\partial$ in angular mode $n$ invert
$-\tfrac12(\partial_s+n+\beta)$. For $n+\beta\ne0$
integrate from a fixed inner circle or from infinity with
decaying exponential kernel, uniformly bounded on each of
these polynomially weighted spaces. On the radial zero-decay
part the scalar estimate of Section~\ref{sec:geom-analytic}
maps weight $s^h$ to $s^{h-2}$ for $h\ne1$.
In degree two the exception $h=1$ has $k=-1$. Lift it by
$N^{-1}$ to weight one in type $(0,1)$ and subtract its
$B$-boundary. Even at $k=-1$ the error has positive decay
or positive Fourier mode, since on the zero-decay block
the error in the Higgs coefficient is divisible by $z$.
Thus $\bar\partial$ solves the remainder.
For a closed one-form with coefficients
$\psi,\phi$ on $d\log z,d\log\bar z$, first remove the
nonradial or positive-decay part of $\phi$ by a $B$-boundary.
Projecting the updated coefficients onto the radial
zero-decay part now gives $-\psi'/2=N\phi$ by closedness
and the same error calculation. At the exceptional weight
$k=1$ use the primitive $N^{-1}\psi_{-1}$, with the same
weight $s^{-1}$ in its norm. Here $N$ identifies weights
$1,-1$. The other weights use Hardy. This leaves a holomorphic
one-form, whose primitives are necessarily holomorphic.
The $L^2$ complex is fine, proving the comparison.

Put $A=D_h-B$. Commuting contraction by the K\"ahler form
with exterior multiplication in a unitary coframe gives
$A^*=i[\Lambda,B]$, $B^*=-i[\Lambda,A]$. Thus
$A^2=B^2=AB+BA=0$ gives $\Delta_{D_h}=2\Delta_B$
\cite[\S2, p.~22]{Sim92}. This is an identity of
quadratic forms on the complete curve. Indeed cutoffs in
$(\log s)/L$ have differential $O(1/L)$, and local smoothing
on compact sets approximates in the joint graph norms.

For $D_h=\nabla+\psi$ we have on functions
$\|D_h v\|^2=\|\nabla v\|^2+\|\psi v\|^2$ by
$\nabla^*\psi=0$. The radial Hardy inequality applied to
$|v|$ bounds $\|v\|$ by $C\|D_h v\|$ plus a compact core
norm. The latter is absorbed by local compactness, since a
nonzero flat limit contradicts the nontrivial scalar
monodromy at the moving point. Apply this also to the dual
using the Hodge star. Thus, for $T=D_h$ and hence for $T=B$,
$T_0$ and $T_1^*$ are bounded below. Their closed orthogonal
ranges in degree one have common perpendicular the harmonic
space, the same for both complexes. This gives harmonic
representatives, with degrees zero and two vanishing.

By the end calculation in Section~\ref{sec:geom-analytic}
the flat harmonic space injects into ordinary cohomology
with image the middle cohomology. Indeed the image restricts
to zero on the ends and contains the image of compact supports.
The bounded comparison applies at every step, since the
logarithmic Higgs residues have zero spectrum, initially by
the compact labels and at later steps by the nilpotence
calculation below. Thus the radial speed is $O(1/r)$ by
Lemma~\ref{lem:end-estimate}.
Compare \cite[Theorem~7 and the remark on p.~768]{Sim90}
for the weight description.

\smallskip\noindent\emph{Variation.}
Trivialize by translation near the moving point and by the
identity at the other ends. In unitary identifications
$S=T_0,T_1^*$ vary smoothly from fixed graph domains to $L^2$.
Indeed on the ends the singular unitary line is fixed and
only smooth bounded zero-order terms vary. On the compact
interior use the first-order elliptic estimate. With $\dagger$
the bounded adjoint for the fixed graph norm, the range
projection $S(S^\dagger S)^{-1}S^\dagger$ is smooth by the
lower bound and the inverse series. Subtracting the two
projections from the identity gives smooth harmonic projection.

Lift $\partial_y$ by $v=\partial_y+u\partial_x$ with these
end conventions. On relative forms the base operators are
the projected graded commutators with $\iota_v,\iota_{\bar v}$
of the corresponding absolute differential. Indeed these
commutators preserve boundaries. Smooth exact differences
lift smoothly in degree zero since both differentials there
have closed range and zero kernel, hence smooth local left
inverses on their fixed graph domains. The commutators have
only base derivatives and bounded multipliers on the ends.
For $D_h$ compactly supported representatives therefore give
the flat connection of middle cohomology. For $B$ take
holomorphic \v Cech representatives and pass to forms by a
partition constant near each section. Lifting to absolute
forms and taking $B$ gives, modulo two base factors, the
connecting class on $dy$ and zero on $d\bar y$, since the
local lifts can be taken holomorphic. Contraction of the lift
contributes only a relative boundary. Thus one obtains the
stated Higgs field and holomorphic structure.

Explicitly the Higgs operator before projection is
$\theta(v)+u_{\bar x}\,d\bar x\wedge\iota_{\partial_x}$.
The corresponding term from $D_h-B$ on $\bar v$ is its
adjoint. The remaining pair is metric. On $v$ it is
$\nabla_{h,v}+u_x\,dx\wedge\iota_{\partial_x}$ for the
Chern connection, with conjugate formula on $\bar v$.
Indeed the two form corrections supply the Jacobian in
differentiating the conformally invariant one-form integral.
Orthogonal projection preserves these identities. Flatness
and holomorphicity now give Hitchin's equation.

\smallskip\noindent\emph{Growth at a collision.}
For $a$ off the vertical jumps the dual vertical lattice
has cut $1-a$. Indeed negation takes the growth exponents
in $(a-1,a)$ into $(-a,1-a)$. Dualizing $C_a$ in reverse
order with $\omega_{X/Y}$ gives the horizontal
cuts $W_1,W_{-1}$, since opposite nonzero fractional weights
pair into the section ideal. The quotient by the usual cuts
is acyclic by $N:\Gr_1\simeq\Gr_{-1}$. Hence $F_a$ and the
dual construction at $1-a$ pair perfectly. Indeed the derived
pairing shifted by two is perfect by fibrewise Serre duality
and derived base change. At the node the difference of branch
evaluations is dual to allowing simple poles with opposite
residues. The trace
$R^1f_*\omega_{X/Y}=\mathcal O_Y$ is the ordinary sphere trace
since blowing up adds $\mathcal O(-1)$ on each exceptional
curve. Over a discrete valuation ring the only correction to
duality in degree one is $\Ext^1$ of degree two, a torsion
module. On smooth fibres the Serre integral on the partition
representatives equals the integral on harmonic forms.
Indeed an $L^2$ boundary pairs to zero against a closed
dual form by Stokes with complete cutoffs. The error tends
to zero by Cauchy--Schwarz on the tails.

Sections of $F_a$ satisfy the growth bound. Represent lifts
by \v Cech cocycles on a finite cover near the special fibre,
using a smooth partition constant near each section. At
$y=xv$ the coefficients of relative logarithmic forms,
including partition derivatives, are bounded in the input
metric by $|y|^{-a}$ times a polynomial in $|\log|y||$,
by the two cuts. The annulus has logarithmic length
$O(1+|\log|y||)$. At a horizontal section positive decay
absorbs all logarithms in its coordinate $z$, up to powers
of $1+|\log|y||$. At zero decay, after the vertical factor,
$W_{-2}$ gives squared weight at most
$C(1+|\log|z||)^{-2}$ even for source coordinate $yz$.
These bounds pass to harmonic projection. Conversely,
the dual cut can be decreased to $1-a-\delta$ simultaneously
on both components for some $\delta>0$, without changing
the lattice. At the node this gains
$|x|^\delta|v|^\delta=|y|^\delta$. Pairing
a section satisfying the bound with that lattice thus gives
$O(|y|^{-1+\delta/2})$, hence removable functions.
This proves equality of lattices, also at jumps by taking
cuts just above them. For iteration, write $\check F$ for the
dual construction. Right continuity gives
$\check F_b=(F_{<1-b})^\vee$. By Cauchy--Schwarz in the integral
pairing, the true dual norm is bounded by the norm on $\check F$.
Thus both growth bounds needed for the next step hold.

\smallskip\noindent\emph{Nilpotence.}
Modulo $y$, $R^1 f_* C_a$ injects into the cohomology of the
special fibre by the multiplication sequence, compatibly
with the connecting map. It suffices to prove nilpotence
there, since $F_a/yF_a$ is a quotient. Centre coordinates at
the puncture. On the main component split the logarithmic
forms using $x$, and on the exceptional component using
$t=x/y$. Both splittings extend to the node, with coordinates
$x,v=y/x$, since $d\log t=-d\log v$. They respect the
horizontal conditions since the sections are constant in
the corresponding coordinates. Under each splitting the
connecting map comes from the base coefficient of the Higgs
field on the relative complex. This coefficient vanishes on
the main component and acts nilpotently on the exceptional
component. Indeed at the generic point there the logarithmic
term is $A(yt)(d\log t+d\log y)$ with nilpotent residue
$A(0)$ in the chosen parabolic lattice. This suffices by
local freeness. At the node use the first splitting.
Applying the normalization sequence of the fibre termwise
to the relative and absolute complexes gives a compatible
long exact sequence, so the connecting map is nilpotent on
the whole fibre as well. Thus the output is tame. Lemma~\ref{lem:end-estimate} bounds its logarithmic Higgs
coefficient by $O(1/|\log|y||)$, so flat norms and their
duals grow at most logarithmically to a fixed power on rays.
The flat filtrations are trivial. The semisimple labels remain of finite
order by the reflection formula.

For algebraicity choose a polystable representative over a
finite extension of the generic point of the source. Spread
the stable summands and their frames over a finite \'etale
cover of a smooth dense open. At fixed residue ranks the
horizontal filtrations above are obtained by kernels and
images of residue powers. Only finitely many levels modulo
periodicity occur. Formation of the complexes and connecting
maps commutes with specialization of the parameters after
shrinking. Indeed the complexes consist of vector bundles,
and by generic flatness the finitely many coherent direct
images on the target curve times the parameter space are
flat over the parameters. Derived base change then gives the
assertion on cohomology. Torsion at the target marks is the
kernel of a fixed high power of their ideal after shrinking.
Indeed spread the generic torsion sequence, keeping its
torsion-free quotient locally free and its kernel flat over
the parameters. At each step
there are only finitely many interval and line types. A rank-zero
interval acquires rank at most one, and an exceptional line
with at most one nontrivial finite monodromy has reflected
rank at most one by the rank formula. These fixed types can
be handled separately on a common dense stratum. The unitary
line summands split off by relative Higgs Hom and evaluation
at constant multiplicity, by polystability and tensor compatibility.
The resulting map agrees with the continuous word on a dense set
since the generic Betti and Dolbeault strata are both dense open
in the usual topology. A finite choice at the target poses no
problem. Shrink to a finite \'etale cover of the image. A continuous
section of its pullback over a smooth open chooses a union of
connected components and is therefore algebraic.
For the resulting map $P$ and general $x$, the points
$t^{-1}P(tx)$ lie in a fixed finite fibre by equivariance
after forgetting the extra data. Connectedness of $\C^\times$
gives equivariance of $P$.
\end{proof}

For compact weights we can use nearby rational points in the
same facets and stability chambers. The parahorics and stability
tests do not change, by the argument of
Proposition~\ref{prop:move-flags}. The graded bases are therefore
unchanged.

\begin{lemma}\label{lem:bc-reflect}
In the remaining case of Proposition~\ref{prop:bcshift},
$k=2$, $B'\in\{0,1\}$, $D\ge3$, $m=1$, the homogeneous
base is a graded finite linear quotient.
\end{lemma}
\begin{proof}
We may suppose $b\ge3$. The degree argument in that
proposition gives $r\ge5$. Write $N=2r$,
$M=N-T=r-B'+A+S$ and let $u$ count unit rows at $J$ after
induction. Thus
\[
       A+S\le1,\qquad u=2M-N+\sum_{s>2}(s-2)=2-2B'.
\]
At the three marks $*,q,J$ choose two initial columns on each
arm. At $*$ take the two signs, at $q$ the dominant reciprocal
pair of height $R$. At $J$ take a reciprocal pair of height $M$
if present, otherwise the first two sign columns. At other marks
take the first sign column. These are scalar classes with at
most one transvection by $S\le1$ and Lemma~\ref{lem:bcmax}.

The chosen heights at $J$ sum to $2M-u$. Indeed adding an
ordinary column of height $M$ leaves no unit rows. At a sign
maximum let $h$ count the original nonunit sign rows and $j$
be the greatest ordinary height. By the construction in
Lemma~\ref{lem:bcmax} the induced nonunit count is
$\max(h,j)$ or $\max(h,j)+1$. Only the largest ordinary
column can cut a pair of units. We have $M-u-1>j$, except
possibly if $2j\le N-M$ and $r+3(A+S)+B'\le6$.
In these exceptions $(r,B',j)$ must be $(5,0,2),(5,1,3)$
or $(6,0,3)$. The bound $M+h+2j\le N$ and sign parity give
sign partitions $(2,1^4),(1^4),(1^6)$ respectively, with
scalar ordinary pair of height $j$. The centralizers at $J$
have dimensions $19,19,30$, while $*,q$ cost $r+4,r^2$.
This gives $2b=2$ in every case. Hence $h>j$, and induction
leaves the units unchanged, proving $h=M-u$.

\smallskip\noindent\emph{A reflection of central rank two.}
Let $a,b_1,c$ denote the first arm vertices on the three
chosen arms and also their reflections. Write
\[
   \beta=2e_0+e_a+e_{b_1}+e_c,\qquad
            w=sab_1csab_1cs .
\]
The word is the conjugate of $s$ by $sab_1c$, hence reflects
in $\beta$. Its tested roots are $\beta$ and the eight
$e_0+\sum_{i\in I}e_i$, $I\subset\{a,b_1,c\}$, by direct
reflection. Their parameters are respectively $-1$ and the
products forbidden by the isotropic line test. In columns
$\beta$ has heights $(1,1)$ at the three marks and $(2)$
elsewhere. For the dimension vector $\alpha$ we obtain
\[
 (\alpha,\beta)=-2(l-2)N+4+2R+2M-u+
                       2\sum_{i\ne *,q,J}(N-T_i)=2 .
\]
The reflection sends $\alpha$ to $\alpha-2\beta$ and multiplies the labels by
$(-1)^{\beta_{ij}}$. Indeed, if the first product is $\lambda$,
the three central parameters are $\lambda,-1,-1/\lambda$.
Take successive multipliers $c_i,1,c_i^{-1}$, inverting them
for the reciprocal system. The rank becomes $N-4$ and $*$
is now regular with no signs. At a sign $J$
remove the first two columns and insert $(M-2,h-2)$ at the
opposite sign, giving there $(2^{h-2},1^u)$. At each small
mark delete four units. The changed reciprocal columns have
height at least $r-3$, and the other columns there have total
height at most two. Thus even after a merger the ordering is
valid. Zero heights can be suppressed.

\smallskip\noindent\emph{Selfduality.}
We check duality and the braid relation on the entire affine quotient.
Write $p=P/\xi$, $q=Q$ on each edge and $h=1+qp$.
For inverted labels take $p^\vee=-q^{\mathsf T}h^{-\mathsf T}$,
$q^\vee=p^{\mathsf T}$. This replaces each vertex matrix by
its inverse transpose since $1-ph^{-1}q=(1+pq)^{-1}$.
For the central blocks $L_{ij}=q_i p_j$, reflection acts by
\[
 R_\lambda(L)=\lambda L+(\lambda-1)(1-T),
                  \qquad T=\text{strictly upper part of }L .
\]
The strictly upper blocks stay fixed, the lower ones acquire $\lambda$,
and $h_j$ becomes $\lambda h_j$. Thus
$L^\vee_{ij}=-L_{ji}^{\mathsf T}h_j^{-\mathsf T}$ gives
$(R_\lambda L)^\vee=R_{\lambda^{-1}}(L^\vee)$.
Arm swaps preserve the central matrices, so commute with duality
on the quotient by the cycle trace argument.

For a first swap $a$ put its arm last by cyclic permutation.
Moving an initial segment to the end conjugates the reflected
block matrix by the scalar $\lambda$ on those arms, as the
formula shows. This is a change of frames since $q'$ is injective
and $p'$ surjective. Normalize the finite first labels to one, with finite $c_i=1$.
Changing this choice introduces a surface character, which
passes unchanged through later operations since $P/\xi,Q$
are unchanged. Matching final labels removes the twist.
With infinity labels $\lambda,\lambda g$ the words $sas,asa$
give the same final labels and dimensions. On the finite submatrix
they act by $R_g R_\lambda$ and $R_{\lambda g}$ respectively,
since the infinity swap leaves that submatrix fixed. These agree
because $T$ is unchanged. This proves the braid relation. Compare
\cite[Definition~2.3 and Theorem~2.4(ii)]{DR03}. Indeed all central
traces follow from this submatrix and the rank by expanding
$A_i=1+p_iq_i$ and tracing cyclically. The infinity matrix is the
inverse product. This includes lines and intervals.

Commuting $a$ through $w$ uses these braids and the commutations
of the different arms. Indeed,
writing $b_1$ as $b$ in this word only, the successive words
up to commuting different arms are
\[
\begin{gathered}
 sabcsabcsa,\quad sacsbsacsa,\quad sacsbscsas,\quad
             sacscbscas,\\
 sascsbscas,\quad asacsbscas,\quad asabcsabcs .
\end{gathered}
\]
Braid moves permute the tested roots and the one additional
test is inequality of the two labels. Pairing remaining
reciprocal columns by height requires only swaps of unequal
labels. Thus each distinct selfdual simple maps individually
to a selfdual simple or an interval, and distinct positive-rank
outputs stay distinct by strictness.

\smallskip\noindent\emph{The type of the form.}
Every source tuple splits into distinct alternating simples.
A nonzero invariant isotropic subspace violates genericity,
and a repeated summand would supply one. For rank $d$ and
column heights $a_{ij}$ let $o_i$ count odd sign rows and put
\[
 F=\tfrac12\big((l-2)d(d+1)-\sum_{ij} a_{ij}^2-\sum_i o_i\big),
             \qquad \Delta=(l-2)d-\sum_i o_i .
\]
For an alternating simple its dimension of variation is $F$,
for a symmetric simple $F-\Delta$, by the centralizer formula
and submersivity of the product at finite stabilizer.
For distinct selfdual simples the cross term in $F$ is the
dimension of parabolic first cohomology of their Hom system.
Indeed the Euler formula on the sphere subtracts the dimensions
of the local intertwiners from $(l-2)$ times its rank, and
global invariants and coinvariants vanish. On smaller Jordan
strata $F$ cannot increase. Moving a box down increases the
sum of column squares by at least two and decreases the odd
row count by at most two. The prescribed $F$ is unchanged by
$w$ since the root pairing is preserved and the odd row count
drops by four at $*$ and each small mark, and nowhere else.

Every symmetric target simple has $\Delta>0$. Indeed $*,q$
have no signs. Equality would force involutions at all other
marks, scalar away from $J$. If $A=0$ the matrix at $q$ also
satisfies a quadratic equation. Two quadratic matrices generate
an irreducible representation of dimension at most two. After
subtracting scalars they have scalar squares, their anticommutator
is central, and the algebra is spanned by $1,x,y,xy$. A line
is impossible at $q$. In dimension two $*,q$ and the scalar
marks have determinant one, hence so does $J$, contradicting
irreducibility in the torus $\mathrm{SO}_2$. If $A=1$, then
$S=0$ and every induced row at $J$ has size at most two.
A reciprocal maximum uses the full dimension, excluding equality.
At a sign maximum any ordinary column would extend a nonunit
sign row to size at least four. Thus only the new sign remains
and equality would make $J$ scalar, again impossible.

Consequently no stratum containing a symmetric summand can
contain a dense part of the source image of dimension $F$.
The general image is symplectic and has exact Jordan types
by the strict dimension drop above. Hence its closure is in
the prescribed symplectic quotient by the trace embedding.

Finally every target isotropic determinant selection of size
$e$ lifts, up to sign, to a source selection leaving two lines
in reserve at every mark. Reserve opposite choices from distinct
dominant hyperbolic pairs at $q$ and a reciprocal $J$, two
old sign lines at a sign $J$ or a small mark, and one of each
sign at $*$. The remaining capacities are the target capacities
up to individual sign changes. If the lifted product is $-1$,
add all reserved pairs, whose total product is $-1$. Either way
we contradict the source test in size $e$ or $e+2\le r$.
The target is therefore intrinsically generic. Equality of the
dimensions identifies the closed image with a whole component.
Lemma~\ref{lem:bc-trans} transfers the regular-mark conclusion
of Proposition~\ref{prop:BC-regular}.
\end{proof}

\subsection{The signs and the largest eigenspaces}
\label{sec:bcmixed}

We sort the remaining prescriptions by the number of Jordan blocks
at a single eigenvalue. This is the geometric multiplicity, even
when the eigenvalue is not semisimple. In the ordinary orthogonal
representation, a positive anisotropic axis alone is ignored in
testing whether a sign is available on an isotropic line.

\begin{lemma}\label{lem:bcmax}
Let $N=2r$ and $M=N$ in $C$, $M=N+1$ in $B$. Write $m_i$
for the largest geometric multiplicity at $i$, measured on the
prescribed class in the standard representation. In $C$,
$t_i(N)=M-m_i$. In $B$, $t_i(N)$ is $M-m_i$ or $M-m_i-1$, and the
latter value is at least $r$.
\end{lemma}
\begin{proof}
Refine ordinary blocks by columns. To induce a zero
$\mathrm{GL}_l$ block into one grade, add two to each of its
first $l$ rows, padding by zeros. If this cuts a matched pair
at a size required to have even multiplicity, add one instead
to each row of that pair, using paired zeros in the orthogonal
case. Indeed one may extend the chains by one at each end.
For the cut pair of size $a$ take two chains of size $a+1$
with hyperbolic multiplicity form. Reduce by the bottom
isotropic line in one chain to recover the two size-$a$ chains.
For paired zeros use a hyperbolic plane. The resulting partition
has the required parity. The centralizer dimension increases
by $l^2$ by the column formula, proving induction by
Proposition~\ref{prop:move-flags}. For a very-even partition
choose the appropriate connected orbit. The operation is used
only to compute row sizes here.

Thus the maximum length in $C$ is $m_i$. In $B$ the length of
an orthogonal partition has the parity of the ambient dimension.
On adjoining ordinary columns its length becomes the least
integer of that parity above or equal to the previous length
and all those column heights. If increased beyond their maximum
it ends in one. The two lengths have opposite parity. Writing
$u$ for their maximum, the number of fields is $u-1$ when
the longer partition ends in one and $u$ otherwise, by the
deletion rule. This gives the two possibilities. If $m_i>r$,
that maximum belongs to a sign. Its partition remains longest,
of length $m_i$, and ends in one by dimension. This proves
the last assertion.
\end{proof}

Treat $k=1$ first. Indeed when no smaller $k$ is available,
Proposition~\ref{prop:bcshift} and Lemma~\ref{lem:bc-reflect}
cover $k=2$, with a sign-free $q$ by the line test.
For $k=1$ assume $B\le1$ by Proposition~\ref{prop:BC-strip}.
If a mark $q$ is free of signs, the row count there is at
most $R$, by the preceding lemma and its proof. Hence
$B'=D-R\le B$ and Proposition~\ref{prop:bcshift} applies.

We can further refine a sign partition whenever its last
positive part is at least two. Subtract two from every row
and use the construction in the lemma in reverse. Iterate,
using the new ordinary centres. This preserves the desired
conclusion by Proposition~\ref{prop:move-flags}. In even
orthogonal dimension a two-row partition can be refined all
the way to ordinary pairs. Indeed equal even rows are dealt
with as above, and for odd rows subtract two from the first
until they are equal, then from both until only a torus remains.
The same argument removes a single positive orthogonal row
or a regular symplectic sign. All ordinary columns can be
made independent. After each refinement one may reuse every
preceding case. In particular we may suppose every remaining
sign partition ends in one. The distinguished zero residue
at $*$ has two or three unit rows and is left unchanged.

If signs are available everywhere, each mark has exactly one
eligible sign $\epsilon_i$, and $\prod\epsilon_i=-1$ by the
line test. In $B$ this means either no negative space or just
an anisotropic positive axis opposite the negative space.
At $*$ the sign is positive in $B$. In testing genericity
of the projected odd orthogonal data one can avoid even the
maximal-plane determinant wall by a small move of the ordinary
angles at $*$, since any maximal isotropic plane uses those
simple parameters. All other primitive parabolic characters
already agree. This move preserves the compact system by
the stability inequalities of Proposition~\ref{prop:move-flags}.
One may first fix the actual lifts and absorb a central relation
defect in one of them.

Put
\[
 e=\sum_{i\ne *}(M-m_i)-M .
\]
Then $e\ge0$. In fact select maximizing eigenvalues $z_i$.
The relation and the line test imply that the product of
$A_i/z_i$ over $i\ne *$ has no eigenvalue one. Every selected
eigenvalue is available on an isotropic line, as is every
eigenvalue at $*$. Now apply the rank inequality to
$I-UV=(I-U)+U(I-V)$. In $C$ we have $e=B$.
In $B$ let $l$ count the losses of one in Lemma~\ref{lem:bcmax}.
Then $e=B+l-1$ and $lr\le 2r+B$, so $l\le2$.
In particular $e\le2$. At most one nonanchor mark has an
ordinary maximum, even counting ties. Indeed each such mark
costs at least $r+1$ in $C$ or $r+2$ in $B$ since a sign is
present. The two costs would exceed $M+e$.

Induce all ordinary blocks towards the available sign.
At a strict sign maximum the last unit survives, since each
addition ends strictly before it and a cut pair reaching
the last row in $B$ would have even size. At a strict ordinary
maximum in $B$ the number of fields is the ordinary maximum
$R$. To see this add a column of height $R$ first. If the
length remains $R$ the last row has size at least two,
and if it becomes $R+1$ the final unit survives. Thus at a
strict ordinary maximum $q$ we have $e=B$ also in $B$.
When signs attain all maxima, $l\le1$, so $e\le1$.

\begin{proposition}\label{prop:bcmixed}
Suppose there is a strict ordinary maximum $R$ at $q$.
Let $s$ be the length of its sign partition, and put
$g=R-s$. In $B$ all these cases give a graded finite
linear quotient. In $C$ the same conclusion holds if $e+g\ge2$.
\end{proposition}
\begin{proof}
Write $h$ for the rank of the sign cluster, including
the positive axis in $B$, and $m$ for its number of fields.
Then $m=s$ in $C$, $m=s-1$ in $B$, with $m\ge2$.
In $B$, $e+g$ is even. Indeed the sum of all sign lengths
has the parity of the number of positive signs, by the
orthogonal parity rule. Writing $l$ for the number of marks, subtracting it from $(l-2)M$
gives the odd integer $e+g-3$. Hence $e+g\ge2$ here also.
As above $D=\sum_{i\ne *,q}T_i=R+e$.

Translate all ordinary pairs at $q$ as in
Proposition~\ref{prop:bcshift}, this time keeping the sign
cluster at zero. Merge the two lists of integer heights
$\mu_i=v(2i)$ at zero and $\nu_i$ on the general linear
half $\lambda$ at one, taking the latter first at ties.
Read the merged list $d_j$ from left to right. Start with
$(a_0,b_0)=(h,r-h)$ and decrement $a$ or $b$ on reading
a zero or ordinary entry respectively. In the same frame
the polynomial is
\[
 f=H_0+\sum_{j=1}^r u_jH_j,\qquad
 H_j=Y^{a_j}(Y-1)^{b_j},\qquad
 u_j\in L\left(\sum_{i\ne *,q} t_i(2j)i-d_jq\right).
\]
Indeed at Taylor order $d$ the allowed variations at $q$
are divisible by the powers of $Y$ and $Y-1$ counting
unread heights greater than $d$. The corresponding $H_j$
are monic of successive degrees and form a basis of precisely
these multiples below degree $r$. At the other marks the
shift by a term of order two preserves all inequalities.
Each line has degree $L_j\ge\min(j,D)-d_j\ge0$, since the
ordinary list visits every height through $R$.

In $C$ the chart has no square conditions. We detail the
additional interpolations in $B$. Let $k_j$ count the square
inputs and vertex roots through nonunit fields away from $q,*$
in row $j\ge2$. If $k_j>0$ then $L_j\ge k_jj-d_j$ and
$d_j\le j-1$ for $j\ge3$ since $\mu_1\le2$. The only possible
failure of $L_j\ge k_j$ is $j=d_j=2$ with just one effective
$J$ besides $q,*$, saving two at this input. Then the sign
cluster at $q$ has only unit fields, hence positive sign.
A negative sign has a nonunit field against the opposite axis,
surviving deletion since its length is at least four. Thus $J$
has negative sign. At $J$ all fields have size at most two
by the equality of savings. There are $D=R+e\ge5$ of size
two so the index is interior. They cannot form a square
since the first row meets the unpaired positive axis.

At a square input or vertex of the zero cluster at index $i$
and integral height $d$, the entry is last at that height.
Its row $j$ satisfies $j\ge i+d$. The coefficient of $Y^{h-i}$
at order $d$ has pivot $(-1)^{b_j}$ on that row. No later
row contributes. For $i\ge2$ the degree after other inputs
is at least one. Indeed for $k_j>0$ use
$L_j-k_j\ge(k_j-1)j+i-k_j$, and otherwise use
$L_j\ge\min(i,D-m)$. At index one the first monic square
just reads the leading value, and no isolated root is needed.
This gives triangular interpolation with independent sign
coordinates. For the first splitting of a doubled quadratic
edge use the next coefficient of its right endpoint row.
The new rows at the next order have consecutive degrees
below that endpoint, so together with the endpoint they
permit this extra coefficient while keeping both clusters'
new initials. Higher degree doubled edges use off-edge
entries as before. This verifies the marked tests before
imposing the anchor.

Put $j_0=h+\sum_{i\le m}\lambda_i$. The rows $j\ge j_0$
have $a_j=0$ and therefore contribute directly to $f(0)$.
In $C$, $j_0,j_0+1$ have distinct heights $m,m+1$ and
both degrees at least one since $D-m\ge2$ and $j_0\ge h+m$.
In $B$ first use $j=j_0+1$. It has degree at least
$\min(j-m-1,D-m-1)$, with $D-m-1=e+g\ge2$.
If counted at other marks, after those evaluations the
degree is still at least $j-m-2$. Hence when $h\ge2$
this row suffices alone unless $h=2$ and all $\lambda_i=1$.
In that case take also $j_0+2$, of height $m+2$, still
with at least one degree left. For $h=1$ the sign is a
positive three-space with zero residue. The zero cluster
has one simple letter so row $j_0$ is usable too. These
two rows work by the same estimates unless $\lambda$ is
all units. In that case $j_0=3$ and $d_j=j-1$ for $j=3,4$.
At a counted mark the additional saving of any other
effective mark suffices. With only one effective $J$, failure
would require a counted input with saving $j$ there,
impossible by the negative-sign argument above.

Thus the same jet test applies, since the two correcting
orders when needed are consecutive. At $q$ the extra vanishing
preserves the ordinary initials by divisibility by $(Y-1)^{b_j}$.
The corrections start above order $m$ in $C$ and for the simple
$B$ cluster, and above $m+1$ in the other $B$ cases. Thus they
also preserve the first splitting at every doubled root.
At any other test point we may prescribe one further value
as in Proposition~\ref{prop:bcshift}. The moving dimension
argument, now using the sum of the two local codimensions at
$q$, identifies the chart. Ordinary evaluation is a triangular
projection with rational fibres. The arithmetic signed group
is full and ordinary contacts are transverse.

In $B$ the physical terminal has $D-m-2=e+g-1>0$
ordinary zeros. Thus Section~\ref{sec:BC-regular} gives
connectedness, also in $C$ when $D-m-2>0$. Otherwise use
its parity argument with dual ideals on the separated pair at $q$.
The terminal is fixed up to its scalar. That scalar is a free
linear coordinate by the evaluation at the zero cluster at $q$,
so its root causes no difficulty. This proves the field
assertion and the conclusion follows by descent.
\end{proof}

\subsection{The last sign prescriptions}\label{sec:bclast}

The following extension of the regular calculation will allow us
to keep the determinant and the spin lifts during a reflection.

\begin{lemma}\label{lem:bcfinite}
On a sphere with a regular semisimple mark, the finite linear
quotient conclusion for the homogeneous cone holds also for
the following two problems in the range $b\ge3$.
\begin{enumerate}
\item A symplectic group of rank at least two, with finite
equivariant covers of the other exact graded nilpotent orbits,
taking the finite normal extensions over their closures.
\item The full orthogonal group of even dimension $2n\ge4$,
with fixed nontrivial determinant character, no sign at the
regular mark, and no invariant isotropic determinant relation.
Assume that adjoining the determinant line realizes the system
in an intrinsically generic odd orthogonal problem.
\end{enumerate}
\end{lemma}
\begin{proof}
The first assertion follows directly from
Proposition~\ref{prop:BC-regular}. For the second choose a
determinant identification first, forgetting it by finite descent.
The framed deformation complex again uses the skew
endomorphisms, the trace pairing and its residue.
Apply the section-frame construction of
Proposition~\ref{prop:rotation-family} directly to the closed
$\GL(V)$-orbit of a symmetric form and its inverse in
$\operatorname{Sym}^2 V^*\oplus\operatorname{Sym}^2 V$.
The finiteness argument for reductions uses the optimal flag
only for $\GL(V)$. The vector semistability test suffices.
A positive-slope maximal destabilizing Higgs subbundle would
be deck invariant and isotropic, since its map to its Higgs
dual of negative slope vanishes. Equality for a nonzero
equivariant isotropic invariant subbundle is excluded by the
determinant test. Nor is there a nonzero infinitesimal stabilizer.
A nonzero eigenvalue of a skew symmetry gives an isotropic
degree-zero direct summand. For a nonzero nilpotent symmetry
its last nonzero power has isotropic image, whose saturation
has nonnegative degree as the image is a quotient.
An isometric identification of the determinant is a finite choice
on the frame stack, as are choices of components of the
graded frames. Fix these component choices while translating
centres, since an isometry may reverse an $\mathrm{SO}_2$ centre. Impose
the closed residue conditions and finite normalizations there,
and on the homogeneous slice descend by the finite stabilizer
of the component using Proposition~\ref{prop:finite-graded-descent}.

Thus the framed calculation and
Proposition~\ref{prop:stein-product} apply to the even system
itself. The orbit incidences there need only the local reductive
Lie algebras. Its dimension is given by \eqref{eq:charge-dim}.

Translate the other centres to general values without changing
the residue markings. The only additional local model consists of
two odd orthogonal grades, with an involution of the Lie algebra
on the quadratic disc. In Proposition~\ref{prop:BCD-local}
the two odd lists work directly, with no deletion. If $m$ is
the number of fields, $m$ is odd by counting the first grade
on each interval. In an orthonormal frame the Pfaffian changes
sign around the mark and has order $m/2$. Use the ordinary
coefficients of $z^{-1/2}\operatorname{Pf}$. The wedge argument
of Lemma~\ref{lem:local-null-jets} still applies to the upper
bound on dimension. Indeed the lattice volume has order half the
dimension of the off-diagonal block, and the divided Pfaffian
reduces the minors bound by $1/2$. Thus the local cost is at
least $c=(q+r-1)/2$ with local rank $r$. The constructed
chart has exactly this cost since the Pfaffian order rounds
down. This gives equality and the same elementary-divisor
calculation, including Lemma~\ref{lem:reserve-field} with
this $c$. Indeed division by $z^{1/2}$ is integral in the
tame frame, since every Pfaffian monomial uses an odd number
of entries between the two odd blocks.
Globally the Pfaffian coefficient line has degree
$n(\#D-2)-s/2$ for $s$ determinant-changing marks, by squaring.
Here $s$ is even and at most $\#D-1$. The line has no $H^1$
and this degree correction cancels the local corrections.

For clarity we check smoothness of the maximal local model
directly in this outer case. At every prefix cut of the
orientation argument in Proposition~\ref{prop:BCD-local},
the leading Pfaffian there gives the vertex root in the
fixed-residue source field. Indeed the summand is defined
over that field by its distinct slopes. Its splitting of
the lattice descends by the spectral projectors, integral
after geometric extension by the constructed chain and
uniqueness. Its primitive spaces of odd size are entire
multiplicity spaces of the fixed residue, with fixed volumes,
and the other primitive spaces carry their alternating
volumes. Hence the indicated leading Pfaffian is defined
over the source field, up to a fixed constant. This argument
also works at the left endpoint of every square chain not
beginning at the monic coefficient. Such an edge has paired
even entries in both columns, so no odd label crosses that
cut. We may use full series here since independent tails
on the source are purely transcendental over the finite jets.

The connected-frame classes split over just the prefix roots
and the square chains by the same sign proof. Lemma~\ref{lem:reserve-field}
therefore identifies the maximal field exactly, since a chosen
initial root on a square chain recovers its successive root
coefficients recursively. The resulting normalization is
polynomial, with precisely the indicated isolated vertex values
replaced by their roots, and the chain coordinates of
Proposition~\ref{prop:BCD-local}. Thus no null-jet estimate
for an outer form is required. Starting with this smooth model,
the minor and character arguments of Lemma~\ref{lem:reserve-local}
use only equality in the bound on the minors and the reality of the two grading
eigenvalues. The resulting rational functions need only be regular
on the smooth image off $B$, which suffices for restriction at
the generic point of the incidence. The
sphere proof of Proposition~\ref{prop:reserve-incidence} applies,
with the Pfaffian line just computed. This proves the second
assertion.
\end{proof}

\begin{theorem}\label{thm:bccomplete}
For the simply connected factors of types $B_r,C_r$, $r\ge3$,
every labelled component on the marked sphere has a graded
finite linear quotient as homogeneous base for any distinct marks.
\end{theorem}
\begin{strategy}
After the reductions of Section~\ref{sec:bcmixed}, each mark has exactly one
eligible sign $\epsilon_i$. A quadratic middle convolution (the central
reflection with parameter $-1$ in the star-shaped quiver) exchanges
symplectic and orthogonal local systems, changes the rank, and produces a
problem with a regular mark, already treated in
Proposition~\ref{prop:BC-regular} and Lemma~\ref{lem:bcfinite}.
Lemma~\ref{lem:bc-trans} transports the unmarked identification to
the Dolbeault side. In type $B$ we then identify the spin choices
with the orientations of the rank-one nilpotents on a dense open
and extend the finite covers by normalization.
\end{strategy}

\begin{proof}
Use the reductions of Section~\ref{sec:bcmixed}, with
$b\ge3$. Write $l$ for the number of marks. Let $p_i$ be the sign partition at $\epsilon_i$
and $s_i=\ell(p_i)$. The only other sign space is the
anisotropic positive axis at a negative choice in $B$.
The remaining possibilities give
\[
 \delta=(l-2)M-\sum_i s_i
 =\begin{cases}
 -3 & B,\\
 -1\text{ or }-2 & C.
 \end{cases}
\]
Indeed in $B$ all signs attain the maximum, so $\delta=e-3$
is odd and $e\le1$. In $C$ the value is $e-2$ when all signs
are maximal, and otherwise $e+g-2=-1$ by the only case
left by Proposition~\ref{prop:bcmixed}.

\smallskip\noindent\emph{The quadratic reflection.}
Use compact finite-order parameters in the same open
facets, preserving the stability signs. Such parameters
exist by rational approximation since the faces and walls
are rational affine. Use the central reflection of
Lemma~\ref{lem:bc-trans} with the first column at each
$\epsilon_i$. Its parameter is $-1$. The new rank is
$M+\delta$. The ordinary eigenvalues change sign.
At $-\epsilon_i$ the new partition is $p_i$ shortened by
one on every row. At $\epsilon_i$ put a column of height
$s_i+\delta$ before the old opposite partition.
These are admissible partitions of the other symmetry type:
the shortened rows change parity and the opposite partition
was empty or $(1)$. At a negative mark in $B$ the height is
at least one since $s_i\ge4$ after the refinements.
At $*$ only simple ordinary pairs remain, with an additional
axis in odd target dimension.

On the exact locus the original tuple is a sum of distinct
selfdual simples of the given symmetry, since the radical
of any invariant subspace would violate an isotropic
determinant test. On simples of rank at least two quadratic
middle convolution reverses symmetry. Indeed the quadratic
kernel is its own dual and the image of compactly supported
in ordinary cohomology in degree one inherits a perfect
pairing of opposite sign by Poincar\'e duality. This follows
also from the explicit form below. A line in $B$ must agree
with the selectors except at a single negative nonanchor
$j$. Indeed the sum of the ranks of $I-A_i/\epsilon_i$
off $*$ is exactly $M$, and the product has no fixed vector.
Equality in the rank inequality therefore holds separately
on every summand. Such a line has reflected central rank
zero and contributes no target letter.

The affine reflection and the trace embedding in
Lemma~\ref{lem:bc-trans} thus give a closed image in the
character variety for the full isometry group of the other symmetry. For the
odd orthogonal source full and special conjugation agree.
To see that the image fills a component, the group dimension
changes by
$(\delta+\eta)(M+\delta/2)$, and each centralizer dimension
by $(\delta+\eta)(s_i+\delta/2)$, with $\eta=1$ for
orthogonal source and $-1$ for symplectic source. Indeed
in the sum of squared column heights only the first column
changes and the old and new odd-row counts on the sign
spaces sum to $2s_i+\delta$. The expected dimensions
therefore agree.

The total Witt index on the sign spaces drops by at least
one at every mark. Thus a determinant-one test on isotropic
$u$-planes in the target lifts, up to a total sign, to
$u$-planes in the source, with one extra line of sign
$\epsilon_i$ available at each mark. If necessary add
these lines to correct the product. This excludes all
such tests, even after twisting by signs. Hence the expected
dimension is attained on every target component, by the
same product submersion at finite stabilizer. The closed
image is a component, and the normalizations agree.

In odd orthogonal target dimension twist by the determinant.
In even dimension with trivial determinant choose an orientation
at $*$, where the sign-free regular class splits into two
disjoint special orthogonal classes. This identifies the full
quotient with the corresponding oriented one. At any other
split orbit take the finite union of possible prescribed choices
and then the given component. In even dimension with nontrivial
determinant $\chi$ use the second part of Lemma~\ref{lem:bcfinite}.
Indeed after adjoining $\chi$ the two sign spaces together
have dimension one less than the original symplectic sign
space. The same spare-line argument proves genericity.
The added line is absent at the regular mark of the even
summand, also on every smaller orbit stratum.

To verify the closed-locus condition of Lemma~\ref{lem:bc-trans}
in this disconnected case, work on the reduced spaces before
normalization. Adjoin the determinant line with its induced form
and, on the Higgs side, zero Higgs field. The sum has a canonical
orientation. Any change of orientation can also be absorbed by
a sign on the added line. This construction in families induces
morphisms of coarse spaces. On the Betti side the map is a closed
embedding by \cite[Theorems~7.1 and~10.1(a)]{Pro76}, since each
word trace changes by the fixed trace of the line and odd full
and special conjugation coincide. On the Higgs side the map is
proper by the projectivity argument in Lemma~\ref{lem:bcfinite}.
Indeed it sends the characteristic polynomial $f(T)$ to $Tf(T)$,
a closed embedding of coefficient spaces. If the data include a determinant
identification, the twisted Pfaffian is finite over these
coefficients by squaring. The regular mark excludes the
weight of $\chi$ in the even summand, so the added line has
multiplicity one and its orthogonal complement recovers the
original object. The proper injective map is a homeomorphism
onto its closed image and identifies the normalizations, by
finiteness and generic degree one in characteristic zero.
The vector-bundle tame correspondence respects the forms,
determinant and direct sum, with the same local orbit conditions
on the complement on every stratum. Hence the odd correspondence
of Proposition~\ref{prop:NAH-homeo} restricts to a homeomorphism
between the two closed images.

Thus the regular cases, including the small ranks already proved,
give the conclusion for $C$ by Lemma~\ref{lem:bc-trans}.

\smallskip\noindent\emph{The spin lifts.}
In type $B$ we must work on a finite cover of the resulting
symplectic system. First, a line summand of the type found
above is absent on the general exact locus. Removing it
decreases the group dimension by $M-1$, and the centralizer
dimension by $s_i-1$ for $i\ne j$ and zero at $j$, since
one removes a unit row. The complement still has finite
stabilizer, so its exact moduli dimension bounds that of
the line locus. The codimension is at least
\[
 (l-2)(M-1)-\sum_{i\ne j}(s_i-1)=s_j-2>0 .
\]

At a negative mark the two spin lifts are equivalent as a
labelled two-element set to the two unit generators of its
positive axis, after a fixed identification on one fibre.
Indeed a centralizing isometry acts on the lift by the
determinant on the negative space, equal to its determinant
on the positive axis. In the Clifford algebra the volume
element lifting minus identity on that even space changes
by precisely this determinant. The ordinary paired part
has connected general linear centralizer of its semisimple
element, and the unipotent part lifts uniquely. At positive
marks fix the lift, since the semisimple centralizer is
connected. This argument also allows two disconnected
choices of lifted class.

We show that the axis labels become the two primitive
orientations of the unique length-two block at the new
selected sign. Choose $*$ at infinity. After the selector
twists put $D_i=A_i-I$, $E_i=A_i+I$ for the finite generators
on the orthogonal space $(V,Q)$. In the column presentation
of the middle convolution \cite[Definition~2.1 and
Lemma~2.5]{DR03}, write $\iota_i$ for the coordinate
inclusions into the sum of copies of $V$. The generators are
$I+\iota_iB_i$ where $B_i\iota_i=-E_i$ and $B_i\iota_j$
equals $D_j$ on one side and $-D_j$ on the other.
The form
\[
       S(w,\iota_i z)=Q(B_i w,D_i z)
\]
is alternating by the opposite off-diagonal signs and
$A_i^t Q A_i=Q$. Expansion gives invariance. Its radical
consists of $w$ with $B_iw\in\ker D_i$ for every $i$.
Subtracting $\sum_i\iota_i(-B_iw/2)$ leaves a vector in
$\bigcap\ker B_i$, so this radical is exactly the quotient
kernel of middle convolution.

On $\iota_iV$ the generator acts by $-A_i$. For a negative
selector the $-1$ primary of $A_i$ is the positive axis $U$
before twisting. Its image $\iota_i U$ survives the quotient,
since otherwise every other finite generator would fix that
line pointwise after twisting, giving the excluded line
summand. On the unipotent primary the image of the generator
minus identity is this line by nondegeneracy of $S$.
Its primitive form, pairing a preimage with an image, is
$-2Q|_U$ by the displayed formula. Thus the two choices
correspond equivariantly after a constant rescaling.

There are an odd number of negative selectors. Simultaneous
reversal of the vectors switches the two spin product defects.
On the symplectic side this reversal is the scalar $-1$.
The full orthogonal and symplectic stabilizers agree as
products of scalar signs on the distinct surviving simples,
by the reflection equivalence. The extra full orthogonal
sign over the special orthogonal stabilizer is exactly the
simultaneous reversal. Consequently after quotienting, the
chosen product defect gives precisely one representative,
and fixed individual lifted classes select components.
These identifications are algebraic on the dense framed
strata by the constant-rank construction. They identify the
finite fields and hence their normal models.

\smallskip\noindent\emph{The same marking on Higgs bundles.}
A rank-one symplectic nilpotent has two generators $v,-v$
with $N(x)=\omega(v,x)v$. This double cover extends normally
over zero by the vector space, since the entries of $N$
generate its even invariant ring. We explain why the
correspondence preserves the double cover over the exact
locus. In \eqref{eq:angular-transport} take $B=0$,
$L=-\log\rho^2=2r$, $S_0=k$ and $c=-2\pi i$.
The holonomy in the adapted frame is
\[
 S_0\left(1+cL^{-1}\Ad(e^{-X})Y+O(L^{-1-\delta})\right).
\]
The estimate holds uniformly on compact subcharts before the
finite quotient, since the inverse on the symplectic adjoint
bundle in Section~\ref{sec:geom-analytic} requires only the
vanishing of infinitesimal stabilizers.
The primary projection and unipotent logarithm are polynomial
on the fixed spectrum. Thus on the selected primary the logarithm
multiplied by $L$ tends to $\Ad(e^{-X})(cY)$.
The maps to the punctured rank-one orbit
for small radius and in the limit are homotopic by this
continuous extension, identifying the vector choices using
$\sqrt L>0$ and a fixed root of $c$. The identification is
compatible with frame changes, as we now check.

A graded change $g_0$ satisfies $g_0Y_2=Y_1g_0$. In the
$\mathfrak{sl}_2$-module of homomorphisms, $g_0$ is killed
by the lowering operator, so has only nonpositive degrees.
Thus $L^{H_1/2}g_0L^{-H_2/2}$ for $1\le L<\infty$ gives a
path of symplectic intertwiners to the degree-zero part,
still invertible by the same argument for $g_0^{-1}$.
Higher terms of the holomorphic change vanish in the limit
by strict affine order. The limiting unitary change differs
from this endpoint by positive metric factors centralizing
the triples, whose real powers give paths of intertwiners.
The two changes therefore induce the same transport of the
generator signs, also for terminal stabilizers.

The spin map is tensor compatible. Over the common dense
finite \'etale locus the preceding calculation therefore
identifies the corresponding finite covers of the compact
Dolbeault systems after the unmarked transport of
Lemma~\ref{lem:bc-trans}. One may restrict to the principal
stabilizer strata, or use the framed finite sets and divide
by the stabilizers as above. Indeed the exact Jordan types
and the unordered lists of ranks and local types of the
distinct simple summands define finite constructible
stratifications on both sides, by taking direct sums. These
stratifications match by tensor compatibility of the tame
correspondence. Thus the generic type contains a dense
algebraic open on the Higgs side and the frame calculation
applies there. The graph of the cover isomorphism is a union of
connected components of the finite \'etale fibre product, hence
algebraic. Normalization extends the isomorphism.
Squared scaling respects the identification, since the two
lifts can differ only by discrete deck transformations.
Apply the first part of Lemma~\ref{lem:bcfinite} to the
resulting marked symplectic system. This concludes the proof.
\end{proof}

\section{The exceptional groups and interpolation}\label{sec:exceptional-start}
We need two local facts. Which invariant coefficients occur,
and how many integral orbits give them? A single interpolation
argument then handles $G_2$ and most of $F_4$. In type $E$ we
can work directly with differentials.

The following observation will select the marks throughout.
In each exceptional type the highest root of each length is
a fundamental weight, as one checks by pairing with the simple
coroots. On our simply connected lift it generates the character
group of a maximal parabolic. Thus for each length some graded
group lacks roots of that length. Otherwise, at each mark move
a root of value one to this highest weight, contradicting
\ref{H:generic}. Refining the flags only removes roots.
\subsection{Integral sections from the principal nilpotent}
\label{sec:shifted-principal}

A single construction gives the order conditions and the integral
orbit simultaneously in most of the calculations below.
Use the cyclic form of a parahoric lattice, with $z=u^m$.
Conjugating root lines by the facet cocharacter over $u$ makes
the grading the eigenvalue grading of an inner automorphism of
order $m$. An exact lift has the form
$e+\sum_{j\ge1}u^jX_j$, with $X_j$ in grade $j\bmod m$.
The first period consists of $X_1,\ldots,X_m$.
We may conjugate the grading and residue together.

\paragraph{Principal slices.}
The argument below also applies when some degrees coincide. At a principal
nilpotent $N=\sum_i E_{\alpha_i}$ the invariant differentials span
the conormal space by the wedge identity in
Lemma~\ref{lem:local-null-jets}. On $N$ plus any height-graded
complement to $[N,\fg]$ in nonpositive heights the invariants
give polynomial coordinates. Indeed the dilation giving height
$h$ weight $1-h$ fixes $N$ and gives each $p_d$ weight $d$.
The linear part is invertible, so one solves by increasing weight,
simultaneously within each weight.

\begin{lemma}\label{lem:shifted-principal}
Suppose the basic degrees $d$ are distinct. Choose simple roots
and nonnegative integers $b_i$ giving their grades modulo $m$.
For each $d$ choose a positive
root $\beta_d$ of height $d-1$ such that
\[
 E_{-\beta_d}\notin[N,\fg].
\]
Write $b(\sum a_i\alpha_i)=\sum a_ib_i$. Suppose
\[
 \sum_d\mu_d=(q+r)/2,\qquad
 b(\beta_d)<m\mu_d,\qquad
 e=\sum_{b_i=0}E_{\alpha_i}.
\]
Then after an invertible homogeneous triangular change of basic
invariants, the reduced local image closure is given by
$\operatorname{ord}_z p_d\ge\mu_d$. Over general first
eligible coefficients and arbitrary later terms there is one
integral class. One may instead allow $b(\beta_d)\le m\mu_d$
and replace the formula for $e$ by the requirement that
the constant term in \eqref{eq:shifted-principal} below belong
to the prescribed orbit for general initial parameters.
\end{lemma}

\begin{proof}
The $E_{-\beta_d}$ give a complement as above, by their
distinct heights and transversality. The new invariants
therefore restrict to the coefficients $c_d$ in this basis.
Set $c_d=z^{\mu_d}a_d(z)$ and conjugate by the adjoint
cocharacter with simple values $b_i$.
This yields the section
\begin{equation}\label{eq:shifted-principal}
 \sum_i u^{b_i} E_{\alpha_i}
 +\sum_d u^{m\mu_d-b(\beta_d)}a_d(u^m) E_{-\beta_d}.
\end{equation}
It satisfies the grading and realizes every indicated coefficient
on the prescribed open. In each sufficiently large truncation the
box has the dimension of the irreducible image closure by
Lemma~\ref{lem:local-null-jets}, so the lower coefficients
vanish on all lifts.

Apply Lemma~\ref{lem:reserve-field} with $y_d=z^{-\mu_d}p_d$.
For independent tails Galois acts transitively on full classes.
Formula~\eqref{eq:shifted-principal} singles out an invariant
one, since carrying its residue to $e$ is unique up to the
full stabilizer. Thus the component group is transitive on the
geometric first-layer components. This remains true over general
initial values and is independent of the later terms.
\end{proof}

To check the root data in the lemma, write one digit per simple
root in the chosen order. Generate the positive roots by reflecting the simple
roots to closure and keeping the nonnegative vectors. Write $R_j$
for those of height $j$. The same rule chooses the transverse directions in all five
exceptional types. Every positive root of height $d-1$ works
except
\[
     011110\quad(E_6,\ d=5),\qquad
     1122210\quad(E_7,\ d=10)
\]
in the numbering of Section~\ref{sec:typeE-lists}.
Among the remaining roots minimize $b(\beta_d)$. The smallest
order giving a strictly positive exponent in
\eqref{eq:shifted-principal} is then
\[
             \mu_d=1+\left\lfloor b(\beta_d)/m\right\rfloor .
\]
For instance $100101$ in $E_6$ gives minimum two in height
four. The sole root of cost one there is the excluded $011110$.

To verify the rule, write the matrix of $[-,N]$ with
columns $a\in R_d$ and rows in $R_{d-1}$, one more row than
columns. Delete the proposed row. The nonzero entries join
$a$ to $a-\alpha_j$. In $G_2,F_4$ every deletion leaves a
unique matching. For type $E$ the entry is
$(-1)^{a_j+\sum_{i>j}a_i C_{ij}}$ in the simply laced
bracket convention of Section~\ref{sec:typeE-lists}, with Cartan
matrix $C$. Expanding along the first column gives the
following absolute determinants other than one, in addition
to the two zeros above.
\[
\begin{array}{c|c|l|l}
 &d&|\det|=2&|\det|=3\\\hline
 E_6&6&101111&\\
 E_7&6&0011111,\ 1011110&0101111\\
    &8&1111111&\\
 E_8&8&11111110&10111111\\
    &12&01122221,\ 11122211&\\
    &14&12232111&
\end{array}
\]
Order both lists lexicographically. For each nonzero entry in the first
column, say in row $i$, multiply its minor by the entry and $(-1)^{i+1}$.
The empty determinant is one. The largest matrix is seven by seven.

The roots of degree zero for the periodic grading are those with
$b(\alpha)\equiv0\pmod m$, of either sign. If they span, the
grading point in the closed alcove is a vertex. The dimension of
the graded group is $r$ plus the number of these roots. To compute
$q$, solve $\alpha_i(h)=2$ on the zero digits for $h$ in the span
of their coroots. By the triple decomposition, $q$ is $r$ plus
the number of degree-zero roots of $h$-weight zero or one.

\subsection{The two root lengths in type \texorpdfstring{$G_2$}{G2}}\label{sec:gpw-g2}

\begin{theorem}\label{thm:gpw-g2}
For simple $G$ of type $G_2$, the homogeneous Stein base of every
marked component in Theorem~\ref{thm:comparison} is a graded affine
space. In particular the dual boundary complex $\Delta_\infty(\UB)$
and the link $L_\infty Z$ both have the homotopy type of $S^{2b-1}$.
\end{theorem}

\begin{proof}
We apply the interpolation criterion of
Proposition~\ref{prop:exc-moving-jets} below. In rank two one
can see the local conditions directly. For each root length
there is one discriminant factor, and for a fixed quadratic
coefficient the factors differ by a known section.

Use the long $\SL_3$ with diagonal entries $t_1+t_2+t_3=0$ on its
Cartan. The short roots are $\pm t_i$, the long roots are $t_i-t_j$
for $i\ne j$. These twelve roots give the $G_2$ root system, with
Weyl group generated by permutations and simultaneous negation.
Thus the basic invariants and the two root products up to constants are
\[
 Q=\sum t_i^2,\qquad P=(t_1t_2t_3)^2,\qquad
 \Delta_s=P,\qquad \Delta_l=P-Q^3/54 .
\]
On the group torus the three entries have product one. The roots
taking value one give the centralizer types in the first five rows
below, or all of $G_2$ at the identity. The centralizers are
connected. Indeed the permutations fixing the tuple are generated
by swaps of equal entries. If inversion preserves the multiset, one
entry is one and the other two are inverse, so inversion followed
by their interchange is also a root reflection in the centralizer.

Remove marks prescribing the identity alone. In the proper
centralizers all simple factors are of type $A$. Refine to zero
residue by the flags of successive kernels. Their dimensions
are the partial sums of the column lengths, so a lowering flag
of these dimensions is forced on the exact orbit.
Proposition~\ref{prop:move-flags} preserves the Stein ring.

Translate by general ordered centres at $R,L,S$. Write
$2k_i$ for the graded centralizer dimension and $D_l,D_s$ for
the generic marked orders of the discriminants.
\[
\begin{array}{c|l|c|cc}
 &\text{graded data}& k_i &D_l&D_s\\ \hline
 R&\text{torus}&1&0&0\\
 L&A_1\text{ long, zero}&2&2&0\\
 S&A_1\text{ short, zero}&2&0&2\\
 I&A_1A_1\text{ vertex, zero}&3&3&3\\
 T&A_2\text{ vertex, zero}&4&4&3\\
 H_j&G_2\text{ hyperspecial, orbit of dimension }14-2j,\quad 1\le j\le3&j&j&j\\
 H_4&G_2\text{ hyperspecial, long-root vector}&4&3&4
\end{array}
\]
Use cutoffs $(0,0)$ at $R$, $(0,2)$ at $L,S$ and $(1,k_i)$
elsewhere. Their sums are $k_i+1$ minus the centre dimension,
as required in Section~\ref{sec:moving-jets}. There are no
auxiliary parameters $V_p$.

\paragraph{The moving rows.}
Remove the terms outside the centralizing Levi as in
Section~\ref{sec:moving-jets}. At $R$ the ordered Cartan value
determines a unique lift up to integral conjugacy by
\'etaleness. At $L,S$ the quadratic $Q$ has nonzero derivative
on the general centre, giving the only proper prefix minor.
The vanishing discriminant is a unit times the rank-one
quadratic. Indeed on the Cartan both vanish to order two on
the same mirror. The opposite root lattices can be shifted
to degree zero since the root is primitive. Thus the rank-one
part is $zY$ with $Y(0)$ regular semisimple at order two.
Diagonalization over the disc gives a single integral class.

\paragraph{The fixed rows.}
Apply Lemma~\ref{lem:shifted-principal} with the short simple
root first, so the highest root is $32$. Use the following
values. In degree two take the simple root of smaller digit
(either for a tie), and in degree six take $32$ itself.
\[
\begin{array}{c|c|c|c}
 &m&(b_i)&(\mu_2,\mu_6)\\ \hline
 H_1&1&00&(1,1)\\
 H_2&1&01&(1,2)\\
 H_3&1&01&(1,3)\\
 H_4&1&10&(1,4)\\
 I&2&11&(1,3)\\
 T&3&13&(1,4)
\end{array}
\]
The degree-zero root systems in the last two rows are $A_1A_1$
and the long $A_2$, respectively.
For the four nonzero nilpotent orbits compare
\cite[\S8.5]{Yun21}. The positive roots are $10,01,11,21,31,32$. For the dominant triple characteristic
the tests of Section~\ref{sec:shortflags} exclude $11,12,21$
by parity and $20$ by $\dim\fg_4=1<2=\dim\fg_6$.
The remaining nonzero diagrams $01,10,02,22$ give centralizer
dimensions $8,6,4,2$ by counting weights zero and one.
The two root triples, the principal triple of the long $A_2$
and the principal triple realize them. Uniqueness follows
from the open orbit in weight two.

Only $H_2$ uses equality in Lemma~\ref{lem:shifted-principal}.
Its constant term is a short simple root vector plus a
nonzero multiple of the negative highest root vector.
The root triples commute, and counting weights zero and one
for the sum of their coroots gives centralizer dimension four.

The quadratic agrees with $Q$ up to a scalar. In the sextic
the sole possible correction is a multiple of $Q^3$, which
does not change the conditions at cutoffs at most three.
At $H_4,T$ set the degree-six parameter of the principal
section to zero. The value of every invariant is then its
value on the rank-one triple of the chosen degree-two root.
Indeed the other simple term contracts to zero under its
fundamental coweight. The long-root triple lies on the
short discriminant, and the short-root triple on the long
discriminant. Thus the sextic generator is proportional to
$\Delta_s,\Delta_l$ respectively. This also verifies the
two discriminant orders, taking the quadratic zero simple
and the first eligible sextic general.

\paragraph{Interpolation on the curve.}
Write $m$ for the number of remaining marks and $n$ for the
number of fixed rows. The root-length test at the start of
Section~\ref{sec:exceptional-start} supplies a row $R$ or $S$
and a row $R,L$ or $T$. Thus $n\le m-1$, $\sum k_i\le4m-2$,
and $\sum D_*<\sum k_i$ for each length. By
\eqref{eq:dim-formula}, $b=14(g-1)+7m-\sum k_i$.
We may assume $b\ge2$, since a normal positively graded curve
is an affine line.

The two interpolation bundles of Proposition~\ref{prop:exc-moving-jets}
have degrees
\[
  2(2g-2+m)-n,\qquad
  6(2g-2+m)-\sum k_i+\#R .
\]
Both are at least $2g$ for $g\ge1$. On the sphere $m\ge3$,
the first is at least $m-3$, and the second is nonnegative since
\[
 6(m-2)-\sum k_i=b-m+2\ge0\quad(m\le4),\qquad
 6(m-2)-\sum k_i\ge2m-10\quad(m\ge5).
\]
Thus both bundles are generated with vanishing $H^1$,
and each sextic discriminant has positive residual degree.
The proposition gives affine space.
\end{proof}

\subsection{Interpolation with moving centres}\label{sec:moving-jets}

The count of imposed Taylor coefficients can improve considerably
if one allows the centre parameters to vary until the end.
The calculation uses the ordinary invariant degrees in the ambient
group, even when a residue belongs to a smaller Levi.

Use Proposition~\ref{prop:move-flags} on a labelled simple factor.
Write $f_1,\ldots,f_r$ for basic invariants of increasing degrees
$d_j$, and $A=K_C(D)$. At $p$ keep the $c_p$ central parameters
ordered on an open where the Lie centralizer $L$ of their value
is constant. The local calculation can be made inside $L$.
Indeed, successive conjugations remove the positive parahoric
layers outside $\Lie L$, since the adjoint of the graded residue
is invertible there. The same induction, applied to a conjugator,
leaves only transformations inside $L$ when the graded centre is
fixed. The ambient quotient map in local Levi coordinates $x$
is $f=\Phi(x)$, \'etale at the chosen value. On the Cartan this
is the map between the quotients by $W_L$ and $W$, with $W_L$
the stabilizer of the chosen point.

Put the $c_p$ central coordinates first, followed by basic
invariants of the derived group of $L$. Suppose the local image
has the following description.
\begin{enumerate}
\item There are cutoffs $0=\mu_1=\cdots=\mu_{c_p}<\mu_{c_p+1}
 \le\cdots\le\mu_r$, with the initial string omitted when
 $c_p=0$. In derived coordinate $j$ prescribe the terms of orders
 $<\mu_j$ by a finite birational parametrization of their reduced
 image by $V_p/J_p$, a vector space modulo a finite linear group.
 All coefficients at and above their cutoffs are free. At a mark
 with no centre one may first change the ambient basic generators
 triangularly. Here we also allow each prescribed term to depend
 polynomially on free coefficients of strictly smaller order in
 earlier rows. In this case finiteness and birationality are
 relative to the free coefficients, which are coordinates on both source and target.
\item At each jump, including the centre, the minor of $d\Phi$
 in the first $a$ rows and columns is invertible, where
 $a=\#\{j:\mu_j\le h\}$ for $h\ge0$. The cutoffs satisfy
 \[
         \sum_j\mu_j-\dim V_p=(q_p+r)/2-c_p .
 \]
\item Over general parameters and general first free derived
 coefficients $[z^{\mu_j}]x_j$ the prescribed local orbit set is
 a singleton. Fix the generic marked orders of the separate
 discriminants on this open. At a mark without centre we also
 allow the open test to use triangular changes of these first
 coefficients, with invertible diagonal for general parameters
 and shifts depending on completed earlier rows.
\end{enumerate}
With a regular centre ($c_p=r$) one simply orders the regular
Cartan value. With prescribed zeros for all the initial terms,
$V_p=0$.

\begin{proposition}\label{prop:exc-moving-jets}
Suppose the line bundles
\[
      E_j=A^{d_j}(-\textstyle\sum_p\mu_{pj}p)
\]
are generated with vanishing $H^1$ and the degree on the curve
of each discriminant factor exceeds the sum of its marked orders.
Then the homogeneous Stein base is a graded finite linear quotient.
The base is an affine space if all $J_p$ are trivial.
\end{proposition}
\begin{strategy}
Solve the Taylor conditions row by row, using linear algebra
at a mark and interpolation on the curve. This gives a model
with finite quotient germs. To identify it with the Stein
base we check the component field using ordinary branching.
\end{strategy}

\begin{proof}
Choose the independent parameters in $\prod V_p/J_p$. Construct
the global rows successively. At $p$ the first $c_p$ values have
no constraint. On completing them, make the \'etale base change
to order the centre. In order $h>0$ the formula is
\[
      [z^h]f=d\Phi(x(0))[z^h]x+P_h(x(0),\ldots,[z^{h-1}]x).
\]
For $h<\mu_j$ the first $a<j$ rows determine the $a$ free
local entries by the indicated minor. The others are prescribed.
Lower orders likewise use only completed rows. The same holds
without a centre by triangularity. Thus we know the required
prefix of row $j$. Split the surjective restriction map linearly
and add $H^0(E_j)$.

The resulting space is normal with finite quotient germs,
since we used only affine factors and \'etale extensions of
$\prod V_p/J_p$. It normalizes the incidence of coefficients
and ordered centres on this open. Indeed the sections recover
the local jets by inverting $\Phi$ successively, and the
adjoined parameters are integral over those jets and generically
recoverable by (1).

By Riemann--Roch, $\sum_j(2d_j-1)=\dim G$ and
\eqref{eq:charge-dim}, its dimension is $b+\sum_p c_p$.
The actual image is closed of this dimension, hence a whole
component. On every component the tests in (3) hold generically.
At a jump from $a'$ to $a$ eliminate the old $a'$ entries.
The Schur complement on the new block is invertible, and
generation of the $E_j$ makes the corresponding global values
arbitrary at the chosen mark. Without centre, vary the first
free values in row order, since the changes are triangular.
The centre orderings are \'etale, so this test is dominant on
each component. Intersect the resulting finitely many dense opens.

\smallskip\noindent\emph{Ordinary branching.}
For any simple group the last invariant line contains a
regular Cartan value $c$ with $f_r(c)=1$ and $f_j(c)=0$ for
$j<r$. Indeed the largest degree $H$ is one plus the height
of the highest root $\theta$ and occurs once. This follows
from the principal slice argument in
Section~\ref{sec:shifted-principal} applied to $\ker\ad f$
for the principal lowering element $f$. The lowest height
space is the single root line for $-\theta$.

Write $\theta^\vee=\sum n_i\alpha_i^\vee$. Normalize root
vectors so that $e_\alpha^*=e_{-\alpha}$ for the compact
adjoint and $[e_\alpha,e_{-\alpha}]=\alpha^\vee$. Then
$x=\sum\sqrt{n_i}e_{\alpha_i}+e_{-\theta}$ commutes with
$x^*$, so is semisimple. For the adjoint cocharacter $\rho^\vee$
with simple values one, $s^{-1}\Ad(\rho^\vee(s))x$ tends
to a principal nilpotent as $s\to\infty$. Thus $x$ is regular.
For a primitive $H$-th root $\zeta$, $\Ad(\rho^\vee(\zeta))x=\zeta x$,
so the lower invariants vanish. Conjugate and rescale to get $c$.
By homogeneity every discriminant factor therefore has a
nonzero pure top power of $f_r$ and dominates the earlier rows.

At ordinary points evaluation is submersive by generation
row by row. Thus the degree hypothesis gives simple crossings
of each length as in Appendix~\ref{sec:exceptional-component-field}.
First leave the regular centres unordered, so no ordering uses
the last row. Over the field of the curve and all other
parameters the last value is an independent variable. Over
the generic earlier values the Cartan cover of this line has
arithmetic group $W$ by definition. Indeed the reduced
discriminant factors stay nonconstant, separable and pairwise
coprime on this generic line by the pure top powers and Gauss's
lemma. Its geometric group is normal and contains a reflection
of each length, hence equals $W$. The earlier values are
algebraically independent by submersivity. Geometric
connectedness of the line cover therefore preserves the full
group upon extension to the field of the curve and the other
parameters. Now on the curve itself the arithmetic group is $W$,
and ordinary inertia of each length gives the same geometric
group by normality. Ordering the regular centres only extends
the parameter field.

By Proposition~\ref{prop:exceptional-component-field} the
singleton local classes now identify the Stein field with
the incidence field. Normality identifies the bases on the
whole centre open. There Proposition~\ref{prop:move-flags}
splits off the smooth centre factor. Apply
Proposition~\ref{prop:finite-graded-descent} at the homogeneous
vertex. For trivial $J_p$ the product is smooth, hence the
homogeneous cone is an affine space.
\end{proof}

\begin{lemma}\label{lem:prefix-rank}
Let $e_1\le\cdots\le e_r$ be the ordinary degrees in the Levi,
including $c_p$ initial ones for the centre. Suppose $a<r$,
$e_a<e_{a+1}$. Take $x$ in the centre and $v,R_1,\ldots,R_a$
in the Cartan. A sufficient test for the corresponding minor is
\[
 [T^{\sum_{j\le a}(e_j-1)}]
 \det\big(df_j(x+Tv)R_l\big)_{j,l\le a}\ne0 .
\]
\end{lemma}
\begin{proof}
The chain rule inserts the diagonal entries $T^{e_j-1}$ between
the differential on the quotient and the Jacobian of the local
invariants at $v$. In the determinant expansion only the first
$a$ columns can realize the indicated order. The coefficient is
therefore the desired minor times the directional Jacobian in
those columns. The full minor is automatic by \'etaleness.
\end{proof}

\subsection{Reducing the orbit lists}\label{sec:shortflags}

We prove directly that each residue outside the lists below
admits a refinement with normal flag stabilizer. This avoids
computing the degrees of generalized Springer maps. Compare
\cite[Proposition~3.1]{Fu10} and
\cite[Theorem~4.1 and Tables~1--4]{dGE09}.

Let $H$ be a simple factor, $\fg=\Lie H$ and $q=\dim\fg^e$.
It suffices to put $e$ in a proper parabolic with Levi projection
$e'$ in $\mathfrak l$ such that $\dim\mathfrak l^{e'}=q$,
and to bound the orbit of the flag under $Z_H(e)$ by two.
Indeed the incidence in Proposition~\ref{prop:move-flags} then
has dimension $\dim H-q$ and contains the orbit in its image.
Its image is the orbit closure, and index at most two gives
normality. Each refinement decreases semisimple rank.

In type $A$ the zero orbit needs no refinement. Otherwise
take the flag of successive kernels. The
Levi projection vanishes and the sum of the squared column
lengths is the centralizer dimension in $\GL_n$, by counting
maps between strings. In the other
classical types normality is automatic by the same proposition.
For a partition $\lambda$ the centralizer dimension is
\[
 2q=\sum_j(2j-1)\lambda_j\ \pm\ \#\{j:\lambda_j\text{ odd}\},
\]
with $+$ for the symplectic group. Indeed its Lie algebra is
the symmetric or exterior square of the string representation.
Two different strings contribute their smaller length, a
single one contributes half its length rounded up or down.
For a gap $\lambda_i-\lambda_{i+1}\ge2$, including the last
drop, take the isotropic span of the first $i$ top vectors.
On the orthogonal quotient these strings shorten by two.
If a part occurs exactly twice in positions $i,i+1$ and
its multiplicity form is symmetric, take the first $i-1$
top vectors and an isotropic line among the next two.
The first $i-1$ strings shorten by two and the equal pair by one
each. In either case the displayed formula drops by $i^2$
for $q$, recovered from the zero $\GL_i$ block.
Thus the remaining partitions have no gaps and avoid these double
parts, in agreement with \cite[Theorem~3.4.2]{Top13}.

\paragraph{The characteristic of a triple.}
Take $h$ dominant. Write $\fg_j$ for its weight spaces,
$d_j=\dim\fg_j$ and $H_0=Z_H(h)$. The simple values of $h$
are integers from zero to two. Indeed the triple integrates
on the simply connected cover, and $h=[e,f]$ lies in the
span of the coroots of weight-two roots. A larger digit would
exclude that node from the span, contradicting positivity
of the inverse Cartan matrix for $h\ne0$. By the triple
strings $q=d_0+d_1$ and
\[
             [\fg_j,e]=\fg_{j+2}\qquad(j\ge-1).
\]
Thus $H_0e$ is open in $\fg_2$. Moreover $Z_{H_0}(e)$
has the same orbit on our finite flag set as $Z_H(e)$.
Indeed a map commuting with $\ad e$ preserves the filtration by
weights $\ge j$, as is seen between two strings centred at zero.
Conjugating by the cocharacter of $h$ and taking the limit at
zero therefore contracts each centralizer element to one in
$H_0$ without changing its component. One may work in the
adjoint group since the centre fixes every flag.

If a digit is two, omit all such nodes. The Levi contains
$\fg_{-1},\fg_0,\fg_1$, and the displayed surjections project
to the Levi for $j\ge-1$. Duality gives injectivity for
$j\le-1$. Thus the Levi centralizer still has dimension
$d_0+d_1$ and $H_0$ fixes the flag.

\paragraph{Binary diagrams.}
We give the small rank tests explicitly. Keep binary diagrams
in the coroot lattice satisfying the span test above and
$d_j\ge d_{j+2}$ for $j\ge0$, with even difference for odd $j$.
The parity follows from the alternating form on a string of odd
highest weight and the symmetric Killing form.
In $F_4$ this leaves zero, the five nonzero hyperspecial cases of
Section~\ref{sec:f4-local} and $1010$. For $1010$ the grade-two
roots are $0120,0121,0122,1110,1111$. Under node four these
give a binary quadratic and a linear form. Move the latter
to highest weight. The lowest coefficient of the quadratic
is then nonzero by openness. Omitting node four gives a
long-root vector in $B_3$, with $q=14$ including the centre.
The flag in the $H_0$-orbit is the line of the linear form,
so the stabilizer of $e$ fixes it.

In type $E$ take edges $13,34,24,45,56,67,78$, stopping at
the rank. Use the bracket signs of Section~\ref{sec:typeE-lists}.
On the weight-two roots in lexicographic order of simple
coefficients take $x$ with $j$th coefficient
$(j^3+77j+7)\bmod1009$, starting at $j=1$. All ranks below
are in characteristic zero. The map $\ad x:\fg_0\to\fg_2$
is onto in every row, so if the diagram occurs we may take
$e=x$. Discard failures of the other surjections. Omit each positive
node in turn. Use the resulting refinement whenever the Levi
block of $\ad x$ has nullity $q$. Again $H_0$ fixes
the flag. The counts are
\[
\begin{array}{c|rrrrr}
 &\text{binary candidates}&\text{failures}&\text{refined}&
       \text{table below}&\text{left, including zero}\\ \hline
 E_6&10&0&5&1&4\\
 E_7&16&3&3&2&8\\
 E_8&34&6&5&5&18
\end{array}
\]
For the fourth column omit node $i$. In $x$ replace the
coefficients on the Levi by ones at the positions $J$ in
the full weight-two list (again starting at one) and zeros elsewhere.
\[
\begin{array}{c|c|l|l}
 h&i&J&\text{test}\\\hline
 011010&1&1,3,5&T\\
 1000010&7&2&T\\
 1001010&3&1&T\\
 00010001&1&1,5&T\\
 00010100&7&1,10,13&[x_{11},x_{20}]\\
 01100010&1&1,3,5,10&[x_{011},x_{101}]\\
 10000101&7&10&T\\
 10001010&8&1,11,13,14,19&[x_{110},[x_{110},x_{011}]]
\end{array}
\]
To check the table, form the columns $[x,Y]$
on root vectors and simple coroots. The block from grade zero
to two has rank $d_2$, and deletion of all rows and columns
outside the Levi gives nullity $q$. The $H_0$-orbit of the
flag is a projective line, or a plane in the two rows starting
with $0001$ in rank eight. In rows $T$ project the kernel of
the first block to the simple summand acting on this projective
space. The result is a line generated by a matrix with eigenvalues
proportional to $(1,-1)$ or $(1,0,-1)$. The finite orbit consists
of eigenlines or dual eigenlines. Its size is at most two since
the full stabilizer normalizes the matrix line and can rescale
its generator only by a sign.

In the other rows $x_a$ denotes the sum of the terms
of $x$ whose roots have coefficients $a$ on the positive
nodes of $h$ in increasing order. The displayed bracket $R$ is
therefore fixed by $Z_{H_0}(x)$. In its multidegree the only
node-$i$ grades are zero and one, and $R$ has grade one.
Bracketing $R$ with the negative node-$i$ directions in
$\Lie H_0$ gives ranks $2,1,1$, respectively. Hence the
stabilizer of $R$ fixes the flag. Indeed a second projective
point would be $p s_i P$ for $p\in H_0\cap P$, with $P$ the
chosen parabolic. Then $p^{-1}R$ and its reflection both have
grade one, so the lowering operator at $i$ kills $p^{-1}R$
by the two possible grades. This contradicts the full rank,
which is invariant under $H_0\cap P$.

To check the last column, take the dominant conjugates of
the principal characteristics on the following supports.
Solve for simple values two in the coroot span of each support.
\[
\begin{array}{c|l}
 E_6&1,125,12356\\
 E_7&1,12,125,1257,1235,12356,1245\\
 E_8&1,12,125,1257,123,1235,12357,12356,1245,123568,\\
 &12457,123567,134678,124567,1234678
\end{array}
\] Include zero and in $E_8$ also the characteristics
$(4,2,2,0,1,-1,0,0)$ and $(6,4,2,2,0,2,0,-2)$ in the coordinates
of Section~\ref{sec:typeE-lists}. This gives exactly the remaining
diagrams. The two extra characteristics come from partitions
$(5,3)$ and $(7,3)$ on $D_4,D_5$, with a principal $A_1,A_2$,
respectively.

\subsection{The local calculations in type \texorpdfstring{$F_4$}{F4}}\label{sec:f4-local}

The two lengths now give two different marked orders in many
more ways. We make the local calculation once, including the
nonlinear conditions which occur at just two orbits. This will
also specify the exact numerical range of the interpolation
argument.

Use the long roots $\pm e_i\pm e_j$ and short roots $\pm e_i$
and $(\pm e_1\pm e_2\pm e_3\pm e_4)/2$. In order, twice the
simple roots are
\[
 (0,2,-2,0),\quad (0,0,2,-2),\quad (0,0,0,2),\quad (1,-1,-1,-1).
\]
For Cartan coordinates $t_i$ put $s_j=e_j(t_1^2,\ldots,t_4^2)$,
using $e_j$ here for the elementary symmetric functions.
Use basic invariants of degrees $2,6,8,12$ given by
\begin{equation}\label{eq:F4-basic}
 A=s_1,\quad U=s_2-A^2/4,\quad Y=s_3-AU/6,\quad
 C=U^2+12s_4,\quad D=U^3-36Us_4 ,
\end{equation}
with $U$ auxiliary. Invariance under the last reflection follows
by substitution. The cubic $4U^3-3CU-D=0$ gives finiteness and
degree at most $3\cdot 2^4\cdot 4!$. This is the Weyl order,
since the signed permutation group stabilizes the coordinate
octet and its orbit consists of that octet and the two octets of
half-sign vectors of respective parities. Thus $A,Y,C,D$
generate by normality.

\begin{proposition}\label{prop:F4-local}
After the flag changes of Proposition~\ref{prop:move-flags},
all nontrivial marks in type $F_4$ have the local descriptions
of Section~\ref{sec:moving-jets} in the following tables.
The four digits give the cutoffs $\mu$. The last column gives
upper bounds for the two generic marked orders, long first.
Only $I^q$ needs a nontrivial quotient $V_p/J_p$.
\end{proposition}

\[
\begin{array}{c|c|c|c}
 &q_p&\mu&(D_l,D_s)\\\hline
 R&4&0000&(0,0)\\
 L&6&0002&(2,0)\\
 S&6&0002&(0,2)\\
 LL&10&0023&(6,0)\\
 LD&8&0013&(2,3)\\
 LS&8&0022&(2,2)\\
 B_2&12&0024&(4,4)\\
 SS&10&0023&(0,6)\\
 L_3&16&0135&(8,5)\\
 LLS&12&0223&(6,2)\\
 C_{31}&14&0134&(4,7)\\
 B_{32}&10&0123&(6,3)\\
 LSS&12&0223&(2,6)\\
 B_3&22&0246&(12,6)\\
 C_3&22&0246&(6,12)\\
 I&36&1469&(18,15)\\
 F'_4&18&1235&(9,8)\\
 F'_3&16&1234&(8,8)\\
 F'_2&24&1346&(12,12)
\end{array}
\qquad
\begin{array}{c|c|c|c}
 &q_p&\mu&(D_l,D_s)\\\hline
 B_2^m&8&0013&(3,2)\\
 B_3^m&14&0134&(7,4)\\
 C_3^m&16&0135&(5,8)\\
 C_{31}^m&10&0123&(3,6)\\
 I^m&24&1346&(12,12)\\
 I^q&20&1346&(9,9)\\
 (F'_2)^m&18&1235&(8,9)\\
 H_l&36&1469&(15,18)\\
 H_s&30&1458&(14,14)\\
 H_{ls}&24&1346&(12,12)\\
 H_{2s}&18&1235&(8,9)\\
 H_{l2}&16&1234&(8,8)
\end{array}
\]

\begin{proof}
\emph{The list.}
On the left the nilpotent is zero. The labels $L,S$ mean a
long and a short $A_1$, $LL,SS$ the corresponding $A_2$'s,
and juxtaposition of different types means a product.
$R$ is regular. The four exceptions to the ordinary proper
Levi notation are
\[
\begin{array}{c|cccc}
 &LD&L_3&B_{32}&C_{31}\\\hline
 \text{derived Levi}&B_2&B_3&B_3&C_3\\
 \text{graded derived group}&D_2&D_3&D_2B_1&C_2C_1 .
\end{array}
\]
At the four nonzero vertices, $F'_2,F'_3,F'_4,I$ in simple
root order, the graded types are $C_3A_1,A_2A_2,A_3A_1,B_4$.
One can recover the list by taking the proper subsets of
the five simple affine roots, the added doubled root being
$(-2,-2,0,0)$. Take the roots of the subsystem generated by
the subset for the graded type, and all roots in the rational
span for the derived Levi. Equivalently, omit one node for
the vertices and two or more for the proper Levis. In the
latter case the subsets of sizes $0,1,2,3$ give respectively
$1,2,5,7$ different pairs of types.

On the right, $m$ means the minimal nonzero orbit in the
classical factor of rank at least two and $I^q$ means
$(2^4,1)$ in $B_4$. By Section~\ref{sec:shortflags} the
last five rows suffice at the origin, corresponding to
$A_1,\widetilde A_1,A_1+\widetilde A_1,A_2+\widetilde A_1$
and $A_1+\widetilde A_2$. The dimensions follow by subtracting
the orbit dimension in the graded group.

\emph{Proper Levi calculations.}
For ordinary zero orbits an invariant of degree $a$ in the
derived Levi vanishes to order $a$. Division of the residue
series by $z$ gives regular semisimple reduction at general
initial values, hence a single orbit by diagonalization.
For the other rows use Proposition~\ref{prop:BCD-local}.
To compute the Newton polygons in the derived
Levi of rank $n$ use the elementary functions $r_j$ of the
squared letters. At $D_a B_{n-a}$ in $B_n$ there are
$h=\min(2a,2n-2a+1)$ letters of order $1/2$, the others of
order one. The number $h$ is the rank of a general off-diagonal block
between the two grades. The orders are $\max(j,2j-h)$.
The possible relative orientation is immaterial since on a
single active plane simultaneous negation reverses both grade
orientations. At a hyperspecial orthogonal mark there is just
the ambient orientation, corrected by the central sign in odd
dimension.

At $C_3^m,C_{31}^m$ there are respectively one and three
independent letters of order $1/2$, with remaining letters of
order one. At $B_2^m,B_3^m,C_{31}$ there is a doubled leading
square. The two letters are $z^{1/2}(a+O(z))\pm z(b+O(z))$
and the remaining letter, if present, is $z(c+O(z))$.
Thus $r_1,r_2-r_1^2/4,r_3$ have orders $1,3,4$ and initials
$2a^2,a^2(c^2-4b^2),a^4c^2$, omitting $c,r_3$ in rank two.
This gives the stated independent coefficients and the open
conditions in Proposition~\ref{prop:BCD-local}. The root orders
follow by counting the roots perpendicular to the leading
letters inside the derived Levi, since all roots outside have
order zero. For example at $C_{31}$ two long and two short
roots are perpendicular. Thus the orders are $2+4/2$ and
$2+10/2$.

For the proper Levi prefixes use \eqref{eq:F4-basic} and
Lemma~\ref{lem:prefix-rank}. With $M$ the matrix of the four
doubled simple roots take
\[
 x=M^{-1}(i\mathbf1_{i\notin J})_i,\qquad
 v_i=i^2+1,\qquad (R_j)_i=j^{i-1}
 \qquad(1\le i,j\le4).
\]
For all ordinary subdiagrams $J$ of size one, two and three
use every strict jump of the ordinary degrees, including the
centre. The products of the $4,9,10$ extracted coefficients
modulo $1009$ are respectively $228,404,657$. These numbers
can be obtained by formal differentiation in
\eqref{eq:F4-basic}, truncating each matrix entry at the
desired order before expanding the determinant. Every required
jump occurs among these.

\emph{Integral sections for the order conditions.}
The nine rows below follow from
Lemma~\ref{lem:shifted-principal}. The superscript $m$ in a
row name still denotes a minimal orbit, while the period is
shown separately. The minimum rule of
Section~\ref{sec:shifted-principal} gives the displayed orders
from the following simple values.
\[
\begin{array}{c|ccccccccc}
 & I&H_l&F'_4&F'_3&F'_2&I^m&(F'_2)^m&H_{ls}&H_{l2}\\\hline
 m&2&1&4&3&2&2&2&1&1\\
 (b_i)&2211&1011&2211&1111&1111&2011&1011&0101&0100
\end{array}
\]
In each periodic row the degree-zero roots span. Their numbers,
in order, are $32,14,12,20,32,20$.
The long simple root of digit zero in the last two periodic
rows gives a minimal vector in $B_4,C_3$ respectively, as
also follows from the centralizer dimensions.

We specify generators for the applications on the sphere.
Write
\[
 \ell(t)=(t_1+t_2,t_1-t_2,t_3+t_4,t_3-t_4).
\]
This map interchanges the root lengths up to scaling and
$\ell^2=2$. Use $A,Y,C,D$ at $H_l,(F'_2)^m,H_{2s}$ and
their composites with $\ell$ at $I,F'_4$.
For the other rows the cutoffs are ceilings $\lceil d/k\rceil$,
so every homogeneous triangular substitution preserves them.

First consider $H_l,I$. At $I$ choose a short root of odd grade
and take $u$ times the sum of its two opposite root vectors,
with a variable scalar, plus $u^2$ times an arbitrary perpendicular
Cartan vector. Diagonalizing the root triple and moving its root
to $e_1$ gives the Cartan series
\[
         t=(z^{1/2}a,zy_1,zy_2,zy_3).
\]
At $H_l$ use a long-root triple with $E+za^2F$ and add $z$
times a perpendicular Cartan vector. This gives $\ell(t)$
up to a constant scaling of parameters. All four parameters may
be series in $z$. Substitution in \eqref{eq:F4-basic} on
$\ell(t)$ gives the orders $1,4,6,9$. Indeed writing
$Z=a^2$ and $r_i=e_i(y_1^2,y_2^2,y_3^2)$, the first coefficients
of $3A,-9Y/4,5C/16,15D/256$ on $\ell(t)$ are
\[
 6Z,\quad -3Z^2r_1,\quad 5Z^2(r_1^2-3r_2),\quad
 -15Z^3(2r_1^3-9r_1r_2+27r_3)/8 .
\]
They are independent and their differential lifts arbitrary
tails. This identifies the same image closure by dimension.
The triangular change induces an invertible triangular
change on first eligible coefficients, since in each direction
every monomial must respect the orders on the free box.
The orders of the two discriminants follow by counting roots
perpendicular to the active line.

At $(F'_2)^m,F'_4$ the minimizing sextic roots are $1220,0122$
respectively. The sole monomial possibly changing the
orders under triangular substitution is the square of the
sextic in degree twelve. In the principal section set all
coordinates except the sextic to zero. Contracting the simple
term outside the support of $\beta_6$ reduces the invariant
calculation to $B_3,C_3$ respectively. The principal sum there
plus a nonzero negative highest-root term has only its degree-six
coordinate nonzero, by the height grading and transversality.
Up to scaling it therefore has the Cartan values
\[
   v=(0,1,\xi,\xi^2),\qquad \ell(v)
       \quad(\xi^3=1,\ \xi\ne1),
\]
respectively. Indeed the first subsystem is on the last three
axes, the second is perpendicular to $e_1+e_2$, and their
invariant degrees are $2,4,6$. Since $D(v)=0$, the chosen
degree-twelve generators have no offending square.

For $H_{2s}$ there is also a rational section. Use the long
$A_2$ permuting positions $2,3,4$ and the short root $e_1$
in $B_4$. In the nine-space with frame indexed by $0,\pm1,
\ldots,\pm4$ and pairing $\delta_{i,-j}$ set
$F_{ij}=E_{ij}-E_{-j,-i}$. Take
\[
 X=F_{32}+F_{43}+F_{10}
   +z(F_{-1,4}+aF_{2,1}+bF_{-3,4}+cF_{2,3}+dF_{-1,2}).
\]
The constant term is principal in the indicated Levi, whose
simple roots form a base of the roots in their span.
Expanding $\det(T-X)=T^9-s_1T^7+s_2T^5-s_3T^3+s_4T$ gives
\[
 s_1=2cz,\qquad s_2=(2ad+c^2)z^2,\qquad
 s_3=-2az^2+2acdz^3,\qquad s_4=2a(ab-c)z^3 .
\]
Thus the first coefficients in orders $1,2,3,5$ of $A,Y,C,D$
are
\[
       2c,\qquad -2a,\qquad 24a(ab-c),\qquad
                    -144a^2d(ab-c).
\]
Solving in order $c,a,b,d$ gives a rational inverse. Substituting
series in these variables realizes arbitrary tails. As in
Lemma~\ref{lem:shifted-principal}, dimension proves all lower
vanishings and the rational section gives a single class.

Finally $\Delta_s$ is proportional to
$C^3-D^2=108s_4(U^2-4s_4)^2$, and $\Delta_l$ to its
composite with $\ell$. For orders $1,2,3,5$ their orders are
nine and eight respectively, since $D(\ell(v))=-864$ while
$A(v)=C(v)=D(v)=0$ and $Y(v)=1$. On the dual box they are
interchanged. For either ceiling box the pure square of the
last generator gives the asserted upper bound.

\emph{Two nonlinear initial conditions.}
Write $k=2,1$ for $H_s,I^q$ respectively. In
\eqref{eq:F4-basic} start with squared elementary coefficients
$s_1,s_2,s_3,s_4$ of orders at least $1,k,k+2,k+4$.
The general Cartan arc has two active letters of order $k/4$
and two of order one. For $k=2$ the active squares have distinct
leading terms. For $k=1$ the active letters form a single
quartic with opposite leading squares. This follows from the
two edges of the quartic in the squares. The four roots of
each length on the last plane have order one and all others
have order $k/4$, giving the two orders in the table.

Subscripts now denote Taylor coefficients in $z$. Put $u=U_k$
and $c=C_{2k+1}$. The four invariants $A,Y,C,D$ have orders at
least $1,k+1,2k,3k$, with
\[
 Y_{k+1}=-A_1u/6,\quad C_{2k}=u^2,\quad
 D_{3k}=u^3,\quad D_{3k+1}=3uc/2 .
\]
For $k=1$ also require
\[
 D_5=3uC_4/2+3v/8,\qquad uv=c^2 .
\]
Indeed $D^2\equiv C^3\pmod {z^{6k+4-k}}$ by substitution.
Conversely for $u\ne0$ the equation
$4B^3-3(C/z^{2k})B-D/z^{3k}=0$ has a unique lift of the
simple root $B(0)=u$. The displayed equations imply
$B^2\equiv C/z^{2k}\pmod {z^{4-k}}$, as seen by taking the
square root with constant $u$ and substituting modulo that
power. Thus $U=z^kB$ recovers exactly the prescribed orders.
The additional parameters are $u$ alone when $k=2$, and
$(u,c,v)=(a^2,ab,b^2)$ modulo simultaneous sign on $(a,b)$
when $k=1$. The parametrization is finite birational even
across $u=0$ since $u$ is integral and generically $D_{3k}/C_{2k}$,
and $v$ is then recovered linearly. The codimension in the
series is $5k+7=(q_p+4)/2$ in each case.

We check occurrence and uniqueness, since a normalized
coefficient image alone does not determine the Stein field.
Take the $B_2$ on the active plane with the remaining two
coordinates central in its Levi. For $H_s$ use the hyperspecial
short-root orbit $(3,1,1)$ in $B_2$. Its two negative quadratic
fields are just the two active letters, giving a single class
by Proposition~\ref{prop:BCD-local}. For $I^q$ take the
$B_4$ vertex at $(1/2,1/2,1/2,1/2)$. The integral roots on the
active plane give $D_2$ and we take regular reduction in both
$A_1$ factors. This is the case $(3,1)$ on the even grade
and $(1)$ on the odd grade of $B_2$. The same proposition
gives the negative quartic. The sign on the quartic
packet changes both grade orientations, since the packet
uses three positions in the even-dimensional grade and one
in the other. Thus there is again a single class.
The eight short weights of this $B_4$ are a half-sign octet.
Pairing with $e_1-e_2,e_1+e_2$ gives each of $(\pm1,0)$ and
$(0,\pm1)$ twice. Hence the two regular elements have joint
partition $(2^4,1)$ in the nine-dimensional representation.

In both cases the class constructed in the Levi gives a
Galois-invariant geometric class in $F_4$. Indeed the simple
root $u$ of the cubic singles out the coordinate octet, the
two slopes distinguish the planes, and the remaining choices
are signed permutations on them. The active Weyl group is
internal to the Levi. At the origin the complementary actions
fix the vertex. At the half-sum compensate any odd sign change
on the complement by an active sign. The combined change of
vertex is an integral translation of even sum, hence a coroot
translation. Its representative preserves the connected
parahoric and normalizes the Levi. The same class therefore
results for every conjugate choice.

By irreducibility and the codimension just computed, occurrence
on this open already gives the entire reduced image closure,
by Lemma~\ref{lem:local-null-jets}. To see that there can be
no other integral classes, put $V=D/C$ and use the coordinates
\[
 \left( A/z,\quad V/z^k,\quad
       (Y+AV/6)/z^{k+2},\quad (C-V^2)/z^{k+4}\right).
\]
On $u\ne0$ they are regular in the lattice variables.
The substitution is invertible on the generic series.
The four initials are
independent. After $A_1,u$ one can vary $Y_{k+2}$ and then
$D_{2k+4}$, whose coefficient in the last initial is $-2/u$.
These are precisely first free indices. Thus even when the
last two initials use higher terms of earlier rows, they can
be varied successively as in Proposition~\ref{prop:exc-moving-jets}.
The distinct nonzero
roots on the second edge are an open condition on the same
initials, since $C-V^2$ has leading term $108s_4$ and
$Y+AV/6$ has the same initial as $s_3$. Thus
Lemma~\ref{lem:reserve-field} applies. Transitivity
on the geometric classes and the invariant class constructed
above give a singleton.
\end{proof}

\begin{corollary}\label{cor:F4-gen}
For a marked simple factor of type $F_4$ the homogeneous Stein
base is a graded finite linear quotient in positive genus and
on the sphere with at least six effective marks. On the sphere
the same holds whenever, componentwise,
\[
   (m-2)(2,6,8,12)-\sum_p\mu_p\ge0,\qquad
   24(m-2)(1,1)-\sum_p(D_l,D_s)_p>0,
\]
where $m$ counts the effective marks after the flag changes.
\end{corollary}
\begin{proof}
Apply Proposition~\ref{prop:exc-moving-jets}. In positive genus
the cutoffs are at most $(1,4,6,9)$, so each degree exceeds
$2g-1$ except possibly for the quadratic at $g=m=1$.
There intrinsic genericity forces the regular row. Both
discriminants have degree $24(2g-2+m)>18m$. On the sphere
the two inequalities are exactly the sufficient degree tests.
For $m\ge6$ apply the root-length test of
Section~\ref{sec:exceptional-start}, here with highest roots
$\omega_1,\omega_4$. A mark lacking long roots is $R,S$ or
$SS$, of cost at most $0023$, giving the first inequality. With $R$
the marked order in either colour is at most $18(m-1)$.
Otherwise the second mark is distinct with cost at most twelve
in each colour, so the bound is $18(m-2)+6+12$. Both bounds
are strictly less than $24(m-2)$.
\end{proof}

\subsection{The small spherical configurations in type \texorpdfstring{$F_4$}{F4}}\label{sec:f4-sphere}

Assume $b\ge3$ by Proposition~\ref{prop:two-residual}.
The root-length test requires either $R$ or a pair
\[
       P\in\{S,SS\},\qquad Q\in\{L,LL,LD,L_3\}.
\]
Starting with $R$ or $PQ$, the following table lists the
completions which can violate Corollary~\ref{cor:F4-gen}
before further genericity tests. Write $J=\{I,H_l\}$,
so $J^2$ means any unordered pair from $J$.
\[
\begin{array}{c|l|l|l}
\text{start}&m=3&m=4&m=5\\\hline
 R& & C_3H_l^2,\ B_3 I^2 & H_l^4,\ I^4\\
 S\,LL,\ S\,LD,\ SS\,L&H_s&&\\
 S\,L_3&B_3,C_3,F'_2,I^m,I^q,H_{ls}&J^2&\\
 SS\,L_3&L_3,C_3^m,F'_4,(F'_2)^m,H_{2s},I^q&J^2,\ JH_s&
\end{array}
\]
To verify the table, add rows of
Proposition~\ref{prop:F4-local} in nonincreasing order of
charge $q$, fixing any order for ties. Keep the running sums
of $q,\mu,D_l,D_s$. Discard a branch if $\sum q>52(m-2)-6$
or if even repeating the largest remaining bounds in every
slot satisfies both inequalities. The only rows above $1346$
are $1469$ at charge $36$ and $1458$ at charge $30$.
For example $SS\,L_3$ at $m=3$ leaves charge at most $20$
and last two cutoffs at most $(3,4)$, giving the six failures
shown. At $m=5$ the only possible failure is order eighteen
at every mark besides $R$, since $PQ$ costs at most
$(0,1,5,8)$ with orders at most $(8,11)$.

One character shortens the list further. At $L_3$ a short
root has value $-1$, since on the $B_3$ coordinates all long
roots have value one and no short root does. The same value
occurs at $I,F'_2,F'_4$ independently of the nilpotent, on a
half-sign root, $e_2$, and $0121$, respectively. Beside $L_3$
exclude any of these vertices and a second $L_3$. Indeed the
two values $-1$, with a short root of value one at every other
mark in the listed tuple, violate \ref{H:generic} for $\omega_4$.
Thus we have the four tuples with $R$, the ten rows of
Lemma~\ref{lem:f4-ten}, and $SS L_3 H_l^2$.

\begin{lemma}\label{lem:f4-short}
The four configurations $R C_3 H_l^2$, $R B_3 I^2$, $R H_l^4$
and $R I^4$ give graded finite linear quotients.
\end{lemma}
\begin{proof}
Use the regular mark in Proposition~\ref{prop:reserve-incidence}.
At $H_l$ and $I$ the periods are one and two. In the calculation
of Proposition~\ref{prop:F4-local}, the choices $1011$ and
$2211$ in Lemma~\ref{lem:shifted-principal} give sections of
the order box $1469$ with \emph{fixed} residue. At $B_3,C_3$
central translation leaves an ordinary zero in the derived
group. Divide by $z$ and use the principal section there,
keeping the central coordinate free.

In each case the normalization $V$ of Section~\ref{sec:free-reserve}
is the box itself. Indeed truncate the section, setting unused
tails to zero. Every element of the relative algebraic closure
integral over the box is regular on the affine Lie jets.
Restriction to the section embeds this integral extension in
the field of the box, since a prime over zero is zero.
Thus all the local hypotheses hold.
\end{proof}

\begin{lemma}\label{lem:f4-ten}
The ten configurations below give graded finite linear quotients
on a general ordered marked sphere.
\end{lemma}
\begin{proof}
Use $0,1,\infty$ and $0,\infty,1,7$ in the order shown.
Fix general labelled centres and prescribe all constant terms.
The imposed lengths are now $\max(1,\mu_j)$ at each mark.
Subtracting them from $(m-2)d_j$ leaves degrees at least $-1$
in every row. Thus all prefixes can be prescribed even though
the last polynomial is fully determined. The normalized
coefficient model at fixed centres is affine of dimension $b$
by the same induction as in Proposition~\ref{prop:exc-moving-jets},
including the extra variable $u$ at $H_s$. The proper image on
each occurring component fills the model by dimension.

Here we verify the open conditions and monodromy by specialization.
For $A,Y,C,D$ use \eqref{eq:F4-basic}. These give the
indicated orders at $H_l,H_{ls},H_{2s}$ by the preceding
local calculation. Use the following substitutions for
the proper Levis, where $r_j=e_j(a^2,c^2,e^2)$.
\[
\begin{array}{c|c|c}
 &\text{Cartan point}&\text{local variables}\\\hline
 S&(x,b,c,e)&(b,c,e,x^2)\\
 LL&(b,a+c,a+e,a-c-e)&
 (b,a,-c^2-ce-e^2,-ce(c+e))\\
 LD&(b,a,c,e)&(b,a,c^2+e^2,c^2 e^2)\\
 L_3,B_3&(b,a,c,e)&(b,r_1,r_2,r_3)
\end{array}
\]
For $L,SS,C_3$ and $C_3^m$ use respectively $S,LL,B_3,B_3$
with the Cartan point transformed by
$(t_1+t_2,t_1-t_2,t_3+t_4,t_3-t_4)$. This similarity exchanges
lengths, up to scale.

The columns give ordinary degrees, the resultants of the two
ordinary polynomials with their derivatives, their mutual
resultant and two ordinary test positions.
\[
\begin{array}{c|c|c|r|c}
 &\deg&\operatorname{Res}(f,f')&\operatorname{Res}(f_l,f_s)&T_8,T_{12}\\\hline
 S L_3 B_3&(4,11)&743,799&330&11,19\\
 S L_3 C_3&(10,5)&731,788&817&9,5\\
 L\,SS\,H_s&(8,4)&103,652&407&8,7\\
 S\,LL\,H_s&(4,8)&145,592&543&6,7\\
 S\,LD\,H_s&(8,5)&859,341&286&17,54\\
 S L_3 H_{ls}&(4,5)&804,385&546&7,3\\
 SS L_3 C_3^m&(11,5)&401,638&142&17,5\\
 SS L_3 H_{2s}&(8,4)&671,489&10&4,16\\
 S L_3 H_l^2&(10,5)&331,504&298&25,2\\
 SS L_3 H_l H_s&(11,5)&788,225&750&3,14
\end{array}
\]
We specify the finite calculations modulo $1009$.
\begin{enumerate}
\item Use centre values $(1,3,7),(7,19),(11)$ for respectively
three, two, one centre coordinates. Set $u=13$ where present.
Start each configuration at $s=421$. Before each polynomial
coefficient replace $s$ by the least nonnegative residue of
$48271s$ modulo $2147483647$, then use $s\bmod1009$. Use increasing invariant degree and increasing
powers $0$ through $(m-2)d_j$ in each polynomial. Correct each
row by Hermite interpolation to the required prefixes, using
leftmost pivot columns and zero free corrections. At infinity
reverse coefficients. The prefixes are computed by the
order-by-order solve in Section~\ref{sec:moving-jets}.
\item Evaluate each product of doubled roots as a polynomial
in $A,Y,C,D$ and divide by the prescribed marked factors at
finite points to obtain $f_l,f_s$. Both are nonzero at the
finite marks. The degrees check the order at infinity.
At $T_8,T_{12}$ factor the short-weight polynomial
$\prod_{\alpha\ {\rm short}}(Z-2\alpha)$, likewise by expressing
its coefficients in the four invariants. In every row the
degrees are $8,8,8$ and $12,12$, respectively, without repetition.
These operations use just homogeneous polynomial identities,
obtainable by equating coefficients after Cartan substitution.
\item To check dominance of the local initials, differentiate
the prefixes allowing all centres to vary. More explicitly, use
as variables all global polynomial coefficients and $u$ when
present. At a proper Levi recover local jets $x$ by solving
$f=\Phi(x)$ through order $\max\mu$, and use
$\delta x=(d\Phi(x))^{-1}\delta f$ at that precision. Impose
zero variation below $\mu_j$ in row $j$, differentiating the
specified right sides at $H_s$. The dimensions of the resulting
kernels are $9,9,8,8,9,7,9,7,9,9$ in order. At each mark separately
the four coefficients of indices $\mu_j$ on this kernel have
rank four, using at $H_s$ instead the four constant terms of
the rational coordinates in Proposition~\ref{prop:F4-local}.
\end{enumerate}
All pivots for the required solves are units, so these tests
lift to characteristic zero. Thus the local singleton statements
hold on the family, and the ordinary crossings are simple and
disjoint.

Work first over the rational parameter field of the interpolation,
allowing the centres to vary and in the four-point case also the
fourth position. Over $\Z_{(1009)}$ invert the denominators,
the pivots used in the solves and the discriminant at the
ordinary evaluation point. Both tests lie on this normal integral
open of the parameter chart times the ordinary curve. The Cartan
cover is a finite \'etale $W$-torsor there, since $1009$ is prime
to $|W|$ and the tested values are regular. Each connected finite
\'etale cover of this open has connected generic fibre by normality.
Thus the generic arithmetic group contains representatives of
both Frobenius classes. It normalizes the subgroup generated by
ordinary inertia of the geometric generic curve, since it
permutes the ordinary branch points and a different path
conjugates inertia geometrically.

The two permutations force all reflections. For each length,
the root lines split into three sets of four mutually
perpendicular lines. Take both signs on each line. For short
roots use the coordinate axes and the two parities of half
signs, and for long roots the three pairings of four indices.
An element of order twelve cycles the three sets, since a
stabilizer acts by signed permutations of four axes and none
has order twelve. An element of order eight preserves at
least one set and is transitive on it. Indeed its fourth
power is $-1$, since the eighth cyclotomic polynomial has
degree four and the action is rational and faithful.
The roots whose reflections belong to the ordinary inertia
subgroup meet both lengths. At either length, powers of the
order-twelve element take one such root into the set preserved
by the order-eight element. Powers of the latter fill this set,
and the former cycles it through the three sets.
Thus the geometric generic Weyl group is full. This persists
over an algebraic closure of the complex parameter field.
On the ordinary open with the discriminant removed the cameral
torsor has geometrically integral generic fibre over the
parameters. By spreading out, the same holds over a dense open
of the parameter space. Intersect with the dense opens of the
local tests and simple crossings. For general positions and
general labelled centres this open is dense in the remaining
affine parameters. Proposition~\ref{prop:exceptional-component-field}
therefore gives degree one over the normalized model. Use
Proposition~\ref{prop:move-flags} to return to the homogeneous
base.
\end{proof}

\subsection{A family on a short-root hyperplane}\label{sec:F4-mirror}

\begin{proposition}\label{prop:F4-mirror}
For $SS L_3 H_l^2$ the Stein base on the translated component
is affine three-space at general fixed centres. The homogeneous
base is smooth.
\end{proposition}
\begin{proof}
Put the four marks at $0,\infty,1,\lambda$ and write
$Q=(t-1)(t-\lambda)$. The calculation has a special feature.
Everywhere on the curve one short root vanishes. To determine
the finite sheets we shall move an ordinary modification along
the curve of the remaining eigenvalues.

\emph{The coefficient image.}
The four sections $A,Y,C,D$ have degrees $4,12,16,24$.
At $SS$ we have $C,D$ of orders at least $2,3$. Indeed after
a Weyl transformation the centre has $U=\prod t_i=0$.
The long-root quotient, with coordinates $A,Y,U,\prod t_i$,
is \'etale there since no long root vanishes. Thus $C,D$ are
the ordinary transverse invariants of the short $A_2$.
At $H_l$ the orders are $1,4,6,9$. It follows that
\[
 C=t^2 Q^6 c(t),\quad D=t^3 Q^9 d(t),\qquad
 \deg c\le2,\quad \deg d\le3 .
\]
The short discriminant is proportional to $C^3-D^2$ by
\eqref{eq:F4-basic}, or by multiplying the short roots.
Its order at infinity is at least five by the $L_3$ row.
Hence $\deg(c^3-d^2)\le1$. At the centre $b e_1$ there
$U=-b^4/4\ne0$, so both displayed degrees are exact.
Set $R=c^3-d^2$. Then
$d(3c'd-2cd')=cR'-3c'R$ has degree at most two.
Since $\deg d=3$, the bracket vanishes. Thus $c^3/d^2$
is constant, equal to one by the leading terms.

Write $c=r^2,d=r^3$ with $r$ linear and set
$U=tQ^3r=D/C$. This is the root of the cubic in
\eqref{eq:F4-basic} giving fourth letter zero.
The other three squared letters have sum $A$, second symmetric
function $U+A^2/4$, and product $Y+AU/6$.
At $L_3$ the unit letter has square $b^2$ at infinity.
The product of the two remaining small squares must vanish
to order three there by $0135$. The last order is automatic
because the fourth letter vanishes. Thus, putting $A=Qa$,
$\ell=tr$, $Y=Q^4(p-a\ell/6)$, we have
\[
 a=a_0+\alpha t+a_2t^2,\quad
 \ell=t(v-a_2^2 t/4),\qquad p=p_0+wt .
\]
Here $a_2=b^2$, and $a_0,p_0$ are the two fixed independent
values from $SS$, up to the fixed frame. In particular
$a_2p_0\ne0$. The three free coefficients $\alpha,v,w$
are regular functions of the sections, since the leading
coefficient of $r$ is fixed and nonzero. This is a closed
affine three-space containing the proper image, hence equal to
the image by \eqref{eq:charge-dim}. With $X$ a squared letter
divided by $Q$, take the smooth projective normalization $D_*$
of the signed curve
\begin{equation}\label{eq:F4-sign}
       X(X-a/2)^2+Q(\ell X-p)=0,\qquad x^2=QX .
\end{equation}
For general parameters and ordinary $t$ the cubic has three
distinct nonzero roots, as seen by varying $w$. No other short
hyperplane occurs generically since $U\ne0$ and the fourth
letter is zero.

\emph{The volume estimate.}
On the translated component $M$ write $h:M\to Z$ for the Stein map, $\rho:Z\to\A^3$
for the finite map and $\sigma$ for the symplectic form.
On a general fibre $F$ of $h$, contraction with lifts identifies
tangent vectors $\xi$ to $Z$ with invariant one-forms $\eta_\xi$
on the abelian torsor $F$, since $F$ is Lagrangian. Put
$\theta=x\,dt/(tQ)$ on the family of signed curves.

There is a map $m:D_*\to F$ with
\[
 m^*\eta_\xi=c\,(\iota_{\widetilde{d\rho(\xi)}}d\theta)|_{D_*}
\]
for a fixed $c\ne0$, where the tilde denotes any lift to the
curve family. Indeed away from coincidences a signed letter
specifies a cocharacter $\pm2e_i$ in a Cartan frame. The
stabilizer of the fourth coordinate hyperplane has order
$1152/12=96$, exhausted by signed permutations of the first
three coordinates and the sign on the fourth. This cocharacter
is central in the Levi of the semisimple part, so commutes with
the full field and is independent of frame. It varies algebraically.
The generalized eigenspace projections of the adjoint field
are polynomial in it after separating the eigenvalues, giving
the semisimple part, and diagonalizing frames exist \'etale
locally since the centralizer is a fixed smooth Levi.

Fix an object of $F$ and a general $q_0$ on each component of
$D_*$. Modify by the indicated cocharacter at $q$ and its
negative at $q_0$. To see the family algebraically, work over
the ordinary open where the signed cover is \'etale. Split
the sheets \'etale locally, apply their cocharacters to the
transition functions of $\mathcal O(q-q_0)$ and multiply.
All these cocharacters are central in the same Levi, so the
product descends independently of the ordering. The canonical
trivialization off the two projected points glues back the
original object elsewhere. At $q=q_0$ the twist is trivial.
Stability is open and the invariants are unchanged, giving a
rational map into $F$ which extends by properness.
Moving $q$ gives the transition principal part
$-2e_i\,dt(q)/(t-t(q))$ in the signed frame, with local fields
unchanged. By Proposition~\ref{prop:rotation-family} this pairs
by residue with the field variation. Brackets from changing
frame and the derived Levi pair to zero. Thus only the signed
letter varies, giving the formula by lifting with $t$ fixed.
It is independent of lift since two vertical vectors pair to zero.

Take a general point of any divisor $T=0$ in $\A^3$. We check
below that the normalized family is smooth there except for
nodes $uv=T$, and $d\theta$ is holomorphic on the total space.
Hence the contractions for the three base coordinate vectors
have squared $L^2$ norms $O(1+|\log|T||)$ on nearby fibres.
Indeed on the neck lift $\partial_T$ by $u^{-1}\partial_v$.
The restriction is a bounded multiple of $du/u$ on
$|T|/\delta<|u|<\delta$. Tangential contractions are bounded
combinations of $du,dv$, each of bounded squared norm by integration
in its own disc coordinate. Use compactness away from the necks.

At a general point above this divisor use coordinates
$(s,y_1,y_2)$ on $Z$ with $\rho=(s^e,y_1,y_2)$.
The density of $h_*|\sigma^3|^2$ is a constant times the integral
on $F$ of $|\eta_{\partial_s}\wedge\eta_{\partial_{y_1}}
\wedge\eta_{\partial_{y_2}}|^2$, by expansion in base and fibre
directions. After choosing an origin, addition of three copies
of $m$ gives a dominant map from some component of $D_*^3$ to
$F$. Indeed the tangent images span, since a form killing them
would give zero variation of every letter, hence $d\rho(\xi)=0$
and $\xi=0$ at a general point. Pulling back by this map computes the integral up to the positive degree of the map. Invariant forms pull back to sums,
so expanding the wedge and integrating on the product gives
the bound
\[
               O\bigl(|s|^{2(e-1)}(1+|\log|s||)^3\bigr).
\]
Yet the density is bounded below. Over $s=0$ a dominating
divisor in $M$ exists by proper surjectivity and is generically
in the smooth symplectic stratum by codimension. Near its
general point $h$ is $(u^k,y_1,y_2)$ in local coordinates
by generic smoothness along the divisor and extraction of a
unit root. A small polydisc contributes at least a positive
constant times $|s|^{2/k-2}$. Thus $e=1$.

\emph{Verification on the curve.}
On $tQX\ne0$ the signed cover is \'etale over
$G+vX-w=0$, where
\[
 G=\frac{X(X-a/2)^2}{tQ}-\frac{a_2^2tX}{4}-\frac{p_0}{t}.
\]
Singularities satisfy $G_t=0$, $v=-G_X$, $w=G+vX$.
The first equation is reduced for general centres. As a polynomial
in $X$ its constant term $p_0/t^2$ is a unit with independent
parameter $p_0$, and its $X$-derivative is independent of $p_0$.
Thus the incidence is a generically smooth surface. Over a
divisor its dominating components map generically finitely
and separably. The differential kernel is the kernel of the
Hessian in $X,t$, so the general collision is a node smoothed
by $w$. At $X=0$ with $tQ\ne0$, $p=0$ forces $w\ne0$, so
the cubic has nonzero $t$-derivative $-Qw$ and branching is
simple. At zero the three roots are distinct and nonzero.

At $q=1,\lambda$ write $A_q=a(q)/2$. If $A_q=0$ the general
parameter has $p(q)\ne0$. The cubic is smooth by its
$t$-derivative and $x^2=X^2(X-a/2)^2/(p-\ell X)$ separates
the two branches. For $A_q\ne0$ near $X=0$ use
$(x/Q)^2=p/((X-a/2)^2+Q\ell)$ with unit denominator, smooth
even at $p(q)=0$ since $w\ne0$ there. Near $X=A_q$ put
$n=X(X-a/2)/x$. The equations $x^2=QX$, $xn=X(X-a/2)$
solve for $t,X$ in $x,n$. The remaining equation
$n^2=p-\ell X$ has a collision only at $x=n=0$,
$p(q)=\ell(q)A_q$. Its quadratic part is
\[
 n^2+\frac{\ell(q)}{A_q}xn+
 \frac{\ell'(q)A_q+\ell(q)a'(q)/2-w}{Q'(q)A_q}x^2 .
\]
This is generically nondegenerate since after eliminating $w$
only the squared mixed coefficient contributes a quadratic
term in $v$. Again $w$ smooths the node.

At infinity put $s=1/t$, $A_*=s^2a$, $Q_*=s^2Q$,
$P=w+p_0s$, $B_*=s^3(a^2/4+Q\ell)$, regular by cancellation.
The high root of $s^2X$ has simple nonzero value $a_2$,
giving two smooth signed branches. For the others put $y=sX$.
Then
\[
 yL=sQ_*P,\qquad L=B_*-A_*y+sy^2,\qquad (s^2x)^2=sQ_*y .
\]
If $B_*(0)\ne0$ the branch at $y=0$ gives
$(sx)^2=Q_*^2P/L$, smooth even for $w=0$ since $p_0\ne0$.
The branch at $y=B_*(0)/a_2$ is simply ramified. On
$B_*(0)=0$ the general $w$ is nonzero. There $s$ is a
function of $y$ with derivative zero at the collision, so
$(s^2x/y)^2=L/P$ has nonzero $y$-derivative on the right.
These finite charts agree on the dense open by their formulas
and hence give the normalization.

Finally $\theta$ has only logarithmic poles with constant
residues. Indeed $x$ vanishes above $1,\lambda$, while $x$
at zero and $s^2x$ at infinity have fixed limiting values.
This checks all divisors since the family is finite over the
$t$-line times the parameter open. Thus $d\theta$ is regular
by smoothness of the total space. Purity as in
Section~\ref{sec:uniform-vertex} and simple connectivity of $\A^3$ give degree one, and
Proposition~\ref{prop:move-flags} gives the homogeneous conclusion.
\end{proof}

\begin{theorem}\label{thm:F4-all}
For every marked component of type $F_4$ the homogeneous
base for general marked positions is a graded finite linear
quotient. For arbitrary positions the link in positive
dimension has the homotopy type of a finite unitary quotient
of $S^{2b-1}$.
\end{theorem}
\begin{proof}
Combine Corollary~\ref{cor:F4-gen}, Lemmas~\ref{lem:f4-short}
and~\ref{lem:f4-ten}, and Proposition~\ref{prop:F4-mirror},
using Proposition~\ref{prop:finite-graded-descent} for any
flag descent. In the four-mark calculation descend on the chosen
general curve and use Section~\ref{sec:uniform-vertex} to transfer
the homotopy type to the original curve.
\end{proof}

\section{A differential criterion for the groups of type E}\label{sec:rank-test}
This section completes the proofs of Theorems~\ref{thm:marked-quotient}
and~\ref{thm:both} (Section~\ref{sec:e8-global}).

In types $E_6,E_7,E_8$ we can avoid determining either
the equations of the local image or the number of integral
classes over its generic point. Recall from
Section~\ref{sec:free-reserve} the map
\[
      \pi:S\longrightarrow V,\qquad
      D_0=\dim V=rN-c,\qquad c=(q+r)/2.
\]
Here $S$ is the affine space of jets with fixed residue and $V$
is the normalization in the relative algebraic closure in $\C(S)$.
In particular $V$ includes all finite choices visible on the source.
Write $o$ for the vertex. We look at derivatives at \emph{all}
points of the null fibre, even when no single derivative has large rank.

\subsection{Splitting off tangent directions}

\begin{proposition}\label{prop:null-span}
Put
\[
      U=\sum_{x\in\pi^{-1}(o)}d\pi_x(T_xS)\ \subset T_oV.
\]
If $\dim U\ge D_0-2$, then $V$ is smooth.
In computing a lower bound one may use the original coefficient
functions and any $J$-invariant polynomials on the first layer.
\end{proposition}

\begin{proof}
Use the positive Higgs grading on $A=\C[V]$.
Through each $x$ over $o$ take the finite plane germs of
Section~\ref{sec:uniform-local-global-link}.

General planes span $T_xS$. Moreover $U$ is graded by equivariance.
Choose homogeneous $s_1,\ldots,s_l\in A$ inducing a basis of $U^*$.
Thus the planes, allowing $x$ to vary, satisfy the joint tangent
condition of Lemma~\ref{lem:trace}. We get
\[
             V\simeq\A^l\times V',\qquad
             \C[V']=A/(s_1,\ldots,s_l).
\]
In particular $V'$ is normal. In the finite plane germ above,
the fibre of the projection to $V'$ over its vertex has dimension
$l$ by finiteness. A general plane of dimension $D_0-l$ through
$x$ thus gives a finite dominant germ from a smooth plane to $V'$. If
$D_0-l\le2$, Proposition~\ref{prop:two-residual}
gives a graded linear quotient for $V'$, hence for $V$.
Lemma~\ref{lem:reserve-local} gives smoothness.
The assertion on first-layer functions follows from the same
lemma, independently of smoothness.
\end{proof}

\subsection{A count with positive roots}\label{sec:null-count}

Return to the notation of Section~\ref{sec:shifted-principal}.
Use the same minimum rule for $\mu_d$, now allowing
$\sum_d\mu_d>c$. Choose a simple grading $b_i\ge0$
modulo the period $m$. An optional positive nonsimple root
$\eta$ must have $b(\eta)\equiv0\bmod m$. Consider
\begin{equation}\label{eq:null-jet}
        X(u)=\sum_i u^{b_i}E_{\alpha_i}+E_\eta ,
        \qquad z=u^m ,
\end{equation}
omitting the last term if no root is indicated.
All coefficients lie in one nilradical. We require $X(0)$ to
lie in the prescribed orbit for the degree-zero root system.

\begin{lemma}\label{lem:null-count}
For distinct basic degrees, \eqref{eq:null-jet} gives
\[
       \dim U\ \ge\ \sum_d(N-\mu_d)
          =D_0-\left(\sum_d\mu_d-c\right).
\]
For several such presentations of the same grading and orbit
one may first take the minimum in each degree.
\end{lemma}
\begin{proof}
For each $d$ choose a minimizing transverse root $\beta_d$. Vary
$X$ in the allowed directions
\[
             u^{mj-b(\beta_d)}E_{-\beta_d},
               \qquad \mu_d\le j<N.
\]
For an invariant of degree $a$, a nonzero term of the derivative
must balance the height $d-1$ with $a-1$ positive heights.
Consequently $a\le d$. If $a=d$, all heights must be one.
The additional root has disappeared. Conjugation by the
cocharacter with simple values $b_i$ and transversality at the
principal nilpotent give a nonzero constant times $z^j$.
Order the rows by degree. These are triangular pivots in the
original coefficient space, hence give the bound for $U$.
We may take columns from different jets, conjugating their
residues to the same representative, since the pivots are in
the same coefficient coordinates.
\end{proof}

The map from $U$ to the original coefficient space respects
the Higgs grading. Extra functions of other degrees can therefore
supply independent directions. This observation will account for
the only two losses greater than two.

\subsection{A regular semisimple mark}\label{sec:e8}
\begin{proposition}\label{prop:typeE}
For each labelled factor of type $E_6,E_7$ or $E_8$ the homogeneous
Stein base is a graded finite linear quotient.
\end{proposition}

In these three types the highest root is the fundamental
weight at node $2,1,8$, respectively, with the numbering of
Section~\ref{sec:shortflags}. There is just one root length.
Hence Section~\ref{sec:exceptional-start} supplies a regular
mark for Proposition~\ref{prop:reserve-incidence}. Refine the
other marks as in Section~\ref{sec:shortflags}. It remains to
verify the two local hypotheses of that proposition.

\subsection{The local lists}\label{sec:typeE-lists}
Translate the centre of each graded quotient to a general value.
If $R_0$ denotes the degree-zero roots, the roots vanishing on a
general central element are precisely those in the rational span
of $R_0$. Thus on each simple factor of its centralizer, a Levi
subgroup, we are at a vertex.
The classical factors are of types $A,D$ and are covered by the
local arguments in Proposition~\ref{prop:BC-regular}. The torus
has no conditions beyond its prescribed constant term.
We give the calculation for every vertex of type $E$, including
those in proper Levis.

Use edges $13,34,24,45,56,67,78$ up to the rank in question.
In $E_8$ use the following doubled simple roots in an orthonormal
coordinate system, writing $\varepsilon_i$ for its basis vectors.
\[
 (1,-1,-1,-1,-1,-1,-1,1),\quad
 2(\varepsilon_1+\varepsilon_2),\quad
 2(\varepsilon_{j+1}-\varepsilon_j)\quad(1\le j\le6).
\]
For roots with simple coefficients $a,b$ and Cartan matrix $C_0$ put
\[
 [E_a,E_b]=(-1)^{\sum_i a_i b_i+\sum_{i>j}a_i(C_0)_{ij}b_j}E_{a+b}
\]
when $a+b$ is a root. For opposite roots use the same formula
with $E_0$ replaced by the coroot of $a$. These are the simply laced brackets. Indeed the sign is
bimultiplicative, its diagonal on roots is $-1$ and interchanging
two roots multiplies the sign by $(-1)^{(a,b)}$. Substitution
in Jacobi gives cancellation of the two nonzero terms for a
root sum, and the coroot relation for sum zero.

The degree-zero roots span, so the grading point in the closed
alcove is a vertex. Delete its node to obtain $H$. The period
$m$ is the highest root coefficient there, one at the affine
node. Coweight translations inducing diagram symmetries give
conjugate Lie gradings.

The tables give the centralizer dimension $q$, the data $b,\eta$
of \eqref{eq:null-jet} and the loss $\epsilon=\sum_d\mu_d-(q+r)/2$.
The basic degrees in order are $(2,5,6,8,9,12)$ for $E_6$,
$(2,6,8,10,12,14,18)$ for $E_7$ and $(2,8,12,14,18,20,24,30)$
for $E_8$. For the ordinary zero residue take $m=1$, all
$b_i=1$. Then $\mu_d=d$ and $\sum d=(\dim G+r)/2=c$.

Recover the orbits from Section~\ref{sec:shortflags}. At most
one factor carries a nonzero orbit, never a type $A$ factor.
For $D_l$ the partitions of $2l$ have even parts of even
multiplicity, no gap greater than one including at zero, and
no odd part occurring twice. None is very even. These lists
and the exceptional lists have distinct dimensions for each
fixed $H$ except at $q=46$ for ordinary $E_8$, with dominant
characteristics $10010001,00100101$ in table order.
\begin{table}[!t]\begin{minipage}{\linewidth}
\renewcommand{\arraystretch}{0.96}
$E_6,E_7$ are on the left, ordinary $E_8$ on the right. A dash means no extra root.
\[\begin{array}[t]{cccr|c|r}
G&H&m&q&b&\epsilon\\\hline
E_6 & E_6 & 1 & 56 & 111011 & 0\\
 &  &  & 38 & 100101 & 0\\
 &  &  & 24 & 000100 & 0\\\hline
E_6 & A_5A_1 & 2 & 38 & 111111 & 0\\\hline
E_6 & A_2A_2A_2 & 3 & 24 & 111111 & 0\\\hline
E_7 & E_7 & 1 & 99 & 1110111 & 0\\
 &  &  & 81 & 1110101 & 1\\
 &  &  & 69 & 1001011 & 0\\
 &  &  & 63 & 1001010 & 0\\
 &  &  & 51 & 1001001 & 0\\
 &  &  & 43 & 0001001 & 0\\
 &  &  & 41 & 1000101 & 2\\\hline
E_7 & D_6A_1 & 2 & 69 & 1111112 & 0\\
 &  &  & 51 & 1110112 & 1\\
 &  &  & 41 & 1101011 & 1\\
 &  &  & 37 & 1001101 & 1\\
 &  &  & 33 & 1001010 & 0\\\hline
E_7 & A_7 & 2 & 63 & 1111111 & 0\\\hline
E_7 & A_5A_2 & 3 & 43 & 1111111 & 0\\\hline
E_7 & A_3A_3A_1 & 4 & 33 & 1111112 & 0\\
\end{array}
\qquad
\begin{array}[t]{ccr|cc|r}
H&m&q&b&\eta&\epsilon\\\hline
E_8 & 1 & 190 & 11101111 & - & 1\\
 &  & 156 & 11101011 & - & 2\\
 &  & 136 & 10010111 & - & 1\\
 &  & 120 & 10010101 & - & 0\\
 &  & 112 & 10010101 & 01121000 & 4\\
 &  & 102 & 10010011 & - & 2\\
 &  & 94 & 10010010 & - & 1\\
 &  & 86 & 00010011 & - & 1\\
 &  & 84 & 00010011 & 00111100 & 2\\
 &  & 80 & 00010010 & - & 0\\
 &  & 76 & 00010010 & 00111100 & 2\\
 &  & 72 & 00010010 & 01122100 & 4\\
 &  & 66 & 00010001 & - & 0\\
 &  & 60 & 10001000 & - & 1\\
 &  & 48 & 00001000 & - & 0\\
 &  & 46 & 00100001 & - & 2\\
 &  & 46 & 00001000 & 00111111 & 1\\
\end{array}\]

For the remaining $E_8$ vertices use both $D_8$ rows at $q=72$ together.

\begingroup
\setlength{\arraycolsep}{3pt}
\[\begin{array}[t]{ccr|cc|r}
H&m&q&b&\eta&\epsilon\\\hline
D_8 & 2 & 120 & 11111111 & - & 0\\
 &  & 94 & 11101111 & - & 1\\
 &  & 76 & 11101011 & - & 2\\
 &  & 72 & 01101101,\, 10011012 & - & 2\\
 &  & 66 & 10010111 & - & 0\\
 &  & 60 & 10010101 & - & 0\\
 &  & 56 & 10010101 & 01121000 & 2\\
 &  & 46 & 10010010 & - & 1\\
 &  & 36 & 00010010 & 01122100 & 2\\\hline
D_5A_3 & 4 & 60 & 11111111 & - & 0\\
 &  & 46 & 11101111 & - & 1\\
 &  & 36 & 01101101 & - & 1\\
\end{array}
\quad
\begin{array}[t]{ccr|cc|r}
H&m&q&b&\eta&\epsilon\\\hline
E_6A_2 & 3 & 86 & 11111113 & - & 1\\
 &  & 64 & 11101113 & - & 2\\
 &  & 46 & 01101011 & - & 1\\
 &  & 32 & 01100100 & - & 0\\\hline
E_7A_1 & 2 & 136 & 11111122 & - & 1\\
 &  & 102 & 11110112 & - & 2\\
 &  & 84 & 11010112 & - & 2\\
 &  & 72 & 10011011 & - & 2\\
 &  & 66 & 10010102 & - & 0\\
 &  & 54 & 00101011 & - & 1\\
 &  & 46 & 00101001 & - & 1\\
 &  & 44 & 00101001 & 01111110 & 2\\\hline
A_8 & 3 & 80 & 11111111 & - & 0\\\hline
A_4A_4 & 5 & 48 & 11111111 & - & 0\\\hline
A_7A_1 & 4 & 66 & 11111122 & - & 0\\\hline
A_5A_2A_1 & 6 & 46 & 22111111 & - & 1\\
\end{array}\]
\endgroup
\end{minipage}\end{table}

\paragraph{How to check the tables.}
The indecomposable positive roots among $b(\alpha)\equiv0\bmod m$
give the diagram of $H$ by inner products. For $\eta$ absent,
make the principal characteristic on the zero digits of $b$
dominant in this system (Section~\ref{sec:shifted-principal}).
For $D_l$ subtract vector weight multiplicities two apart to
obtain the partition. Both $D_8$ rows at $72$ give $(3,2^2,1^9)$.
Their orders $(1,3,4,5,6,6,8,10)$ and $(1,3,4,4,6,7,8,11)$
have coordinatewise minimum of sum $42$, only two more than
$c=40$. This is why we use both points in the same null fibre.

When $\eta$ occurs, use the bracket above on the degree-zero root
spaces and the Cartan subalgebra. The successive nonzero ranks are
\[
\begin{array}{c|r|l}
 H&q&\rank((\ad X(0))^j),\quad j=1,2,\ldots\\\hline
 E_8&112&136,59,14,1\\
 &84&164,104,58,22,4,1\\
 &76&172,109,60,26,8,1\\
 &72&176,113,64,31,10,2\\
 &46&202,159,120,88,60,38,22,10,4,1\\
 D_8&56&64,29,6\\
 &36&84,54,30,14,4,1\\
 E_7 A_1&44&92,60,34,14,4,1
\end{array}
\]
These data determine the orbit, a check needed even when the
dimension agrees with a single entry of the reduced list.
Indeed for a candidate characteristic write $d_j$ for the
dimension of weight $j$ in $\Lie H$, including the Cartan.
By the triple strings the rank drop from power $j-1$ to $j$
is $d_{j-1}+d_j$. Try the simple values $0,1,2$ on the first
factor, taking zero on the second since every root of the
support is orthogonal to it. The unique matches in the five
ordinary rows are
\[
10000001,\quad00000101,\quad00100001,\quad01000010,\quad00100101.
\]
The two orthogonal partitions are $(3,2^6,1)$ and $(4^2,3,2^2,1)$,
and the $E_7$ characteristic is $1001000$.
Finally for each $d$ take the least cost at height $d-1$ as
in Section~\ref{sec:shifted-principal}, always in the ambient
root system. This gives the displayed losses without any choice
of basic generators.

\subsection{The bottom weight of the first jet}\label{sec:two-traces}
At the ordinary vertex of $E_8$ only $q=72,112$ remain.
The same observation supplies the missing directions in both rows.
Write $x=e+zy+\cdots$, let $(e,h,f)$ be a triple, and grade
$\fg$ by $h$, with highest weight $M$. Project $y$ to
$v\in\fg_{-M}$. Positive congruences add brackets $[a,e]$
to $y$, invisible in $v$. The Lie algebra $\fg^e$ has
nonnegative weights and only its weight-zero part, the triple
centralizer, can act on $v$. Thus when this part acts trivially,
the coordinates of $v$ are invariant under the connected
group $J$ and descend by Proposition~\ref{prop:null-span}.
For even $M$ this holds automatically on a bottom line.
Indeed $\langle v,(\ad e)^M w\rangle$ for the Killing form
is nondegenerate by the triple strings and symmetric by invariance.

Use bidegrees (Higgs degree, Taylor order), dividing the
corrected doubled weights by two. The bottom coordinates have
bidegree $(1+M/2,1)$. We count with the roots
$\pm\varepsilon_i\pm\varepsilon_j$ for $i<j$ and the half sums
$\tfrac12(\pm\varepsilon_1\pm\cdots\pm\varepsilon_8)$ with
an even number of minus signs.

\paragraph{The row at $72$.}
Take $e=n+e'$ in $D_4D_4$, with $n$ of partition $(5,3)$
and $e'$ a root vector for $\varepsilon_5-\varepsilon_6$.
For $h=(4,2,2,0,1,-1,0,0)$ the bottom consists of the two
root lines $-\varepsilon_1-\varepsilon_2,-\varepsilon_1-\varepsilon_3$
of weight $-6$. The two root lists contribute respectively $16,16$ roots of
weight zero and $15,16$ of weight two. Hence $\dim\fg_0=40$,
$\dim\fg_2=31$.
By the triple strings their difference is the dimension of the
triple centralizer. The three commuting rank-one algebras for
$\varepsilon_5+\varepsilon_6$ and $\varepsilon_7\pm\varepsilon_8$
already give nine dimensions and commute with the first $D_4$.
Hence we obtain two independent differentials of bidegree
$(4,1)$ at the constant jet.

\paragraph{The row at $112$.}
Take $e=E_{12}+E_{23}+E_{45}$ in the $A_4$ on the first
five coordinates, using matrix units. For
$h=(2,0,-2,1,-1,0,0,0)$ the unique bottom line is
$\C E_{31}$ of weight $-4$. Write $\ell$ for its coordinate.
Put $P_8(x)=\tr((\ad x)^8)$. In $[z^3]P_8$ a term with
six or more copies of $e$ cannot have total weight zero.
Thus every term uses five copies of $e$ and three of $y$.
Their three weights must sum to $-10$, forcing at least one
bottom factor. Consequently $X=[z^3]P_8/\ell$ is a polynomial
on the first layer, invariant by cancellation, and descends too.

On $x=e+z(\ell E_{31}+E_{34}+wE_{51})$ the five-dimensional
characteristic polynomial is $T^5-z\ell T^2-z^2w$.
For its roots $t_i$, the $E_8$ root sum is
\[
 P_8=2\sum_{i<j}(t_i-t_j)^8+10\sum_{i<j}(t_i+t_j)^8
             +20\sum_i t_i^8=-2880 z^3\ell w.
\]
The last equality follows from Newton's identities.
At $\ell=w=0$ the jet is nilpotent, and $\ell,X$ have
independent differentials there. Their bidegrees are $(3,1),(5,2)$.

In both cases these bidegrees are distinct from those of the
raw rows. The two extra directions therefore reduce the
remaining dimension from four to at most two.

\subsection{From the local images to the global base}\label{sec:e8-global}
\begin{proof}[Proof of Proposition~\ref{prop:typeE}]
By Lemma~\ref{lem:null-count} and the two additional calculations,
Proposition~\ref{prop:null-span} applies in every row. It remains
to check the character condition of Lemma~\ref{lem:reserve-local}
when $m>2$. For zero residue the reductive group at the vertex
is semisimple. For nonzero residue only $D_5A_3$ and $E_6A_2$
need checking. The two partitions in $D_5$ are $(2^2,1^6)$
and $(3,2^2,1^3)$. Their connected triple centralizers are
semisimple by the multiplicity forms.

In $E_6$ the principal supports are $1,125,12356$. The connected
centre of the Levi of the support is a maximal torus of the
triple centralizer, since inside the Levi the derived triple
is principal. To count the roots of the triple centralizer, group the
$E_6$ roots by their coefficients off the support. For each
nonzero tuple subtract the number of roots of triple weight two
from the number of weight zero. This counts the trivial strings.
The resulting nonzero weights number $30,8,2$ and have ranks
$5,3,1$, respectively, equal to the torus dimensions. This proves
semisimplicity in all three cases. Thus also the effective
connected frame action has no nontrivial character.

The local arguments apply factor by factor after the central
translations. Indeed the jet sources and invariant quotients
are products there, and so are the normalizations in the relative
algebraic closures, since the resulting generic fibres are
geometrically integral. The exceptional divisors in the first
layer of Lemma~\ref{lem:reserve-local} are pulled back from
individual factors, so its functions of order one work on the
product. Proposition~\ref{prop:reserve-incidence} now applies.
Descend the flags in reverse order by
Propositions~\ref{prop:move-flags} and~\ref{prop:finite-graded-descent}.
\end{proof}

\begin{proof}[Proof of Theorem~\ref{thm:marked-quotient}]
For $b\le2$ combine Proposition~\ref{prop:two-residual}
with Lemma~\ref{lem:weighted-linear-link}.
In higher dimension choose one complex structure on the
oriented surface. On the sphere choose the ordered points
in the required dense open, possible since there are only
finitely many lift sectors and factors. For their simply
connected simple factors use Theorem~\ref{thm:type-a},
Propositions~\ref{prop:BCD-positive}, \ref{prop:D-sphere},
\ref{prop:sp4} and Theorem~\ref{thm:bccomplete} in the
classical cases. In the exceptional cases apply
Theorems~\ref{thm:gpw-g2}, \ref{thm:F4-all} and
Proposition~\ref{prop:typeE}.
Omit zero-dimensional factors and include the vector space
from the torus. The product is a graded finite linear quotient,
as is its quotient by the stabilizer of the selected lift by
Proposition~\ref{prop:finite-graded-descent}.
Lemma~\ref{lem:weighted-linear-link} gives the sphere quotient.
Theorem~\ref{thm:comparison} identifies this link, up to homotopy,
with $\Delta_\infty(\UB)$ for the original curve.
\end{proof}

\begin{proof}[Conclusion of the proof of Theorem~\ref{thm:both}]
Point components have empty ends. Section~\ref{sec:calculations}
settles the closed case. For $k>0$ and $d>0$, apply
Theorem~\ref{thm:comparison} to the given curve for the square
and Theorem~\ref{thm:marked-quotient} for the homotopy type of
its base.
\end{proof}

\Needspace{10\baselineskip}
\part{Applications}\label{part:applications}
\section{Spheres and a nontrivial quotient}\label{sec:applications}

Can we take $\Gamma=1$ in Theorem~\ref{thm:both}?
We start with a family in which the homogeneous base is a vector
space. In this family one can say more about the comparison
by computing the winding numbers of explicit traces. We end
with two dual boundary complexes distinguished by their fundamental groups.

\subsection{A regular fibre detected by traces}\label{sec:directed-periods}
For $\GL_n$ one may fix just the characteristic polynomial at each puncture, allowing all Jordan types with that polynomial. For $G$ the corresponding condition is the whole reduced fibre of $G\to G/\!/G$, called a \emph{full spectral fibre}.
A full spectral fibre is the closure of one regular class
\cite[Corollary~3.5]{Su26b}. For semisimple groups see
\cite[Theorem~6.11(a),(c)]{Ste65}. Indeed a fixed semisimple
representative $s$ leaves the unipotent part in $Z_G(s)^\circ$,
since the latter part lies on a one-parameter unipotent subgroup
commuting with $s$. In this connected reductive centralizer the
regular unipotent class is dense in the unipotent variety, and its
centralizer has dimension $\rank G$. In particular every regular
semisimple class is a full spectral fibre.

For $\SL_n$ and $\GL_n$ on a closed
curve of genus at least two, consider a spectral curve
$(\lambda-\omega_0)^n=Q$, where $\omega_0$ is a holomorphic one-form
(zero for $\SL_n$) and $Q$ is a holomorphic $n$-differential with
simple zeros. In \cite[Theorem~1.3, Lemma~3.2 and Propositions~3.3--3.4]{HS26b}
we choose directed curves on this cover and take the traces of
their projections in the standard representation. The winding classes
of these traces form a $\Z$-basis of the first cohomology of a nearby
regular Hitchin fibre. This gives holomorphic coordinates at infinity
near any such direction. Here we adapt the construction to every root
system. Over a suitable ball of directions we obtain a finite covering
and compute its winding lattice.

\begin{proposition}\label{prop:finite-trace-sector}
Suppose $d=2b>0$. Allow either a closed curve of genus at least two in
any flat sector, or a marked curve with $2g+k\ge3$ under
\ref{H:compatible} and \ref{H:generic}, with each prescription
a whole reduced fibre of $G\to G/\!/G$.
The homogeneous Stein base is a graded vector space. There are $d$
regular functions $f_i$ on $\UB$, traces in representations of $G$, and
an open convex cone $\mathcal C\subset\R_{>0}^d$ such that, for large $R$,
one component $V$ of
\[
 \{x\in \UB:(\log|f_i(x)|)_i\in \mathcal C,\quad \textstyle\sum_i\log|f_i(x)|>R\}
\]
is a finite covering of the corresponding open set in $(\C^*)^d$
under $f=(f_i)$. The image under $\Psi$ of a regular fibre of
the Stein map $h$ lies in $V$ and its inclusion is a homotopy
equivalence. The
induced winding lattice in $\Z^d$ has index equal to the covering
degree. The lattice is generated by the columns of the matrix of
leading Laurent exponents of the traces for suitable positive
weights at one full crossing.
Over a smaller ball of Hitchin directions, $u_1$ has a unique
inverse computed from the leading exponents and the period map
$F$ below.
The comparison in \eqref{eq:square} is
unique up to homotopy for the fixed evaluations.
\end{proposition}
\begin{strategy}
Choose a cyclic cover with holomorphic tautological form and closed
curves along which the highest weight has a strict pointwise gap in
real growth over every other weight (\emph{directed curves}). For
Higgs fields far out in a fixed ball of
directions, the trace of parallel transport along such a curve is dominated by
its highest eigenline, which gives $\log|f_i|=tL_i(y)+O(1)$ uniformly
\eqref{eq:directed-traces}. These asymptotics make $f$ a finite covering over a
logarithmic sector, and comparison with the meridian tori of
Section~\ref{sec:marked-degree} computes the winding lattice.
\end{strategy}

\begin{proof}
We first identify the vector base.
Write $A=K_C(D)$ and let $m_j$ be the basic invariant degrees of a
simple factor. Its summand in the homogeneous base is
\[
                \bigoplus_j H^0(C,A^{m_j}(-D)).
\]
For a closed curve see Section~\ref{sec:closed-degree}.
For marked data take a simply connected simple lift at the homogeneous
endpoint. The graded nilpotent in the dense orbit at each mark is
regular in the reductive quotient. Its Borel flag is unique. Indeed
a principal nilpotent has nonzero components in all simple root
spaces modulo the commutator of the nilradical. This persists under
the Borel. By Bruhat decomposition a second Borel containing it
would require a Weyl element sending every simple root to a positive
root, hence the identity.

By Proposition~\ref{prop:move-flags} refine to these flags and vary
all ordered toral residues $r_p$. The joint Stein base is finite over
the incidence space
\[
    a_j\in H^0(C,A^{m_j}),\qquad a_j(p)=\chi_j(r_p),
\]
where $\chi$ is the invariant quotient and the fibre of $A$ at a
mark is trivialized by residue. Since $\deg A>0$,
$H^1(C,A^{m_j}(-D))^*=H^0(C,A^{1-m_j})=0$.
A splitting of restriction to the marks makes the incidence an
affine space. Its dimension equals that of the joint base by
Riemann--Roch and \eqref{eq:charge-dim} with $q_p=\rank G$ for this
factor. Thus each component dominates the incidence.

Restrict first to the open set of parameter tuples with every
$r_p$ regular. The finite joint Stein map to this incidence is
\'etale there by the argument of
Proposition~\ref{prop:reserve-incidence}. Indeed we can use any
one mark for the free toral variation in
Lemma~\ref{lem:reserve-open}. At every mark all root values are
units, so successively removing the root terms in the Iwahori
lattice gives the ordered toral series. The invariant differential
on this series is invertible. Thus the lift of a coefficient variation is unobstructed
at each mark. The locus where the field fails to be regular
at some ordinary point has codimension at least two by that lemma. The same infinitesimal lifting argument gives
ramification index one in codimension one, hence \'etaleness
by purity.

Fix one such parameter tuple. The source slice is connected by
Proposition~\ref{prop:move-flags}, and the target slice is affine
space by the restriction splitting. Its connected finite \'etale
cover has degree one. The finite joint map is therefore birational
and hence an isomorphism by normality, also on the zero-parameter
slice. Forgetting the unique flags preserves the coefficients.

The centre contributes $H^0(C,K_C)\otimes\Lie Z(G)$ as in
Section~\ref{jself:torus-detail}. Changes of lift fix the adjoint
coefficients, and a finite torus twist has zero Higgs field. Thus
the same description holds after taking the component stabilizer.
Choose a Hermitian metric making the different weight spaces orthogonal
and write $S$ for its unit sphere.
Write $h$ also for the map in these coordinates.
On the original end write $h\Psi^{-1}(x)=\delta_t y$, with
$t>0$ and $y\in S$, using Proposition~\ref{prop:stein-product}
for marked data. This angular projection represents the prescribed
link projection by Section~\ref{sec:target}.

\paragraph{Directed periods.}
In a simple factor let $H$ be the Coxeter number, the largest
invariant degree. Take the regular $c\in\ft$ with only its
degree-$H$ invariant nonzero, equal to one, constructed under
\emph{Ordinary branching} in the proof of
Proposition~\ref{prop:exc-moving-jets}.

Take a general $Q\in H^0(C,A^H(-D))$ as top coefficient, setting
the others to zero. On the normalization $\Sigma$ of $\lambda^H=Q$
in $A$ the tautological differential $\lambda$ is holomorphic.
Indeed $A^H(-D)$ has degree $H(2g-2)+(H-1)k$ and is generated
except in the two cases below. Thus $Q$ as a section of $A^H$
has simple zeros at the marks and simple ordinary zeros.
Write $z=w^H$ locally at a zero and $\lambda=u\ell$, with $u$ a
unit times $w$ and $\ell=dz$ or $dz/z$ according as the point is
ordinary or marked. At a mark $\lambda$ is a unit times $dw$.
A simple zero gives transitive cyclic monodromy. When
$(g,k,H)=(0,3,2)$ this factor contributes no directions. When
$(g,k,H)=(1,1,2)$ a nonzero $Q$ is the square of a holomorphic
elliptic differential. Use either sheet of the normalization.

Choose a narrow open convex sector of complex numbers $v$ whose
angular closure has $-\Re(vc)$ inside one open Weyl chamber.
Each root forbids only two phases. Use positive multiples of the
corresponding fundamental weights $\mu$ in the root lattice.
Their representations factor through the adjoint simple quotient
of $G$. On $-\Re(vc)$ the highest weight has multiplicity one
and strictly dominates every other weight. Its value is positive,
since the sum of all weights with multiplicities is zero.

Call a piecewise smooth regular curve directed when
$\lambda(\dot\gamma)$ lies in this sector on each regular piece,
including one-sided derivatives. Away from the marks, zeros and
branch points, directed closed curves generate $H_1(\Sigma,\Z)$.
In translation coordinates for $\lambda$, the flow in a fixed
interior unit direction $v$ is defined almost everywhere for all
time and preserves finite flat area. The excluded trajectories
through the finitely many deleted points have area zero. By
recurrence, arbitrarily near a point $p$ there is an $x$ returning
arbitrarily close to itself at large times $T$. Follow the orbit
from $\epsilon$ to $T-\epsilon$, joining its endpoints to any
ordered pair of points close to $p$ by two short segments.
For fixed small $\epsilon$ these are directed if all errors are
small enough. Mutual accessibility classes are therefore open,
so there is one. Subdivide an arbitrary loop in translation discs.
Replace each arc by the difference of two directed segments to a
common point slightly ahead. For each negative edge add the cycle
formed by that edge and a directed return path. The resulting
nonnegative cycle decomposes into directed loops, proving generation.

Choose finitely many such generators. Along their fixed projections
to $C$ the Cartan eigenform $c\lambda$ continues to a closed lift
$\Lambda_a$ for nearby coefficient tuples $a$, by \'etaleness of
$\chi$ along the paths. Consider
\[
             L_{\mu,\gamma}(a)=-2\Re\int_{\pi\gamma}\mu(\Lambda_a),
             \qquad \pi:\Sigma\longrightarrow C .
\]
Their differentials span the real cotangent space. Indeed the
variation of the lifted form at the chosen tuple is
\[
          \eta=\sum_j(d\chi_c)^{-1}e_j\,
                  \dot a_j(z)u^{1-m_j}\ell ,
\]
where $e_j$ denotes a coordinate vector and $\dot a_j(z)$ is
written in the frame $\ell^{m_j}$. At a branch it has order at
least $H-m_j$ term by term, using $\dot a_j(z)=O(z)$ at the marks.
In the exceptional elliptic case the variation is holomorphic on
either sheet. Thus if all real period derivatives vanish,
$\Re\mu(\eta)$ is exact and harmonic on the compact curve, hence
zero. The weights span and $d\chi$ is invertible at ordinary
unramified points, so $\dot a=0$. This uses only the normalization
of the cyclic cover and the lifts along the loops.

Combine the factors, using for the centre a basis of characters of
$G/[G,G]$ on the handles. Their real log periods are coordinates by
Section~\ref{jself:torus-detail}. Choose the central differential
off their kernels and invert individual characters to make the
values positive. Select $d$ independent rows $L_i$, with associated
trace functions $f_i$ on $\UB$. All $L_i$ are positive at the chosen
point, and $L(\delta_t a)=tL(a)$ along the rays in question.
The Euler vector is transverse to $S$ and maps to the radial
vector under $dL$. Thus, after normalizing the initial tuple,
$F=L/\sum_iL_i$ is a diffeomorphism on a small closed ball
$B_1\subset S$ onto its image in the open standard simplex.

\paragraph{Uniformity on the fibres.}
We claim, throughout this ball and uniformly over the fibres,
\begin{equation}\label{eq:directed-traces}
         \log|f_i(x)|=t L_i(y)+O(1)\qquad(t\to\infty).
\end{equation}
For marked data the actual coefficients of $\Phi/t$ are
$w_j(1/t,y)=w_j(0,y)+O(t^{-1})$ by
Section~\ref{sec:geom-inputs}. On the fixed ordinary paths the
periods consequently change by $O(t^{-1})$. This proves the claim
for the centre. For a simple factor we separate only the highest
weight. Its representation has bounded rescaled characteristic
coefficients on compact sets, since they are invariant polynomials
in the rescaled field.

On a finite cover of the paths by ordinary discs write $\Phi=T\,dz$
in the chosen representation. By \eqref{eq:disc-excess} the matrices
$T/t$ are bounded on smaller discs and every limit in unitary frames
is normal. The strict real gap gives a uniform complex gap for the
highest line on these discs, after shrinking $B_1$. Its holomorphic
spectral projector $P$ therefore satisfies $|P|^2\to1$ uniformly,
by continuity of the resolvent and orthogonality in every limit.
Testing Lemma~\ref{lem:end-estimate}(1) against an interior cutoff
and subtracting $1$ before integrating by parts gives, on smaller discs,
\[
              \int\bigl(|\nabla P|^2+|[T^*,P]|^2\bigr)=o(1).
\]
Translate each directed loop slightly in a fixed transverse direction
in the translation coordinates of $\lambda$. The sector condition
bounds the Jacobian away from zero on each piece parametrized by
arc length. The trace and period are unchanged by this homotopy, since
the Cartan lift continues across the strip. By Fubini and
Cauchy--Schwarz some translate has both $L^1$ norms $o(1)$.

Split orthogonally along the highest line. The mixed connection
terms have $L^1$ norm $o(1)$ since the orthogonal projector is
$PP^*/|P|^2$. The same holds for the mixed terms of $T$ by the lower left block of
$[T^*,P]$ in Lemma~\ref{lem:end-estimate}(2).
Use parallel unitary frames for the diagonal connections and
divide transport by the accumulated growth on the first line.
The remaining block then contracts at rate at least $ct$: after
division of its generator by $t$, every limit of the self-adjoint
part has spectrum below $-c$ by normality and the directed gap.
Here transport uses the negative of the connection matrix.
Thus the block diagonal evolution has norm at most one on every
subinterval. Variation of constants bounds the error from the
mixed terms by $\exp(o(1))-1$. At the endpoint the first line
contributes a unit phase and the other block contributes $o(1)$,
also after the unitary change of frame. Restoring the growth gives
\eqref{eq:directed-traces}.

\paragraph{The integral winding numbers.}
The functions $f_i$ are algebraically independent. In any
polynomial relation choose $F(y)$ avoiding the finitely many
equalities between the weights of its monomials. By
\eqref{eq:directed-traces} a single monomial would dominate.
Thus $f:\UB\to\C^d$ is generically finite and is finite \'etale
and surjective over some principal open $g\ne0$, by clearing
denominators and removing the branch locus.
Shrink $B_1$ to a ball on which all sufficiently distant dilates
are regular values of the smooth exact fibration, as in
Section~\ref{sec:marked-degree}. The regular fibres are real $d$-tori by
Sections~\ref{sec:regular-tori} and~\ref{sec:closed-degree}. Choose $y_0$ in its interior
such that $F(y_0)$ has a unique leading monomial for $g$.
Take the cone $\mathcal C$ over a small open convex ball about $F(y_0)$
whose closure stays inside $F(B_1)$ and in that same strict
region. For large $R$ the indicated logarithmic region lies
in $g\ne0$ uniformly in the arguments.

By properness all points over this region have $t$ large.
Indeed a bounded set of base values has relatively compact preimage,
on which all the $f_i$ are bounded.
They miss $y^{-1}(\partial B_1)$ by \eqref{eq:directed-traces}.
Conversely over a smaller ball about $y_0$ all sufficiently
distant Hitchin fibres lie over the region. This last family is
connected by properness and connected fibres, hence lies in one
covering component $V$. That component therefore lies over
$\mathrm{int}(B_1)$ on the Hitchin side. For a sufficiently
remote fibre $F_0$ on the chosen ray we have
\[
   \Psi(F_0)\subset V\subset
   \Psi\bigl(h^{-1}(\mathrm{int}(B_1)\times(T_0,\infty))\bigr).
\]
The composite is a homotopy equivalence by smooth proper
triviality over the contractible sector. All three spaces have
the homotopy type of a $d$-torus, the middle one by covering
theory and convexity of the log region. Thus the two arrows
induce isomorphisms on $H_1$, by taking determinants, and are
homotopy equivalences. Projection to the argument torus sends
this lattice to the subgroup defining the covering, proving
the index assertion.

\paragraph{Reading the lattice at a crossing.}
Take a ball $B_0$ about $y_0$ so small that all sufficiently
remote fibres above $B_0$ lie in $V$. Identify $L(Z_0)$ with
$S$ along rays. For $y_*\in B_0$ choose $w\in K$ with
$u_1(w)=y_*$, possible by Section~\ref{sec:marked-degree}.
Approach the monomial valuation $v_w$ by normal radii with
generic leading constants as in Section~\ref{sec:geom-inputs}.
The angular limit is $y_*$, so \eqref{eq:directed-traces} gives
\[
    F(y_*)=\frac{(-v_w(f_i))_i}{-\sum_i v_w(f_i)} .
\]
Here the denominator is positive, since $t/R$ tends to a
positive number by the nonzero normalized lift.

Choose $a=F(y_*)$ with rationally independent coordinates.
After rescaling the ray to make the denominator one, we have
$-Mw=a$ on a cone of linearity of the trace valuations.
These cones are rational and $M$ is integral. Thus $w$ must be
interior to a full cone, $M$ invertible and the weights independent.
Indeed otherwise $a$ belongs to a proper rational subspace.
At the corresponding crossing the $i$-th row $m_i$ of $M$ is
the exponent of the unique leading Laurent term $c_i z^{m_i}$.

The entire meridian $T$ with $|z_j|=e^{-\tau w_j}$ lies in $V$
for $\tau$ large, by uniform convergence in the phases.
By Section~\ref{sec:marked-degree}, $[T]=\pm[\Psi(F_0)]$ in
$H_d(\UB;\Z)$. The latter class has infinite order and generates
the image of $H_d(V;\Z)\cong\Z$. Hence $T\to V$ has degree
$\pm1$ and induces an isomorphism on $H_1$. The leading
monomials give the winding matrix $M$ on $T$, so the lattice
is $M\Z^d$ and the covering degree is $|\det M|$.

Order the circles as in Section~\ref{sec:marked-degree}.
For any other inverse ray the meridian would give the same class
in $\UB$, hence also in $V$ by injectivity. Pushing forward to the
argument torus shows that $\det M$ has the same sign at every
inverse ray. Projectivizing $-M$ along positive rays and composing
with $F^{-1}$ gives the same local degree at each inverse point.
The global degree has absolute value one, so there is exactly one.
Local invertibility and compactness give the inverse on a smaller ball.

Finally both targets are homotopy spheres by
Theorem~\ref{thm:comparison} and the vector base calculation.
The pullback of the top class to the end has infinite order
by Section~\ref{sec:marked-degree}. The fixed evaluations thus
determine the degree and hence the homotopy class.
\end{proof}

\begin{corollary}\label{cor:spectral-sphere}
Suppose $k>0$, $2g+k\ge3$ and the compatible, intrinsically generic prescriptions are full spectral fibres.
On each normalized component of positive dimension $d$ the two targets in \eqref{eq:square} are homotopy equivalent to $S^{d-1}$.
\end{corollary}
\begin{proof}
By Proposition~\ref{prop:finite-trace-sector}
the homogeneous base is a vector space of dimension $d/2$.
Its link is a sphere, so Theorem~\ref{thm:comparison} gives the result.
\end{proof}

\subsection{Sphere criteria and central isogenies}\label{sec:sphere-cases}
Assume $d>0$ throughout. By a PL sphere we mean that the dual complex of
the indicated dlt log Calabi--Yau compactification is piecewise linearly
homeomorphic to $S^{d-1}$. This implies that the dual boundary complex
of $\UB$ has the homotopy type of $S^{d-1}$.

\begin{corollary}\label{cor:sphere-cases}
Under the hypotheses of Theorem~\ref{thm:both} the following hold.
\begin{enumerate}
\item Closed curves and tori give PL spheres. So do all components
of dimension two. For a marked curve with $d=4$ we have the equivalences
\[
 \Delta_\infty(\UB)\simeq S^3\quad\Longleftrightarrow\quad
 Z_0\text{ smooth at }0\quad\Longleftrightarrow\quad
 K(D')\cong_{\rm PL}S^3 ,
\]
where $0$ denotes the vertex of the homogeneous Stein base $Z_0$ and
$D'$ is the boundary of the crepant dlt model of Section~\ref{sec:target}.
\item In every genus, if all simple factors of the derived group
are of type $A$ or $G_2$, then $\Delta_\infty(\UB)\simeq S^{d-1}$.
For every central form the dual complex $K$ is then a topological
sphere. The same homotopy conclusion
holds for $\Sp_4$ on the sphere if $d\ge6$.
\end{enumerate}
\end{corollary}

\begin{proof}
For closed curves use Appendix~\ref{sec:trinion-order} and
Corollary~\ref{je:all-elliptic-spheres}. For tori, any compatible puncture
values leave the handle coordinates free. Use the coordinate
compactification of Section~\ref{jself:torus-detail}, whose
dual complex is the boundary of a cross-polytope. In dimension
two the dual complex $K$ is a circle by Section~\ref{sec:marked-degree}.
In dimension four Theorem~\ref{thm:comparison}(3) identifies
$K$ topologically with the link of the normal
surface $Z_0$. In homogeneous coordinates every nonzero ray meets
a small Euclidean sphere transversely, since the squared norm
has strictly positive radial derivative. A homotopy sphere gives
a simply connected link, hence a smooth vertex by Mumford's
criterion as in Proposition~\ref{prop:two-residual}. Conversely
a smooth vertex has link $S^3$. Any triangulation of this sphere
is PL equivalent to the standard one by Moise's Hauptvermutung
\cite{Moi52} (see also \cite[Theorem~2.2]{Mas11}).
A PL sphere gives the ordinary homotopy assertion by
Proposition~\ref{prop:model-independence}.

For $\Sp_4$ apply Proposition~\ref{prop:sp4} and
Theorem~\ref{thm:comparison} on the given marked sphere.
For products use Section~\ref{sec:uniform-vertex}. Theorem~\ref{thm:gpw-g2}
handles $G_2$, which has trivial centre. Central twists of finite
order have zero Higgs field on the torus factor. For $\SL_n$
we must check that these twists act trivially on the affine
space of Theorem~\ref{thm:type-a}. They fix the characteristic
coefficients. We show that the coefficients determine the entire
homogeneous base.

\smallskip\noindent\emph{The type $A$ factors.} Use the column refinement and scalar residues $\beta_{pl}$ of
that theorem, writing $b$ now for the base dimension of the
factor. Omit point factors. For $h=b+g\ge2$ the proof there
identifies the translated Stein base with an affine plane of
characteristic polynomials. Indeed the dimension, factorization
and norm arguments use only $h\ge2$.

It remains to consider $g=0$, $b=1$. The same residue argument
gives multiplicities $a m_{pl}/n$ for each integral spectral
factor of degree $a$. Its strict transform has
arithmetic genus one. Two distinct factors of degrees $a,a'$
have intersection
\[
 aa'\Big(k-2-\sum_{p,l}m_{pl}^2/n^2\Big)=0
\]
after the blowups, since $h=1$. Here the resultant before blowup
has degree $aa'\deg K_C(D)$. The spectral module lifts to the
blowup since $(y-\beta_{pl})/z$ preserves each local eigenblock.
Disjoint supports would split the module, contradicting stability
since the distinct scalar residues determine the flags.
Thus the general polynomial is $Q^s$ for an integral $Q$.
The exponent $s\mid n$ is constant on a dense open, by the
finite stratification by monic powers. The system for $Q$ has
dimension at most one by the normal-section bound of
Theorem~\ref{thm:type-a} and at least one since the image is a
curve. Distinct integral members are disjoint after blowup.
They are linearly equivalent, since the degree and the
multiplicities at all blown-up points agree. Restricting to
one member, the section of a disjoint member trivializes the
normal bundle. The restriction sequence thus gives at most
two independent sections, and these two have no common zero.
The resulting pencil has smooth general member $S$ by Bertini.

Divide a defining section of $S$ by that of a disjoint member.
The ratio is regular near the entire support and acts nilpotently
on the module. This endomorphism preserves the flags, so
stability makes it scalar and hence zero. We obtain
a rank-$s$ bundle on $S$, of fixed degree by Euler characteristic.
Conversely pushforward gives the required residues and flags,
and the determinant on $\PP^1$ is fixed by its degree.
As in Theorem~\ref{thm:type-a}, the choice of determinant
trivialization is immaterial. The stable pushforwards form
a connected family. For $s=1$ use the Picard variety. For $s>1$ take
any two such bundles $E$ on $S$ and choose $m$ large enough that
both $E(m)$ are generated. Then $s-1$ general sections are
everywhere independent, since rank loss has codimension two.
Both bundles occur in extensions of a varying line bundle by
$\mathcal O_S(-m)^{s-1}$. The extension spaces form a vector
bundle over the corresponding Picard variety by vanishing
of the Hom groups for large $m$. The locus of stable
pushforwards is open, hence irreducible. As in
Theorem~\ref{thm:type-a}, the stable points are smooth and
the general fibre is connected. The image is the whole line
of powers by properness. Monic powering is a closed embedding,
since its $j$th coefficient recovers that of $Q$ recursively
with multiplier $s$. The finite Stein map is thus an isomorphism.

\smallskip\noindent\emph{Specialization.} Replace $\beta$ by $t\beta$. By Proposition~\ref{prop:move-flags}
the joint Stein base is $Z_0\times\A^1$ for this factor, finite
over its coefficient image. For $t\ne0$ dilation gives the
planes above, in the pencil case after extracting $Q$. The
power identity extends by density. Subtract the section given
by the vertex and extend the direction spaces to $t=0$ by
properness of the Grassmannian. The resulting affine bundle
is exactly the image in the extracted coordinates, since both
are closures of the same family over $t\ne0$. Thus the finite birational map to this
smooth image is an isomorphism also at zero. Forgetting the
unique flags preserves the coefficients. This proves triviality
of the stabilizer action. The link of this graded affine space is
a sphere by Lemma~\ref{lem:weighted-linear-link}. For marked curves
Theorem~\ref{thm:comparison}(3) now gives the claimed homeomorphism.
\end{proof}

\Needspace{8\baselineskip}
\subsection{Semisimple punctures and the adjoint symplectic group}\label{sec:psp}
A finite quotient can change the dual boundary complex even when
every prescribed class is closed.

\begin{theorem}\label{thm:psp}
Put $n=2a+1$ with $a\ge1$, $H=\Sp_{2n}(\C)$ and
$G=H/\{\pm I\}$. In $H$ let $C_0$ have eigenvalues
$1^{n-1},(-1)^{n-1},i,-i$ and be semisimple, where $i^2=-1$.
Let $t=\operatorname{diag}(p_1,\ldots,p_n,p_1^{-1},\ldots,p_n^{-1})$
for distinct positive primes. Prescribe in $G$ the images of
$C_0,C_0,H\cdot t$ at three punctures on the sphere. There is a normal
component $\UB$ of dimension $d=4a$ containing the open set
$(\C^*)^d/(z\mapsto z^{-1})$. For a suitable projective dlt log Calabi--Yau
compactification $(\overline{\UB},D)$ of $\UB$ with reduced boundary, the
dual boundary complex of $\UB$ and the dual complex of $(\overline{\UB},D)$ satisfy
\[
 \Delta_\infty(\UB)\simeq\mathbb{RP}^{d-1},\qquad
 K(D)\cong_{\rm PL}\mathbb{RP}^{d-1}.
\]
For the component with the indicated product-one lifts in $H$,
both assertions hold with $S^{d-1}$ in place of $\mathbb{RP}^{d-1}$.
\end{theorem}
\begin{strategy}
Inside the big Bruhat cell the slice $C_0\cap wU$ is a torus
$(\C^*)^{n-1}$ by an explicit factorization. Fix the ordered flag
of the regular third class. Solving the surface relation leaves
two copies of this slice modulo diagonal sign translations,
again a torus. In the adjoint group a further change of lift acts
by inversion. The volume form has
simple poles along the boundary of $(\PP^1)^d$, inversion acts antipodally on
the boundary of the cross-polytope, and the quotient of this dual complex is
$\mathbb{RP}^{d-1}$.
\end{strategy}

\begin{proof}
Every nonzero character of a proper parabolic restricted to its maximal
torus has a nonzero exponent vector. Evaluated on a Weyl conjugate of
$t$, this gives a nontrivial monomial in distinct primes. On the
other two classes the same character takes roots of unity. Thus
the genericity condition of Definition~\ref{def:generic} holds, both upstairs and in the adjoint group, using
its own torus lattice. The product in the abelianization is
automatically one.

\smallskip\noindent\emph{One puncture.}
Use $w=\left(\begin{smallmatrix}0&I\\-I&0\end{smallmatrix}\right)$
as symplectic form and as a representative of the longest Weyl element.
Write $B=TU$ for the Borel preserving the standard isotropic flag and set
$Z=C_0\cap wU$. Every matrix in $wU$ has the form
\[
 X=\begin{pmatrix}0&A^{-\mathsf T}\\-A&-AB_0\end{pmatrix}
\]
with $A$ upper unitriangular and $B_0$ symmetric. Set $L=A^{-1}$,
$S=L+L^{\mathsf T}$. Eliminating the first coordinate in the
eigenvalue equation for $X$ gives the pencil
$L^{\mathsf T}+\lambda B_0+\lambda^2 L$. Hence the two eigenspaces
at $\lambda=\pm1$ have dimension $n-1$ exactly when both
$S\pm B_0$ have rank one. The remaining two eigenvalues have product
one. Requiring $\operatorname{tr}(AB_0)=0$ gives their sum zero,
so they are $i,-i$, and $X$ is semisimple.

Factor $S+B_0=vv^{\mathsf T}$ and $S-B_0=uu^{\mathsf T}$.
Each column is determined up to sign, and the diagonal equations
give $v_j^2+u_j^2=4$. Put $z_j=(v_j+i u_j)/2$. Then
$v_j=z_j+z_j^{-1}$, $u_j=(z_j-z_j^{-1})/i$, and
\[
 L_{jk}=z_j/z_k+z_k/z_j\ (j<k),\qquad
 (B_0)_{jk}=z_jz_k+(z_jz_k)^{-1}.
\]
Let $D$ be the matrix with rows $(z_j,z_j^{-1})$ and let
$J_2=\left(\begin{smallmatrix}0&1\\1&0\end{smallmatrix}\right)$.
Thus $L+L^{\mathsf T}=DJ_2D^{\mathsf T}$ and $B_0=DD^{\mathsf T}$.
With $r_j$ the transpose of row $j$, block inversion gives
\[
 \prod_j(I-r_jr_j^{\mathsf T}J_2)
       =I-D^{\mathsf T}L^{-1}DJ_2.
\]
Indeed the last column above the diagonal of $L$ is
$D_{<n}J_2 r_n$, yielding the stated last factor upon block inversion.
The $j$th factor has off-diagonal entries $-z_j^2,-z_j^{-2}$ and
zero diagonal. For $n$ odd the product has the same form with $z_j$
replaced by $l=z_1z_3\cdots z_n/(z_2z_4\cdots z_{n-1})$.
Taking the trace after right multiplication by $J_2$ gives
$\operatorname{tr}(AB_0)=l^2+l^{-2}$. Thus $l^4=-1$.
Neither $v$ nor $u$ vanishes on this locus since such vanishing would
give $l^4=1$. The signs of the two columns act on $l$ by $-1/l$
and $1/l$, simply transitively on its four allowed values. The
factorization of each nonzero rank-one symmetric matrix by a
column is a double \'etale cover (locally choose a nonzero diagonal
entry and its square root). Fixing $l=\zeta$ with $\zeta^2=i$ therefore
identifies the whole $Z$ with $(\C^*)^{n-1}$.

A row sign $\epsilon\in T[2]=\{\pm1\}^n$ acts by conjugation on
$Z$. It multiplies each $z_j$ by $\epsilon_j$ before restoring $l$.
Writing $e=\prod_j\epsilon_j$, the correction multiplies all rows
by $e$, so the action is $z_j\mapsto e\epsilon_jz_j$. As $n$ is
odd these are all the sign translations on the $n-1$ independent
coordinates. There is also a central operation. Put
$h=\operatorname{diag}(iI_n,-iI_n)$. Conjugating $-X$ by $h$
fixes $A$ and negates $B_0$, exchanging $v$ and $u$. It sends
$z_j$ to $i/z_j$ and preserves $l=\zeta$ because $i/\zeta=\zeta$.

\smallskip\noindent\emph{Two punctures and the relation.}
Anchor the third puncture at $Ut$ by fixing its flag.
The ordered eigenvalues of the regular element $t$ determine
the flag algebraically by the spectral projectors.
In $C_0\cap BwB$ every matrix can be written as
$v\tau X(z)\tau^{-1}v^{-1}$ with $v\in U$, $\tau\in T$. Indeed
the open Bruhat cell has unique coordinates $v c w b v^{-1}$ with
$v,b\in U$, $c\in T$. Taking a square root $\tau$ of $c$ leaves
an element of $Z$ after undoing the conjugations. Its changes of
root are exactly the row signs above. Write the first two matrices
as $v_j\tau_j^2w b_jv_j^{-1}$ ($j=0,1$) and the third as $u_2t$.
With
\[
 a'=\tau_1^{-2} b_0v_0^{-1}v_1\tau_1^2,\qquad
 b'=b_1v_1^{-1}u_2 ,
\]
the relation becomes $v_0\tau_0^2\tau_1^{-2} w a' w b't=1$.
Since $wUw^{-1}\cap B=1$, it forces
\[
 a'=1,\qquad (\tau_0/\tau_1)^2=w^{-2}t^{-1},\qquad
 b'=tv_0^{-1}t^{-1}.
\]
These equations are sufficient: the definitions of $a',b'$ recover
$v_1,u_2$ successively. Conjugation by $U$ fixes the gauge $v_0=1$,
and conjugation by $T$ removes $\tau_1$. The two independent
choices of row signs act transitively on the square roots for
$\tau_0/\tau_1$. At any chosen root the stabilizer is the diagonal
$T[2]$. Consequently the whole open set in the lifted quotient is
$(Z\times Z)/T[2]$. In coordinates $x_j,y_j$ ($j<n$) from
the two factors, its ring is the Laurent algebra on
$q_j=x_j^2/i$ and $r_j=y_j/x_j$: $(2,0),(-1,1)$ span the
invariant exponent lattice for each pair.

The finite projection $H\to G$ allows changing the lifts of the
first two matrices by $-I$, since $-C_0=C_0$. The third lifted
class is disjoint from its negative, as all eigenvalues of $t$
are positive. Choose that third lift. Among product-one lifts the only
remaining change is simultaneous negation at the first two punctures.
Conjugations in $G$ lift to $H$, and the central changes of lift
commute with conjugation. Thus taking invariants gives exactly the
downstairs chart. In the coordinates above negation
replaces both $\tau_j$ by $\tau_jh^{-1}$ and both internal
coordinates by $i/z_j$. The ratio $\tau_0/\tau_1$ is unchanged.
Hence $q_j\mapsto q_j^{-1}$ and $r_j\mapsto r_j^{-1}$.
This gives the asserted open of dimension $2(n-1)=4a$.
The prescribed semisimple classes are smooth and closed, so the
normalization of each prescribed class is the identity.
Thus the two components are normal \cite[Theorem~5.2]{Su26b}.

\smallskip\noindent\emph{The two dual complexes.}
Pull back the trace pairing of Section~\ref{sec:logarithmic-form}
from $G$ to $H$. By simplicity this pairing is proportional to
the trace pairing of a faithful representation of $H$. The adjoint
local systems agree, so up to a nonzero constant the Goldman
volume upstairs is the pullback of the volume downstairs.
On the torus with coordinates $z=(q_1,\ldots,q_{n-1},r_1,\ldots,r_{n-1})$
all word traces are regular. By Lemma~\ref{lem:log-goldman}
the volume is regular there and logarithmic along the coordinate
boundary of $(\PP^1)^d$. Dividing by $\bigwedge_j d\log z_j$
therefore gives a regular function on $(\PP^1)^d$, hence a nonzero
constant. The cone of poles is $\R^d$ and inversion acts by negation.
By Lemma~\ref{lem:closed-polar-descent} the two links are PL
homeomorphic to $S^{d-1}$ and $\mathbb{RP}^{d-1}$, respectively
(compare \cite[Example~60]{KX16}). Proposition~\ref{prop:model-independence}
identifies these links with the dual complexes of the crepant dlt
models and gives the asserted homotopy types of the dual boundary
complexes of the two Betti components.
\end{proof}

\begin{corollary}\label{cor:coefficient-fibre}
For the two components of Theorem~\ref{thm:psp}, identify the Lie
algebras by the central isogeny and use the same basic invariant
polynomials. The Hitchin coefficient images agree.
For the component upstairs the general fibre over the coefficient
image is disconnected.
\end{corollary}
\begin{proof}
Write $\widehat Z$ and $Z$ for the Stein bases upstairs and downstairs.
By the chart calculation in Theorem~\ref{thm:psp} the central
twists preserving the chosen lift component are generated by
$\tau=(-1,-1,1)$.
Projecting an adapted harmonic reduction through $H\to G$, or
twisting by a unitary central torsor, preserves the harmonic
equations and leaves the adjoint Higgs field unchanged. Uniqueness
and Lemma~\ref{lem:normalization-lift} make the correspondence
equivariant. Thus $\tau$ also preserves the lifted Dolbeault
component. The central descent of Section~\ref{sec:geom-analytic}
on the original slice $s=1$ identifies $\UD$ with the quotient of
this component $\widehat U_{\mathrm D}$ by $\langle\tau\rangle$. The coefficient
images coincide, say with $B$, and taking regular functions gives
$Z=\widehat Z/\langle\tau\rangle$.
By Theorems~\ref{thm:comparison}(3) and~\ref{thm:psp} the links of $\widehat Z$
and $Z$ have the homotopy types of $S^{4a-1}$ and
$\mathbb{RP}^{4a-1}$, respectively. Their fundamental groups differ
since $a\ge1$. Thus $\tau$ acts nontrivially on $\widehat Z$, and
\[
 [\C(\widehat Z):\C(B)]=2[\C(Z):\C(B)].
\]
Over a dense open of $B$ the finite map from $\widehat Z$ is
\'etale. Each point of a geometric fibre indexes one connected
component of the Hitchin fibre, by Stein factorization.
\end{proof}

\appendix
\Needspace{9\baselineskip}
\part*{Appendices}
\section{Graph measurements and logarithmic neighbourhoods}
\label{sec:sampled-edge}
For Theorem~\ref{thm:comparison}(1) we pass from a finite graph
(Section~\ref{sec:graph-valued}) to the characteristic differentials
(Section~\ref{sec:coefficient-measurement}), controlling the punctures
by Section~\ref{sec:tame-estimate}. The last two subsections concern
logarithmic neighbourhoods and the residue matrix at a full crossing.
\subsection{A finite calculation for each graph}\label{sec:graph-valued}

Put $Y_N=\mathrm{GL}_N(\mathbb C)/\mathrm U(N)$,
the space of Hermitian norms. For two such norms let $d(P,Q)$ be the
decreasing list of log singular values of the identity between them.
Its Euclidean norm is the distance for our normalization of the
symmetric-space metric. An oriented edge on an equivariant graph
gives a vector $d_e(P)$ from a choice of norms at the vertices,
using the assigned monodromy to transport across the edge.
For positive weights $w_e$, write
$Q(d)=\sum_e w_e|d_e|^2$. As in Theorem~\ref{thm:comparison},
the logarithmic height of $x\in\UB$ is $R(x)=1+\max_i\log^+|g_i(x)|$.

Minimizing frames may diverge. We eliminate them by asking
which simultaneous upper bounds on exterior powers are possible.
For an edge tuple $q$ with weakly decreasing rows, let $D(q)$
list the initial partial sums on each edge, including the total,
and also the negative total. Thus $D(q)\le D(q')$ means
majorization on every edge.

\begin{lemma}\label{lem:valued-measurement}
Fix a finite connected graph with at least one edge,
positive weights and edge matrices given by surface words in a linear test. There are
finitely many nonzero regular functions $h_l$ on $\UB$ and nonzero
vectors $m_l$ of nonnegative integers with the following property.
For $t\ge1$ put $a_l=t^{-1}\log|h_l|$, allowing $-\infty$.
Let $p(a)$ minimize $Q$ on
\[
 \mathcal P(a)=\{q:\ \text{rows weakly decreasing},\quad
                         m_l\cdot D(q)\ge a_l\ \text{for all }l\}.
\]
Every assignment gives a feasible $d/t$. For $R\le Bt$ there
exists an assignment with
\[
                    Q(d/t)\le Q(p(a))+C_B/t .
\]
Here the constant can depend on the graph. The minimizing vector
is continuous on the feasible right sides and piecewise linear
for finite entries. The minimum is convex and nondecreasing in
the right sides. In particular, for $t=R$ the vector $p(a)$
extends continuously to the logarithmic boundary of
Lemma~\ref{lem:actual-log-path}.
\end{lemma}
\begin{strategy}
For a vector $v$ in a representation of a product of general linear groups,
the infimum of the norm over the orbit of $v$ is comparable to
$\max_l|H_l(v)|^{1/k_l}$ for finitely many invariant polynomials $H_l$.
Applied to the exterior powers of the edge matrices, with independent changes
of frame at the vertices, this replaces the unknown norms by the linear
constraints $m_l\cdot D(q)\ge a_l$. A summation by parts then compares the
Euclidean norm of a row with these majorization bounds.
\end{strategy}

\begin{proof}
Let a product of general linear groups act on a direct sum of
algebraic representations. For the maximum of fixed block norms,
there are multihomogeneous invariant polynomials $H_l$ of positive
degrees $k_l$ such that
\[
       \max_l |H_l(v)|^{1/k_l}\ \le\ \inf_g\|gv\|\
                        \le\ C\max_l |H_l(v)|^{1/k_l}.
\]
Indeed the unit vectors minimizing norm on their orbits form a
compact set, cut out by the closed conditions $\|gv\|\ge1$.
At each such vector the orbit closure misses zero also in the
Zariski topology, since a constructible orbit is Euclidean dense
in its algebraic closure. Average a polynomial equal to one on
that closure and zero at zero over the product of unitary groups.
The average is invariant by Zariski density. Some multihomogeneous
component is nonzero at the vector. Finitely many suffice by
compactness. Normalize each to have supremum one on the unit
sphere. Taking a minimum in the Euclidean orbit closure and
rescaling proves the estimate, with the empty maximum taken as zero.

Apply this first to simultaneous conjugation of the generator
matrices and their inverses. In some frame all their norms are
at most $e^{CR}$. Indeed the evaluated invariants are regular
functions on $\UB$, hence polynomial in the height generators.

Now allow independent changes of frame at the vertices. For
each edge matrix $M_e$ of size $N$ take as separate blocks
$\bigwedge^k M_e$ for $1\le k\le N$ and $(\det M_e)^{-1}$,
with the induced actions at source and target. Their logarithmic
operator norms give exactly $D(d)$. Let $m_l$ be the multidegree
of $H_l$, so $k_l=\sum_j m_{lj}$. Evaluation gives regular
functions $h_l$ on $\UB$ since simultaneous conjugation is a change
of vertex frames. Discard identically zero functions.

The first inequality of the norm estimate, or simply
multihomogeneity, gives $a_l\le m_l\cdot D(d/t)$ in every frame.
Using the generator frame at every vertex gives a bounded
feasible tuple for $R\le Bt$, so $p=p(a)$ is bounded.
To realize the upper bound multiply block
$j$ by $e^{-tD_j(p)}$. Every $H_l$ now has absolute value at
most one. The norm estimate gives frames with
$D(d/t)\le D(p)+C/t$ entrywise. For a row $x$ of $d/t$ and the corresponding row $y$
of $p$, put $s_i=\sum_{j\le i}(x_j-y_j)$. Summation by parts gives
\[
 x\cdot(x-y)=\sum_{i<N}(x_i-x_{i+1})s_i+x_Ns_N
              \le (C/t)(x_1-x_N+|x_N|).
\]
Here $|s_N|\le C/t$ by the two determinant blocks. Hence $|x|\le |y|+3C/t$.
Summing the weighted squares proves the claim.

Increasing a right side shrinks the feasible set. Interpolating
two feasible tuples gives a feasible tuple for the interpolated
right sides, so convexity of $Q$ gives convexity of the minimum.
For finite right sides the feasible parameter cone is closed by
linear elimination. In orthonormal coordinates for $Q$, projection
expresses $p$ as a nonnegative combination of active inward normals
by separation. Eliminating dependencies gives such a combination
with linearly independent normals. The active equalities now give a linear
formula on a closed polyhedral region defined by feasibility and
nonnegativity of the multipliers. Finitely many regions suffice.
At limits where some right sides tend to $-\infty$, omit those
constraints first. The remaining minimizers converge, so eventually
satisfy the omitted constraints as well. Taking $t=R$ finishes
the proof.
\end{proof}

For example, for one loop $M\in\SL_2$ one may use the single
row $(x,-x)$ with $x\ge\max(0,t^{-1}\log(|\tr M|/2))$.
The infimum of the first log singular value is $\log\rho$,
where $\rho$ is the spectral radius, by shrinking the Jordan
off-diagonal entry. Since $\rho-1\le|\tr M|\le2\rho$,
the minimizing $x$ differs from $t^{-1}\log\rho$ by at most
$(\log 3)/t$.

\subsection{Measuring the characteristic coefficients}\label{sec:coefficient-measurement}
The leading coefficients of a Higgs field can be tested on one
ordinary coordinate disc. Restriction to the disc is injective on
the finite-dimensional space of holomorphic differentials with the
prescribed poles. Integrals against finitely many smooth densities
therefore determine a differential. Indeed, for a basis of the
space use the conjugate basis coefficients times a nonnegative
bump function positive on a smaller disc. The resulting Gram
matrix is positive definite.

For a linear test representation $\tau:G\to\mathrm{GL}(V)$, choose a Hermitian norm invariant under a maximal compact subgroup $K\subset G$.
The induced map $G/K\to Y_{\dim V}$ is totally geodesic: $d\tau$ sends $\operatorname{Lie}(K)$ to skew-Hermitian matrices and $i\operatorname{Lie}(K)$ to Hermitian matrices.
Choose a nonconstant meromorphic function $C\to\mathbb P^1$
whose poles are simple and include every mark.
Indeed, for a reduced divisor of degree $>2g$ containing the marks,
omitting any pole cuts out a proper hyperplane by Riemann--Roch. Thus all marks
map to one regular value. Move that value and the branch values off
the four branch values of the quotient of the hexagonal
elliptic curve by negation. The smooth fibre product
gives a fixed translation cover $\widehat C\to C$
of degree $q=2$, unramified over the marks. It is connected
since the double covering has branch points. The projection
to the elliptic curve gives translation coordinates away from
its ramification points.
Compose the harmonic map with the totally geodesic map and
pull back to this cover. The resulting norm $u$ is harmonic
also at ramification points by smoothness, with Higgs field
the pullback of $d\tau(\Phi)$.

Use trace energy $\int|du|^2$. On a closed cover let
$A=M$ be the energy of $u$, minimal by convexity along
pointwise geodesics. With marks, let $A$ be its energy on
$\widehat C_L$, the inverse image of the truncation at
height $L\ge2$, and $M$ the free infimum on
$\widehat C_{L-1/L}$. Write $\Gamma=A-M\ge0$.
We shall use only the infimum.

Let $h$ be the side of an equilateral mesh and $R$ the logarithmic
height of the point of $\UB$ before pullback to the cover. Write
$g_\theta$ for the ordered eigenvalues of the differential of $u$ in
direction $e^{i\theta}$. Suppose
a labelled mesh can be translated through one elementary lattice
cell without changing its monodromy labels or the weights.
The three ordinary edge orientations are $\theta,\theta+\pi/3,
\theta+2\pi/3$. An ordinary interior edge has weight
$w_0=\sqrt3/3$. Keep this weight also on ordinary boundary
edges. In the marked case require that every translate
cover $\widehat C_{L-1/L}$ and lie in $\widehat C_L$.
Count every edge incident to an exceptional triangle as exceptional.
The area per lattice point is
$A_h=\sqrt3 h^2/2$. Denote by $\langle\ \rangle$ the average over
one lattice cell. With $s\in[0,1]$ the linear edge parameter,
integration and translation give
\[
 \sum_{e\ {\rm ordinary}} w_0h^2
 \left\langle\int_0^1|g_{\theta_e}|^2\,ds\right\rangle
 \ \leq\ A.
\]
Indeed for each fixed edge parameter the translated cells
in one direction have disjoint interiors. The factor
$w_0 h^2/A_h$ is $2/3$, and the sum of the three directional tensor
squares is $3/2$ times the Euclidean metric. This coefficient uses
trace energy without the factor $1/2$.

We first prove $M\le Q(d)$ for every assignment of vertex norms.
Form the Euclidean comparison triangle with the three target distances as side lengths.
Its vertex map to $Y_N$ extends with Lipschitz constant one.
We give the argument of Lang and Schroeder \cite{LS97} in this finite-dimensional case.
For prescribed images $y_i$ of finitely many points $x_i$, minimize $\max_i(d(y,y_i)^2-|x-x_i|^2)$ at a new point $x$.
Properness of $Y_N$ gives a minimizer.
The active gradients have zero in their convex hull.
Thus $\sum\lambda_i\log_y y_i=0$ for nonnegative active weights of sum one.
The Euclidean variance identity in $T_yY_N$, together with $|\log_y y_i-\log_y y_j|\le d(y_i,y_j)\le |x_i-x_j|$, bounds the attained maximum by $-|x-\sum\lambda_i x_i|^2\le0$.
Extend on a countable dense set and take limits.
Each edge must map to the constant-speed geodesic joining its endpoints.
The extensions therefore glue equivariantly.
Compose with the affine map from each source triangle to its comparison triangle, allowing a degenerate target triangle.
For an equilateral triangle its trace energy is $\sqrt3/6$ times the sum of the squared edge lengths.
On each exceptional shape one uses upper weights for its affine energy.
Summing gives an equivariant competitor of energy at most
the graph energy, after restriction to the inner truncation
when there are marks.

Put $p=p(a)$ in Lemma~\ref{lem:valued-measurement} with $t=R$.
The upper bound there gives $M/R^2\le Q(p)+C_{h,L}/R$.
Since the monodromy labels and weights are fixed, $p$ is the same
for every translate. Sample $u$ at
the vertices of a translated mesh and form the rows
\[
 b_e(s)=
 \begin{cases}
    h g_{\theta_e}(s)/R &\text{on ordinary edges},\\
    d_e(u)/R &\text{on exceptional edges}.
 \end{cases}
\]
Then $D(d(u)/R)\le D(\int_0^1 b\,ds)$. Indeed the derivative of the
log norm of a parallel $k$-vector is bounded by the sum of the
$k$ largest infinitesimal eigenvalues, with equality for the
determinant. Integrate and take the operator norm. Since all
multidegrees are nonnegative, the mean row tuple is feasible.
Thus its difference from $p$ has nonnegative inner product with
$p$ for $Q$. Expanding the square and averaging gives
\begin{equation}\label{eq:mesh-projection}
 \left\langle\int_0^1 Q(b-p)\,ds\right\rangle
 \le \frac A{R^2}+\eta^2-Q(p)
 \le \frac{\Gamma}{R^2}+\eta^2+\frac{C_{h,L}}R ,
\end{equation}
provided the exceptional edges contribute at most $\eta^2R^2$
to the sampled energy. The term $C_{h,L}/R$ will be sent to
zero before refining the mesh.

At each branch value on the translation torus, place a hexagonal patch of radius $8h$ about a nearest mesh vertex.
Keep the branch point fixed and move the polygonal boundary with the translated mesh.
Its clearance of at least $3h$ keeps the fan angles bounded away from zero during translation.
The isotopy relative to the branch values lifts to the covering surface, preserving the edge labels and allowing a common set of upper weights.
With marks choose $L$ so large that the inverse images
of these branch values lie in the interior of
$\widehat C_{L-1/L}$. Before translating, select the closed
triangles meeting $\widehat C_{L-1/(2L)}$. Their union is
connected, and the two required inclusions hold for all
translates when $h$ is sufficiently small at fixed $L$.
Indeed diameters and displacements tend uniformly to zero,
and the intervening collars have positive width.
On each exceptional patch the coordinate change is $z-z_0=w^k$, so a bounded number
of edges of source diameter $O(h^{1/k})$ contribute
$O(R^2 h^{2/k})$ when $|du|\leq CR$ in smooth coordinates.
On a closed curve the same triangle filling on a fixed
coarse mesh gives $A\le CR^2$, using the generator bound
of Lemma~\ref{lem:valued-measurement}. With marks the energy
on each fixed core is $O(R^2)$ by
Lemma~\ref{lem:fixed-tame-exhaustion} below.
In a smooth conformal coordinate, nonpositive target curvature gives
$\tfrac12\Delta|du|^2\ge|\nabla du|^2$ by the Bochner identity.
The mean-value inequality gives $|du|\le CR$ on smaller discs,
the smooth case of \cite[Theorem~2.4.6]{KS93}.
If $k_0$ is the largest ramification index, with $k_0=1$ in the unramified case, we may take $\eta=O(h^{1/k_0})$.

Take a smooth test density $\varphi\,dA$ compactly supported on a disc projecting injectively to both the original curve and the translation torus, away from the branch values. Extend $\varphi$ by zero. Write $a_e$ for the initial vertex of an edge at zero translation, and let $B$ bound the entries of $g_\theta/R$ near the support. Put $\operatorname{clip}_B(x)=\max(-B,\min(x,B))$. The finite measurement at angle $\theta$ is
\[
 M_{h,j}(\theta)=A_h\sum_{e\text{ directed along }\theta}\varphi(a_e)
       \sum_{l=1}^{\dim V}\operatorname{clip}_B
           \!\left(\frac{p_{e,l}}{h}\right)^j .
\]
For each fixed edge parameter the translates of the starting cells cover the support once. Since $A_h/h^2=\sqrt3/2$, the averaged squared-error bound, Cauchy--Schwarz and the Lipschitz bound for $x^j$ on $[-B,B]$ give
\[
 \left|M_{h,j}(\theta)-
      \int\varphi\sum_l(g_{\theta,l}/R)^j\,dA\right|
       \le C_{\varphi,j}(h^{1/k_0}+h+\sqrt{\Gamma}/R)
            +C_{h,L,\varphi,j}/\sqrt R .
\]
The $O(h)$ term comes from evaluating the smooth density at $a_e$.

Write the pulled-back field as $F\,dz$ in the translation
coordinate. The spectrum $g_\theta$ is that of
$c(e^{i\theta}F+e^{-i\theta}F^*)$ for a fixed nonzero real
convention factor $c$. Thus $(ce^{i\theta})^{-j}M_{h,j}(\theta)$
approximates the polynomial
\[
   R^{-j}\int\varphi\tr\bigl((F+xF^*)^j\bigr)\,dA,
   \qquad x=e^{-2i\theta}.
\]
Interpolation at $j+1$ distinct values of $x$ recovers its
constant term with the same order of error. On the hexagonal
torus with lattice $\Lambda=\Z[\zeta]$, $\zeta=e^{\pi i/3}$,
use the meshes $[m(1+r\zeta)]^{-1}\Lambda$ for $0\le r\le j$.
They descend since $(1+r\zeta)\Lambda\subset\Lambda$. The
directions of $1/(1+r\zeta)$ are distinct modulo $\pi$ and the
mesh sizes are comparable to $1/m$ for fixed $j$.

For example, on an elliptic curve the constant diagonal Higgs matrices $A=\operatorname{diag}(1,1,-2)$ and $-A$ give equal scalar speeds in every real direction, yet their cubic traces are $-6$ and $6$.
Their ordered edge vectors recover the two signs.
The cover and test discs stay fixed as $L$ increases.
Section~\ref{sec:tame-estimate} bounds $\Gamma$ for the
punctured curve.

\paragraph{Trace invariants and nonvanishing.}
The following two arguments apply equally to closed and punctured curves.
Every invariant $P$ homogeneous of degree $m>0$ is a linear
combination of degree-$m$ traces. To see this uniformly, embed
$G\subset\GL(V)$ and take a $G$-equivariant projection
$\pi:\End(V)\to\fg$. The class function $P(\pi(g-1))$ is a sum
of matrix coefficients of $V^{\otimes j}$ for $0\le j\le m$.
After decomposition and averaging over a maximal compact subgroup,
Schur's lemma turns each coefficient into a multiple of a character.
Compare \cite[\S4.4]{AH61}. Substitution of $g=\exp(tX)$ and
comparison of the coefficients of $t^m$ gives the assertion.

Finally the normalized full coefficient tuple has nonzero limit at infinity.
Put $B=\max_m\|b_m\|^{1/m}$.
On discs covering a chosen set of generator loops, a monic root bound gives eigenvalues of size $O(1+B)$ in a faithful representation.
The disc estimate of Lemma~\ref{lem:end-estimate}(1) gives the same bound
for the harmonic norm of the Higgs field on smaller discs
\cite[Proposition~2.1]{Moc16}.
Integrating the self-adjoint part of the flat connection along the loops bounds the generator matrices and their inverses by $e^{C(1+B)}$ in the base norm of the harmonic $G$-reduction.
Choose a unitary frame belonging to this reduction, so the matrices are evaluated in a single $G$-frame.
Regular invariant generators consequently have that bound after changing $C$.
Functions on a finite normalization satisfy monic equations over the original coordinate ring and obey the same type of bound.
Thus $R\le C'(1+B)$.
As $R\to\infty$ the normalized tuple stays away from zero.

\subsection{Truncation at a puncture}\label{sec:tame-estimate}
We explain the uniformity in the local Jordan types used by the graph measurement.
Write $s\ge0$ for the coordinate along a cylindrical end and $\theta\in\mathbb R/\mathbb Z$ for the angular coordinate.
We use energy $\tfrac12\int |du|^2$ in this subsection.
Let $A$ be the peripheral matrix in one linear test representation and let $j$ be the decreasing vector of logarithmic absolute eigenvalues.
Every period from $P$ to $AP$ has angular energy at least $|j|^2/2$.
The \emph{excess} is the energy with this lower bound subtracted on each circle.
The radial energy and the integrated angular excess are separately nonnegative.

\begin{lemma}\label{lem:tail-estimate}
Fix the rank and peripheral eigenvalues. A period $v$ with
$\int_0^1|v'|^2\le |j|^2+\delta$, $\delta\ge0$, extends to an
equivariant half-cylinder with total excess
$O(\sqrt\delta+\delta)$, uniformly in the Jordan type.
\end{lemma}
\begin{proof}
Use $P=v(0)$ as unit norm. For the log singular values $c$ of
$A$, spectral radius on exterior powers gives $j\preceq c$,
so $|j|^2\le|c|^2\le|j|^2+\delta$. Write $A=D+N$ in unitary
triangular coordinates with diagonal $D$. For $\delta\le1$,
choose $K$ with $Kt^2-e^{2t}$ convex on the fixed interval
containing $c_i,j_i$. Then majorization gives
\[
 n^2=\|N\|_{\rm HS}^2
      =\sum_i(e^{2c_i}-e^{2j_i})\le K\delta .
\]
For $\delta>1$ use $n\le\sqrt{\dim V}\exp(|j|+\sqrt\delta)$.
Thus $b=\max(1,n)$ and $a=n/b$ satisfy
$\log b+a\le C\sqrt\delta$.

At height $s\ge0$ declare the columns of
$\operatorname{diag}((b(1+as))^{N_0-i})$ orthonormal, where
$N_0$ is the rank. Use the geodesic period from this norm to
its $A$-translate. The strictly upper part $N_s$ in this basis
has norm at most $a/(1+as)$. The radial speed has the same
bound up to a constant by convexity of distance. The squared
angular speed is
$\tfrac14\tr((\log((D+N_s)^*(D+N_s)))^2)$.
Its derivative at $D$ vanishes on strictly upper directions
by diagonal unitary invariance. Second derivatives are bounded
on the compact set with $\|N_s\|_{\rm HS}\le1$. Thus the
angular excess is $O(a^2/(1+as)^2)$, giving total cost $O(a)$.

Prepend a unit strip of geodesic interpolation from $v$.
Squared-distance convexity bounds the squared distance of
$v(t)$ from the original geodesic period by
$t(1-t)(\int|v'|^2-|c|^2)\le\delta/4$. The new initial period
differs from that geodesic by $O(\log b)$ by convexity.
Hence the radial cost is $O(\delta)$, and so is the angular
excess by convexity of energy.
\end{proof}

Write $C_T$ for the core with cylinders of length $T$
and $\kappa=\tfrac12\sum_i |j_i|^2$ for the sum of
angular baselines. Fix a triangulation of the core. Give its
vertices the unit norm in local frames from the generator
bound of Lemma~\ref{lem:valued-measurement}. Each edge
has length $O(R)$ and triangle filling costs $O(R^2)$.
The boundary periods have squared speeds $O(R^2)$ using
a fixed piecewise smooth parametrization. The lemma therefore
gives a global competitor of excess at most $CR^2$.

\begin{lemma}\label{lem:fixed-tame-exhaustion}
Let $h$ be the tame harmonic norm with zero flat growth weights for a fixed tuple $\rho$. Let $m_T$ be the infimum of equivariant energy on $C_T$ among locally Lipschitz maps with free boundary. If a locally Lipschitz global competitor has energy at most $\kappa T+B$ for all $T$, then
\[
  \sup_T\bigl(E(h;C_T)-\kappa T\bigr)
   =\lim_{T\to\infty}(m_T-\kappa T)\le B .
\]
More precisely, the deficit at height $T\ge2$ is at most
$C(Be^{-cT}+T^{-1})$ for constants depending only on the rank
and peripheral eigenvalues.
\end{lemma}
\begin{proof}
First compare $h$ with any fixed locally Lipschitz global competitor $v$ of
finite excess. On each end $|\partial_s h|=O(1/s)$ for $s$
large. Indeed the limiting eigenvalues $a$ of
Lemma~\ref{lem:end-estimate} are purely imaginary by the zero
flat weights. The bounds on $U$ and $P_a-P_a^*$ thus give
the assertion for the self-adjoint radial coefficient.
Consequently $h$ travels $O(\log T)$ along a ray. For $v$
the radial energy is finite, so Cauchy--Schwarz bounds the
distance travelled by $O_v(\sqrt T)$ in $L^2(d\theta)$.
Convexity and first variation along the geodesic from $h$ to
$v$ leave only a boundary term, since $h$ is harmonic. Hence
\[
 E(h;C_T)-E(v;C_T)
 \le\sum_{\rm ends}\|\partial_s h(T,\cdot)\|_2\,
      \big\|\operatorname{dist}(h,v)(T,\cdot)\big\|_2
 = O_{h,v}(T^{-1/2}).
\]
Both energies increase after subtraction of $\kappa T$.
Passing to the limit shows that $h$ minimizes the full excess.
The given competitor bounds this minimum by $B$.

Write $E$ for the full excess of $h$. By restriction,
$D_T=E-(m_T-\kappa T)$ is nonnegative, decreasing and at most $B$.
For a competitor within $\epsilon$ of $m_{n+1}$, the excess on
the last unit strips is at most $\Delta_n+\epsilon$, where
$\Delta_n=D_n-D_{n+1}$. On each end take a circle there with
angular excess at most this bound. Discard the portion beyond
the circle and apply Lemma~\ref{lem:tail-estimate}. By minimality
of $h$, letting $\epsilon$ tend to zero gives
\[
 D_{n+1}\le C(\sqrt{\Delta_n}+\Delta_n),\qquad
 \Delta_n\ge c\min(D_{n+1},D_{n+1}^2).
\]
While $D_{n+1}\ge1$ the deficit decreases geometrically. Once
$D_{n+1}\le1$, the reciprocal increases by at least $c/(1+c)$
per step unless the deficit vanishes. Distinguishing the two
cases at $\lfloor T/2\rfloor$ proves the estimate.
\end{proof}

Apply the estimate on the translation cover with $T=L-1/L$
and $B=CR^2$. Pullback multiplies excess and baseline by $q$,
as the cover is unramified at the marks. Restoring trace
energy in the graph calculation gives
\[
 0\le\Gamma\le C(R^2e^{-cL}+L^{-1}),
\]
since the intervening baselines contribute only $2q\kappa/L$
in trace energy, with $\kappa$ as in this subsection. We keep the original height $R$ throughout,
since the edge labels are surface words.

\subsection{Paths at a logarithmic boundary point}\label{sec:log-path}
The finite-sheet argument of Section~\ref{sec:square-reduction} uses all regular functions to distinguish limiting valuations, although each neighbourhood tests only finitely many of them.

\begin{lemma}\label{lem:actual-log-path}
Let $X$ be an irreducible normal complex affine variety with generators $g_i$ of $\C[X]$.
Put $R(x)=1+\max_i\log^+|g_i(x)|$. Compactify $X(\C)$ by adjoining
the limits at infinity of all $|f(x)|^{1/R(x)}$ for $f\in\C[X]$,
keeping a one-point compactification coordinate to distinguish the
interior. Each boundary point satisfies the connected-neighbourhood
hypothesis of Lemma~\ref{lem:cluster-lift}.
\end{lemma}
\begin{proof}
Let $v(f)$ be minus the logarithm of the limiting coordinate,
allowing $+\infty$. Multiplication and the triangle inequality
give $v(fg)=v(f)+v(g)$ and $v(f+g)\ge\min(v(f),v(g))$.
We put a finite neighbourhood test into a single affine chart
in which every coordinate tends to zero.

Include all generators in the test list and choose one, $h$,
with $v(h)=-1$. Set $t=1/h$. For each $f$ with $a=-v(f)$
finite choose $p/q<a<l/n$ within $\epsilon$ of $a$, with
$q,n>0$. On the open $U$ where $h$ and these $f$ are nonzero,
let $A\subset\C[U]$ be generated by
\[
      t,\quad g_i t^2,\quad f^n h^{-l},\quad h^p/f^q,\quad
      k h^N\quad(v(k)=\infty),
\]
where $k$ runs through the remaining tests. These functions
have strictly positive value and $A[1/t]=\C[U]$. Near the
origin of $\Spec A$, with $t\ne0$, the last three moduli are
below one. Hence $\log |f|/\log|h|$ is within $\epsilon$ of
$a$, and $R/\log|h|=1+O(\epsilon+1/\log|h|)$ by the generator
bounds. Taking $\epsilon$ small and $N$ large puts this punctured
neighbourhood inside all prescribed tests.

Normalize $A$ in its fraction field. Since $U$ is normal, the
result $B$ still satisfies $B[1/t]=\C[U]$. Clearing denominators
extends $v$ to $B$, with nonnegative values by integrality. The
prime of positive value lies over the origin and hence is a
closed point. Points tending to $v$ approach this point in
$\Spec B$ since generators of its maximal ideal tend to zero.
Choose a small connected neighbourhood there in the inverse
image of the preceding chart neighbourhood. Deleting $t=0$
leaves it connected, since any bounded holomorphic idempotent
extends by normality. Its image in $U$ therefore supplies
the required connected set.
\end{proof}

\subsection{The residue matrix at a full crossing}\label{sec:real-residue}
For $d=2b>0$ work on a smooth model of the
normalized component, at the intersection of $d$ polar divisors $z_i=0$. Resolve the zero divisor of the
logarithmic volume together with its poles. At a full intersection of
polar components the logarithmic volume is then nonzero. Write
\[
 \Omega=\sum_{i<j}a_{ij}(z)\,d\log z_i\wedge d\log z_j,
 \qquad A_{ij}=a_{ij}(0),\quad A_{ji}=-A_{ij}.
\]
The Pfaffian of $A$ is the coefficient of
$\bigwedge_i d\log z_i$ in $\Omega^b/b!$ at the crossing, and hence is
nonzero. The double residue on the component of $z_i=z_j=0$
through the crossing is a rational constant by
Lemma~\ref{lem:log-goldman}. Its value at the crossing is
$A_{ij}$. Thus $A$ is real. Equivalently the oriented coordinate
two-torus has period $(2\pi i)^2 A_{ij}$, as one sees by
shrinking the radii.

For completeness, the normal-coordinate change can be made through
units equal to one at the crossing. Put
$\Omega_A=\sum_{i<j}A_{ij}\,d\log z_i\wedge d\log z_j$,
$E=\sum_i z_i\partial_{z_i}$ and $m_u(z)=uz$. All log-coefficients of
$\Delta=\Omega-\Omega_A$ vanish at zero. The convergent integral
\[
             \gamma=\int_0^1m_u^*(\iota_E\Delta)\,\frac{du}{u}
\]
has vanishing log-coefficients there and $d\gamma=\Delta$. After
shrinking, $\Omega_A+v\Delta$ is log-nondegenerate for $0\le v\le1$.
The equation $\iota_{V_v}(\Omega_A+v\Delta)=-\gamma$ gives a
holomorphic vector field $V_v=\sum_i c_i(v,z) z_i\partial_{z_i}$
with $c_i(v,0)=0$. Its flow preserves each branch and pulls $\Omega$
back to $\Omega_A$ at time one. In the resulting coordinates write
$z_i=e^{r_i+i\theta_i}$. For real $A$,
\[
 \operatorname{Im}\Omega=\sum_{i,j} A_{ij}\,dr_i\wedge d\theta_j,
 \qquad \lambda=\sum_{i,j}A_{ij}r_i\,d\theta_j .
\]
On $r=-tw$ the phase torus is Lagrangian and the column of periods of
$\lambda/(2\pi)$ is $tAw$. In its coordinate orientation the integral of
$(\operatorname{Re}\Omega)^b/b!$ is
$(-1)^b(2\pi)^{2b}\operatorname{Pf}(A)$. The unit changes in the flow
give bounded additive changes in the radii and preserve each strict
leading-term test on compact subsets of its chamber.

\section{Recovering the component field}\label{sec:degree-test-round}
\label{sec:exceptional-component-field}
To identify the affinization $Z$ we must know which finite covers of the
coefficient image occur, that is, the field $\C(Z)$
(Proposition~\ref{prop:identify-actual-base}). Under the hypotheses
below, tuples of local integral classes index the connected components
of the geometric generic fibre. Their Galois orbits index the components
dominating the coefficient image. The twisting and branch calculations
are also used in Section~\ref{sec:closed-degree}. Applications to
marked curves occur in Sections~\ref{sec:case-proof}--\ref{sec:exceptional-start}.

Let $G$ be simply connected and simple. Include all varying residue
parameters and any chosen ordering in the Hitchin coefficient image.
Let $R$ be the normalization of such an irreducible image.
Put $K=\C(R)$ and $k=\overline K$.
Assume the generic characteristic is generically regular semisimple
on the curve. At a mark $p$ choose a representative $\gamma_p$ over
$k((z_p))$. Let $\Omega_p$ be the allowed parahoric lattices with
their markings, modulo the loop centralizer of $\gamma_p$.
Representatives are conjugate since the centralizing torus has
trivial first cohomology over this field
\cite[Theorem~3.2.4]{BC22}. Indeed over
$k((z))$ a torus splits over some $z=u^a$, since finite extensions
are totally tamely ramified. Restriction and corestriction with
Hilbert's Theorem~90 kill its first cohomology by $a$. The
Kummer sequence then embeds this group in the second cohomology
of the finite $a$-torsion, which vanishes. The absolute Galois
group is procyclic, and in the cyclic formula for second
cohomology (invariants modulo norms), inflation upon multiplying
the order by $a$ multiplies the numerator by $a$.
The resulting bijections are independent of conjugator and define
Galois actions.

\begin{proposition}\label{prop:exceptional-component-field}
Consider the proper system including all components dominating $R$.
Assume the geometric generic fibre has exact residues, normalization
is an isomorphism there, and each connected component of the
reduced fibre is an abelian-variety torsor. Suppose each $\Omega_p$ is finite.
One may restrict throughout to the exact local residues. Assume every
ordinary discriminant contact is transverse at a smooth point,
and the coroots of the corresponding reflections, transported
along all paths to one fixed cameral marking, generate the coroot
lattice. Then the dominating components correspond to Galois orbits
in $\prod_p\Omega_p$. The component of $\omega$ has Stein base the
normalization of $R$ in $k^{\operatorname{Stab}(\omega)}$.
\end{proposition}
\begin{strategy}
Two objects with the same generic characteristic and local classes
differ by a twist under a commutative model $J$ of the regular
centralizer. The exponential sequence puts the obstruction to a
connected twist in the cocharacter coinvariants, which can be
nonzero. At an ordinary branch, changing the gluing by the stabilizer
$\alpha^\vee(-1)$ changes this obstruction by the coroot class
without changing the object. The generating hypothesis and simple
connectedness let us arrange zero obstruction. We then identify
the geometric components and descend their labels to recover the
Stein field.
\end{strategy}

\begin{proof}
No proper parabolic Weyl subgroup contains geometric monodromy,
since its reflections would span a proper subspace. Thus every
object of this characteristic is stable. An invariant parabolic
of type $P$ would give a fixed point in $W/W_P$.
At a transverse ordinary branch the residual semisimple part
centralizes just one root pair in addition to the Cartan.
Conjugate the lift into this centralizer by eliminating the
other root directions successively. The adjoint of the residue
is invertible there. On the rank-one summand the quadratic
invariant has order one, so the reduction is nonzero nilpotent.
A cyclic vector puts the summand in the form
$B=\left(\begin{smallmatrix}0&z\\1&0\end{smallmatrix}\right)$,
using that invariant as parameter and taking a square root of
a unit for the determinant. This gives regularity and a single
integral orbit, the special case of
\cite[Lemma~3.3.1 and Corollary~3.7.2]{Ngo10}
needed here. The same statements at ordinary unramified
points follow by diagonalization.
Trivialize the twisting line over the function field of the curve.
The Kostant section selects a regular element with the given
invariants on a fixed affine slice
\cite{Kos63}, \cite[(3.1.1) and Theorem~3.2.2]{Ric17}.
Indeed for a principal triple $(e,h,f)$ the strings give
$\fg=[e,\fg]\oplus\ker\ad f$. The second summand has
nonpositive heights, so the principal slice argument in
Section~\ref{sec:shifted-principal} gives a polynomial inverse
on $e+\ker\ad f$, also for repeated degrees. We only need the regular
semisimple generic value.
To this rational section glue representatives of any tuple on the marked discs and
integral regular representatives at the remaining exceptional
points. The local identifications exist by the torus vanishing
above. Patching torsors and sections uses
\cite[Lemma~2.2.11]{BC22}.
Simple connectedness fixes the topological degree.

\smallskip\noindent\emph{Twists in characteristic zero.}
We give the component argument also for a connected reductive
group before fixing topological type, including the case of
no marks. Compare \cite[Proposition~3.9.2, Lemma~4.10.2 and proof of
Proposition~4.10.3]{Ngo10}. To test geometric connectedness
we can identify $k$ abstractly with $\C$ since the two
algebraically closed fields have the same transcendence degree.
Only the finite algebraic cameral cover and its inertia groups
enter the test. No field automorphism is required to be
continuous.

Let $j:U\hookrightarrow C$ omit the marks and the ordinary
branches. Choose a connected component of the cameral torsor
over $U$ and write $\pi:D'\to C$ for its smooth completion,
$H$ for its group. On $U$ the centralizer is the descent of
the constant maximal torus $T$ by $H$. On $D'$ take $T$ with
congruence to the identity along a sufficiently thick
$H$-invariant divisor $A$ supported above all marks.
Denote this smooth model by $T_A$ (in each factor use
$1+u^N x$ invertible at a point of multiplicity $N$).
Use on $C$ the group
\[
       J=((\pi_*T_A)^H)^\circ
\]
with connected fibres. Here $\pi_*$ is restriction of scalars.
It is smooth by finite flatness and the fixed subgroup is
smooth by averaging infinitesimal lifts. At the marks this
group preserves each chosen lattice and marking. Indeed on
the splitting disc clear the denominators in the generic
torus action in affine coordinates of the parahoric.
Congruence of sufficiently high order then gives an integral
element reducing to one. This works for families by the same
polynomial identities. A common bound works on the finitely
many representatives and on their orbits by commutativity.

At an ordinary branch $u^2=z$ with reflection $s_\alpha$,
$J$ is the neutral part of the integral centralizer. In fact
the rank-one Levi is covered by its connected centre times
$\SL_2$ by a central isogeny. Local lifts exist over the
strictly henselian disc. The rank-one centralizer has matrices
$c+dB$ with $c^2-zd^2=1$, corresponding to the units
$c+ud$ of norm one. The identity part has $c(0)=1$.
Equivalently an equivariant torus unit with value in
$(T^{s_\alpha})^\circ$ is the product of a central unit and
such a norm-one unit under $\alpha^\vee$. Divide by its
constant and take the logarithm to see the even central
and odd coroot terms. The full stabilizer is generated by
this neutral model and $\alpha^\vee(-1)$.

Two objects with the same tuple differ by a $J$-torsor twist.
Off the marks and branches use the torsor of isomorphisms.
Glue trivial torsors on the exceptional discs using the local
identifications just established and those at the marks.
Conversely twisting preserves the tuple since smooth torsors
are trivial on complete discs. The action used for twisting
is algebraic by the local descriptions and the same patching
lemma. Changing the chosen identifications by loops fixing the
local objects has no effect on the glued object.

\smallskip\noindent\emph{The component group.}
For the analytic sheaf of sections the exponential sequence is
\[
 0\longrightarrow\mathcal L\longrightarrow\Lie J
       \xrightarrow{\exp} J\longrightarrow 1 .
\]
Indeed the exponential is onto each connected fibre and
locally invertible. Its kernel restricts to the local system
$2\pi i\Lambda$ on $U$, $\Lambda=X_*(T)$. The cokernel of
$j_!(2\pi i\Lambda)\to\mathcal L$ is supported at finitely many
points. Thus by duality on the oriented surface
\[
        H^2(C,\mathcal L)=H_c^2(U,2\pi i\Lambda)
                          \simeq \Lambda_H .
\]
The obstruction of a clutching loop is its logarithm jump
divided by $2\pi i$ in these coinvariants. Indeed the boundary
from the punctured disc is the orientation map from its local
coinvariants to the global ones. For a formal loop the same
calculation uses a convergent representative modulo $J$.
On the splitting disc leave the cocharacter power and constant
term unchanged and truncate the logarithm of the principal unit
equivariantly at sufficiently high order. In particular $z^\lambda$ at an unramified
point gives $\lambda$. At an ordinary branch the stabilizing
loop $\alpha^\vee(-1)$ has logarithm $\pi i\alpha^\vee$ with
jump $\pm2\pi i\alpha^\vee$, so we can kill the corresponding
coroot. By the hypothesis and simple connectedness we can
therefore arrange zero obstruction.

All twists of zero obstruction come from the connected
algebraic group $\Pic^0(D',A)\otimes_\Z X_*(T)$ of degree-zero
torus bundles trivialized on $A$. Indeed the norm
$\pi_*T_A\to J$, the product of the $H$-translates, lands
in the neutral model since the source has connected fibres.
Its differential is split surjective by averaging. Hence
$H^1(D',\ft(-A))\to H^1(C,\Lie J)$ is onto. Exponentiating
gives the claim analytically. The pointed line bundles are
algebraic by projectivity, and an analytic isomorphism of
the resulting algebraic torsors is algebraic by the graph
theorem, since the curve is projective and the isomorphism
torsor is quasi-projective. Here one can embed the extension
of structure group to the affine fixed subgroup in a vector
bundle, and the neutral reductions are open conditions.

The orbit map is algebraic by using the Poincar\'e bundle
with the indicated trivializations, locally on the parameter
space. The fibres of the forgetful map to the product of
ordinary Jacobians are connected rational groups of units
on $A$ modulo constants, or points when $A$ is empty. In the marked case they
map constantly into an abelian variety by hypothesis, so the orbit map
factors through the proper quotient. The finitely many disjoint
connected orbits are thus closed and exactly the geometric
components.
The labels are Galois equivariant since changing the local
conjugators acts through the loop centralizers. For a dominating
normal component with Stein field $F$, the geometric generic
connected components correspond to the embeddings $F\hookrightarrow k$
by proper Stein factorization and geometric connectedness of
the Stein fibres. The stabilizer of the chosen label therefore
fixes precisely this copy of $F$. Normality gives the claimed
integral closure by Proposition~\ref{prop:identify-actual-base}.
\end{proof}

For a single tuple of local orbits,
connectedness already follows from the transitive action of the
connected group of pointed torus bundles above. No properness of that orbit has to be checked.
More generally, replace coroot generation by the assumption
that geometric monodromy lies in no proper parabolic Weyl subgroup.
For each tuple divide $\Lambda_H$ by the ordinary coroot classes
and the classes of all loops fixing the marked representatives.
Two gluing twists whose obstructions agree in this quotient
differ, after changing identifications, by a zero-obstruction
twist. Thus if the quotient has finite order $a$, there are at
most $a$ connected components for this tuple by the same
closed-orbit argument. When it vanishes the tuple still labels
exactly one component.

\paragraph{Ordinary branching.}
For the interpolation arguments, suppose
evaluation at each ordinary point is submersive. Then a general
section avoids the singular discriminant by codimension and
meets its smooth part transversely by generic smoothness. If at
the generic point of the curve evaluation replaces independent
parameters by the basic invariants, leaving the remaining
parameters free, the arithmetic group is $W$ by base change
of the Cartan cover. The geometric group on the curve is a
normal subgroup. If the degree of each discriminant factor
exceeds the sum of its marked orders, ordinary inertia supplies
a reflection of each length. Conjugation then gives every
reflection and hence all the coroots in the proposition.

\section{Computing dual complexes by sewing}\label{sec:trinion-order}
Let $\UB$ be a positive-dimensional normalized Betti component in any
ordinary flat sector on a closed curve of genus at least two. We prove
that the dual complex $K$ of the crepant dlt compactification of $\UB$
is a PL $(d-1)$-sphere. Section~\ref{sec:closed-degree} uses this description of $K$.

We first compute the link of the cone of poles in the function field
and then identify the link with $K$.
For $\SL_n$ and $\GL_n$ the sewing construction in
\cite[Theorem~1.2 and \S4]{HS26b} orders the eigenvalues along
each seam. For general $G$ we use maximal tori and the Weyl group,
keeping track of the central changes of lift in the chosen flat sector.

\begin{lemma}\label{lem:closed-polar-descent}
Let $K$ be a function field over an algebraically closed field of
characteristic zero with a nonzero rational top form $\omega$ having
at most simple poles on every smooth model. On a smooth proper model
with SNC support of $\operatorname{div}\omega$, take the cone of
monomial valuations on the components of coefficient one in
$-\operatorname{div}\omega$, including the zero valuation.
This cone is independent of the model up to homogeneous rational PL
isomorphism. For a finite Galois extension $L/K$, restriction identifies
the cone for the pulled-back form modulo $\operatorname{Gal}(L/K)$
with that for $\omega$. The same holds for links up to PL equivalence.
\end{lemma}
\begin{strategy}
A divisorial valuation lies in the cone exactly when the form has log
discrepancy zero along it, and an inequality in local coordinates shows that
such valuations are monomial on a stratum of poles. Under a finite extension
log discrepancies multiply by the ramification index, so the cone upstairs
maps onto the cone downstairs, with Galois orbits as fibres.
\end{strategy}

\begin{proof}
At the generic centre of a divisorial valuation $v$ take regular
parameters $x_1,\ldots,x_c$ including the local boundary equations.
Write $b_i$ for the coefficients of $-\operatorname{div}\omega$,
putting zero on the other parameters. Then
\[
      1+\operatorname{ord}_v\omega\ \ge\ \sum_i(1-b_i)v(x_i).
\]
Indeed, complete the differentials by those of a separating
transcendence basis of the centre. In the wedge of $d\log x_i$ at
most one logarithmic differential of a uniformizer contributes.
Thus vanishing on the left forces a stratum of poles. Subdivide its
orthant toroidally to insert the ray $(v(x_i))$. The centre now lies
in the open divisor orbit over the generic stratum, since orbit
characters and their inverses have value zero. The inserted divisor
has coefficient one by the monomial change of variables. Applying
the inequality again forces its generic point. Hence the nonzero
rational points of the cone are exactly the positive rational
multiples of the divisorial valuations with equality to zero.

For normalized divisorial valuations $w/v$ the different gives
\[
  1+\operatorname{ord}_w\omega_L=e(w/v)(1+\operatorname{ord}_v\omega).
\]
Restriction and extension preserve divisoriality by the residue
transcendence degree criterion. Extensions form one Galois orbit,
so the assertion holds on rational points. To see the PL statement,
resolve the graph of the maps to the downstairs model equivariantly,
including the inverse boundary in the SNC divisor. A generic pole
stratum upstairs maps dominantly to a pole stratum downstairs, by
applying the preceding description to its equal-weight valuation.
Local boundary equations pull back to monomials times units there.
The resulting linear weight map on each cone computes restriction
first for rational weights and then for real weights by continuity.
Indeed for a regular germ one takes the minimum over its Taylor
support, which has only finitely many coordinatewise minimal terms,
and for fractions one subtracts. On faces this is localization at
the corresponding generic stratum. These rational PL maps give the
claimed bijection on real points modulo the group, since a missing
point or two inequivalent preimages would already occur on rational
polyhedra at rational points. Subdivision into cones of linearity
gives a PL inverse. Applying the degree-one case to common resolutions
identifies all models. Matching vertices on simplicial subdivisions
of the ray sections gives the assertion on links.
\end{proof}

\subsection{The ordered field}
A pair of pants is a sphere with three holes. Let $H$ be simply connected simple, $T$ a maximal torus of rank $r$
and $W$ its Weyl group. Order the regular semisimple monodromies
$A,B,(AB)^{-1}$ of a pair of pants by choosing invariant Borels,
equivalently lifts of their spectra to $T$. The finite \'etale cover
of the regular open in $H^2$ is irreducible. Its monodromy projects
onto each $W$, since a one-word ordering is open in
$(H/T)\times T\times H$. For a simple root $\alpha$ take
\[
 A=a\,\iota_\alpha\begin{pmatrix}0&-1\\1&2+v\end{pmatrix},
 \qquad a\in(\ker\alpha)^\circ
\]
with $a$ general and $\iota_\alpha:\SL_2\to H$ the root homomorphism.
Only the root pair $\pm\alpha$ collides at $v=0$. For general $B$
a small loop gives a reflection on the first word alone.
Conjugation and cyclic permutation now give all of $W^3$.

For the adjoint group frame each puncture by an invariant Borel.
Cut the three-punctured sphere into two ideal triangles. The
triangle charts and the gluing map of
\cite[Lemma~3.15, Theorem~3.16 and Lemma~13.6, v4]{GS19}
give an open torus in this framed space. Indeed the open
relative-position conditions in the triangle charts are unchanged
by rescaling the edge pinnings. The three edge Cartans act by
translations. Pulling back a character along the action gives
a Laurent unit, whose restriction at the identity is the original
character. Their quotient is a torus. The three boundary labels
are likewise monomials up to constants.

They have full rank. Before taking the quotient, vary $A,B$ in
the regular open of $H^2$. At a general pair the Lie centralizers
intersect trivially. For instance diagonalize $A$ and take $B$
in the big cell with all simple root coordinates nonzero. At
fixed first two classes the derivative of the product, right
translated to the identity, has image
\[
 (1-\Ad A)\Lie H+\Ad A(1-\Ad B)\Lie H .
\]
Its annihilator is precisely that intersection. Thus the three
spectra vary independently, also after the finite orderings.
This holds on the dense torus as well.

Lift the first two Cartans to $T$. Each determines a unique
lift of its word in the specified Borel, since unipotent
radicals agree. The third word follows by multiplication.
The finite \'etale pullback is a disjoint union of tori, by
the lattice description of isogenies. Each has full label rank
and hence meets the regular open. That open is the image of an
open subset of the irreducible ordered cover of $H^2$, so the
pullback is a single torus.

To prove that the map to $T^3$ is surjective on cocharacters, we
construct a loop for each simple coroot. For $u=u_1\ne\pm1$, fix general
$b=u_2+u_2^{-1}$ and $c=u_3+u_3^{-1}$ and set
\[
 A=\begin{pmatrix}u&0\\0&u^{-1}\end{pmatrix},\quad
 p=\frac{c-u^{-1}b}{u-u^{-1}},\quad
 B=\begin{pmatrix}p&1\\p(b-p)-1&b-p\end{pmatrix}.
\]
Then $\det B=1$, $\operatorname{tr}B=b$ and $\operatorname{tr}(AB)=c$.
Wind $u$ once around zero. Apply $\iota_\alpha$ to these matrices
and multiply the three words by general elements of
$(\ker\alpha)^\circ$ of product one.
Every root outside $\{\alpha,-\alpha\}$ restricts nontrivially to this kernel, so
only finitely many $u_1$ need be avoided. The other two ordered flags
close up since ordered diagonalizers differ by the torus.
This loop has winding $(\alpha^\vee,0,0)$. Stratified transversality
moves it into the preimage of the open torus without
changing its winding, since the complement has real codimension at
least two. Cyclic permutations and the simple coroot basis prove the
claim. Thus over $F'=\C(T^3)$ the generic fixed-label field is a split
torus field of dimension $q=\dim H-3r$. Indeed the same big-cell
calculation gives stabilizer $Z(H)$ for a general pair. The
complement of the open torus has smaller generic fibre dimension.
The ordered regular locus is integral, being a quotient of the
irreducible ordered cover above. Its geometric generic fibre is
reduced in characteristic zero and equidimensional, since the
geometric components are conjugate. They must all meet the split
torus fibre, so there is only one. At fixed regular labels the
flags are uniquely recovered. The unframed geometric generic fibre
is therefore integral as well.

\subsection{The residual directions}
Work over the label field $F'=\C(T^3)$. The three labels
are independent, hence intrinsically generic. In the relative
coordinates $z_1,\ldots,z_q$ of the ordered torus write the
Goldman form as
\[
                \sum_{i<j} c_{ij}\,d\log z_i\wedge d\log z_j .
\]
By Lemma~\ref{lem:log-goldman} the form is regular on the
torus, since word traces are regular there. On $(\PP^1)^q$
it is logarithmic along the coordinate boundary. The $d\log z_i$
are a global basis of logarithmic differentials there, so the
$c_{ij}$ are regular on this projective variety and belong to
$F'$. Taking double residues at $z_i=z_j=0$ gives
$c_{ij}\in\Q$. The Goldman pairing is nondegenerate by surface
duality, so the relative volume is a nonzero constant multiple
of $\bigwedge_j d\log z_j$, independent even of the labels.
After extending $F'$ to its algebraic closure, the geometric
polar cone is PL $\R^q$ by Lemma~\ref{lem:closed-polar-descent}.
If $q=0$ there is no residual action to compute.

We show that reordering fixes this cone pointwise by specializing
one pair of labels to a collision. Take a simple reflection $w$
in the first factor and write its root as $m\gamma$ with $\gamma$
primitive. Complete $\gamma$ to a character basis $(\gamma,b)$
of $T^3$. By the lattice splitting above, $(\gamma,b,z)$ are
coordinates on the total torus. At the generic point of
$\gamma=1$ the other words are regular semisimple, and the
first word $A$ is regular with nontrivial rank-one unipotent
part. Indeed the remaining free labels still exclude all proper
parabolic relations, so conjugation orbits have dimension $\dim H$.
The semisimple alternative for $A$ costs three dimensions in $H$,
one for its spectrum and two for its larger centralizer.
Its invariant flags add back only one dimension, those in a
rank-one Levi. The other word $B$ is free and the other flags
finite, so this alternative cannot fill a divisor of the torus.

For each of these regular words the flag with a given label
is unique, since a nontrivial unipotent in rank one fixes just
one Borel. Consequently $w$ specializes to the identity on
$\gamma=1$. Choose edge pinnings to lift to representatives.
Properness extends the reordered flags over the generic discrete
valuation ring, and uniqueness identifies the limiting flags. The limit is still in the open torus.

Put $s=\gamma-1$. Consider the total rational volume
\[
             d\log s\wedge\bigwedge_i d\log b_i
                            \wedge\bigwedge_j d\log z_j .
\]
The reflection sends $s$ to $-s/(1+s)$ and the $b_i$ to
$b_i(1+s)^{n_i}$. Since reordering preserves the relative
Goldman volume, the multiplier of the displayed form is
$1/(1+s)$.
For monomial weights $(a,0,v)$ on $(s,b,z)$ with $a\ge0$
the multiplier has value zero. Thus $w$ preserves the half-space
of these valuations. For rational weights this follows from the
pole criterion in Lemma~\ref{lem:closed-polar-descent} on a
toric model, since the transformed weights of $s,b$ are again
$a,0$. For real weights use continuity, taking minima of the
finitely many monomials in numerators and denominators.
We obtain a homogeneous PL involution fixing the open set
$a\gg|v|$, since $(wz_j)/z_j$ specializes to one at $s=0$.
We use the following observation twice. A finite-order homogeneous
PL automorphism of a half-space fixing an open set or the entire
boundary pointwise is trivial. Indeed, take the link at level one
of the sum of the translates of a polyhedral norm and triangulate
equivariantly. This PL ball has a fixed top simplex, either in the
open set after subdivision or incident to a boundary facet. Fixation
propagates across interior facets. For a ray the link is a point.
Taking $a=0$ now proves the assertion for each label.

\subsection{Sewing a fixed closed sector}
Lift the $2g$ generators through the central isogeny
$Z(G)^\circ\times\prod H\to G$ with finite kernel $C_0$. The sector
fixes the product of commutators in each simple factor to a central
element $\zeta$. The choices of lift are quotiented by $C_0^{2g}$.
The word fibre in $H^{2g}$ is irreducible
\cite[Corollary~4.1.4(2)]{AA16}. Cut along a connected
loopless trivalent graph, starting with the theta graph and increasing
genus by replacing an edge with two end edges joined by a double edge.
One can realize the defect by excising a disc and prescribing
$\zeta^{-1}$ on its new boundary, with the product of commutators
followed by the boundary word equal to one. Put this disc inside
a single pair of pants. Its three seam words then multiply to
$\zeta$, and all other vertex products are one. Opposite sides of
a seam have inverse holonomies after transport. Multiplying the
third word of the distinguished vertex by $\zeta^{-1}$ reduces its
calculation to the usual trinion.
As the graph has no loops, the three labels at each vertex are
independent in the common edge field, even after inversion and
central translation.

By van Kampen, sewing amounts to choosing vertex representations
and edge intertwiners modulo changes of vertex frames. Over a
geometric generic point of the seam labels, each vertex space
before quotient is irreducible. Indeed all triples are stable by
genericity. Each component is invariant under the connected
group and has closed image in the quotient. One surjects by
the vertex calculation, hence contains every orbit.
Each intertwiner varies in a torsor under the seam torus.
Thus the ordered cover dominates the labels with geometrically
integral generic fibre. Every component of this finite \'etale
ordering cover dominates the irreducible sector, hence the
unordered labels and, by finiteness, the ordered labels. This
proves connectedness, with deck group $W^E$ for the edge set $E$.

There are rational representatives over the ordered vertex
fields. Diagonalizing one word reduces the adjoint torsor to
the split torus $T/Z(H)$, whose first Galois cohomology vanishes.
The intertwiner torsors are likewise split. Only the vertex
centres still act, by ratios of their endpoint values. The
bending torus is therefore the product of edge tori modulo
these finite coboundaries, again split.

Write $u,z,y$ for the seam, residual and bending coordinates.
Goldman's twist formula \cite[Theorems~4.5 and~4.7]{Gol86}
pairs bends with $d\log u$ by a constant invertible matrix.
Indeed a bend by $\xi$ is represented on a collar by
$d\chi\otimes\xi$, with $\xi$ parallel and $\chi$ increasing
transversely from zero to one. Integrating the cup pairing first
across the collar and then around the seam pairs $\xi$ with the
variation of $\log u$ up to orientation. Conjugation directions
are orthogonal to the Cartan and the central defect leaves the
adjoint system unchanged.

At fixed seams variations are exact on the collars. Subtracting
coboundaries there gives the sum of the vertex pairings modulo
bends. Each bending differential in the top wedge must pair with
a seam differential, so the vertex calculation gives the volume
up to a nonzero constant as
$\bigwedge d\log u_i\wedge\bigwedge d\log z_j\wedge\bigwedge d\log y_k$.

\paragraph{The quotient.}
By Lemma~\ref{lem:closed-polar-descent} the ordered cone is Euclidean.
Write its coordinates as $(s,z,v)$ with seam space $L$, residual
space $V$ and bending space $L^*$, identifying Cartans with their
duals by the invariant form. The action is homogeneous PL of the form
\[
   w(s,z,v)=(ws,\phi_w(s,z),w^*v+a_w(s,z)).
\]
Here $w^*$ denotes the contragredient action. Indeed reordering acts
on vertex fields independently of the intertwiners. On each edge
it changes the diagonalizing frames by normalizer elements, hence
acts on bending characters by the Weyl matrix times rational factors
in the earlier variables. Replacing $v$ by
$|W^E|^{-1}\sum_w(w^*)^{-1}\pr_3(w(s,z,v))$ is a translation on
each fibre and eliminates $a_w$ by reindexing. The residual
calculation gives $\phi_w(0,z)=z$.

If $ws=s$, the cyclic group generated by $w$ acts on
$\R_{\ge0}\times V$ by $(a,z)\mapsto(a,\phi_w(as,z))$, fixing its
boundary pointwise. The half-space observation above gives
$\phi_w(s,z)=z$. Choose $g_s$ sending $s$ to a fixed closed
Weyl chamber. The change
$z\mapsto\phi_{g_s}(s,z)$ agrees on chamber walls by this stabilizer
calculation, has inverse $z'\mapsto\phi_{g_s^{-1}}(g_s s,z')$,
and makes the residual action trivial.

A central change of lift preserves the ordered flags. On each
vertex torus it translates by a constant, being a deck
transformation over the adjoint chart. Hence it fixes the seam
and vertex valuations. It commutes with bending, so on each
remaining real fibre it acts by a translation, necessarily zero
by finite order. Thus the only quotient is the paired action on $L\oplus L^*$,
a doubled real Weyl action. Its quotient is PL Euclidean by the
shelling argument in Section~\ref{je:elliptic}. The contribution of
each simple factor is $(2g-2)q+2(3g-3)r=(2g-2)\dim H$. A central
torus of rank $a$ has the standard logarithmic symplectic volume in
handle coordinates and adds $2ga$ fixed directions.

\paragraph{The dual complex of the crepant model.}
Apply Section~\ref{sec:logarithmic-form} to the original $G$-tuple
with the surface relation imposed. On the dense irreducible locus
the cup pairing is nondegenerate by surface duality. Thus the
filtered compactification is log canonical with Goldman volume
of divisor $-D$, the negative of the reduced boundary. Its
interior is canonical, giving here the conclusion needed from
\cite[Theorem~6.2 and proof of Proposition~6.1, v3]{Shu25}.
A divisible Veronese gives an ample Cartier divisor supported
on $D$. Proposition~\ref{prop:dlt-retain} gives a crepant dlt modification
which is an isomorphism over $\UB$.
The dual complex of this dlt pair is the link of its monomial cone.
By Lemma~\ref{lem:closed-polar-descent} this link is the PL sphere
$S^{d-1}$ computed above.
\section{Volume and periods at singular values}\label{sec:period-appendix}
This appendix supplies the last step of the proof of
Theorem~\ref{thm:comparison}(3) for punctured curves
(Section~\ref{sec:regular-box}). Proposition~\ref{prop:polar-measure} shows
that regular weights have full measure; Lemma~\ref{lem:energy-periods}
identifies the limiting energy with a convex period potential;
Lemma~\ref{lem:period-support} gives an affine support at a singular value;
and Proposition~\ref{prop:singular-separation} excludes a segment of
preimages.

Assume $k>0$. Write $f_s=h_s:M_s\to Z_0$ for the proper maps in the splitting of
Proposition~\ref{prop:stein-product}, $d=2b>0$, and $\Delta$
for the complement of the dilation-invariant open of regular tori
in the smooth exact stratum. All weights in this section are
unprojectivized.

\begin{proposition}\label{prop:polar-measure}
At each full polar crossing $p$ with weight orthant $\sigma_p$,
the inverse image of $\Delta$ under $u_p=u|_{\sigma_p}$ is null
for Lebesgue measure.
\end{proposition}
\begin{proof}
On each slice put $\omega_{K,s}=\Im\Omega_{\mathrm{Dol},s}$.
Let $dV_s=|\omega_{K,s}^{d}/d!|$ on the smooth exact locus,
extended by zero. For a nonnegative continuous function $\varphi$
of compact support on $Z_0$ we claim
\[
 c_p\int_{\sigma_p}\varphi(u_p(w))\,dw
       \ \le\ \int_{M_0}\varphi(f_0)\,dV_0,\qquad c_p>0.
\]
First the integrals on $M_s$ tend to the right side as $s\to0$.
Properness reduces this to finitely many product charts of
Proposition~\ref{prop:rotation-family} with continuous cutoffs.
The density is a universal constant times the squared absolute
value of the relative holomorphic symplectic volume. In a product
chart that volume differs from the constant central volume by
a holomorphic unit. Indeed the ratio and its inverse extend by
normality across the complement of codimension at least two.
The central symplectic form extends on a resolution, so on the
product of the resolution with the disk the densities have a
bounded smooth majorant on compact sets. Dominated convergence
proves the assertion, including at singular points.

For $s=1/t>0$ pull the integral back by the tame correspondence
and Higgs dilation. On the dense smooth exact open the measure
is $t^{-d}dV_1$. In the chart at $p$ write
$z_j=\exp(-tw_j+i\theta_j)$. The squared absolute logarithmic
volume is a smooth positive density at the crossing times
$\prod_j |d\log|z_j|\,d\theta_j|$, so $t^{-d}$ cancels the
Jacobian. For rationally independent positive weights the lifted
base value tends to $u_p(w)$ on the specified sheet. Omitted
analytic sets have zero volume. Restrict to this single chart
and apply Fatou's lemma along integer $t\to\infty$, setting
the integrand to zero outside the chart. The limiting angular
integral is the positive constant $c_p$. This proves the claim.
The measure on the right assigns zero mass to $\Delta$, since
$f_0^{-1}\Delta$ is a proper algebraic subset of the integral
$M_0$. The asserted nullity follows.
\end{proof}

\subsection{The convex potential}

Let $S$ be the integral of the sum of squared eigenform norms,
with multiplicities in the faithful trace representation, over
the marked curve for the central coefficients. Write $E$ for the
renormalized energy $\lim_{L\to\infty}(\int_{C_L}|du|^2-\kappa L)$.
Here the angular baseline $\kappa$ and the energy both use twice
the normalization of Section~\ref{sec:tame-estimate}.
Normalize the squared Higgs
and eigenform norms accordingly. In an orthonormal conformal
coframe, $\Phi=T_0(dx+i\,dy)$ has energy density
$e=\|T_0+T_0^*\|^2+\|i(T_0-T_0^*)\|^2=4\tr(T_0T_0^*)$
from the self-adjoint part $\Phi+\Phi^*$ of the flat connection.
For a regular torus $F_y$ put
\[
 \lambda=\iota_{\mathcal E}\Omega_{\mathrm{Dol}},\qquad
 \Xi_y(\gamma)=\frac{-i}{2\pi}\int_\gamma\lambda,\qquad
 I(y)=\Re\Xi_y ,
\]
where $\mathcal E$ is the holomorphic Euler field. Thus
$d\lambda=\Omega_{\mathrm{Dol}}$ and $I$ uses the primitive
of the shared real form with circle periods divided by $2\pi$.
Write $\Xi=(a,c)$ in a locally flat real symplectic homology
basis for the alternating form induced by $[\omega_I]|_{F_y}$.

\begin{lemma}\label{lem:energy-periods}
The continuous function $S$ satisfies, over the regular open,
\[
 S=C_0 H,\qquad H=\tfrac12\Im(\bar a^{\mathsf T}c)
\]
for a constant $C_0>0$. On each full weight cone $S\circ u$
is convex.
\end{lemma}
\begin{strategy}
The same local estimate \eqref{eq:disc-excess} that separates the
highest line in Section~\ref{sec:directed-periods} identifies the
rescaled energy with the integral of the limiting eigenvalue norms.
Thus $S\circ u$ is a limit of convex graph minima. On the other hand, the
fibre average of the squared $L^2$-norm of the Higgs field gives a
moment map on the base for the averaged form. The Riemann bilinear
relations express its differential as a positive multiple of $dH$.
\end{strategy}

\begin{proof}
We need one energy limit, both for the original problem and
for the homogeneous endpoint. In either problem keep the
peripheral spectra fixed and let $t\to\infty$. If the coefficients
of $\Phi/t$ tend to the central tuple at $y$, then
\begin{equation}\label{eq:energy-limit}
                         t^{-2}E\longrightarrow S(y).
\end{equation}
Indeed on every fixed truncation the scaled energy density converges
uniformly to the spectral density by \eqref{eq:disc-excess}.
The subtracted angular baseline divided by $t^2$ tends to zero.
For a bound uniform in the truncation length, use the harmonic metric
on a fixed core. Its energy and the angular energies of its boundary
circles are $O(t^2)$ by the same disc estimate. Extending the
boundary periods by Lemma~\ref{lem:tail-estimate} gives a competitor
of excess $O(t^2)$. By Lemma~\ref{lem:fixed-tame-exhaustion} the
excess beyond height $L$ is therefore $O(t^2e^{-cL}+L^{-1})$:
the energy up to $L$ dominates the free infimum there.
After division by $t^2$ we may let $L\to\infty$.
The limiting integral is continuous even at repeated roots.
In the logarithmic frame all nonleading coefficients of the
monic characteristic polynomial of degree $N$ vanish at the
marks by nilpotence. They are $O(e^{-r})$ on bounded sets of
central tuples, so each root is $O(e^{-r/N})$ by substitution.

For independent positive weights take $|z_i|=e^{-tw_i}$ at a
crossing. Then $R/t\to a(w)$ and Section~\ref{sec:geom-inputs}
gives \eqref{eq:energy-limit} with $y=u(w)$ for all phases.

To prove convexity we now use the \emph{value} of the graph
minimum. Fix a mesh on the translation cover of degree $q$ in
Appendix~\ref{sec:sampled-edge}. Take $a_R=(R^{-1}\log|h_l|)_l$
for the faithful representation. Inequality~\eqref{eq:mesh-projection}
and the triangle bound give
\[
 \frac M{R^2}-\frac{C_{h,L}}R
 \le Q(p(a_R))\le \frac A{R^2}+Ch^{2/k_0}.
\]
Here $A\le q(E+\kappa L)$, and by
Lemma~\ref{lem:fixed-tame-exhaustion} the difference between
$q(E+\kappa L)$ and $M$ is $O(R^2e^{-cL}+L^{-1})$.
Multiply by $R^2/t^2$ and let $t\to\infty$. By homogeneity and
continuity of the projection,
\[
 \left| S(u(w))-\frac1q Q\bigl(p((-v_w(h_l))_l)\bigr)\right|
    \le C a(w)^2(e^{-cL}+h^{2/k_0}).
\]
Each $-v_w(h_l)$ is a maximum of finitely many linear forms by
the monomial valuation formula. The inequality therefore extends
from independent weights to the whole cone by continuity and
closedness of the feasible parameter cone. The minimum is convex
and nondecreasing in these right sides by
Lemma~\ref{lem:valued-measurement}. Taking $h\to0$ and then
$L\to\infty$ proves convexity.

It remains to identify $S$ with the period potential. Let
$V=\int_{F_y}\omega_I^b/b!$, locally constant by closedness,
and set $\bar\omega=V^{-1}(f_0)_*(\omega_I^{b+1}/(b+1)!)$
on the regular open. For a real base tangent $v$ take its
metric-orthogonal lift $v^h$. Then $\bar\omega(v,Iv)$ is the
fibre average of $|v^h|^2$. By the Lagrangian property
$\eta_v=(\iota_{v^h}\Omega_{\mathrm{Dol}})|_{F_y}$ is independent
of the lift and holomorphic, using local holomorphic lifts.
Cartan's formula gives $d\Xi(v)$ as its periods multiplied by
$-i/(2\pi)$. The complex structure $J$ exchanges horizontal
and vertical spaces isometrically, so the same average is a
fixed positive multiple of
\[
 V^{-1}\int_{F_y}i\eta_v\wedge\bar\eta_v\wedge
                         \omega_I^{b-1}/(b-1)! .
\]
Expanding in the exterior algebra of the torus in the chosen
symplectic basis gives a positive multiple of
$\Im(\overline{da(v)}^{\mathsf T}dc(v))$.
By symmetry of the period matrix $\sum_j da_j\wedge dc_j=0$.
Thus for $a=x+i p$, $c=y'+i q$, the form
$\sum_j dx_j\wedge dy'_j$ has type $(1,1)$.
Evaluation on $(v,Iv)$ now gives
$\bar\omega=-C_1\sum_j dx_j\wedge dy'_j$, $C_1>0$.
In particular $(x,y')$ are local coordinates.

The circle rotating $\Phi$ has moment a positive multiple of
$f=\|\Phi\|_{L^2}^2$ for $\omega_I$, with sign
$df=-C_2\iota_X\omega_I$, $C_2>0$. To check the formula at the
punctures, note that differentiating the squared norm on the configuration
space gives the identity for $(0,i\Phi)$. To stay in the adapted
slice compensate by the compact grading generator of the
nilpotent $\mathfrak{sl}_2$-triple, cut off towards the core.
It is parallel for the leading angular connection and periodic
since its initial value centralizes the angular holonomy. The
remaining model terms are $O(1/r)$, so this gauge tangent is
square integrable \cite[(5.8), \S7.1 and Remark~7.3]{BGM20}.
Pairing it with a tangent solution on the truncated curve gives
the linearized gauge moment, zero on solutions, and boundary
terms $\int_{S_T}\langle\xi,\dot A_\theta\rangle\,d\theta$.
The generator $\xi$ is bounded and $\dot A_\theta$ square
integrable, hence a common sequence of cuts makes all these
terms tend to zero. The bulk pairing converges by square
integrability. This proves the claimed identity on the quotient.

For the induced circle field $X_Z$, integrate
$\iota_X(\omega_I^{b+1}/(b+1)!)=-C_2^{-1}df\wedge\omega_I^b/b!$
along the compact fibres. Closedness of $\omega_I$ and constancy
of $V$ give $d\bar f=-C_2\iota_{X_Z}\bar\omega$ for the fibre
average $\bar f$. In the given real symplectic basis
holomorphic differentials have periods $(v,\tau v)$ with
$\tau=\tau^{\mathsf T}$ and $\Im\tau>0$ by the Riemann bilinear
relations. Both $\lambda|_{F_y}$ and the $\eta_v$ are holomorphic,
so $c=\tau a$, $dc=\tau\,da$ and $a^{\mathsf T}dc=c^{\mathsf T}da$.
Thus $dH=q^{\mathsf T}dx-p^{\mathsf T}dy'$. The circle multiplies
periods by $e^{i\theta}$, giving $d\bar f=C_0\,dH$ with $C_0>0$.

On the central system the nilpotent residues give zero angular
baseline, so $E=f$. Apply \eqref{eq:energy-limit} over $\delta_t y$.
The convergence is uniform on these fibres since every choice
of points gives the same scaled coefficients. Thus
$t^{-2}\bar f(\delta_t y)\to S(y)$. As $\bar f-C_0H$ is constant
along the ray and $H$ has degree two, $S=C_0H$ there.
The regular open is connected by irreducibility.
\end{proof}

\subsection{Specializing the markings}

Fix $0\ne z\in\Delta$ and a small semialgebraic neighbourhood
$U$ of $z$. Write $S_U$ for the smooth exact locus over $U$,
and $F=f_0^{-1}(z)$. Choose $U$ small enough for the retraction
in the proof below before fixing the cell and its markings.
In a full open convex cell of weights
over $U$ let $L$ be the labelled meridian lattice. We use the
segment homotopies and the regular box contractions in the same
$S_U$ as in Section~\ref{sec:regular-box}. Thus the markings
$P_y:L\to H_1(F_y;\Z)$ at regular $y=u(w)$ have a common
composite to $H_1(S_U;\Z)$, pull the fibre polarization back
to one form $E_\sigma$ on $L$, and satisfy
\[
                      P_y^* I(y)=Aw .
\]

\begin{lemma}\label{lem:resolved-meridians}
On the regular part of $U$ there is a flat complex covector
$\eta_y$ with $P_y^*\eta_y=C$ independent of the marking in
this cell. In each of finitely many fixed semialgebraic cuts
trivializing homology, $\Xi_y-\eta_y\to0$ as $y\to z$.
\end{lemma}
\begin{proof}
We have $b\ge2$, since the punctured part of an irreducible
normal positively graded affine curve is a single $\C^*$-orbit
and the regular open is invariant. By
Proposition~\ref{prop:stein-product}, $F\cap S_U$ has real
codimension at least $2b\ge4$. Perturbing loops and bounding
two-chains relative to their boundaries to be transverse to a
finite partition of $F\cap S_U$ into smooth locally closed
algebraic pieces shows that
$H_1(S_U\setminus F;\Z)\to H_1(S_U;\Z)$ is an isomorphism.

Take a projective resolution $\pi:\widetilde M\to M_0$
principalizing the fibre ideal, an isomorphism over
$S_U\setminus F$, with $D=(\pi^{-1}F)_{\rm red}$ simple normal
crossings. Write $\widetilde U=(f_0\pi)^{-1}U$. Invert the
preceding isomorphism and include the complement into the resolved
tube to obtain $\iota:H_1(S_U;\Z)\to H_1(\widetilde U;\Z)$.
Thus $\iota j_yP_y=\widetilde Q$ is independent of the marking.

The absolute form $\lambda$ extends regularly to $\widetilde M$
by the divisor test in Proposition~\ref{prop:stein-product}.
Its restrictions to the
smooth projective components of $D$ are closed and agree on
intersections. In crossing coordinates radial integration gives
one local primitive on all incident branches, so the restrictions
of $-i\lambda/(2\pi)$ define a class on $D$. A semialgebraic
triangulation gives a neighbourhood retraction $\rho$ to $D$ by
taking an open star after subdivision. By the initial choice
of $U$, possible by properness,
pull the class back to $\widetilde U$ and call it $c_z$.
Set $\eta_y=c_z\iota j_y$. Transport sweeps out cylinders in this
tube, proving flatness. Now $C=c_z\widetilde Q$.

Partition the regular base into finitely many semialgebraic
trivializing cells. For both this partition and the preceding
triangulation see \cite[Theorems~2.1 and~6.4]{DK82}.
On each, transport semialgebraic basis loops by the trivialization.
In a Euclidean semialgebraic embedding of a relatively compact
resolved tube the resulting families $\gamma_y$ and
$\rho\gamma_y$ have uniformly bounded lengths. Indeed each
coordinate level has uniformly boundedly many components,
by finite triviality applied to the map sending $(y,t)$ to
$y$ and the coordinate at time $t$. This bounds the variation
by a constant times the range. For any partition, integrate
the number of successive intervals straddling a level, omitting
the finitely many endpoint levels.

The loops $a=\gamma_y$, $b'=\rho\gamma_y$ are uniformly $o(1)$
apart by compactness and $\rho|_D=\id$. Use a smooth semialgebraic
embedding of the resolution, representing projective points by
orthogonal projectors. Extend the form locally by tubular projection. For each
term $A\,dx_i$, integration by parts on the closed loops gives
\[
 \int A(a)\,da_i-\int A(b')\,db'_i
 =\int(A(a)-A(b'))\,da_i-\int(a_i-b'_i)\,d(A(b'))=o(1)
\]
by the length bound. Integration on $b'$ computes $c_z$.
The same conclusion holds
on each fixed semialgebraic slit after algebraic base change,
by pulling back the cells. There are finitely many connected
pieces and the basis change is constant on each piece.
\end{proof}

Extend $H=S/C_0$ continuously. Denote by $[\ ,\ ]_E$ the dual
alternating pairing, with
$[(p,q),(x,y')]_E=q^{\mathsf T}x-p^{\mathsf T}y'$ in a real
symplectic basis.

\begin{lemma}\label{lem:period-support}
After shrinking $U$, on the closure of each such cell one has
\[
 H(u(w))\ \ge\ H(z)+[\Im C,Aw-\Re C]_{E_\sigma},
\]
with equality whenever $u(w)=z$.
\end{lemma}
\begin{proof}
Resolve the base and the discriminant, isomorphically over
the regular open. At a point over $z$ take a coordinate polydisk
with boundary $s_1\cdots s_k=0$. Use local algebraic parameters
and a finite root cover of the $s_i$. The weight-one monodromy
theorem \cite[(6.1), pp.~245--246]{Sch73} makes the commuting
monodromies unipotent. For a direct proof in one variable, polarize
the integral weight-one system by a relatively ample line bundle,
which exists by projectivity. Trivialize on the upper
half-plane with deck transformation $\zeta\mapsto\zeta+1$.
Relative to the splitting $F\oplus\bar F$ at $i$, the holomorphic
Hodge subspace is the graph of $T(\zeta):F\to\bar F$ with
$\|T\|<1$, by positivity for the polarization. The scalar
Schwarz lemma on matrix coefficients gives
$\|T(\zeta)\|\le |(\zeta-i)/(\zeta+i)|=:r$. For a real vector
whose holomorphic part is $v+Tv$, the squared Hodge norm is
$2(\|v\|^2-\|Tv\|^2)$, whereas the squared norm at $i$ is
$2\|v+\overline{Tv}\|^2$. Their ratio is at most
$(1+r)/(1-r)$. At $i+n$ this is $O(1+n^2)$, so both positive
and negative monodromy powers have operator norm $O(1+|n|)$.
All eigenvalues have modulus one. The integral characteristic
polynomials of all powers then have bounded coefficients and
belong to a finite set. Thus the eigenvalues are roots of unity,
and the linear bound limits Jordan blocks to size two.
Apply the argument on transverse discs, then on all positive
monomial discs after the root cover. For the commuting logarithms
$N_i$ on homology this gives $(\sum m_iN_i)^2=0$ for all positive
integers $m_i$. Hence $N_iN_j=0$. The $N_i$ are infinitesimally
symplectic also for the real polarization from $\omega_I$, since
the integral powers of $\exp N_i$ preserve it. Thus
$E(N_i x,N_j y)=-E(x,N_iN_j y)=0$ for that polarization $E$.
Take the first half of a symplectic cycle basis to span a
Lagrangian containing $\sum\mathrm{im}\,N_i$. Each $N_i$ kills
that Lagrangian. In this basis continuation about $s_i=0$ sends
$(a,c)$ to $(a,c+M_i a)$ and adds $M_i=M_i^{\mathsf T}$ to
$\tau$. Put $\zeta_i=\log s_i/(2\pi i)$.

We verify the local expansions without assuming rationality
of this second polarization. Put $T=\tau-\sum M_i\zeta_i$.
For each real $v$ the single-valued function
$\exp(i v^{\mathsf T}Tv)$ has at most polynomial growth along
the coordinate divisors, since $\Im\tau>0$. It is meromorphic
there by multiplication by sufficiently high coordinate powers.
Its winding about each divisor is zero since its logarithm is
single-valued. It is therefore a holomorphic unit. Local logarithms
and polarization give holomorphic $T$. Letting each $\Im\zeta_i$
tend separately to infinity gives $M_i\ge0$. On
$\bigcap\ker M_i$, $\Im T(0)$ is positive definite by the
minimum principle on each nonzero real quadratic evaluation.

On fixed slits the periods are bounded by
Lemma~\ref{lem:resolved-meridians}. Thus the single-valued vector
$a$ extends holomorphically. By $c=\tau a$ we have
$c-\sum M_i a\zeta_i=Ta$, already holomorphic. Boundedness of
$c$ on transverse slits forces $M_i a|_{s_i=0}=0$.
Thus $a_0=a(0)$ lies in the common kernel, and $c$ tends on
fixed slits to $c_0=T(0)a_0$. These limits represent $\eta$.
Put $\alpha=a-a_0$, $v=(T-T(0))a_0$ and $h=a_0^{\mathsf T}v$.
Then $c-c_0=\tau\alpha+v$. Since $dc=\tau\,da$ and $c=\tau a$,
we have $(d\tau)a=0$. Symmetry gives
\[
 dv=-(d\tau)\alpha,\qquad dh=\alpha^{\mathsf T}(d\tau)\alpha .
\]
For the difference from the proposed affine support
\[
 G=H-H(z)-(\Im c_0)^{\mathsf T}\Re\alpha
                 +(\Im a_0)^{\mathsf T}\Re(c-c_0)
\]
we obtain by substitution
\[
 2G=\alpha^*(\Im\tau)\alpha+
           \Im\big((\bar\alpha+\alpha)^{\mathsf T}v+h\big).
\]
To test the sign without logarithms, replace $\Im\tau$ on the
right by $\Im T+r^{-1}\sum M_i$, with an independent $r>0$.
We claim nonnegativity for all sufficiently small $(s,r)$ off
the coordinate boundary. Indeed, after multiplication by $r$
the strict failure set is semianalytic. If its closure contained
the origin, rectilinearization \cite[Theorem~0.2]{BM88}
would give a real analytic arc of failure: lift a convergent
sequence to one of the compact sets in that theorem and take a
segment into an incident quadrant. Along the resulting arc
\[
 \tau'=(2\pi i t)^{-1}\sum_i(\operatorname{ord}_t s_i)M_i+O(1).
\]
If $\alpha\equiv0$ then $v=h=0$. Otherwise write
$\alpha=t^\ell p+O(t^{\ell+1})$, $p\ne0$. The differential
identities give $v=O(t^\ell)$ and $h=O(t^{2\ell})$. If some
$M_i p\ne0$, the positive term with $r^{-1}$ dominates.
Otherwise the pole annihilates $p$, both bounds improve by
one order, and $p^*\Im T(0)p>0$. Both cases contradict failure.
Take $r^{-1}=\min_i\Im\zeta_i$. Restoring the full sum
$\sum_i(\Im\zeta_i)M_i$ only adds a positive semidefinite
matrix. Hence $G\ge0$. Properness gives finitely many such charts.

The linear term just obtained is
$[\Im\eta_y,\Re(\Xi_y-\eta_y)]_E$ in every simultaneous
marking. Pulling back by $P_y$ gives the asserted affine term.
It tends to zero as regular $y\to z$ by the finitely many fixed
cuts of Lemma~\ref{lem:resolved-meridians}, irrespective of
possible winding of $P_y$. By Proposition~\ref{prop:polar-measure}
regular weights are dense, and continuity proves both the
inequality on the closure and contact at every inverse point.
\end{proof}

\subsection{A planar estimate at a singular direction}
\label{sec:singular-planar-bound}

\begin{proposition}\label{prop:singular-separation}
The closure of each of the above full convex cells contains
at most one inverse point of $z$.
\end{proposition}
\begin{strategy}
On each smooth subchamber the Hessian of $H\circ u$ is compatible
with a fixed symplectic form. Its restriction to two directions
with nonzero symplectic pairing has determinant bounded below by
the square of that pairing. Two preimages would give a segment of
contact with the affine support of
Lemma~\ref{lem:period-support}, hence a convex function on a rectangle that
vanishes on one side and has Monge--Amp\`ere measure bounded below; an
integration argument shows that no such function exists.
\end{strategy}

\begin{proof}
Write $\tau=X+iY$. From $dc=\tau\,da$ and the differential of
$H$ in Lemma~\ref{lem:energy-periods} its Hessian in $(x,y')$ is
\[
 g=\begin{pmatrix}Y+XY^{-1}X&-XY^{-1}\\
                    -Y^{-1}X&Y^{-1}\end{pmatrix}.
\]
This is positive and compatible with the dual symplectic form.
Cover the regular weights by countably many neighbourhoods
with regular boxes and finite subdivisions as above. On each
open subchamber $P_y$ is constant in a flat basis, so
$P_y^*I=Aw$ gives the Hessian of $H\circ u$ by linear pullback.
It is compatible with one fixed nondegenerate form
$\omega_\sigma=A^*(E_\sigma^{-1})$, up to sign. For this Hessian
metric $g_\sigma$ write $e_\perp$ for the component of $e$
orthogonal to $v$. Then $|\omega_\sigma(v,e)|$ is bounded by
$\|v\|_{g_\sigma}\|e_\perp\|_{g_\sigma}$, since the compatible
complex structure is an isometry. Squaring gives
\[
 \det\big(D^2(H\circ u)|_{v,e}\big)\ge|\omega_\sigma(v,e)|^2
\]
in the indicated two directions on these open subchambers.
Their union has full measure by Proposition~\ref{prop:polar-measure}
and nullity of the countably many subdivision walls.

Two inverse points would give a segment of contact with the affine
bound of Lemma~\ref{lem:period-support}, by convexity. Write a shorter
segment as $w_0+xv$, $|x|\le2$, in the relative interior of its
smallest face. The finite defining inequalities give an open ball
of strictly inward vectors $e$ for which
\[
       w_0+xv+ye \quad (|x|\le2,\ 0<y\le1)
\]
lies in the open cell. By nondegeneracy we can shrink the ball so
that $|\omega_\sigma(v,e)|^2\ge c>0$ throughout it. For each fixed
$x,y$ with $y>0$ the displayed map of $e$ is an affine isomorphism
onto its image. The exceptional null set of weights therefore pulls
back to a null set of $e$. Fubini gives a single such $e$ for which
almost every point of this rectangle lies in the smooth subchambers.

Restrict $H\circ u$ minus its affine support to this rectangle,
obtaining a convex function $f\ge0$ with $f(x,0)=0$ and
$\det D^2 f\ge c$ almost everywhere. Write $M=\max f>0$.
By vertical convexity $f(x,y)\le My$, so the one-sided horizontal
slopes on $[-1,1]$ are bounded in absolute value by $My$.
For almost every $y$ their total variation bounds
$\int_{-1}^1 f_{xx}\,dx$ by $2My$. Since $f_{xx}f_{yy}\ge c$,
Cauchy--Schwarz gives
\[
        \int_{-1}^1 f_{yy}(x,y)\,dx\ \ge\ \frac{2c}{My}.
\]
This is not integrable at zero. Yet on every vertical line the
one-sided slopes for $0<y<1/2$ lie between $0$ and $2M$ by
convexity and the minimum at zero. Their variation bounds the
integral of $f_{yy}$ there, a contradiction by Fubini.
\end{proof}

\bookmarksetup{startatroot}
\section*{Acknowledgments \& AI disclosure}

We have made substantial use of AI in this project since October 24, 2026.
The main results emerged from several weeks of discussion with AI, during which we supplied the main ideas and directed the research.
We used AI to assess the feasibility of proposed approaches, develop technical arguments, check proofs and references, and improve the exposition.

We have independently checked the arguments and references, and have substantially revised the manuscript.

\bookmarksetup{startatroot}

\end{document}